%% file: main.tex
\pdfoutput=1
\documentclass[11pt]{article}

\RequirePackage{amsmath}
\RequirePackage{amssymb}
\RequirePackage{amsthm}
\RequirePackage{bm}
\RequirePackage{url}
\usepackage{multirow}
\usepackage{natbib}
\usepackage{makecell}
\usepackage{booktabs}
\usepackage{array}
\usepackage{url}
\usepackage{algorithm}
\usepackage{algorithmic}
\usepackage{dsfont}
\usepackage{enumerate}
\usepackage[shortlabels]{enumitem}
\usepackage{mathtools}
\usepackage[margin=1in]{geometry}
\usepackage{graphicx}
\usepackage{subcaption}
\usepackage[colorlinks,
            linkcolor=blue,
            anchorcolor=blue,
            urlcolor=blue,
            citecolor=blue
            ]{hyperref}
\usepackage[T1]{fontenc}
\usepackage{nicefrac}
\usepackage[dvipsnames,svgnames]{xcolor}
\usepackage[utf8]{inputenc}
\usepackage{amsfonts}
\usepackage{lmodern}
\usepackage[protrusion=true,expansion=true]{microtype}
\usepackage{cancel}
\usepackage{thmtools}
\usepackage{caption}
\usepackage{enumitem}

\allowdisplaybreaks

\makeatletter
\@tfor\next:=acdeghijklnopqrstuvwxyzABCDEFGHIJKLMNOPQRSTUVWXYZ\do{%
  \def\command@factory#1{%
    \expandafter\def\csname b#1\endcsname{{\mathbf{#1}}}
  }
 \expandafter\command@factory\next
}
\makeatother

\makeatletter
\@tfor\next:=ABCDEFGHIJKLMNOPQRSTUVWXYZ\do{%
  \def\command@factory#1{%
    \expandafter\def\csname c#1\endcsname{{\mathcal{#1}}}
  }
 \expandafter\command@factory\next
}
\makeatother

\makeatletter
\@tfor\next:=ABCDEFGHIJKLMNOPQRTUVWXYZ\do{%
  \def\command@factory#1{%
    \expandafter\def\csname #1#1\endcsname{{\mathbb{#1}}}
  }
 \expandafter\command@factory\next
}
\makeatother

\makeatletter
\def\greekvectors#1{%
 \@for\next:=#1\do{%
    \def\X##1;{%
     \expandafter\def\csname b##1\endcsname{{\bm{\csname##1\endcsname}}}
     }
   \expandafter\X\next;
  }
}
\greekvectors{Alpha,Beta,Gamma,Delta,Theta,Lambda,Xi,Pi,Sigma,Upsilon,Phi,Chi,Psi,Omega,alpha,beta,gamma,delta,epsilon,zeta,theta,iota,kappa,lambda,mu,nu,xi,pi,rho,sigma,tau,upsilon,phi,chi,psi,omega,varphi,varepsilon,varrho,vartheta}
\makeatother

\makeatletter
\@tfor\next:=abcdefghijklmnpqstuvwxyz\do{%
  \def\command@factory#1{%
    \expandafter\def\csname t#1\endcsname{{\tilde{#1}}}
  }
 \expandafter\command@factory\next
}
\makeatother

\makeatletter
\@tfor\next:=ABCDEFGHIJKLMNOPQRSTUVWXYZ\do{%
  \def\command@factory#1{%
    \expandafter\def\csname t#1\endcsname{{\widetilde{#1}}}
  }
 \expandafter\command@factory\next
}
\makeatother

\makeatletter
\def\greekvectors#1{%
 \@for\next:=#1\do{%
    \def\X##1;{%
     \expandafter\def\csname t##1\endcsname{{\tilde{\csname##1\endcsname}}}
     }
   \expandafter\X\next;
  }
}
\greekvectors{Alpha,Beta,Gamma,Delta,Theta,Lambda,Xi,Pi,Sigma,Upsilon,Phi,Chi,Psi,Omega,alpha,beta,gamma,delta,epsilon,zeta,eta,theta,iota,kappa,lambda,mu,nu,xi,pi,rho,sigma,tau,upsilon,phi,chi,psi,omega,varphi,varepsilon,varrho,vartheta}
\makeatother

\makeatletter
\@tfor\next:=abcdefghijklmnopqrstuvwxyz\do{%
  \def\command@factory#1{%
    \expandafter\def\csname hat#1\endcsname{{\hat{#1}}}
  }
 \expandafter\command@factory\next
}
\makeatother

\makeatletter
\@tfor\next:=ABCDEFGHIJKLMNOPQRSTUVWXYZ\do{%
  \def\command@factory#1{%
    \expandafter\def\csname hat#1\endcsname{{\widehat{#1}}}
  }
 \expandafter\command@factory\next
}
\makeatother

\makeatletter
\def\greekvectors#1{%
 \@for\next:=#1\do{%
    \def\X##1;{%
     \expandafter\def\csname hat##1\endcsname{{\hat{\csname##1\endcsname}}}
     }
   \expandafter\X\next;
  }
}
\greekvectors{alpha,beta,gamma,delta,epsilon,zeta,eta,theta,iota,kappa,lambda,mu,nu,xi,pi,rho,sigma,tau,upsilon,phi,chi,psi,omega,varphi,varepsilon,varrho,vartheta}
\makeatother

\makeatletter
\def\greekvectors#1{%
 \@for\next:=#1\do{%
    \def\X##1;{%
     \expandafter\def\csname hat##1\endcsname{{\widehat{\csname##1\endcsname}}}
     }
   \expandafter\X\next;
  }
}
\greekvectors{Alpha,Beta,Gamma,Delta,Theta,Lambda,Xi,Pi,Sigma,Upsilon,Phi,Chi,Psi,Omega}
\makeatother

\makeatletter
\@tfor\next:=abcdefghijklmnopqrstuvwxyz\do{%
  \def\command@factory#1{%
    \expandafter\def\csname bar#1\endcsname{{\bar{#1}}}
  }
 \expandafter\command@factory\next
}
\makeatother

\makeatletter
\@tfor\next:=ABCDEFGHIJKLMNOPQRSTUVWXYZ\do{%
  \def\command@factory#1{%
    \expandafter\def\csname bar#1\endcsname{{\overline{#1}}}
  }
 \expandafter\command@factory\next
}
\makeatother

\makeatletter
\def\greekvectors#1{%
 \@for\next:=#1\do{%
    \def\X##1;{%
     \expandafter\def\csname bar##1\endcsname{{\bar{\csname##1\endcsname}}}
     }
   \expandafter\X\next;
  }
}
\greekvectors{alpha,beta,gamma,delta,epsilon,zeta,eta,theta,iota,kappa,lambda,mu,nu,xi,pi,rho,sigma,tau,upsilon,phi,chi,psi,omega,varphi,varepsilon,varrho,vartheta}
\makeatother

\makeatletter
\def\greekvectors#1{%
 \@for\next:=#1\do{%
    \def\X##1;{%
     \expandafter\def\csname bar##1\endcsname{{\overline{\csname##1\endcsname}}}
     }
   \expandafter\X\next;
  }
}
\greekvectors{Alpha,Beta,Gamma,Delta,Theta,Lambda,Xi,Pi,Sigma,Upsilon,Phi,Chi,Psi,Omega}
\makeatother

\newcommand{\diff}{\mathrm{d}}

\newcommand{\op}{\mathrm{op}}

\newcommand{\Unif}{\mathrm{Unif}}
\newcommand{\Bern}{\mathrm{Bern}}

\DeclarePairedDelimiterX{\expectarg}[1]{[}{]}{%
  \ifnum\currentgrouptype=16 \else\begingroup\fi
  \activatebar#1
  \ifnum\currentgrouptype=16 \else\endgroup\fi
}
\newcommand{\innermid}{\nonscript\;\delimsize\vert\nonscript\;}
\newcommand{\activatebar}{%
  \begingroup\lccode`\~=`\|
  \lowercase{\endgroup\let~}\innermid
  \mathcode`|=\string"8000
}

\newcommand{\inparen}[1]{\left(#1\right)}

\usepackage{thm-restate}

\ifx\BlackBox\undefined
\newcommand{\BlackBox}{\rule{1.5ex}{1.5ex}}
\fi
\ifx\proof\undefined
\newenvironment{proof}{\par\noindent{\bf Proof\ }}{\hfill\BlackBox\\[2mm]}
\fi

\theoremstyle{plain}
\newtheorem{theorem}{Theorem}
\newtheorem{corollary}[theorem]{Corollary}
\newtheorem{lemma}{Lemma}
\newtheorem{proposition}{Proposition}

\theoremstyle{definition}

\newtheorem{assumption}{Assumption}

\theoremstyle{remark}

\usepackage[capitalize,noabbrev]{cleveref}
\usepackage{refcount}
\newcommand{\crefpdf}[2]{\texorpdfstring{\cref{#2}}{#1 \getrefnumber{#2}}}
\crefname{claim}{claim}{claims}
\crefname{conjecture}{conjecture}{conjectures}
\crefname{assumption}{Assumption}{Assumptions}
\crefname{condition}{condition}{conditions}

\usepackage{graphicx}
\usepackage{booktabs}
\usepackage{natbib}
\usepackage{algorithm}
\usepackage{algorithmic}
\usepackage{amsthm}
\usepackage{amssymb}
\usepackage{amsfonts}
\usepackage{mathrsfs}
\usepackage{enumerate}
\usepackage{braket}
\usepackage{pifont}
\usepackage{geometry}[margin=1in]
\usepackage{color}
\usepackage{float}
\usepackage{indentfirst}

\newcommand{\indep}{\rotatebox[origin=c]{90}{$\models$}}

\makeatletter

\newcommand{\Rn}[1]{\uppercase\expandafter{\romannumeral#1}}
\makeatother

\title{\huge Graph Misspecification in Network Interference: Robustness of the PC Balancing Estimator}

\author{
Binghua Li$^{1}$
\and
Tianhao Wang$^{2}$
\and
Shuangning Li$^{3}$\thanks{Correspondence:
\texttt{shuangning.li@chicagobooth.edu}}
}

\date{
$^{1}$University of California, Berkeley\\
$^{2}$University of California, San Diego\\
$^{3}$University of Chicago
}

\usepackage{needspace}
\addtotheorempreheadhook{\Needspace{3\baselineskip}}
\AddToHook{cmd/bibsection/after}{\addcontentsline{toc}{section}{\refname}}

\makeatother

\begin{document}

\maketitle

\begin{abstract}
Network interference methods often rely on an observed interference graph to model how treatment effects spill over across units. In practice, however, this graph is rarely known exactly and is often constructed from imperfect proxies. This paper studies how graph misspecification affects the PC balancing estimator proposed by \citet{li2022random} for the average indirect effect under network interference. In their random graph framework, the PC balancing estimator modifies a natural unbiased estimator by balancing its weights against the leading principal components of the interference graph, yielding consistency and asymptotic normality when the graph is correctly specified. We consider several forms of graph misspecification. First, we show that when the true interference graph has unobserved edge weights, the PC balancing estimator constructed from the corresponding binary graph remains consistent and asymptotically normal. Second, we study observed graphs that are supergraphs or subgraphs of the true graph. The estimator remains valid under suitable supergraph conditions, which motivates a union-graph strategy when several candidate graphs are available. For randomly sampled subgraphs, a modified estimator using known sampling probabilities restores consistency. Finally, when graph errors are independent of treatment assignment, the estimator remains consistent and asymptotically normal as long as the observed graph is close enough to the true graph in operator norm, and a counterexample with an error of the same order shows that the operator norm of the adjacency error is the right measure of misspecification. In contrast, when graph errors depend on treatment assignment, even very small perturbations can invalidate inference.
\end{abstract}

\section{Introduction}
Causal inference aims to answer questions about cause-and-effect relationships, such as ``What is the effect of a new policy on economic growth?'', ``How does a medical treatment impact patient recovery?'', or ``What is the influence of a product feature on user engagement?'' The goal is to estimate the effect of an intervention from observed or experimental data. Classical formulations typically rely on the Stable Unit Treatment Value Assumption (SUTVA) \citep{rubin1980randomization}, which states that the outcome of each unit depends only on its own treatment status, independent of all other units. Such an assumption enables clear definitions of causal estimands and applications of well-established identification and estimation strategies \citep{imbens2015causal}.

In many applied settings, however, SUTVA can be violated, and cross-unit interference arises when the treatment assigned to one unit affects the outcomes of others. Such interference can occur in diverse domains: in public health, vaccinations may confer herd immunity by protecting untreated individuals through reduced disease  transmission~\citep{ali2005herd, hudgens2008toward}; in digital advertising, social influence can cause treatments to affect not only the targeted individuals but also their peers, for instance when users observe friends adopting a product or endorsing an advertisement \citep{aral2011creating,bakshy2012social}; in online marketplaces, product listings compete for customer attention, so a treatment benefiting one listing, such as a promoted placement, can reduce traffic to competing listings \citep{johari2022experimental}. The presence of interference poses significant challenges for causal inference, as it invalidates standard identification assumptions and can render classical estimators biased, even in experimental settings.

A structured and increasingly adopted approach to modeling interference is the network interference framework \citep{toulis2013estimation, eckles2017design, athey2018exact, aronow2017estimating, leung2020treatment, savje2021average,  li2022random, CortezRodriguezEichhornYu+2023}. In this formulation, an interference graph encodes the channels through which units may influence each other: Nodes represent units, and edges represent possible pathways of spillover. The potential outcome of each unit is modeled as a function of its own treatment and the treatments assigned to other neighbor units in the graph. For instance, interference often arises from social interactions between units, in which case the graph may be a social network with edges indicating acquaintances or communication links. In the online marketplace competition example above, the graph can instead be a competitor network, where an edge between two units indicates that they compete for the same set of users. In either case, knowledge of the interference graph is central to addressing interference.

Many existing methods explicitly leverage the structure of the interference graph either to design experiments or to construct estimators. For example, \citet{aronow2017estimating} use the interference graph to define exposures, which are then used to specify causal estimands and construct estimators; \citet{eckles2017design} design clustered randomization experiments based on the graph, enabling estimators with reduced bias; and \citet{li2022random} use the graph directly in their PC balancing estimator to estimate spillover effects in the presence of interference.

In practice, the interference graph is rarely observed exactly and must often be approximated using proxies. For example, in social platforms such as Facebook, friendship or interaction networks can serve as proxies for social influence pathways \citep{bakshy2012role, bond201261}. In field experiments in economics or political science, researchers may conduct surveys to elicit self-reported connections \citep{banerjee2013diffusion, cai2015social}.

Given that interference graphs are often constructed from imperfect proxies, it is natural to ask:
\begin{quote}
\itshape How can causal inference be conducted when the observed interference graph is misspecified? To what extent are existing estimators robust to such misspecification? And can we leverage any structure in the misspecification to improve inference?
\end{quote}
In this paper, we aim to address these questions by studying the PC balancing estimator proposed by \citet{li2022random} within a random graph framework.

In the network interference literature, most studies adopt a design-based perspective, where randomness arises solely from treatment assignment \citep{toulis2013estimation, eckles2017design, athey2018exact, aronow2017estimating, leung2020treatment, savje2021average, CortezRodriguezEichhornYu+2023}. In contrast, \citet{li2022random} take a super-population perspective, assuming that the observed units are random draws from a larger population, that edges form randomly with probabilities depending on unit-level features, and that potential outcomes are random realizations from an underlying distribution. Under this framework, randomness stems not only from treatment assignment but also from network formation and outcome generation. This super-population approach facilitates the development of asymptotic theory and estimators that go beyond existing design-based results, offering stronger guarantees for inference under network interference \citep{li2022random}.

More specifically, \citet{li2022random} focus on estimating the average direct effect (ADE) and the average indirect effect (AIE). They show that the Horvitz--Thompson and Hájek estimators are consistent for estimating the ADE, and these estimators do not depend on the interference graph. They further propose the PC balancing estimator for the AIE, which explicitly depends on the interference graph. Under regularity conditions and the random graph assumption, they establish consistency and a central limit theorem for this estimator, provided that the interference graph is correctly specified.

In this paper, we study the robustness of the PC balancing estimator under various forms of graph misspecification and provide practical guidelines for improving robustness and interpreting results when such misspecification may occur. Since the average overall effect (AOE) equals the sum of the ADE and AIE \citep{hu2022average}, an AOE estimator can be obtained by adding any ADE estimator to the PC balancing estimator. Because ADE estimators are graph-independent, the impact of graph misspecification on the AOE estimator is entirely determined by its effect on the PC balancing estimator for the AIE. Consequently, our robustness results for the AIE naturally extend to the AOE.

\subsection{Overview of Main Results}

We now provide a brief overview of our main results. Throughout this paper, we assume that interference occurs through a true underlying graph. However, the researcher observes a potentially different graph and constructs the PC balancing estimator based on this observed graph. We examine several types of interference graph misspecification, characterize the robustness of the PC balancing estimator under each case, and provide practical guidelines for handling such misspecification.

\paragraph{Weighted graphs}
In Section~\ref{sec:weighted_graphs}, we consider the case where the true underlying graph has weighted edges, but only an unweighted version of the graph is observed. The edge weights reflect the relative importance of each neighbor's treatment in determining a unit's potential outcome. For example, in settings where interference arises from social interactions, the true graph may represent a social network in which certain individuals are much closer to a given person than others and thus exert a stronger influence. In the absence of weight information, it is not immediately clear whether the PC balancing estimator remains valid. Interestingly, and somewhat surprisingly, we establish in Theorem~\ref{thm:weighted_graphs} that the PC balancing estimator based on the unweighted graph is still consistent for the AIE, and a central limit theorem continues to hold. This result demonstrates that the PC balancing estimator is robust to misspecification in the form of missing edge-weight information.

\paragraph{Supergraphs and subgraphs}
Next, in Sections~\ref{sec:supersampling} and \ref{sec:subsampling}, we study cases where the observed graph is either a supergraph or a subgraph of the true interference graph. A supergraph may arise when additional, irrelevant edges are recorded, for example, when a social network is constructed from all historical interactions rather than current relationships. A subgraph may arise when some true edges are missing, for example, when friendship data are collected from a single platform and do not capture offline connections. When the observed graph is a supergraph, we show in Theorem~\ref{thm:supersampling} that the resulting PC balancing estimator remains consistent for the AIE. This observation suggests a useful practical strategy: if multiple candidate graphs are available and at least one is believed to be correct (as in \citealt{weinstein2023causal}), then taking the union of their edges and constructing the PC balancing estimator based on this union graph yields a consistent AIE estimator under certain low-rank conditions. The situation differs when the observed graph is a subgraph of the true graph. In this case, the standard PC balancing estimator is generally inconsistent. However, if the observed edges constitute a random subsample of the true edges and the subsampling probability is known, a modified PC balancing estimator can be constructed that is consistent for the AIE (see Theorem~\ref{thm:subsampling} for details).

\paragraph{General graph misspecification}
Finally, in Section~\ref{sec:arb_miss}, we consider general forms of graph misspecification without the structural restrictions discussed above. When the graph errors are independent of the treatment assignment, the gap between the PC balancing estimator based on the observed graph and the (infeasible) estimator based on the true graph is controlled by the operator norm of the difference between their adjacency matrices. As a result, the estimator retains its original limiting distribution whenever the observed graph is close enough to the true graph in this norm (Theorem~\ref{thm:arb_miss_upper}). Theorem~\ref{thm:arb_miss_lower} shows that this requirement is sharp in order: we construct an example in which an operator-norm error of the same order changes the limiting distribution. The operator norm is therefore the right measure of misspecification. Building on this, Section~\ref{sec:simulation_random_flipping} proposes a simple robustness check that perturbs the observed graph to assess how much misspecification a conclusion can tolerate. In contrast, when the misspecification depends on treatment, the PC balancing estimator becomes highly sensitive: even small adversarial perturbations to the graph can shift the limiting distribution of the estimator (Theorem~\ref{thm:arb_miss_treatment}).

\subsection{Related Work}\label{sec:related_work}

Several papers study causal inference under interference when the observed network is an imperfect measurement of the true one. \citet{li2021causal} consider Bernoulli designs with a noisy observed network, characterize the bias and variance that the noise induces in standard estimators, and reduce the bias using repeated measurements of the network. \citet{hardy2019estimating} treat the measured network as a noisy representation of the true spillover pathways and correct the resulting bias with a mixture model, while \citet{egami2021spillover} shows that unobserved networks bias spillover estimates even under randomization and develops sensitivity analyses. \citet{weinstein2023causal} bound the bias from using a misspecified network and propose an estimator that is unbiased if at least one of several candidate networks is correct, and \citet{weinstein2025bayesian} treat the true network as latent and combine proxy networks in a Bayesian model. Other papers target specific forms of error. \citet{shankar2024ab} estimate the global average treatment effect using only a superset of each unit's neighbors, which is close in spirit to our supergraph result. \citet{weinstein2026sensitivity} develop bias corrections and a sensitivity analysis for edges missing between sampled ego-networks, and \citet{wilkinsreeves2026single} build proxy exposures from partially observed networks and give a rate under which the error from estimating the network is first-order negligible. More broadly, \citet{savje2024causal} gives conditions under which exposure effects can be estimated precisely even when the exposure mapping is misspecified.

Most of these works propose new estimators or corrections tailored to a particular error model. We instead ask how robust an existing estimator, the PC balancing estimator, is to graph misspecification within the random graph framework of \citet{li2022random}: we characterize which forms and magnitudes of misspecification it tolerates without modification, and when it breaks down.

\input{sections/setting}

\input{sections/weighted_graphs}

\input{sections/sub_super_sampling}

\input{sections/arb_miss}

\newpage
\appendix
\makeatletter
\let\c@lemma\c@theorem
\let\c@proposition\c@theorem
\makeatother
\counterwithin{theorem}{section}
\counterwithin{equation}{section}
\renewcommand{\thelemma}{\thetheorem}
\renewcommand{\theproposition}{\thetheorem}
\renewcommand{\theHtheorem}{\theHsection.\arabic{theorem}}
\renewcommand{\theHlemma}{\theHtheorem}
\renewcommand{\theHproposition}{\theHtheorem}

\section*{Overview of the Appendix}
\addcontentsline{toc}{section}{Overview of the Appendix}

Appendix~\ref{appendix:weighted} proves the results of \cref{sec:weighted_graphs} on weighted graphs. It also contains \cref{thm:infer_dir}, a central limit theorem for graph-independent estimators of the average direct effect under weighted interference, and \cref{prop:weighted_pc_needed}, which shows that, without the PC correction, the estimator of the average indirect effect can have diverging variance under weighted interference; neither is stated in the main text. Appendix~\ref{appendix:supergraph} proves the supergraph results of \cref{sec:supersampling}, namely \cref{thm:supersampling} and \cref{cor:imperfect_supersampling,cor:composite_graph}; \cref{cor:supersampling_construction} is proved in the main text. It also contains \cref{lem:two_graphs}, which compares the estimators computed from two graphs and is used again in Appendix~\ref{appendix:general}. Appendix~\ref{appendix:subgraph} proves the random-subgraph result of \cref{sec:subsampling}, \cref{thm:subsampling}. Appendix~\ref{appendix:general} proves the results on general graph misspecification in \cref{sec:arb_miss}, namely \cref{thm:arb_miss_upper,thm:arb_miss_lower,thm:arb_miss_treatment}.

\input{sections/weighted_graph}

\input{sections/supersampling}

\input{sections/unweighted_graph_with_misspecification}

\input{sections/general_misspecification}

\end{document}

%% file: sections/setting.tex
\section{Setting}

In this section, we introduce the formal setting. We begin by reviewing the framework and main results in \citet{li2022random} and then turn to cases where the interference graph may be misspecified.

\subsection{Network Interference under a Random Interference Graph}

Following \citet{li2022random}, consider a study with $n$ subjects, indexed by $i = 1, \dots, n$. Each subject is independently assigned a binary treatment $W_i \in \{0, 1\}$ according to a Bernoulli trial with probability $\pi = \mathbb{P}(W_i = 1)$. The vector of treatment assignments is denoted by $\mathbf{W} = (W_1, \dots, W_n) \in \{0, 1\}^n$. For each subject, we observe a real-valued outcome $Y_i \in \mathbb{R}$. Following the Neyman–Rubin causal model \citep{imbens2015causal}, we posit the existence of potential outcomes: for any treatment vector $\mathbf{w} \in \{0, 1\}^n$, the potential outcome for subject $i$ is denoted by $Y_i(\mathbf{w})$. The observed outcome corresponds to the potential outcome under the realized treatment assignment, $Y_i = Y_i(\mathbf{W})$.

Assume a network interference model in which interactions among subjects are represented by an undirected interference graph $\bE$, where $E_{ij} = 1$ indicates a connection between subjects $i$ and $j$. A subject's outcome may depend on their own treatment as well as on the treatments of their neighbors in $\bE$. Formally, for any two treatment vectors $\mathbf{w}$ and $\mathbf{w}'$, if $w_i = w'_i$ and $w_j = w'_j$ for all $j$ such that $E_{ij} = 1$, then $Y_i(\mathbf{w}) = Y_i(\mathbf{w}')$.

The objective is to estimate causal effects, including the average direct effect $\bar{\tau}_{\mathrm{ADE}}(\pi)$, the  average indirect effect $\bar{\tau}_{\mathrm{AIE}}(\pi)$, and the average overall effect $\bar{\tau}_{\mathrm{AOE}}(\pi)$ \citep{hu2022average}:
\begin{align}
    \bar{\tau}_{\mathrm{ADE}}(\pi) &= \frac{1}{n} \sum_{i=1}^n \mathbb{E}_\pi \left[ Y_i(w_i = 1;\bw_{-i}) - Y_i(w_i = 0; \bw_{-i}) \mid Y(\cdot) \right],\label{def:taubar,dir}\\
    \bar{\tau}_{\mathrm{AIE}}(\pi) &= \frac{1}{n} \sum_{i=1}^n \sum_{j \neq i} \mathbb{E}_\pi \left[ Y_j(w_i = 1;\bw_{-i}) - Y_j(w_i = 0; \bw_{-i}) \mid Y(\cdot) \right],\label{def:taubar,ind}\\
    \bar{\tau}_{\mathrm{AOE}}(\pi) &= \frac{d}{d\pi} \left\{ \frac{1}{n} \sum_{i} \mathbb{E}_\pi \left[ Y_i \mid Y(\cdot) \right] \right\}.\label{def:taubar,tot}
\end{align}
Here, the expectation $\mathbb{E}_{\pi}$ is taken over the random treatment vector $\mathbf{W}$, and $Y_j(w_i = x; \mathbf{w}_{-i})$ denotes the potential outcome for subject $j$ when subject $i$ is assigned treatment $x$, while all other subjects receive their realized treatments. Given a sampling model for the potential outcomes and the graph, we are also interested in the corresponding population-level estimands, defined as the large-sample limits of the finite-sample quantities, if these limits exist:
\begin{align}
    \tau_{\mathrm{ADE}}(\pi) &= \lim_{n \to \infty} \mathbb{E}[\bar{\tau}_{\mathrm{ADE}}(\pi)],\label{def:taubar,dirlimit}\\
    \tau_{\mathrm{AIE}}(\pi) &= \lim_{n \to \infty} \mathbb{E}[\bar{\tau}_{\mathrm{AIE}}(\pi)],\label{def:taubar,indlimit}\\
    \tau_{\mathrm{AOE}}(\pi) &= \lim_{n \to \infty} \mathbb{E}[\bar{\tau}_{\mathrm{AOE}}(\pi)].\label{def:taubar,totlimit}
\end{align}

We focus on estimating the AIE. In contrast, the ADE admits consistent estimators whose forms do not depend on the interference graph, including the Horvitz--Thompson and Hájek estimators \citep{li2022random}.\footnote{The theoretical properties of the ADE estimator may nevertheless differ in the weighted setting. For completeness, Appendix~\ref{appendix:direct_effect_weighted_graph} discusses whether the central limit theorem for the ADE estimator continues to hold and whether the asymptotic variance changes in this setting.} Moreover, since the AOE equals the sum of the ADE and AIE \citep{hu2022average}, an AOE estimator can be obtained by adding any graph-independent ADE estimator to the AIE estimator. Consequently, when considering interference graph misspecification, our robustness results for the AIE naturally extend to the AOE.

We now present the assumptions introduced in \citet{li2022random}, reorganized here for clarity.

\begin{assumption}[Random Interference Graph]\label{assump:random_graph_graphon}
Each subject $i \in [n]$ has an independent type $U_i \sim \Unif[0,1]$. Let $G : [0,1]^2 \to [0,1]$ be a symmetric measurable function, and for a sparsity level $\rho_n \in (0,1]$ define
\begin{equation}
    G_n(x,y) = \min\{1,\, \rho_n\, G(x,y)\}.
\end{equation}
Conditional on $\{U_i\}_{i=1}^n$, the edges $\{E_{ij} : 1 \le i < j \le n\}$ are independent across $(i,j)$, with
\begin{equation}
    E_{ij} \sim \Bern \bigl(G_n(U_i,U_j)\bigr).
\end{equation}
The adjacency matrix $\bE$ is symmetric with $E_{ji}=E_{ij}$ and $E_{ii}=0$.
\end{assumption}

\begin{assumption}[Graphon Regularity, Sparsity, and Low-Rank Structure]\label{assump:graphon}
    The function
\begin{equation}
\label{eqn:g1_def}
        g_1 (u):= \int_{0}^1 \min\{1, G(u, t)\}  \mathrm{d}t
\end{equation}
     is bounded away from 0, i.e., $ g_1(u_1) \geq c_l \text{ for any } u_1. $ The graphon has a finite second moment: $ \mathbb{E} [G(U_1, U_2)^k] \leq c_u^k, \text{ for } k=1,2. $ The sparsity parameter $\rho_n$ satisfies
    \begin{align*}
        \liminf \frac{\log \rho_n}{\log n} > -\frac{1}{2} \quad \text{and} \quad \limsup \frac{\log \rho_n}{\log n} < 0.
    \end{align*}
    Finally, suppose that we have a rank-$r$ graphon of the form
    \begin{align*}
        G(U_i, U_j) = \sum_{k=1}^{r} \lambda_k \psi_k(U_i) \psi_k(U_j),
    \end{align*}
    such that
    \begin{align*}
        |\lambda_1| \geq |\lambda_2| \geq \dots \geq |\lambda_r| > 0, \quad \mathbb{E} \left[ \psi_k(U_i)^2 \right] = 1, \quad \mathbb{E} \left[ \psi_k(U_i) \psi_l(U_i) \right] = 0 \quad \text{for } k \neq l,
    \end{align*}
    and for $U_1, U_2 \overset{i.i.d.}{\sim} \Unif[0,1]$, $ \psi_k(U_i) $ satisfies the Bernstein condition with parameter $b$, i.e., for any $m \geq 2$, $ \mathbb{E} \left[ \left| \psi_k(U_i) - \mu \right|^m \right] \leq \frac{1}{2} m! \sigma^2 b^{m-2}, $ where $\mu = \mathbb{E}[\psi_k(U_i)]$ and $\sigma^2 = \mathbb{E}[\psi_k(U_i)^2] - \mu^2$.
    \end{assumption}

Assumptions~\ref{assump:random_graph_graphon} and \ref{assump:graphon} together specify a random interference graph generation model. Intuitively, the model assumes that each subject $i$ has a latent type $U_i$, which captures unobserved characteristics of the subject. If subjects are individuals, for example, $U_i$ may represent social preferences, geographic location, or demographic traits. The probability that two subjects $i$ and $j$ are connected depends on their respective characteristics $U_i$ and $U_j$. Assumption~\ref{assump:graphon} further imposes that the underlying graphon has a low-rank structure of rank $r$, meaning that only $r$ latent characteristics effectively govern the connection probabilities between units. It also includes certain regularity and sparsity conditions.

From a technical standpoint, the low-rank assumption is formulated such that the graphon's eigenfunctions are orthogonal. One might wonder whether this implies that the latent characteristics themselves (e.g., preferences, locations, or demographics) must be orthogonal. This is not the case. The orthogonality arises purely from the mathematical representation, not from any restriction on the underlying characteristics. Indeed, any low-rank graphon can be expressed as a decomposition over orthogonal eigenfunctions. To see this, consider a graphon $G \in L^2([0,1]^2)$ that admits the representation $G(U_i, U_j) = \sum_{k=1}^{r} \lambda_k \psi_k(U_i)\psi_k(U_j)$. This graphon defines a compact, self-adjoint operator
\begin{equation*}
    (T_G f)(u) = \int_{0}^{1} G(u,t) f(t)\, \mathrm{d}t.
\end{equation*}
By the spectral theorem, $T_G$ admits an orthogonal basis of eigenfunctions, so we can write
\begin{equation*}
    T_G f = \sum_{k=1}^{r'} \nu_k \langle f, \phi_k \rangle \phi_k, \quad r' \le r,
\end{equation*}
which implies that $ G(U_i, U_j) = \sum_{k=1}^{r'} \nu_k \phi_k(U_i)\phi_k(U_j)$, where the $\phi_k$ are orthogonal eigenfunctions. In summary, any low-rank graphon can be equivalently represented using orthogonal eigenfunctions, without requiring orthogonality among the underlying latent characteristics.

\begin{assumption}[Neighbor-Aggregated Exposure]\label{assump:anonymous}
Let $\bE$ denote the adjacency matrix of the interference graph on the units $[n]$. For any treatment assignment $\bw \in \{0,1\}^n$, the outcome of each subject $i \in [n]$ satisfies
\begin{align}
    Y_i(w_i; \bw_{-i}) = f_i \bigg( w_i, \frac{\sum_{j \neq i} E_{ij} w_j}{\sum_{j \neq i} E_{ij}} \bigg),
\label{eq:A3}
\end{align}
where $f_i:\{0,1\}\times[0,1] \to \RR$ is the potential outcome function for subject $i$, an element of a class $\mathcal{F}$ of functions from $\{0,1\}\times[0,1]$ to $\RR$. An exposure ratio with zero denominator is defined to be zero throughout the paper. Define
\begin{equation}
\begin{split}
    a_i &= f_i(1, \pi) - f_i(0, \pi), \\
    b_i &= \pi f_i(1, \pi) + (1 - \pi) f_i(0, \pi).
\end{split}
\label{def:variance_parameters}
\end{equation}
\end{assumption}

Assumption~\ref{assump:anonymous} states that each unit's outcome depends only on its own treatment and an aggregate summary of its neighbors' treatments. When the interference graph is unweighted, this corresponds to an anonymous interference setting, where each unit's outcome depends solely on its own treatment and the fraction of treated neighbors.

\begin{assumption}[Smoothness]\label{assump:smoothness}
    The potential outcome functions \( f(w, x) \) satisfy
    \begin{align}
        |f(w, x)|,  |f'(w, x)|,  |f''(w, x)|,  |f'''(w, x)| \leq B\label{eq:smoothness}
    \end{align}
    uniformly in \( f \in \mathcal{F} \), \( w \in \{0,1\} \) and \( x \in [0,1] \), where all derivatives of \( f \) are taken with respect to the second argument.
    \end{assumption}

\begin{assumption}[Independence]\label{assump:independence}
Let $\mathcal{E}$ denote the random graph in the model or, when the model has several graphs or random edge weights, the tuple collecting them; by default, $\mathcal{E} = \bE$. We impose the following independence conditions on the data-generating process:
\begin{enumerate}[label=(\roman*)]
\item The pairs $(U_i, f_i)$, for $i = 1, \ldots, n$, are independent and identically distributed draws from a distribution on $[0,1] \times \mathcal{F}$ that does not depend on $n$.

\item The treatment assignments $(W_1, \ldots, W_n)$ are independent and identically distributed with $W_i \sim \mathrm{Bern}(\pi)$ for some $\pi \in (0,1)$.

\item The treatment assignments are independent of the latent types, the potential outcomes, and the graphs:
    \[
        (W_i)_{i=1}^n \,\indep\, \bigl( (U_i, f_i)_{i=1}^n, \mathcal{E} \bigr).
    \]

\item Conditional on the latent types, the potential outcomes are independent of the graphs:
    \[
        (f_i)_{i=1}^n \,\indep\, \mathcal{E} \;\big|\; (U_i)_{i=1}^n.
    \]
\end{enumerate}
\end{assumption}

Assumptions~\ref{assump:random_graph_graphon}--\ref{assump:independence} are stated for a single interference graph $\bE$. Later sections involve several graphs, such as the true graph $\bE$ and an observed graph $\bE^{\mathrm{ob}}$, so we fix the following conventions. Assumption~\ref{assump:anonymous} always refers to the true interference graph, which generates the outcomes; any other graph enters only through the estimator. Assumptions~\ref{assump:graphon} and~\ref{assump:independence}, in contrast, may be imposed on different graphs. We say that Assumption~\ref{assump:graphon} holds for a graph if it holds with $(G, \rho_n)$ replaced by that graph's graphon and sparsity level, and that Assumption~\ref{assump:independence} holds for a graph, or a tuple of graphs, if it holds with $\mathcal{E}$ equal to it. When no graph is named, both assumptions refer to the true graph $\bE$.

\subsection{PC Balancing Estimator}

In order to estimate the AIE, a natural starting point is the following estimator
\begin{equation}
\label{eqn:unbiased}
    \hat{\tau}_{\mathrm{AIE}}^{\mathrm{unbiased}} = \frac{1}{n} \sum_{i=1}^n Y_i \left( \frac{M_i}{\pi} - \frac{N_i - M_i}{1 - \pi} \right),
\end{equation}
where $M_i$ denotes the number of treated neighbors of unit $i$ in the interference graph, i.e., $M_i = \sum_{j \ne i} E_{ij} W_j$, and $N_i = \sum_{j \ne i} E_{ij}$ is the total number of neighbors of $i$. The estimator $\hat{\tau}_{\mathrm{AIE}}^{\mathrm{unbiased}}$ can be shown to be unbiased for the AIE. However, \citet{li2022random} show that this estimator can be inconsistent in relatively dense graph regimes, as its variance diverges with $n$. They find that the variance is primarily driven by the inner products between the weight vector $\left( \frac{M_i}{\pi} - \frac{N_i - M_i}{1 - \pi} \right)_{i=1}^n$ and the principal components of the underlying graphon.

To mitigate this issue, \citet{li2022random} propose the \emph{PC balancing estimator}, which modifies the weight vector to ensure orthogonality to the principal components of the graphon. Equivalently, this can be viewed as projecting out the contribution of the graphon's principal components from the outcomes and estimating the effect using the residual variation. In practice, since the underlying graphon is unknown, the estimator approximates its principal components using the leading eigenvectors of the adjacency matrix. See Algorithm~\ref{alg:pc_balancing_estimator} for details.

\begin{algorithm}[htb]
    \caption{PC Balancing Estimator}\label{alg:pc_balancing_estimator}
    \begin{algorithmic}[1]
        \STATE \textbf{Input:} rank $r$; adjacency matrix $\bE$; outcomes $\bY=(Y_i)_{i=1}^n$; treatments $\bW=(W_i)_{i=1}^n$; assignment probability $\pi$

        \STATE \textbf{Step 1:} Define $M_i = \sum_{j \neq i} E_{ij} W_{j}$ and $N_i = \sum_{j \neq i} E_{ij}$ for all $i \in [n]$
        \STATE \textbf{Step 2:} Eigen-decompose $\bE$ and extract the first $r$ eigenpairs $(\hat{\lambda}_k, \hat{\psi}_k)$ such that $|\hat{\lambda}_1| \ge |\hat{\lambda}_2| \ge \dots \ge |\hat{\lambda}_r|$
        \STATE \textbf{Step 3:} Solve for $\hat{\beta} = (\hat{\beta}_1,\dots,\hat{\beta}_r)$ satisfying, for all $l=1,\dots,r$:
 \begin{align*}
            \sum_{i} \hat{\psi}_l(U_i) \left( \frac{M_i}{\pi} - \frac{N_i - M_i}{1 - \pi} + \sum_{k=1}^{r} \hat{\beta}_k \hat{\psi}_k(U_i) \right) = 0
        \end{align*}
        \STATE \textbf{Step 4:} Compute the estimator:
 \begin{align}
            \hat{\tau}_{\mathrm{AIE}}^{\mathrm{PC}}(\bE) = \frac{1}{n} \sum_{i} Y_i \left( \frac{M_i}{\pi} - \frac{N_i - M_i}{1 - \pi} + \sum_{k=1}^{r} \hat{\beta}_k \hat{\psi}_k(U_i) \right)\label{def:pc_balancing_estimator}
        \end{align}

        \STATE \textbf{Output:} $\hat{\tau}_{\mathrm{AIE}}^{\mathrm{PC}}(\bE)$
    \end{algorithmic}
\end{algorithm}

If the PC balancing estimator has access to the true interference graph $\bE$, then it is consistent and satisfies a central limit theorem. The following result restates Theorem~6 from \citet{li2022random}.

\begin{theorem}[CLT for PC Balancing Estimator]\label{thm:limit_theorem}
    Under Assumptions~\ref{assump:random_graph_graphon}--\ref{assump:independence}, assume that $\sigma_{\mathrm{AIE}}^2$ defined below is positive. Then the PC balancing estimator defined in \eqref{def:pc_balancing_estimator} satisfies
\begin{align*}
    \frac{\hat{\tau}^{\mathrm{PC}}_{\mathrm{AIE}}(\bE) - \tau_{\mathrm{AIE}}}{\sqrt{\rho_n} \sigma_{\mathrm{AIE}}} \Rightarrow \mathcal{N}(0,1), \quad \frac{\hat{\tau}^{\mathrm{PC}}_{\mathrm{AIE}}(\bE) - \bar{\tau}_{\mathrm{AIE}}}{\sqrt{\rho_n} \sigma_{\mathrm{AIE}}} \Rightarrow \mathcal{N}(0,1),
\end{align*}
where
\begin{align*}
    \sigma_{\mathrm{AIE}}^2 &= \mathbb{E} \left[ G(U_1, U_2) (a_1^2 + a_1 a_2)  \right] + \frac{\mathbb{E}\left[ g(U_1) \eta_1^2 \right]}{\pi\inparen{1-\pi}} ,  \\
    \eta_i &= b_i - \sum_{k=1}^{r} \mathbb{E} [b_i \psi_k(U_i)] \psi_k(U_i),
\end{align*}
with variance parameters $a_i$ and $b_i$ defined in \eqref{def:variance_parameters}, and $g=g_1$ defined in \eqref{eqn:g1_def}.
\end{theorem}

\subsection{Network Interference with Misspecified Graphs}
\label{subsection:misspecifed_graph}

Theorem~\ref{thm:limit_theorem} establishes that the PC balancing estimator enjoys desirable asymptotic properties when it has access to the true interference graph~$\bE$. In practice, however, the true graph is rarely known. Instead, we may only observe a misspecified version $\bE^{\mathrm{ob}}$, which differs from the true graph~$\bE$. A central question we investigate in this paper is: what happens when the PC balancing estimator is constructed using $\bE^{\mathrm{ob}}$ instead of $\bE$?

Formally, the PC balancing estimator based on the observed graph $\bE^{\mathrm{ob}}$ is obtained by running Algorithm~\ref{alg:pc_balancing_estimator} with $\bE^{\mathrm{ob}}$ in place of $\bE$.  In particular,
\begin{equation}
    \hat{\tau}_{\mathrm{AIE}}^{\mathrm{PC}}(\bE^{\mathrm{ob}}) = \frac{1}{n} \sum_{i=1}^n Y_i \bigg( \frac{M_i^{\mathrm{ob}}}{\pi} - \frac{N_i^{\mathrm{ob}} - M_i^{\mathrm{ob}}}{1 - \pi} + \sum_{k=1}^{r} \hat{\beta}_k^{\mathrm{ob}} \hat{\psi}_k^{\mathrm{ob}}(U_i) \bigg),
    \label{def:pc_balancing_estimator_ob}
\end{equation}
where $M_i^{\mathrm{ob}} = \sum_{j \ne i} E_{ij}^{\mathrm{ob}} W_j$ and $N_i^{\mathrm{ob}} = \sum_{j \ne i} E_{ij}^{\mathrm{ob}}$. The coefficients $\hat{\beta}_k^{\mathrm{ob}}$ and eigenvectors $\hat{\psi}_k^{\mathrm{ob}}$ are estimated from the observed graph $\bE^{\mathrm{ob}}$ using Algorithm~\ref{alg:pc_balancing_estimator}.

We emphasize that, even though the estimator is built using the observed graph $\bE^{\mathrm{ob}}$, the underlying data-generating process continues to depend on the true interference graph~$\bE$. Specifically,
\[
    Y_i = f_i\bigg(W_i, \frac{\sum_{j \ne i} E_{ij} W_j}{\sum_{j \ne i} E_{ij}}\bigg).
\]
This mismatch between the graph used by the estimator and the graph that governs the outcomes is the source of misspecification, and our analysis in the following sections focuses on how such differences impact the estimator.

Examining Algorithm~\ref{alg:pc_balancing_estimator}, we identify two key points where the estimator relies on the interference graph~$\bE$.

The first is in the computation of $N_i$ and $M_i$, the total number of neighbors and the number of treated neighbors of unit~$i$, respectively. Even the unbiased estimator requires accurate information about these quantities. Errors in $N_i$ and $M_i$ can directly induce bias, as the estimator's unbiasedness relies on the correct specification of these neighborhood counts. Therefore, misspecification in this step primarily affects bias.

The second dependence arises in estimating the principal components of the graphon. Since the underlying graphon is unknown, its principal components are approximated using the eigenvectors of the observed graph. If the graph is misspecified, these estimated eigenvectors may deviate from the true ones, leading to an inaccurate projection. Interestingly, unlike errors in $M_i$ and $N_i$, which introduce bias, inaccuracies in the eigenvectors mainly contribute to inflated variance, as the eigenvector projection step is originally designed to reduce variance in the unbiased estimator.

In the subsequent sections, we analyze in detail how different forms of graph misspecification affect the performance of the PC balancing estimator and through which of the two pathways, bias or variance, these effects manifest. We also encourage readers to keep these two mechanisms in mind, as they provide useful intuition for understanding the results that follow.

%% file: sections/weighted_graphs.tex
\section{Weighted Graphs}\label{sec:weighted_graphs}

In \citet{li2022random}, the interference graph is binary, and the potential outcome of each unit~$i$ is assumed to depend equally on the treatments of all connected units. In many applications, however, this binary representation may be too restrictive. The strength and nature of interactions between individuals are rarely uniform. For example, in a social network, the influence between two friends may depend on how close they are, rather than solely on whether a link exists. To better capture such heterogeneity, we consider weighted interference graphs. Let $\bE^{\mathrm{weighted}} = (E^{\mathrm{weighted}}_{ij})_{i,j=1}^n$ denote the weighted adjacency matrix, where each entry $E^{\mathrm{weighted}}_{ij} \in [0,1]$ encodes the intensity or strength of the connection between units $i$ and $j$. In contrast to the binary case, the values of $E^{\mathrm{weighted}}_{ij}$ are not restricted to $\{0,1\}$.

We assume that Assumption~\ref{assump:anonymous} continues to hold, but now with respect to the weighted graph $\bE^{\mathrm{weighted}}$. In particular, we assume
\begin{equation}
\label{eqn:outcome_model_weighted}
    Y_i(w_i; \bw_{-i}) = f_i \bigg( w_i, \frac{\sum_{j \neq i} E^{\mathrm{weighted}}_{ij} w_j}{\sum_{j \neq i} E^{\mathrm{weighted}}_{ij}} \bigg).
\end{equation}
With weighted graphs, the interference is generally no longer anonymous, since the influence of each neighboring unit on subject~$i$ depends on the corresponding edge weight. This assumption encodes the idea that the spillover effect on unit~$i$ is determined by a weighted average of the treatments of its neighbors, where the weights reflect the strength or importance of each relationship. In other words, a neighbor with a larger edge weight receives a larger weight in this average.

To remain within the graphon framework, we assume that the binary connection graph $\bE^{\mathrm{binary}}$ is generated from the same graphon model as in Assumption~\ref{assump:random_graph_graphon}, and that the edge weights are drawn from a distribution determined by the latent factors of the units. The generative model is summarized below.
\begin{assumption}[Weighted Graph]\label{assump:weighted_independence}
The weighted interference graph is $\bE^{\mathrm{weighted}} = (E^{\mathrm{weighted}}_{ij})_{i,j=1}^n$, where each edge weight satisfies
\[
E^{\mathrm{weighted}}_{ij} = E_{ij}^{\mathrm{binary}}\,\alpha_{ij}, \qquad \alpha_{ij} \in [c_\alpha,1] \ \text{for some constant } c_\alpha>0.
\]
Conditioned on the binary graph $\bE^{\mathrm{binary}}$ and the latent pairs $(U_i, f_i)_{i=1}^n$, the weights $(\alpha_{ij})_{i<j}$ are independent, with $\alpha_{ij}$ drawn from a distribution $P(U_i, U_j)$. We set $\alpha_{ji}=\alpha_{ij}$ and assume $P(u,v)=P(v,u)$ for all $u,v\in[0,1]$.
\end{assumption}

Instead of the full weighted graph, we only observe the binary structure of the connections and not the edge weights. In other words, we observe
\[
    \bE^{\mathrm{ob}} = \bE^{\mathrm{binary}}.
\]
Our goal is to assess whether the estimator $\hat{\tau}^{\mathrm{PC}}_{\mathrm{AIE}}(\bE^{\mathrm{ob}})$ continues to enjoy desirable statistical properties when constructed from this misspecified, weight-agnostic graph.

\begin{proposition}\label{prop:indirect_estimands}
Assume that Assumption~\ref{assump:random_graph_graphon} holds for the binary graph $\bE^{\operatorname{binary}}$, that Assumptions~\ref{assump:anonymous}, \ref{assump:smoothness}, and \ref{assump:weighted_independence} hold for the weighted interference graph $\bE^{\mathrm{weighted}}$, and that parts (i)--(iii) of Assumption~\ref{assump:independence} hold for $\bigl(\bE^{\operatorname{binary}}, (\alpha_{ij})_{i<j}\bigr)$. Let $N_i$ denote the number of neighbors of unit~$i$ in the binary graph, i.e., $N_i = \sum_{j \neq i} E^{\operatorname{binary}}_{ij}$. Conditional on the interference graph $\bE^{\mathrm{weighted}}$ and the potential outcome functions $f_i$, the average indirect effect satisfies

\begin{align*}
    \bar{\tau}_{\mathrm{AIE}} &= \frac{1}{n} \sum_{i=1}^n \Big( \pi f'_i(1,\pi) + (1-\pi) f'_i(0,\pi) \Big) + O\left( \frac{B}{\sqrt{1\vee\min_i N_i}} \right),
\end{align*}
where $B$ is the smoothness constant in~\eqref{eq:smoothness}.

If, in addition, Assumption~\ref{assump:graphon} holds for $\bE^{\operatorname{binary}}$, then the limit $\lim_{n \to \infty} \mathbb{E}\left[\bar{\tau}_{\mathrm{AIE}}(\pi)\right]$ exists, so $\tau_{\mathrm{AIE}}(\pi)$ is well defined. In this case,
\begin{equation}
    \tau_{\mathrm{AIE}}(\pi) = \mathbb{E}\left[\pi\, f'_i(1,\pi) + (1-\pi)\, f'_i(0,\pi)\right].
\end{equation}

\end{proposition}

Proposition~\ref{prop:indirect_estimands} shows that, even with a weighted interference graph, the average indirect effect admits the same representation as in the binary case. In particular, when Assumption~\ref{assump:graphon} holds for the binary graph $\bE^{\operatorname{binary}}$, the proposition ensures that the limit $\lim_{n \to \infty} \mathbb{E}[\bar{\tau}_{\mathrm{AIE}}(\pi)]$ exists, so $\tau_{\mathrm{AIE}}(\pi)$ is well defined. The proof is in Appendix~\ref{appendix:weighted_graph_estimands}.

\begin{theorem}[PC Balancing Estimator for Weighted Graphs]\label{thm:weighted_graphs}
Assume that Assumptions~\ref{assump:random_graph_graphon} and~\ref{assump:graphon} hold for the binary graph $\bE^{\operatorname{binary}}$, that Assumptions~\ref{assump:anonymous}, \ref{assump:smoothness}, and \ref{assump:weighted_independence} hold for the weighted interference graph $\bE^{\mathrm{weighted}}$, and that Assumption~\ref{assump:independence} holds for $\bigl(\bE^{\operatorname{binary}}, (\alpha_{ij})_{i<j}\bigr)$. Assume also that $\sigma_{\mathrm{AIE}}^2$ defined below is positive. Then the PC balancing estimator constructed using the observed binary graph $\bE^{\operatorname{binary}}$ satisfies
\begin{align*}
    \frac{\hat{\tau}^{\mathrm{PC}}_{\mathrm{AIE}}(\bE^{\operatorname{binary}}) - \tau_{\mathrm{AIE}}}{\sqrt{\rho_n} \sigma_{\mathrm{AIE}}} \Rightarrow \mathcal{N}(0,1), \quad \frac{\hat{\tau}^{\mathrm{PC}}_{\mathrm{AIE}}(\bE^{\operatorname{binary}}) - \bar{\tau}_{\mathrm{AIE}}}{\sqrt{\rho_n} \sigma_{\mathrm{AIE}}} \Rightarrow \mathcal{N}(0,1),
\end{align*}
where
\begin{align*}
    \sigma_{\mathrm{AIE}}^2 &= \mathbb{E} \left[ G(U_1, U_2) (a_1^2 + a_1 a_2)  \right] + \frac{\mathbb{E}\left[ g(U_1) \eta_1^2 \right]}{\pi\inparen{1-\pi}} ,  \\
    \eta_i &= b_i - \sum_{k=1}^{r} \mathbb{E} [b_i \psi_k(U_i)] \psi_k(U_i),
\end{align*}
with variance parameters $a_i$ and $b_i$ defined in \eqref{def:variance_parameters}, and $g=g_1$ defined in \eqref{eqn:g1_def}.
\end{theorem}

Theorem~\ref{thm:weighted_graphs} shows that the statistical guarantees of the PC balancing estimator constructed using the observed binary graph $\bE^{\operatorname{binary}}$ continue to hold when the underlying interference graph is weighted. In particular, the estimator remains consistent and satisfies a central limit theorem. Moreover, the variance term $\sigma_{\mathrm{AIE}}^2$ does not depend on the edge weights. This suggests that the PC balancing estimator is robust to misspecification of edge weights: it does not need to observe or use the weights to retain its large-sample properties, as long as the binary structure of the graph is correct. This is especially helpful in settings where fine-grained connection strengths are difficult to measure, such as survey-based social network studies in which researchers observe reported connections but not the underlying intensity of interaction.

The proof of Theorem~\ref{thm:weighted_graphs} is in Appendix~\ref{proof:thm_weighted_graphs}. Here we provide some intuition to help readers understand why Theorem~\ref{thm:weighted_graphs} holds. At first glance, it may seem surprising that an estimator that does not use the edge weights can still perform well. To see why, note first that regardless of the graph weights, the unbiased estimator in~\eqref{eqn:unbiased},
\begin{equation}
    \hat{\tau}_{\mathrm{AIE}}^{\mathrm{unbiased}} = \frac{1}{n} \sum_{i=1}^n Y_i \left( \frac{M^{\operatorname{binary}}_i}{\pi} - \frac{N^{\operatorname{binary}}_i - M^{\operatorname{binary}}_i}{1 - \pi} \right),
\end{equation}
remains unbiased for the average indirect effect. Here $M^{\operatorname{binary}}_i$ is the number of treated neighbors of unit~$i$ in the binary graph,
\begin{equation}
    M^{\operatorname{binary}}_i = \sum_{j \ne i} E^{\operatorname{binary}}_{ij} W_j,
\end{equation}
and $N^{\operatorname{binary}}_i = \sum_{j \ne i} E^{\operatorname{binary}}_{ij}$ is the total number of neighbors of~$i$ in the binary graph. This unbiasedness holds for general potential outcomes, provided that each unit's outcome depends only on its own treatment and the treatments of its neighbors in the binary graph (see, for example, \citealt{hu2022average} for a proof); the weighted model \eqref{eqn:outcome_model_weighted} satisfies this condition. Next, observe that the variance of this unbiased estimator is driven primarily by the variability in $M^{\operatorname{binary}}_i - \pi N^{\operatorname{binary}}_i$, which depends only on the binary structure of the graph and not on the edge weights (see \cref{prop:weighted_pc_needed} in Appendix~\ref{appendix:weighted_balancing_needed}). As a result, the denoising step in PC balancing is aimed at reducing variability that arises from the binary graph. This explains why using principal components from the binary graph is sufficient, and why the estimator does not need access to the actual edge weights.

Finally, we note that our result is closely related to \citet{lu2024estimation}, who study the following heterogeneous additive treatment effect model:
\begin{equation}
\label{eqn:HATE}
Y_i(w_i; \bw_{-i}) = \mu_i + \theta_i w_i + \sum_{j = 1}^n E_{ij}^{\mathrm{binary}} \gamma_{ij} w_j,
\end{equation}
under a design-based framework. They propose eigenvector-based regression adjustment estimators, similar in spirit to PC balancing, that are consistent and asymptotically normal. Both models allow the influence of a neighbor to vary across edges, but they are not the same. The coefficients $\gamma_{ij}$ may take either sign and need not be symmetric, whereas the weights $\alpha_{ij}$ are positive and symmetric and enter the outcome through a normalized exposure. In the special case $f_i(w,x)=\mu_i+\theta_iw+\beta_ix$, the weighted-interference model \eqref{eqn:outcome_model_weighted} has the form \eqref{eqn:HATE} for every unit $i$ with at least one neighbor, with $\gamma_{ij}=\beta_i\alpha_{ij}/\sum_{k\ne i}E^{\mathrm{weighted}}_{ik}$.

%% file: sections/sub_super_sampling.tex
\section{Supergraphs and Subgraphs}
\label{section:super_sub}
In this section, we analyze two specific forms of misspecification, assuming that the observed graph is either a supergraph or a subgraph of the true interference graph. These cases are useful to study because they capture situations in which researchers either observe more connections than actually matter for interference or miss some connections that do matter. For instance, supergraphs may arise when platforms retain records of all historical interactions, even if many of these connections are inactive during the experiment. Subgraphs, on the other hand, often arise from incomplete data collection, such as survey-based social network studies in which respondents do not report all of their relationships.

In the supergraph setting, the observed graph contains all edges of the true graph and may include additional ones, so that
\begin{equation}
    E^{\mathrm{ob}}_{ij} \geq E_{ij} \quad \text{for all } i \neq j.
\end{equation}
Thus the observed network is at least as connected as the true network. In the subgraph setting, the observed graph contains only a subset of the true edges:
\begin{equation}
    E^{\mathrm{ob}}_{ij} \leq E_{ij} \quad \text{for all } i \neq j.
\end{equation}
This reflects scenarios in which some relationships are missing or unreported.

For each of these settings, we consider suitable conditions under which the limit theorem for the PC balancing estimator remains valid. The supergraph case is relatively general: as long as the observed graph contains the true interference graph, the theorem holds, and importantly, we do not need to assume that the true graph $\bE$ is low-rank. It is sufficient for the observed supergraph $\bE^{\mathrm{ob}}$ to possess a low-rank structure. The subgraph case is more restrictive. Here, we assume that the observed edges arise from a random sampling of the true edges, that the sampling probabilities are known, and that the true graph $\bE$ itself is low-rank.

Despite these differences, the limit theorem for the PC balancing estimator remains valid in both settings under their respective conditions. In this sense, the estimator is robust to these forms of misspecification: valid inference does not require observing the true interference graph exactly.

Throughout this section and Section~\ref{sec:arb_miss}, we make the following assumption about the generative model for the true and observed interference graphs.
\begin{assumption}[Coupled True and Observed Random Graphs]\label{assump:two_random_graph}
Each subject $i \in [n]$ has an independent latent type $U_i \sim \Unif[0,1]$. There exist two nonnegative measurable functions $G,\, G^{\mathrm{ob}} : [0,1]^2 \to [0,1]$ such that $G(x,y) = G(y,x)$ and $G^{\mathrm{ob}}(x,y) = G^{\mathrm{ob}}(y,x)$.

Let $\bE$ and $\bE^{\mathrm{ob}}$ be the adjacency matrices of the true and observed graphs. Conditional on $\{U_i\}_{i=1}^n$, the edge-pairs $\{(E_{ij},\, E^{\mathrm{ob}}_{ij}) : 1 \le i < j \le n\}$ are independent across $(i,j)$. For each $i<j$, conditional on $\{U_i\}_{i=1}^n$, the pair $(E_{ij}, E^{\mathrm{ob}}_{ij})$ has marginals
\begin{equation}
    E_{ij} \sim \Bern\bigl(G_n(U_i, U_j)\bigr), \qquad E^{\mathrm{ob}}_{ij} \sim \Bern\bigl(G^{\mathrm{ob}}_n(U_i, U_j)\bigr),
\end{equation}
where
\begin{equation}
    G_n(x,y) = \min\{1,\, \rho_n\, G(x,y)\}, \qquad G^{\mathrm{ob}}_n(x,y) = \min\{1,\, \rho^{\mathrm{ob}}_n\, G^{\mathrm{ob}}(x,y)\},
\end{equation}
for some $\rho_n \in (0,1]$ and $\rho^{\mathrm{ob}}_n \in (0,1]$. The adjacency matrices $\bE$ and $\bE^{\mathrm{ob}}$ are symmetric with $E_{ji}=E_{ij}$, $E^{\mathrm{ob}}_{ji}=E^{\mathrm{ob}}_{ij}$ and $E_{ii}=E^{\mathrm{ob}}_{ii}=0$.
\end{assumption}
Assumption~\ref{assump:two_random_graph} assumes that both the true and observed graphs are generated from graphon models. We adopt this framework to isolate the effect of graph misspecification from that of graph generation itself. We believe that many of the ideas developed here may extend beyond the graphon framework, and there are several interesting directions for future work in that broader setting.

\subsection{Observing a Supergraph of the True Graph}\label{sec:supersampling}

We start with a supergraph setting. Theorem~\ref{thm:supersampling} shows that when the observed graph $\bE^{\mathrm{ob}}$ is a supergraph of the true interference graph, the PC balancing estimator based on the observed graph remains a consistent estimator of the AIE.

\begin{theorem}[PC Balancing with a Supergraph]\label{thm:supersampling}
Consider two graphs $\bE$ and $\bE^{\mathrm{ob}}$ generated under Assumption~\ref{assump:two_random_graph}, with $E^{\mathrm{ob}}_{ij}\ge E_{ij}$ for all $i \ne j$. Suppose that Assumption~\ref{assump:graphon} holds for $\bE^{\mathrm{ob}}$, that Assumptions~\ref{assump:anonymous} and~\ref{assump:smoothness} hold, and that Assumption~\ref{assump:independence} holds for $(\bE,\bE^{\mathrm{ob}})$. For the true graph, assume $\inf_{u\in[0,1]}\int_0^1G(u,t)\,\mathrm{d}t\ge c_l>0$ and $\liminf_{n\to\infty}\frac{\log\rho_n}{\log n}>-\frac12$. Assume also that $\sigma_{\mathrm{AIE}}^{\mathrm{ob}}>0$, where the variance is defined below.

Then the PC balancing estimator based on the observed graph $\bE^{\mathrm{ob}}$ satisfies
\begin{align}
    \frac{\hat{\tau}^{\mathrm{PC}}_{\mathrm{AIE}}(\bE^{\mathrm{ob}}) - \tau_{\mathrm{AIE}}} {\sqrt{\rho_n^{\mathrm{ob}}}\,\sigma_{\mathrm{AIE}}^{\mathrm{ob}}} &\Rightarrow \mathcal{N}(0,1), \quad \frac{\hat{\tau}^{\mathrm{PC}}_{\mathrm{AIE}}(\bE^{\mathrm{ob}}) - \bar{\tau}_{\mathrm{AIE}}} {\sqrt{\rho_n^{\mathrm{ob}}}\,\sigma_{\mathrm{AIE}}^{\mathrm{ob}}} \Rightarrow \mathcal{N}(0,1), \notag
\end{align}
where
\begin{align}
    \inparen{\sigma_{\mathrm{AIE}}^{\mathrm{ob}}}^2 &= \mathbb{E} \Bigl[ G^{\mathrm{ob}}(U_1, U_2)\bigl(a_1^2 + a_1 a_2\bigr) \Bigr] + \frac{\mathbb{E}\bigl[ g^{\mathrm{ob}}(U_1)\,\inparen{\eta_1^{\mathrm{ob}}}^2 \bigr]} {\pi\inparen{1-\pi}}, \notag \\
    \eta_i^{\mathrm{ob}} &= b_i - \sum_{k=1}^{r} \mathbb{E}\bigl[ b_i\,\psi_k^{\mathrm{ob}}(U_i) \bigr]\, \psi_k^{\mathrm{ob}}(U_i), \notag
\end{align}
the variance parameters $a_i$ and $b_i$ are defined in~\eqref{def:variance_parameters}, and $g^{\mathrm{ob}}(U_1)$ is defined analogously to~\eqref{eqn:g1_def}, with $G(U_1,U_2)$ replaced by $G^{\mathrm{ob}}(U_1,U_2)$.
\end{theorem}

The proof of Theorem~\ref{thm:supersampling} is in Appendix~\ref{proof:thm_supersampling}. Theorem~\ref{thm:supersampling} may initially seem surprising, since it imposes very weak structural assumptions on the true graph $\bE$. However, the result becomes more intuitive when viewed from a different perspective. Theorem~\ref{thm:weighted_graphs} shows that the PC balancing estimator continues to work for weighted interference graphs, and that its asymptotic properties do not depend on the specific form of the weights.   The setting considered here can be interpreted as a special case of Theorem~\ref{thm:weighted_graphs}, where some edge weights are zero: certain edges are relevant (present in $\bE$), while others are irrelevant but included in the observed graph $\bE^{\mathrm{ob}}$.   Theorem~\ref{thm:weighted_graphs} indicates that including edges with smaller weights does not affect the validity of the estimator, and the case of zero weights fits naturally into this view. We note, however, that for technical reasons Theorem~\ref{thm:weighted_graphs} requires the edge weights to be uniformly bounded away from zero, and therefore Theorem~\ref{thm:supersampling} is not an immediate corollary of Theorem~\ref{thm:weighted_graphs}.   We believe it is possible to extend Theorem~\ref{thm:weighted_graphs} to allow edge weights that may approach zero, which would further unify the two results.

We remark that Theorem~\ref{thm:supersampling} does not require the true interference graph to be low-rank; instead, it only requires the observed graph to be low-rank.   The intuition is as follows.   The role of the low-rank structure is to enable the use of eigenvectors for PC balancing.   In our setting, the unbiased estimator is constructed using $M_i^{\mathrm{ob}}$ (the number of treated neighbors) and $N_i^{\mathrm{ob}}$ (the number of neighbors) of the observed graph. Consequently, the main source of variance comes from the fluctuations of $M_i^{\mathrm{ob}} - \pi N_i^{\mathrm{ob}}$.   It is therefore natural to denoise these terms using the eigenvectors of the observed graph, so the low-rank condition is needed for $G^{\mathrm{ob}}$ rather than for the true graph $G$.

As a slight diversion, the above discussion also suggests an interesting approach to a different problem. Consider the correctly specified graph setting, but suppose that the true interference graph is far from low-rank; in this case, it is unclear how one could denoise the unbiased estimator. However, Theorem~\ref{thm:supersampling} indicates a possible way forward: one may construct an artificial low-rank supergraph $\bE^{\mathrm{ob}}$ (as long as the underlying graphon is known), and then use this supergraph to form the PC balancing estimator. In other words, even if the true graph is not low-rank, we can replace it with a low-rank supergraph and still obtain a valid procedure. Formally, Algorithm~\ref{alg:supersampling_construction} describes how to construct such an artificial low-rank supergraph $\bE^{\mathrm{ob}}$, a construction that requires a priori knowledge of the graphon $G$ and the latent types $U_i$. Corollary~\ref{cor:supersampling_construction} then shows that, once this artificial supergraph is available, the PC balancing estimator based on $\bE^{\mathrm{ob}}$ remains valid.

\begin{algorithm}
\caption{Construction of a low-rank supergraph}
\label{alg:supersampling_construction}
\begin{algorithmic}[1]
\STATE \textbf{Input:} Interference graph $\bE$, graphon $G$, individual characteristics $U_i$, sparsity parameter $\rho_n$
\STATE \textbf{Output:} Low-rank supergraph $\bE^{\mathrm{ob}}$
\FOR{each pair $(i,j)$ where $i < j$}
    \IF{$E_{ij} = 1$}
        \STATE $E_{ij}^{\mathrm{ob}} \gets 1$
    \ELSE
        \STATE $E_{ij}^{\mathrm{ob}} \sim \text{Bern}\left(\frac{\rho_n (1-G(U_i,U_j))}{1-\rho_n G(U_i,U_j)}\right)$
    \ENDIF
\ENDFOR
\STATE \textbf{Return:} $\bE^{\mathrm{ob}}$
\end{algorithmic}
\end{algorithm}

    \begin{corollary}[Supergraph Construction]\label{cor:supersampling_construction}
        Let $\bE$ satisfy Assumptions~\ref{assump:random_graph_graphon}, \ref{assump:anonymous}, \ref{assump:smoothness}, and~\ref{assump:independence}. Assume $\inf_{u\in[0,1]}\int_0^1G(u,t)\,\mathrm{d}t\ge c_l>0$, $\liminf_{n\to\infty}\frac{\log\rho_n}{\log n}>-\frac12$, and $\limsup_{n\to\infty}\frac{\log\rho_n}{\log n}<0$. In Algorithm~\ref{alg:supersampling_construction}, generate the additional edges using independent uniform random variables, such that the family of these variables is independent of the existing graph, latent types, outcome functions, and treatments taken together. Assume $\sigma_{\mathrm{AIE}}^{\mathrm{ob}}>0$ for the variance defined below. The resulting graph has $\rho_n^{\mathrm{ob}}=\rho_n$, and the PC balancing estimator, using its leading eigenvector, satisfies

\begin{align}
            \frac{\hat{\tau}^{\mathrm{PC}}_{\mathrm{AIE}}(\bE^{\mathrm{ob}}) - \tau_{\mathrm{AIE}}}{\sqrt{\rho_n^{\mathrm{ob}}} \sigma_{\mathrm{AIE}}^{\mathrm{ob}}} \Rightarrow \mathcal{N}(0,1), \quad \frac{\hat{\tau}^{\mathrm{PC}}_{\mathrm{AIE}}(\bE^{\mathrm{ob}}) - \bar{\tau}_{\mathrm{AIE}}}{\sqrt{\rho_n^{\mathrm{ob}}} \sigma_{\mathrm{AIE}}^{\mathrm{ob}}} \Rightarrow \mathcal{N}(0,1), \notag
        \end{align}

        where
        \begin{align}
        \inparen{\sigma_{\mathrm{AIE}}^{\mathrm{ob}}}^2 &= \mathbb{E} \left[ (a_1^2 + a_1 a_2)  \right] + \frac{\mathbb{E}\big[  \big(\eta_1^{\mathrm{ob}}\big)^2 \big]}{\pi\inparen{1-\pi}} , \notag \\
            \eta_i^{\mathrm{ob}} &= b_i - \mathbb{E} [b_i],\notag
        \end{align}
        where the variance parameters $a_i$ and $b_i$ are defined in \eqref{def:variance_parameters}.
    \end{corollary}
    \begin{proof}[Proof of Corollary~\ref{cor:supersampling_construction}]

    For sufficiently large $n$, $\rho_n<1$. Conditional on the latent types,
    \begin{align*}
        \mathbb P(E_{ij}^{\mathrm{ob}}=1\mid U) &=\rho_nG(U_i,U_j) +\{1-\rho_nG(U_i,U_j)\} \frac{\rho_n\{1-G(U_i,U_j)\}} {1-\rho_nG(U_i,U_j)}
        =\rho_n.
    \end{align*}
    The construction preserves every true edge, and the independent auxiliary uniforms preserve conditional independence across edge pairs. Thus $G^{\mathrm{ob}}\equiv1$ and $\rho_n^{\mathrm{ob}}=\rho_n$. Assumption~\ref{assump:graphon} holds for $\bE^{\mathrm{ob}}$: the graphon $G^{\mathrm{ob}}$ has rank one, with $\lambda_1=1$ and $\psi_1^{\mathrm{ob}}\equiv1$, its function $g_1$ is identically one, and the two conditions on the sparsity level $\rho_n^{\mathrm{ob}}=\rho_n$ are imposed in the corollary. With $r=1$ and $\psi_1^{\mathrm{ob}}\equiv1$, the variance in Theorem~\ref{thm:supersampling} is the variance stated in the corollary. The auxiliary randomization is independent of everything else, so Assumption~\ref{assump:independence} also holds for $(\bE,\bE^{\mathrm{ob}})$. The true-degree and positive-variance assumptions are imposed in the corollary, so Theorem~\ref{thm:supersampling} applies.

\end{proof}

  We also note that Theorem~\ref{thm:supersampling} applies not only to perfect supergraphs but also to a class of imperfect ones. In other words, we do not strictly require $E_{ij}^{\mathrm{ob}} \geq E_{ij}$ for all $1 \leq i < j \leq n$. This extension requires that the number of missing edges, edges present in the true graph but absent from the observed graph, be sufficiently controlled. Let $S_{\mathrm{miss}}$ denote the set of missing edges and let $\deg_{\mathrm{miss}}(i)$ be the number of missing edges incident to node $i$:
\begin{align*}
    S_{\mathrm{miss}} &= \{ (i,j) : E_{ij} = 1,\; E_{ij}^{\mathrm{ob}} = 0 \}, \\
    \deg_{\mathrm{miss}}(i) &= \sum_{j \neq i} \mathbf{1}\{ (i,j) \in S_{\mathrm{miss}} \}.
\end{align*}
The ratio $\deg_{\mathrm{miss}}(i)/N_i$ is the fraction of the true neighbors of unit $i$ that are missing from the observed graph; we set it to zero when $N_i=0$. For the limit theorem to continue to hold in this imperfect setting, we require that the average of this fraction over the units be small relative to $\sqrt{\rho_n^{\mathrm{ob}}}$, the scale of the fluctuations of the estimator:
\[
    \frac{1}{n}\sum_{i=1}^n \frac{\deg_{\mathrm{miss}}(i)}{N_i} = o_p\Bigl(\sqrt{\rho_n^{\mathrm{ob}}}\Bigr).
\]
Under this condition, we obtain the following corollary.

    \begin{corollary}[Imperfect Supergraphs]\label{cor:imperfect_supersampling}
Under the same conditions as Theorem~\ref{thm:supersampling}, except that the requirement $E^{\mathrm{ob}}_{ij} \ge E_{ij}$ for all $1 \le i < j \le n$ is replaced by
\[
    \frac{1}{n}\sum_{i=1}^n \frac{\deg_{\mathrm{miss}}(i)}{N_i} = o_p\Bigl(\sqrt{\rho_n^{\mathrm{ob}}}\Bigr),
\]
where the ratio is zero when $N_i=0$, the PC balancing estimator based on the observed graph $\bE^{\mathrm{ob}}$ satisfies
\begin{align}
    \frac{\hat{\tau}^{\mathrm{PC}}_{\mathrm{AIE}}(\bE^{\mathrm{ob}}) - \tau_{\mathrm{AIE}}} {\sqrt{\rho_n^{\mathrm{ob}}}\,\sigma_{\mathrm{AIE}}^{\mathrm{ob}}} &\Rightarrow \mathcal{N}(0,1), \quad \frac{\hat{\tau}^{\mathrm{PC}}_{\mathrm{AIE}}(\bE^{\mathrm{ob}}) - \bar{\tau}_{\mathrm{AIE}}} {\sqrt{\rho_n^{\mathrm{ob}}}\,\sigma_{\mathrm{AIE}}^{\mathrm{ob}}} \Rightarrow \mathcal{N}(0,1), \notag
\end{align}
where
\begin{align}
    \inparen{\sigma_{\mathrm{AIE}}^{\mathrm{ob}}}^2 &= \mathbb{E} \Bigl[ G^{\mathrm{ob}}(U_1, U_2)\bigl(a_1^2 + a_1 a_2\bigr) \Bigr] + \frac{\mathbb{E}\bigl[ g^{\mathrm{ob}}(U_1)\,\inparen{\eta_1^{\mathrm{ob}}}^2 \bigr]} {\pi\inparen{1-\pi}}, \notag \\
    \eta_i^{\mathrm{ob}} &= b_i - \sum_{k=1}^{r} \mathbb{E}\bigl[ b_i\,\psi_k^{\mathrm{ob}}(U_i) \bigr]\, \psi_k^{\mathrm{ob}}(U_i), \notag
\end{align}
the variance parameters $a_i$ and $b_i$ are defined in~\eqref{def:variance_parameters}, and $g^{\mathrm{ob}}(U_1)$ is defined analogously to~\eqref{eqn:g1_def}, with $G(U_1,U_2)$ replaced by $G^{\mathrm{ob}}(U_1,U_2)$.
\end{corollary}

The proof of Corollary~\ref{cor:imperfect_supersampling} is in Appendix~\ref{proof:cor_imperfect_supersampling}.

Another setting where Theorem~\ref{thm:supersampling} becomes useful is when we have several candidate interference graphs and suspect that one of them is correct, but do not know which one. This type of scenario has been considered by \citet{weinstein2023causal}. For example, suppose we have two or more candidate graphs, each constructed from different sources of information (e.g., friendship links, past interactions, or shared attributes), and we believe that the true interference pattern is captured by one of them but cannot identify which one a priori. In this situation, we can consider the union of all candidate edge sets. This union graph is guaranteed to be a supergraph of the true interference graph, since any true edge must appear in at least one of the candidates. If the union graph satisfies the observed-graph assumptions of Theorem~\ref{thm:supersampling}, that theorem gives the stated limit law for its PC balancing estimator. Corollary~\ref{cor:composite_graph} below establishes a separate guarantee for unions of conditionally independent candidate graphs under its finite-rank and sparsity assumptions.

Formally, consider $m$ candidate graphs with adjacency matrices $\bE^{\mathrm{ob},1}, \dots, \bE^{\mathrm{ob},m}$, and assume that one of the candidates coincides with the true interference graph $\bE$. Construct a union graph $\bE^{\mathrm{ob}}$ by taking the elementwise maximum of the candidate adjacency matrices,
\begin{equation}
\label{eqn:max_graph}
    E^{\mathrm{ob}}_{ij} = \max_{k=1,\dots,m} E^{\mathrm{ob},k}_{ij}.
\end{equation}
By construction, every true edge must appear in at least one candidate, so the union graph $\bE^{\mathrm{ob}}$ is a supergraph of the true graph $\bE$.

\begin{assumption}[Multiple Candidate Graphs]\label{assump:multiple_random_graph}
Each subject $i \in [n]$ has an independent latent type $U_i \sim \Unif[0,1]$. For each candidate graph $k \in \{1,\dots,m\}$, let $G^{\mathrm{ob},k} : [0,1]^2 \to [0,1]$ be a nonnegative measurable function, symmetric in its arguments: $ G^{\mathrm{ob},k}(x,y) = G^{\mathrm{ob},k}(y,x). $

Let $\bE^{\mathrm{ob},k}$ denote the adjacency matrix of candidate graph $k$. Conditional on $\{U_i\}_{i=1}^n$, the edge indicators $ \{ E^{\mathrm{ob},k}_{ij} : 1 \le i < j \le n,\; k=1,\dots,m \} $ are independent across $(i,j,k)$ and satisfy
\begin{equation}
    E^{\mathrm{ob},k}_{ij} \sim \Bern\bigl(G^{\mathrm{ob},k}_n(U_i,U_j)\bigr),
\end{equation}
where $ G^{\mathrm{ob},k}_n(x,y) = \min\{1,\,\rho^{\mathrm{ob},k}_n\, G^{\mathrm{ob},k}(x,y)\}$, $   \rho^{\mathrm{ob},k}_n \in (0,1]. $ Each adjacency matrix $\bE^{\mathrm{ob},k}$ is symmetric with $E^{\mathrm{ob},k}_{ji} = E^{\mathrm{ob},k}_{ij}$ and $E^{\mathrm{ob},k}_{ii}=0$.
\end{assumption}

\begin{corollary}[Union Graph]\label{cor:composite_graph}
Consider a fixed number $m$ of candidate graphs with adjacency matrices
$\bE^{\mathrm{ob},1}, \dots, \bE^{\mathrm{ob},m}$, generated under Assumption~\ref{assump:multiple_random_graph}.
Assume that a fixed candidate graph coincides with the true interference graph $\bE$.
Suppose that Assumption~\ref{assump:graphon} holds for each candidate graph $\bE^{\mathrm{ob},k}$ with the common sparsity level $\rho_n$, where
$\liminf_{n\to\infty} \frac{\log \rho_n}{\log n} > -\frac{1}{2}$ and $\limsup_{n\to\infty} \frac{\log \rho_n}{\log n} < -\frac13$. Suppose also that Assumptions~\ref{assump:anonymous} and~\ref{assump:smoothness} hold, and that Assumption~\ref{assump:independence} holds for $\bigl(\bE^{\mathrm{ob},1},\dots,\bE^{\mathrm{ob},m}\bigr)$. Let $G^{\mathrm{ob}}=m^{-1}\sum_{k=1}^mG^{\mathrm{ob},k}$, let $r$ be its rank, and set $\rho_n^{\mathrm{ob}}=m\rho_n$. Let $(\sigma_{\mathrm{AIE}}^{\mathrm{ob}})^2$ be the variance in Theorem~\ref{thm:supersampling} for the graphon $G^{\mathrm{ob}}$, with $\psi_1^{\mathrm{ob}},\ldots,\psi_r^{\mathrm{ob}}$ orthonormal eigenfunctions of $G^{\mathrm{ob}}$ for its nonzero eigenvalues, and assume that it is positive. Then the PC balancing estimator using the $r$ leading eigenvectors, ordered by absolute eigenvalue, of the union graph defined in~\eqref{eqn:max_graph} satisfies

\begin{align}
    \frac{ \hat{\tau}^{\mathrm{PC}}_{\mathrm{AIE}}(\bE^{\mathrm{ob}}) - \tau_{\mathrm{AIE}} }{ \sqrt{\rho_n^{\mathrm{ob}}}\,\sigma_{\mathrm{AIE}}^{\mathrm{ob}} } &\Rightarrow \mathcal{N}(0,1), \qquad \frac{ \hat{\tau}^{\mathrm{PC}}_{\mathrm{AIE}}(\bE^{\mathrm{ob}}) - \bar{\tau}_{\mathrm{AIE}} }{ \sqrt{\rho_n^{\mathrm{ob}}}\,\sigma_{\mathrm{AIE}}^{\mathrm{ob}} } \Rightarrow \mathcal{N}(0,1). \notag
\end{align}

\end{corollary}

Corollary~\ref{cor:composite_graph} does not follow from Theorem~\ref{thm:supersampling} directly. Conditional independence of the candidate edges gives
\begin{align*}
    \mathbb P(E^{\mathrm{ob}}_{ij}=1\mid U_1,\ldots,U_n) &=1-\prod_{k=1}^m \{1-\rho_nG^{\mathrm{ob},k}(U_i,U_j)\}\\
    &=\rho_n^{\mathrm{ob}}G^{\mathrm{ob}}(U_i,U_j) +O(\rho_n^2).
\end{align*}
In general, this probability is not a sparsity level times a graphon that does not depend on $n$, as Assumption~\ref{assump:two_random_graph} requires of the observed graph. The upper condition on $\rho_n$ in the corollary gives $n\rho_n^3\to0$, and then the term of order $\rho_n^2$ changes the estimator by $o_p(\sqrt{\rho_n})$. If candidate $k$ has rank $r_k$, the rank $r$ of $G^{\mathrm{ob}}$ is at most $\sum_{k=1}^m r_k$, and eigenfunctions from different candidates need not be orthogonal. The proof of Corollary~\ref{cor:composite_graph} is in Appendix~\ref{pf:corcomp}.

Experimental results in \cref{sec:simulation_composite_graph} show that the PC balancing estimator applied to the union graph is more robust to misspecification of the true graph than estimators based on the individual candidate graphs.

\subsection{Observing a Random Subgraph of the True Graph}\label{sec:subsampling}

In this subsection, we examine the setting where the observed network is a random subgraph of the true underlying graph. In this model, each true edge is independently observed with some probability $p$, so the observed graph is a randomly thinned version of the true interference graph. This type of missingness arises naturally in practice, for example when platforms record only a random subset of interactions due to storage or rate limits, when sensors or devices drop detections uniformly at random, or when organizations release a randomly subsampled network for privacy or auditing purposes. Our results show that a modified version of the PC balancing estimator remains valid under this form of random edge subsampling.

In this setting, we can construct an unbiased estimator of the adjacency matrix of the true interference graph by taking $\hat{\bE} = \bE^{\mathrm{ob}}/p$, where $\bE^{\mathrm{ob}}$ is the observed subgraph. Using this estimated adjacency matrix, we form a modified PC balancing estimator by replacing the observed degree and treated-degree quantities with their unbiased versions, namely $\hat{N}_i = \frac{1}{p} N_i^{\mathrm{ob}}$ and $\hat{M}_i = \frac{1}{p} M_i^{\mathrm{ob}}$, and then plugging these into Algorithm~\ref{alg:pc_balancing_estimator}. This modified estimator is $1/p$ times the PC balancing estimator based on the observed graph, that is, $p^{-1}\,\hat{\tau}^{\mathrm{PC}}_{\mathrm{AIE}}(\bE^{\mathrm{ob}})$ (see \cref{lem:sub_rescaling} in Appendix~\ref{appendix:subgraph}).

\begin{theorem}[PC Balancing with a Random Subgraph]\label{thm:subsampling}
Consider two graphs $\bE$ and $\bE^{\mathrm{ob}}$ generated under Assumption~\ref{assump:two_random_graph}, with $E^{\mathrm{ob}}_{ij} \leq E_{ij}$ for all $1 \le i < j \le n$ and, for some constant $p \in (0,1]$, $ \PP [E^{\mathrm{ob}}_{ij} = 1 \mid E_{ij} = 1, U_1,\dots,U_n] = p. $ Suppose that Assumption~\ref{assump:graphon} holds for $\bE$, that Assumptions~\ref{assump:anonymous} and~\ref{assump:smoothness} hold, and that Assumption~\ref{assump:independence} holds for $(\bE,\bE^{\mathrm{ob}})$. Assume also that $(\sigma_{\mathrm{AIE}}^{\mathrm{sub}})^2$ defined below is positive. Then the modified PC balancing estimator based on the observed graph $\bE^{\mathrm{ob}}$ satisfies
\begin{align*}
    \frac{\hat{\tau}^{\mathrm{PC}}_{\mathrm{AIE}}(\bE^{\mathrm{ob}}/p) - \tau_{\mathrm{AIE}}}{\sqrt{\rho_n}  \sigma_{\mathrm{AIE}}^{\mathrm{sub}}} \Rightarrow \mathcal{N}(0,1), \quad \frac{\hat{\tau}^{\mathrm{PC}}_{\mathrm{AIE}}(\bE^{\mathrm{ob}}/p) - \bar{\tau}_{\mathrm{AIE}}}{\sqrt{\rho_n}  \sigma_{\mathrm{AIE}}^{\mathrm{sub}}} \Rightarrow \mathcal{N}(0,1),
\end{align*}
where
\begin{align*}
    \inparen{\sigma_{\mathrm{AIE}}^{\mathrm{sub}}}^2 &= \frac{1}{p}\left(\mathbb{E} \left[ G(U_1, U_2) (a_1^2 + a_1 a_2)  \right] + \frac{\mathbb{E}\left[ g(U_1) \eta_1^2 \right]}{\pi(1-\pi)} \right),  \\
    \eta_i &= b_i - \sum_{k=1}^{r} \mathbb{E} [b_i \psi_k(U_i)] \psi_k(U_i),
\end{align*}
with variance parameters $a_i$ and $b_i$ defined in \eqref{def:variance_parameters}, and $g=g_1$ defined in \eqref{eqn:g1_def}.
\end{theorem}

The proof of Theorem~\ref{thm:subsampling} is in Appendix~\ref{appendix:subgraph}. Theorem~\ref{thm:subsampling} shows that, when the sampling probability is known, we can still obtain a consistent estimator of the average indirect effect even if the observed graph is a subsampled version of the true one. There is, however, an inflation in variance: the smaller the sampling probability $p$, the larger the variance of the estimator.

We expect this result to extend beyond a constant sampling probability. If the sampling probability varies across units or edges but is known, or can be estimated sufficiently accurately, the same construction should apply, with each observed edge rescaled by the inverse of its own sampling probability. We also expect an analogous result for weighted graphs, in which, as in Theorem~\ref{thm:weighted_graphs}, the asymptotic variance would not depend on the edge weights. Formalizing these extensions is an interesting direction for future work.

%% file: sections/arb_miss.tex
\section{General Graph Misspecification}\label{sec:arb_miss}

In Sections~\ref{sec:weighted_graphs} and \ref{section:super_sub}, we examined specific forms of graph misspecification and their consequences for the PC balancing estimator. In this section, we move beyond those special cases and study the robustness of PC balancing to general errors in the adjacency matrix. Our goal is to determine the maximum level of misspecification the estimator can tolerate while still delivering valid inference.

More concretely, we assume that Assumption~\ref{assump:two_random_graph} holds in the treatment-independent case and ask: if the observed graph differs from the true graph by a small amount, is the estimator still reliable? How small is ``small''? And when the difference becomes larger, when can inference fail? We consider two scenarios.   (1) When the graph errors are independent of the treatment assignment, we show that the operator norm of the difference between the true and observed adjacency matrices is an appropriate measure of misspecification. Under the stated assumptions, the PC balancing estimator remains consistent and satisfies the original central limit theorem when $\mathbb{E}[\|\bE^{\mathrm{ob}}-\bE\|_{\mathrm{op}}^2]=o(n\rho_n^{3/2})$, whereas we construct an example with expected squared operator-norm error of order $n\rho_n^{3/2}$ whose limiting distribution differs from that under the correctly specified graph.   (2) When the graph errors depend on the treatment assignment, we show that even very small perturbations can cause the PC balancing estimator to behave poorly.

\subsection{Graph Errors Independent of the Treatment}
\begin{theorem}[Graph Errors Independent of the Treatment]\label{thm:arb_miss_upper}
    Consider two graphs $\bE$ and $\bE^{\mathrm{ob}}$ generated under Assumption~\ref{assump:two_random_graph}. Suppose that Assumption~\ref{assump:graphon} holds for $\bE$, that Assumptions~\ref{assump:anonymous} and~\ref{assump:smoothness} hold, and that Assumption~\ref{assump:independence} holds for $(\bE,\bE^{\mathrm{ob}})$. Assume further that
\[
    \mathbb{E}[\|\bE^{\mathrm{ob}}-\bE\|_{\mathrm{op}}^2] =o(n\rho_n^{3/2}).
\]
If $\sigma_{\mathrm{AIE}}^2>0$, with $\sigma_{\mathrm{AIE}}^2$ defined below, then the PC balancing estimator based on the observed graph $\bE^{\mathrm{ob}}$ satisfies
\begin{align*}
    \frac{\hat{\tau}^{\mathrm{PC}}_{\mathrm{AIE}}(\bE^{\mathrm{ob}}) - \tau_{\mathrm{AIE}}}{\sqrt{\rho_n} \sigma_{\mathrm{AIE}}} \Rightarrow \mathcal{N}(0,1), \quad \frac{\hat{\tau}^{\mathrm{PC}}_{\mathrm{AIE}}(\bE^{\mathrm{ob}}) - \bar{\tau}_{\mathrm{AIE}}}{\sqrt{\rho_n} \sigma_{\mathrm{AIE}}} \Rightarrow \mathcal{N}(0,1)
\end{align*}
where
\begin{align}
    \sigma_{\mathrm{AIE}}^2 &= \mathbb{E} \left[ G(U_1, U_2) (a_1^2 + a_1 a_2)  \right] + \frac{\mathbb{E}\left[ g(U_1) \eta_1^2 \right]}{\pi\inparen{1-\pi}} , \notag \\
    \eta_i &= b_i - \sum_{k=1}^{r} \mathbb{E} [b_i \psi_k(U_i)] \psi_k(U_i),\notag
\end{align}
with variance parameters $a_i$ and $b_i$ defined in \eqref{def:variance_parameters}, and $g=g_1$ defined in \eqref{eqn:g1_def}.
\end{theorem}

The proof of Theorem~\ref{thm:arb_miss_upper} is in Appendix~\ref{proof:thm_arb_miss_upper}. Theorem~\ref{thm:arb_miss_upper} states that when the errors in the graph are independent of the treatment assignments, and when the observed graph is sufficiently close to the true interference graph in the sense that the expected squared operator norm of the difference between their adjacency matrices is small enough, the central limit theorem for the PC balancing estimator based on the observed graph continues to hold.

Recall from the discussion in Section~\ref{subsection:misspecifed_graph} that the PC balancing estimator depends on the interference graph $\bE$ in two ways: first through the computation of $N_i$ and $M_i$, the total number of neighbors and the number of treated neighbors of unit $i$, where misspecification  can affect the bias of the estimator; and second through the estimation of the principal components of the graphon, where inaccuracies in the eigenvectors  can change the variance. In the proof of Theorem~\ref{thm:arb_miss_upper}, the bias from the first pathway is the error term that requires the strongest condition, which indicates that the estimator is more sensitive to errors in the neighbor counts (bias) than to errors in the estimated eigenvectors (variance). When true edges are missing from the observed graph, the observed neighbor counts misrepresent each unit's exposure, which shifts the mean of the estimator by an amount governed by the fraction of each unit's true edges that are missing. The condition $\mathbb{E}[\|\bE^{\mathrm{ob}}-\bE\|_{\mathrm{op}}^2]=o(n\rho_n^{3/2})$ is what keeps this shift below the $\sqrt{\rho_n}$ scale of the estimator's fluctuations, whereas all other error terms, including those from the eigenvectors, remain negligible under the weaker condition $\mathbb{E}[\|\bE^{\mathrm{ob}}-\bE\|_{\mathrm{op}}^2]=o(n\rho_n)$.

Given this result, it is natural to ask whether the operator norm is indeed the appropriate measure of misspecification and whether the bound in the theorem is sharp. The next result constructs an example showing that when the expected squared operator norm of the difference between the true and observed adjacency matrices  is of order $n\rho_n^{3/2}$, the asymptotic distribution of the PC balancing estimator differs from that under a correctly specified graph, so the bound in Theorem~\ref{thm:arb_miss_upper} is sharp in order.

\begin{theorem}[Lower Bound]\label{thm:arb_miss_lower}
There exist graphs $\bE$ and $\bE^{\mathrm{ob}}$ generated under Assumption~\ref{assump:two_random_graph}, together with potential outcomes, such that Assumption~\ref{assump:graphon} holds for $\bE$, Assumptions~\ref{assump:anonymous} and~\ref{assump:smoothness} hold, Assumption~\ref{assump:independence} holds for $(\bE,\bE^{\mathrm{ob}})$,
\[
    \mathbb{E}[\|\bE^{\mathrm{ob}}-\bE\|_{\mathrm{op}}^2] = \Theta(n\rho_n^{3/2}),
\]
and
\[
    \hat{\tau}_{\mathrm{AIE}}^{\mathrm{PC}}(\bE^{\mathrm{ob}}) - \hat{\tau}_{\mathrm{AIE}}^{\mathrm{PC}}(\bE) = \delta_n + o_p\left(\sqrt{\rho_n}\right),
\]
where the leading error term satisfies
\[
 \mathbb{E}[\delta_n]=-\frac{\sqrt{\rho_n}}2, \qquad \operatorname{Var}(\delta_n)=\frac{\rho_n}{4}.
\]
\end{theorem}

The proof of Theorem~\ref{thm:arb_miss_lower} is in Appendix~\ref{proof:thm_arb_miss_lower}.

The example behind Theorem~\ref{thm:arb_miss_lower} works through the same pathway. With probability one half, about a $\sqrt{\rho_n}$ fraction of the true edges is missing from the observed graph, and the resulting bias in the neighbor counts shifts the estimator down by $\sqrt{\rho_n}$; this shift is the leading term $\delta_n$. The change in the PC correction is of smaller order. Because the shift is of the same order as the $\sqrt{\rho_n}$-scale fluctuations of the estimator, the limiting distribution changes. In the example, $\tau_{\mathrm{AIE}}=1$ and $\sigma_{\mathrm{AIE}}^2=2$, so Theorem~\ref{thm:limit_theorem} gives $(\hat{\tau}^{\mathrm{PC}}_{\mathrm{AIE}}(\bE)-\tau_{\mathrm{AIE}})/\sqrt{\rho_n}\Rightarrow\mathcal{N}(0,2)$, whereas $(\hat{\tau}^{\mathrm{PC}}_{\mathrm{AIE}}(\bE^{\mathrm{ob}})-\tau_{\mathrm{AIE}})/\sqrt{\rho_n}$ converges in distribution to the mixture of $\mathcal{N}(0,2)$ and $\mathcal{N}(-1,2)$ with equal weights.

In practice, the true graph is unknown, so the condition of Theorem~\ref{thm:arb_miss_upper} cannot be verified directly. \Cref{sec:simulation_random_flipping} illustrates these results numerically and, building on them, proposes a simple robustness check based on random perturbations of the observed graph.

\subsection{Graph Errors Dependent on the Treatment}
In this subsection, we study the case where graph misspecification depends on the treatment assignment. We show that, under such dependence, even an extremely small difference between the observed and true adjacency matrices can invalidate the limit theorem and introduce  a shift of order $\sqrt{\rho_n}$ in the estimator. Here the random-graph assumptions are imposed only on the true graph.

\begin{theorem}[Graph Errors Dependent on the Treatment]\label{thm:arb_miss_treatment}
There exist a true graph $\bE$ and potential outcomes satisfying Assumptions~\ref{assump:random_graph_graphon}--\ref{assump:smoothness}, with Assumption~\ref{assump:independence} holding for $\bE$, and a symmetric binary observed graph $\bE^{\mathrm{ob}}$ with zero diagonal that depends on the treatment, such that
\[
 \mathbb{E}[\|\bE^{\mathrm{ob}}-\bE\|_{\mathrm{op}}^2]=O(1)
\]
and
\[
 \hat\tau^{\mathrm{PC}}_{\mathrm{AIE}}(\bE^{\mathrm{ob}}) -\hat\tau^{\mathrm{PC}}_{\mathrm{AIE}}(\bE) =\frac{\sqrt{\rho_n}}4+o_p(\sqrt{\rho_n}).
\]
\end{theorem}

The proof of Theorem~\ref{thm:arb_miss_treatment} is in Appendix~\ref{proof:thm_arb_miss_treatment}.

The condition  $\mathbb{E}[\|\bE^{\mathrm{ob}}-\bE\|_{\mathrm{op}}^2] = O(1)$  means that the discrepancy between the true and observed graphs is extremely small. An operator-norm error of constant order is far smaller than the scale $n\rho_n$ of the graph itself, and in fact corresponds to a perturbation that affects only a vanishingly small portion of the adjacency matrix. In the example that proves the theorem, the two graphs differ at about $n\sqrt{\rho_n}/8$ of the $n(n-1)/2$ pairs of units. Such errors are therefore negligible relative to the size of the network.

Theorem~\ref{thm:arb_miss_treatment} shows that even errors of this extremely small magnitude can create systematic deviations in the PC balancing estimator when the errors are aligned with the treatment assignment. In the example that proves the theorem, $\tau_{\mathrm{AIE}}=0$ and $\sigma_{\mathrm{AIE}}^2=2$, so Theorem~\ref{thm:limit_theorem} gives $\hat{\tau}^{\mathrm{PC}}_{\mathrm{AIE}}(\bE)/\sqrt{\rho_n}\Rightarrow\mathcal{N}(0,2)$, whereas $\hat{\tau}^{\mathrm{PC}}_{\mathrm{AIE}}(\bE^{\mathrm{ob}})/\sqrt{\rho_n}\Rightarrow\mathcal{N}(1/4,2)$: the estimator computed from the observed graph is not centered at the average indirect effect at the scale of the limit theorem. This demonstrates that treatment-dependent graph errors can invalidate inference even when their expected squared operator norm remains small.

\section{Experiments}\label{sec:simulation}

This section illustrates the theory with three simulation experiments, one for each form of misspecification studied above.

\begin{enumerate}[label=(\roman*)]
    \item \emph{Unobserved edge weights} (\cref{sec:weighted_graphs}). Interference runs through a weighted graph, but the estimator uses only its binary support.
    \item \emph{Multiple candidate graphs} (\cref{sec:supersampling}). One of several candidate graphs is the true interference graph. We compare the estimator built on each candidate with the estimator built on their union.
    \item \emph{Random edge perturbations} (\cref{sec:arb_miss}). The observed graph is a random perturbation of the true graph, and we track how the estimator changes as the perturbation grows.
\end{enumerate}

In all three experiments, treatments are independent $\mathrm{Bernoulli}(1/2)$ draws and outcomes follow $f_i(w,x)=\frac12(w+U_i x)^2$, so the target is $\tau_{\mathrm{AIE}}(1/2)=5/12$. \Cref{sec:simulation_details} gives the full data-generating processes.

\subsection{Weighted Graphs}\label{sec:simulation_weighted_graphs}

The first experiment checks the prediction of \cref{thm:weighted_graphs} that the estimator does not need the edge weights. We generate a sparse binary graph $\bE^{\mathrm{binary}}$ and give its edges independent weights $\alpha_{ij}\sim\mathrm{Unif}[0,1]$. From the same latent variables, graph, and treatments, we generate two outcome vectors, one from the weighted exposure and one from the unweighted exposure:
\begin{align*}
    Y_i &= f_i\biggl( W_i, \frac{\sum_{j\neq i}\alpha_{ij}E^{\mathrm{binary}}_{ij}W_j}{\sum_{j\neq i}\alpha_{ij}E^{\mathrm{binary}}_{ij}} \biggr) && \text{(weighted exposure)},\\
    \tilde Y_i &= f_i\biggl( W_i, \frac{\sum_{j\neq i}E^{\mathrm{binary}}_{ij}W_j}{\sum_{j\neq i}E^{\mathrm{binary}}_{ij}} \biggr) && \text{(unweighted exposure)},
\end{align*}
where $f_i(w,x)=\frac12(w+U_i x)^2$. We compare the distributions of two PC balancing estimators, one computed from $Y$ and the other from $\tilde Y$. In both cases, the estimator uses only the binary graph $\bE^{\mathrm{binary}}$, so the first ignores the edge weights that generated its outcomes, while the second is correctly specified.

\begin{figure}[!htbp]
\centering
\includegraphics[width=\linewidth]{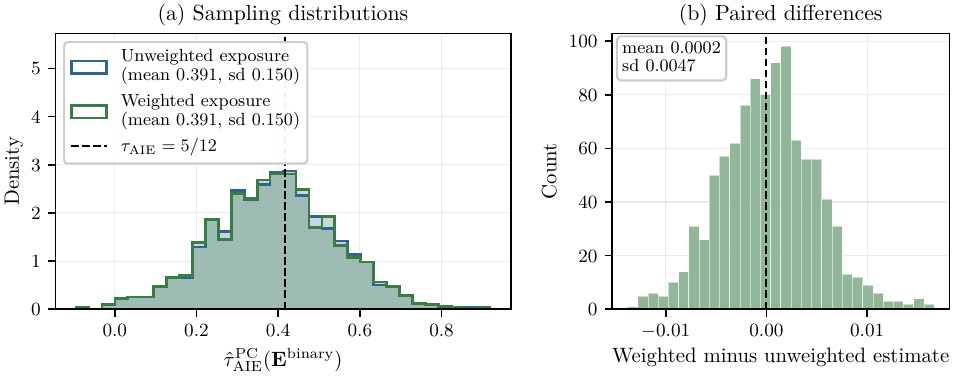}
\caption{
Weighted-edge experiment. (a) Distribution of the PC balancing estimator computed from the binary graph, with outcomes generated from the unweighted exposure (blue) and from the weighted exposure (green). The dashed line marks $\tau_{\mathrm{AIE}}(1/2)=5/12$. (b) Weighted-exposure estimate minus unweighted-exposure estimate within each repetition. }
\label{fig:weighted_vs_unweighted}
\end{figure}

\Cref{fig:weighted_vs_unweighted} shows that the two distributions are almost identical, and within each repetition the two estimates differ by only about $3\%$ of the estimator's standard deviation (panel (b)). This agrees with \cref{thm:weighted_graphs}, under which the estimator built from the binary graph has the same limiting distribution whether or not the interference is weighted. The agreement holds even though the design slightly violates two of our assumptions (\cref{sec:simulation_details}).

\subsection{Union Graph}\label{sec:simulation_composite_graph}

The second experiment illustrates the union-graph strategy of \cref{cor:composite_graph}. We draw three candidate graphs $\bE^{\mathrm{ob},1}$, $\bE^{\mathrm{ob},2}$, and $\bE^{\mathrm{ob},3}$ from three different low-rank graphons. The first is the true interference graph, $\bE=\bE^{\mathrm{ob},1}$, and the other two are misspecified. Their union, $E^{\mathrm{union}}_{ij}=\max_{k=1,2,3}E^{\mathrm{ob},k}_{ij}$, is then a supergraph of the true graph. We compare the distributions of four PC balancing estimators computed from the same outcomes: $\widehat{\tau}^{\mathrm{PC}}_{\mathrm{AIE}}(\bE^{\mathrm{ob},1})$, $\widehat{\tau}^{\mathrm{PC}}_{\mathrm{AIE}}(\bE^{\mathrm{ob},2})$, and $\widehat{\tau}^{\mathrm{PC}}_{\mathrm{AIE}}(\bE^{\mathrm{ob},3})$, each based on a single candidate graph, and $\widehat{\tau}^{\mathrm{PC}}_{\mathrm{AIE}}(\bE^{\mathrm{union}})$, based on the union graph. Only the first uses the correct graph.

\begin{figure}[!htbp]
    \centering
    \includegraphics[width=\linewidth]{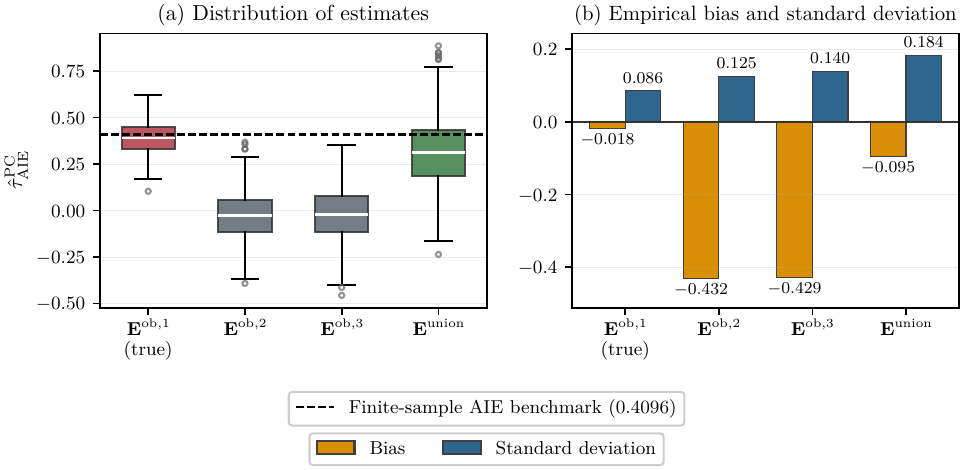}
    \caption{
    Union-graph experiment, with true graph $\bE=\bE^{\mathrm{ob},1}$. (a) Distribution of the PC balancing estimator based on each candidate graph and on the union graph. The dashed line marks the finite-sample AIE benchmark (\cref{sec:simulation_details}). (b) Empirical bias relative to this benchmark, and empirical standard deviation. }
    \label{fig:arb_miss_composite_graph}
\end{figure}

\Cref{fig:arb_miss_composite_graph} shows that the estimators based on the misspecified candidates $\bE^{\mathrm{ob},2}$ and $\bE^{\mathrm{ob},3}$ are substantially biased, while the estimator based on the union graph removes most of this bias. It is, however, more variable than the estimator based on the true graph $\bE^{\mathrm{ob},1}$: its standard deviation is about twice as large, and its bias, though small, is about five times as large. The larger spread is expected from \cref{thm:supersampling}, since the union graph has about six times as many edges as the true graph and the standard deviation of the estimator grows roughly with the square root of the density of the graph it uses. The union graph is therefore not meant to compete with the true graph when the latter is known. Its value is as a safe choice when the true graph is unknown but believed to be among the candidates.

\subsection{Random Edge Perturbations}\label{sec:simulation_random_flipping}

\begin{figure}[!b]
	\centering
	\includegraphics[width=\linewidth]{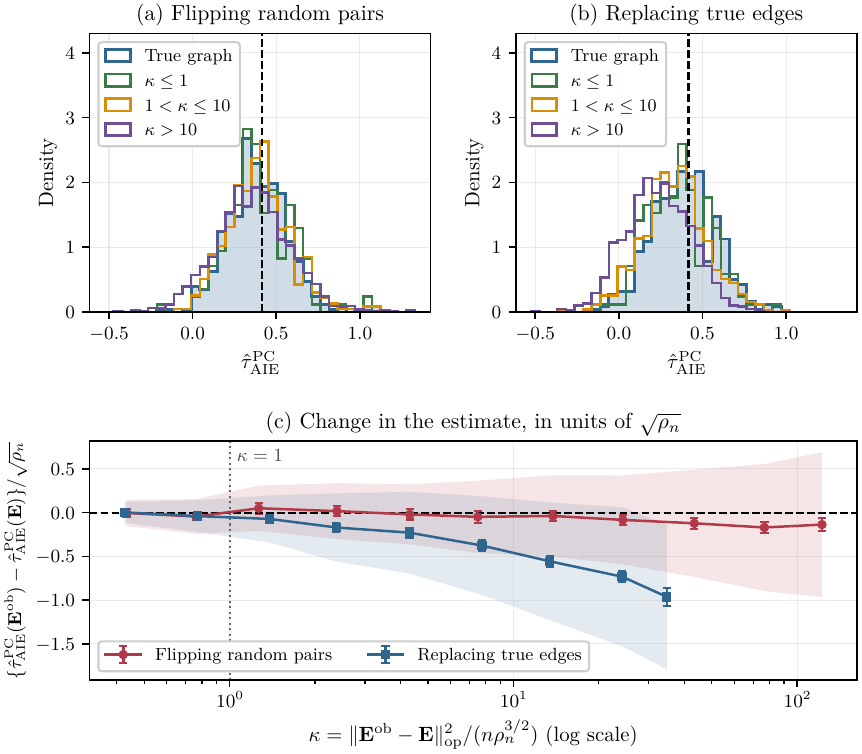}
	\caption{
		Random edge-perturbation experiment. (a, b) Distribution of the estimator based on perturbed graphs, grouped by $\kappa=\|\bE^{\mathrm{ob}}-\bE\|_{\mathrm{op}}^2/(n\rho_n^{3/2})$, when (a) random pairs are flipped and (b) true edges are replaced. The shaded histogram is the estimator based on the true graph, and the dashed line marks $\tau_{\mathrm{AIE}}(1/2)=5/12$. (c) Average change in the estimate, $\{\widehat{\tau}^{\mathrm{PC}}_{\mathrm{AIE}}(\bE^{\mathrm{ob}})-\widehat{\tau}^{\mathrm{PC}}_{\mathrm{AIE}}(\bE)\}/\sqrt{\rho_n}$, against $\kappa$, with $95\%$ confidence intervals and $\pm1$ standard deviation bands. }
	\label{fig:arb_miss_random_flipping}
\end{figure}

\Cref{sec:arb_miss} shows that the PC balancing estimator keeps its limiting distribution as long as the observed graph is close to the true graph in operator norm. In this experiment, we randomly perturb the true graph and examine how the estimator changes as a function of the size of the perturbation. Specifically, \cref{thm:arb_miss_upper,thm:arb_miss_lower} identify the operator norm of $\bE^{\mathrm{ob}}-\bE$ as the right measure of misspecification: if $\mathbb{E}[\|\bE^{\mathrm{ob}}-\bE\|_{\mathrm{op}}^2]=o(n\rho_n^{3/2})$, the limiting distribution of the estimator is unchanged, whereas once this quantity is of order $n\rho_n^{3/2}$, the limiting distribution can change in the worst case. We therefore measure the size of a perturbation by
\[\kappa=\frac{\|\bE^{\mathrm{ob}}-\bE\|_{\mathrm{op}}^2}{n\rho_n^{3/2}}.\]
When $\kappa$ is small, the estimator is unaffected; once $\kappa$ is of order one or larger, it can be affected under the worst-case misspecification.

We consider two ways of perturbing the true graph, with $\kappa$ ranging from well below one to well above it.
\begin{enumerate}[label=(\alph*)]
    \item \emph{Flipping random pairs.} A random number of node pairs are flipped.
    \item \emph{Replacing true edges.} A random fraction of the true edges is deleted, and the same number of spurious edges is added at random, so each unit loses part of its true neighborhood.
\end{enumerate}
All perturbed graphs in a repetition share the same true graph, treatments, and outcomes, so any change in the estimate comes only from the graph the estimator uses.

\Cref{fig:arb_miss_random_flipping}(c) plots the average change in the estimate caused by the perturbation, in units of $\sqrt{\rho_n}$, the scale of the estimator's fluctuations. A value close to zero means that the misspecification does not shift the center of the estimator. The two designs behave very differently. When random pairs are flipped, the estimate stays centered even for $\kappa$ above $100$. When true edges are replaced, the estimate is essentially unchanged for $\kappa\le1$ but drifts downward once $\kappa$ exceeds one, by about $0.7\sqrt{\rho_n}$ on average when $\kappa>10$.

The difference comes from the sparsity of the true graph. Because almost every node pair is a non-edge, flipping a random pair almost always adds a spurious edge, so design (a) essentially adds edges and leaves the observed graph close to a supergraph of $\bE$. Design (b), in contrast, deletes true edges. By \cref{sec:supersampling}, adding edges preserves the limiting distribution of the estimator. By \cref{sec:subsampling}, a randomly thinned graph yields a valid estimator only after the observed edges are rescaled by the sampling probability; without this correction, the missing edges bias the estimator.

Recall from the discussion after \cref{thm:arb_miss_upper} that the estimator is more sensitive to bias than to variance: the bias from graph misspecification is the error term that requires the strongest condition. Missing true edges create exactly this bias: each true neighbor contributes to the estimate through the effect of its treatment on unit $i$'s outcome, and dropping it removes part of that effect. A spurious neighbor has no effect on unit $i$'s outcome, so it adds noise but no bias. It is therefore the bias from missing edges that the condition on $\kappa$ is needed to control.

This explains the two patterns in \cref{fig:arb_miss_random_flipping}. In design (a), which mostly adds edges, the estimate stays centered far beyond $\kappa=1$ and only becomes more variable, as \cref{thm:supersampling} predicts for supergraphs, so for this kind of error the condition in \cref{thm:arb_miss_upper} is sufficient but far from necessary. In design (b), which deletes true edges, the estimate is unaffected while $\kappa\le1$, as \cref{thm:arb_miss_upper} predicts, and once $\kappa$ exceeds one it shifts by an amount comparable to its standard error, enough to invalidate confidence intervals, in line with \cref{thm:arb_miss_lower}.

\paragraph{A practical robustness check.}
These findings suggest a simple check that practitioners can run on their own data. Since deleting edges is the harmful direction, we apply design (b) to the observed graph: for a perturbation level $q\in(0,1)$, delete each edge of $\bE^{\mathrm{ob}}$ independently with probability $q$, add the same number of edges uniformly at random among unconnected pairs, and recompute the PC balancing estimator on the perturbed graph, keeping the treatments and outcomes fixed. Repeating this many times at each $q$ gives a distribution of perturbed estimates. We suggest reporting the tipping point $q^*$, the smallest $q$ at which the central $95\%$ band of this distribution covers zero, together with the corresponding operator-norm distance between the perturbed and observed graphs.

The fraction $q^*$ is easy to interpret: if the analyst believes that less than a fraction $q^*$ of the true edges are missing from the observed graph, then the sign of the estimate is stable under random misspecification of that size, whereas a small $q^*$ signals a fragile conclusion. We use the band rather than the average because random deletions tend to shrink the average estimate toward zero rather than push it past zero, as in \cref{fig:arb_miss_random_flipping}(c).

We remark that this is a robustness check rather than a formal sensitivity analysis. Since the perturbations are random, it does not capture the worst case: systematic errors, such as missing edges concentrated among particular units or errors that depend on the treatment (\cref{thm:arb_miss_treatment}), may shift the estimator more at the same operator-norm distance. The band also reflects only the randomness of the perturbation, not the sampling variability of the estimator.

\subsection{Simulation Details}\label{sec:simulation_details}

\paragraph{Common setup.}
In all simulations, treatments are assigned independently according to a Bernoulli design, $W_i \overset{\mathrm{ind}}{\sim} \mathrm{Bernoulli}(\pi)$ with $\pi=1/2$, and latent node-specific variables satisfy $U_i \overset{\mathrm{iid}}{\sim} \mathrm{Unif}[0,1]$ for $i=1,\ldots,n$. Unless otherwise stated, outcomes are generated according to
\[
    f_i(w,x)=f(w,x,U_i)=\frac12(w+U_i x)^2.
\]
When a realized graph contains an isolated node ($N_i=0$), the corresponding exposure ratio is defined to be zero in the finite-sample calculations.

Since the data-generating process is fully specified, the average indirect effect (AIE) can be computed analytically. Using $\partial_x f\left(w, x, U_i\right)=U_i\left(w+U_i x\right)$, we obtain
\[
    \tau_{\mathrm{AIE}}(\pi) = \mathbb{E}\left[ \pi\,\partial_x f(1,\pi,U_i) +(1-\pi)\,\partial_x f(0,\pi,U_i) \right] = \pi\left(\mathbb{E}U_i+\mathbb{E}U_i^2\right) = \frac{5\pi}{6}.
\]
In particular, when $\pi=1/2$, $\tau_{\mathrm{AIE}}(1/2)=5/12\approx0.4167$.

\paragraph{Weighted graphs (\cref{sec:simulation_weighted_graphs}).}
The binary graph is generated from
\[
G(u,v)=\frac{27}{4}\{uv-2u^2v^2+u^3v^3\} = \frac{27}{4}uv(1-uv)^2,
\]
with
\[
\mathbb{P}(E^{\mathrm{binary}}_{ij}=1\mid U_i,U_j) = \rho_n G(U_i,U_j), \qquad \rho_n=n^{-0.4}.
\]
This graphon $G$ is nonnegative on $[0,1]^2$ and attains its maximum value of one. Note, however, that $g_1(u)=\int_0^1 G(u,t)\,\mathrm{d}t=\frac{27}{4}\bigl(\frac{u}{2}-\frac{2u^2}{3}+\frac{u^3}{4}\bigr)$ vanishes at $u=0$, so this graphon does not satisfy the degree lower bound $g_1\ge c_l>0$ of Assumption~\ref{assump:graphon}. We generate edge weights independently as $\alpha_{ij}\sim \mathrm{Unif}[0,1]$. These weights can be arbitrarily close to zero, whereas Assumption~\ref{assump:weighted_independence} requires them to be at least a positive constant $c_\alpha$. The experiment therefore also checks how the estimator behaves when these assumptions are slightly violated.

In each Monte Carlo repetition, we redraw $U_1,\ldots,U_n$, the binary graph, the treatment vector, and the edge weights. We use $n=5000$, PC rank $r=3$, and $n_{\mathrm{rep}}=1000$ Monte Carlo repetitions.

\paragraph{Union graph (\cref{sec:simulation_composite_graph}).}
We use $n=5000$ and $\rho_n=n^{-0.45}$, and consider $m=3$ candidate graphs, denoted by $\bE^{\mathrm{ob},1}$, $\bE^{\mathrm{ob},2}$, and $\bE^{\mathrm{ob},3}$. Conditional on the latent variables $U_1,\ldots,U_n$, the candidate graphs are generated independently according to
\[
    \begin{aligned}
    E^{\mathrm{ob},k}_{ij} &\sim \mathrm{Bernoulli}\left( G_{k,n}(U_i,U_j) \right), \qquad k=1,2,3,\\
    G_{k,n}(u,v) &= \min\{1,\max\{0,\rho_n G_k(u,v)\}\}.
    \end{aligned}
\]
Each untruncated kernel $G_k$ has the rank-three representation
\[
    G_k(u,v) = \sum_{\ell=1}^{3} \lambda_{k,\ell} \psi_{k,\ell}(u)\psi_{k,\ell}(v), \qquad k=1,2,3,
\]
where the basis functions are constructed from the trigonometric system
\[
    \psi_{2j-1}(u) = \sqrt{2}\cos(2\pi j u), \qquad \psi_{2j}(u) = \sqrt{2}\sin(2\pi j u).
\]
Specifically, we define
\[
    \psi_{k,\ell}(u) = \psi_{s_{k,\ell}}(u), \qquad \ell=1,2,3,
\]
with indices and coefficients given, for $\ell=1,2,3$, by $s_{1,\ell}=\ell$, $\lambda_{1,\ell}=0.1+0.1\ell$, $s_{2,\ell}=\ell+3$, $\lambda_{2,\ell}=0.4+0.1\ell$, and $s_{3,\ell}=\ell+6$, $\lambda_{3,\ell}=0.7+0.1\ell$.

The kernels $G_k$ take both positive and negative values, and the edge probabilities are obtained by clipping $\rho_nG_k$ to $[0,1]$. This nonlinear operation can increase kernel rank. The rank-three expansions above describe the untruncated kernels.

Outcomes are generated from the true graph,
\[
    Y_i = f_i\biggl( W_i, \frac{\sum_{j\neq i}E_{ij}W_j}{\sum_{j\neq i}E_{ij}} \biggr) + \varepsilon_i, \qquad \varepsilon_i\sim N(0,0.2^2),
\]
where $f_i(w,x)=\frac12(w+U_i x)^2$.

The latent variables and the three candidate graphs are drawn once for the plotted simulation. Conditional on these realized graphs, we run $n_{\mathrm{rep}}=500$ independent Monte Carlo repetitions, generating new treatment assignments and noise variables in each repetition. Each individual graph estimator retains three principal components, and the union-graph estimator retains nine. These are chosen based on the numbers of basis functions in the untruncated kernels. Because the latent variables are drawn only once, we measure bias relative to the finite-sample benchmark $\pi n^{-1}\sum_{i=1}^n(U_i+U_i^2)$, the empirical analogue of $\tau_{\mathrm{AIE}}(\pi)$, which equals $0.4096$ in the plotted run.

\paragraph{Random edge perturbations (\cref{sec:simulation_random_flipping}).}
The true graph is generated from the same graphon used in the weighted-edge experiment,
\[
    G(u,v)=\frac{27}{4}uv(1-uv)^2, \qquad \mathbb{P}(E_{ij}=1\mid U_i,U_j)=\rho_n G(U_i,U_j), \qquad \rho_n=n^{-0.4}.
\]
The plotted experiment uses $n=2000$, $n_{\mathrm{rep}}=500$ Monte Carlo repetitions, treatment probability $\pi=1/2$, PC rank $r=3$, and the deterministic potential-outcome function $f_i(w,x)=\frac12(w+U_i x)^2$ with no additive noise.

In each Monte Carlo repetition, we redraw $U_1,\ldots,U_n$, the true graph $\bE$, the treatment vector $\bW$, and the outcome vector $\bY$ generated from the true graph. Conditional on this realized $(U,\bE,\bW,\bY)$, we generate $n_{\mathrm{flip}}=5$ perturbed observed graphs. This produces $n_{\mathrm{rep}}\, n_{\mathrm{flip}}$ perturbed-graph estimates. For each perturbed graph, we compute $\widehat{\tau}^{\mathrm{PC}}_{\mathrm{AIE}}(\bE^{\mathrm{ob}})$ and $\kappa$, and we also report the estimator $\widehat{\tau}^{\mathrm{PC}}_{\mathrm{AIE}}(\bE)$ based on the true graph.

In design (a), we draw the number of flipped pairs as
\[
    L\sim \mathrm{Unif}\left\{ 0,1,\ldots,|\bE| \right\},
\]
where $|\bE|=\sum_{i<j}E_{ij}$ is the number of edges in the true graph. Then $L$ unordered off-diagonal node pairs are selected uniformly at random, without replacement, and each selected pair is toggled:
\[
    E^{\mathrm{ob}}_{ij} = 1-E_{ij} \quad\text{for selected pairs } \{i,j\}, \qquad E^{\mathrm{ob}}_{ij}=E_{ij} \quad\text{otherwise}.
\]
The graph is symmetrized by setting $E^{\mathrm{ob}}_{ji}=E^{\mathrm{ob}}_{ij}$, and $E^{\mathrm{ob}}_{ii}=0$. At the upper end, the observed graph contains roughly twice as many edges as the true graph, which corresponds to a severely contaminated network. Small values of $L$ give $\kappa$ below one, while values of $L$ near $|\bE|$ give $\kappa$ above $100$.

In design (b), we draw $q\sim\mathrm{Unif}[0,0.5]$ and delete each edge of $\bE$ independently with probability $q$. We then add the same number of new edges, placed uniformly at random among pairs that are not connected in $\bE$.

In \cref{fig:arb_miss_random_flipping}(a) and (b), we group the perturbed graphs into three ranges. Graphs with $\kappa\le1$ are within the scale allowed by \cref{thm:arb_miss_upper}, graphs with $1<\kappa\le10$ are at or somewhat above it, and graphs with $\kappa>10$ are well above it. In both designs, the estimator based on the true graph lies about $0.03$ below $\tau_{\mathrm{AIE}}(1/2)$, a finite-sample bias unrelated to the perturbation.

%% file: sections/weighted_graph.tex
\section{Proofs for \crefpdf{Section}{sec:weighted_graphs}: Weighted Graphs}\label{appendix:weighted}

This appendix proves the results of \cref{sec:weighted_graphs} and adds \cref{thm:infer_dir} and \cref{prop:weighted_pc_needed}, neither of which is stated in the main text. Throughout this appendix, we write $\bE$ for the binary graph $\bE^{\mathrm{binary}}$ of \cref{sec:weighted_graphs}. The weighted interference graph $\bE^{\mathrm{weighted}}$ then has entries $\alpha_{ij}E_{ij}$, and $N_i$ and $M_i$ are the numbers of neighbors and of treated neighbors of unit $i$ in $\bE$. We also write
\begin{align}\label{eq:weighted_degree}
    T_i=\sum_{j\ne i}\alpha_{ij}E_{ij}
    \qquad\text{and}\qquad
    S_i=\sum_{j\ne i}\alpha_{ij}E_{ij}W_j
\end{align}
for the weighted degree of unit $i$ and the weighted number of its treated neighbors, so that $Y_i=f_i(W_i,S_i/T_i)$ by \eqref{eqn:outcome_model_weighted}. When we condition on the weights, the latent types and the potential outcome functions, we write
\begin{align*}
    \alpha=(\alpha_{ij})_{i<j},\qquad
    U=(U_i)_{i=1}^n
    \qquad\text{and}\qquad
    f(\cdot)=(f_i)_{i=1}^n.
\end{align*}

The estimands are those defined in \eqref{def:taubar,dir}--\eqref{def:taubar,tot}, and their population versions are defined in \eqref{def:taubar,dirlimit}--\eqref{def:taubar,totlimit}. Appendix~\ref{appendix:weighted_graph_estimands} gives the estimands under weighted interference (\cref{prop:general_estimands}) and proves \cref{prop:indirect_estimands}, and Appendix~\ref{proof:thm_weighted_graphs} proves \cref{thm:weighted_graphs}. Appendix~\ref{appendix:direct_effect_weighted_graph} shows that graph-independent estimators of the average direct effect remain asymptotically normal under weighted interference (\cref{thm:infer_dir}), and Appendix~\ref{appendix:weighted_balancing_needed} shows that, without the PC correction, the estimator of the average indirect effect can have diverging variance (\cref{prop:weighted_pc_needed}).

\subsection{Estimands under Weighted Interference}\label{appendix:weighted_graph_estimands}

We first bound the degrees. In the proof of \cref{prop:indirect_estimands}, the lower bound verifies the condition on $\min_iN_i$ in \cref{prop:general_estimands}. It is also used in the proofs of \cref{thm:weighted_graphs,thm:infer_dir}. The upper bound is used in Appendices~\ref{appendix:supergraph} and~\ref{appendix:general}.

\begin{lemma}\label{lem:weighted_degree_lower}
Suppose that Assumption~\ref{assump:random_graph_graphon} holds for $\bE$ and that the function $g_1$ in \eqref{eqn:g1_def} satisfies $g_1(u)\ge c_l$ for every $u\in[0,1]$ and some constant $c_l>0$. Then, for every $n\ge2$,
\begin{align}
    \mathbb{P}\biggl(\min\nolimits_iN_i<\frac{c_ln\rho_n}{4}\biggr)&\le n\exp\biggl(-\frac{c_ln\rho_n}{16}\biggr),\label{eq:degree_lower_tail}\\
    \mathbb{P}\bigl(\max\nolimits_iN_i>2n\rho_n\bigr)&\le n\exp\biggl(-\frac{n\rho_n}{3}\biggr).\label{eq:degree_upper_tail}
\end{align}
If, in addition, $n\rho_n/{\log n}\to\infty$, then $\min_iN_i\ge c_ln\rho_n/4$ and $\max_iN_i\le2n\rho_n$ with probability tending to one, and $\mathbb{E}[1/(1\vee\min_iN_i)]\to0$. If, moreover, $\alpha_{ij}\ge c_\alpha$ as in \cref{assump:weighted_independence}, then $\min_iT_i\ge c_\alpha c_ln\rho_n/4$ with probability tending to one. The condition $n\rho_n/{\log n}\to\infty$ holds under \cref{assump:graphon}.
\end{lemma}

\begin{proof}[Proof of \cref{lem:weighted_degree_lower}]
Fix $i$. By \cref{assump:random_graph_graphon}, conditional on $U_i$, the pairs $(U_j,E_{ij})$, $j\ne i$, are independent and identically distributed. Hence $N_i=\sum_{j\ne i}E_{ij}$ is binomial with parameters $n-1$ and $p_i=\int_0^1G_n(U_i,t)\,\diff t$. Since $\rho_n\le1$, we have $G_n\ge\rho_n\min\{1,G\}$, so that $p_i\ge\rho_ng_1(U_i)\ge c_l\rho_n$. For $n\ge2$, the conditional mean of $N_i$ is therefore at least $(n-1)c_l\rho_n\ge c_ln\rho_n/2$. For a binomial variable $X$, the Chernoff bound states that $\mathbb{P}(X\le\mathbb{E}[X]/2)\le\exp(-\mathbb{E}[X]/8)$. Hence
\begin{align*}
    \mathbb{P}\biggl(N_i<\frac{c_ln\rho_n}{4}\biggm|U_i\biggr)\le\exp\biggl(-\frac{c_ln\rho_n}{16}\biggr),
\end{align*}
and \eqref{eq:degree_lower_tail} follows from a union bound over $i$.

For the upper bound, $G\le1$ by \cref{assump:random_graph_graphon}, so $p_i\le\rho_n$. Conditional on $U_i$, the degree $N_i$ is therefore stochastically smaller than a binomial variable $X$ with parameters $n$ and $\rho_n$. The Chernoff bound $\mathbb{P}(X\ge2\mathbb{E}[X])\le\exp(-\mathbb{E}[X]/3)$ gives
\begin{align*}
    \mathbb{P}\bigl(N_i>2n\rho_n\mid U_i\bigr)\le\exp\biggl(-\frac{n\rho_n}{3}\biggr),
\end{align*}
and \eqref{eq:degree_upper_tail} follows from a union bound over $i$.

Suppose now that $n\rho_n/{\log n}\to\infty$. Then the right-hand sides of \eqref{eq:degree_lower_tail} and \eqref{eq:degree_upper_tail} tend to zero, so $\min_iN_i\ge c_ln\rho_n/4$ and $\max_iN_i\le2n\rho_n$ with probability tending to one. The ratio $1/(1\vee\min_iN_i)$ is at most one, and it is at most $4/(c_ln\rho_n)$ when $\min_iN_i\ge c_ln\rho_n/4$. Hence
\begin{align*}
    \mathbb{E}\biggl[\frac{1}{1\vee\min_iN_i}\biggr]
    \le\frac{4}{c_ln\rho_n}+n\exp\biggl(-\frac{c_ln\rho_n}{16}\biggr)\to0.
\end{align*}
If $\alpha_{ij}\ge c_\alpha$, then $T_i\ge c_\alpha N_i$ for every $i$ by \eqref{eq:weighted_degree}, so $\min_iT_i\ge c_\alpha c_ln\rho_n/4$ with probability tending to one. Finally, \cref{assump:graphon} requires $\liminf\log\rho_n/{\log n}>-1/2$, which implies $n\rho_n/{\log n}\to\infty$.
\end{proof}

By \eqref{eq:weighted_degree} and the definitions of $N_i$ and $M_i$,
\begin{align}\label{eq:centered_sums}
    M_i-\pi N_i=\sum_{j\ne i}E_{ij}(W_j-\pi)
    \qquad\text{and}\qquad
    S_i-\pi T_i=\sum_{j\ne i}\alpha_{ij}E_{ij}(W_j-\pi).
\end{align}
Conditional on the graph and the weights, each of these is a sum of $N_i$ independent variables with mean zero that are bounded by one in absolute value. The next lemma gives the moment bounds that follow. They are used in the proofs of \cref{prop:general_estimands,thm:weighted_graphs} and in Appendix~\ref{appendix:direct_effect_weighted_graph}.

\begin{lemma}\label{lem:exposure_moments}
Suppose that parts~(ii) and~(iii) of \cref{assump:independence} hold for $\bigl(\bE,(\alpha_{ij})_{i<j}\bigr)$ and that $0\le\alpha_{ij}\le1$. Then, for every unit $i$, conditional on $\bE$, $\alpha$, $U$ and $f(\cdot)$, the variables $M_i-\pi N_i$ and $S_i-\pi T_i$ have mean zero,
\begin{align}\label{eq:exposure_second_moments}
    \mathbb{E}\bigl[(M_i-\pi N_i)^2\mid\bE,\alpha,U,f(\cdot)\bigr]&=\pi(1-\pi)N_i,\notag\\
    \mathbb{E}\bigl[(S_i-\pi T_i)^2\mid\bE,\alpha,U,f(\cdot)\bigr]&=\pi(1-\pi)\sum_{j\ne i}\alpha_{ij}^2E_{ij}\le\pi(1-\pi)T_i,
\end{align}
and, for $p\in\{4,6,8\}$ and an absolute constant $C$,
\begin{align*}
    \mathbb{E}\bigl[(M_i-\pi N_i)^p\mid\bE,\alpha,U,f(\cdot)\bigr]\le CN_i^{p/2}
    \qquad\text{and}\qquad
    \mathbb{E}\bigl[(S_i-\pi T_i)^p\mid\bE,\alpha,U,f(\cdot)\bigr]\le CN_i^{p/2}.
\end{align*}
The same statements hold conditional on $\bE$, $\alpha$ and $f(\cdot)$, and conditional on $\bE$ and $\alpha$. They also hold when we condition, in addition, on further random variables, provided that the vector of treatments $(W_1,\ldots,W_n)$ is independent of the collection of all the variables on which we condition.
\end{lemma}

\begin{proof}[Proof of \cref{lem:exposure_moments}]
By parts~(ii) and~(iii) of \cref{assump:independence}, the variables $W_j-\pi$, $j=1,\ldots,n$, are independent of $\bE$, $\alpha$, $U$ and $f(\cdot)$, and they are independent of each other with mean zero and variance $\pi(1-\pi)$. Conditional on $\bE$, $\alpha$, $U$ and $f(\cdot)$, the two sums in \eqref{eq:centered_sums} therefore have mean zero, and their second moments are the sums of the variances of their terms. This gives \eqref{eq:exposure_second_moments}, where the inequality holds because $\alpha_{ij}^2\le\alpha_{ij}$ and $\sum_{j\ne i}\alpha_{ij}E_{ij}=T_i$.

Each sum has at most $N_i$ nonzero terms, and each term is bounded by one in absolute value. For such a sum, the Marcinkiewicz--Zygmund inequality bounds the $p$-th moment by a constant multiple of $N_i^{p/2}$, where the constant depends only on $p$. Finally, the right-hand sides of all the bounds are functions of $\bE$ and $\alpha$, so the statements remain true when we condition on less, by the tower property of conditional expectation. When we condition on further variables, the argument above applies without change, because it uses the conditioning variables only through the fact that the vector of treatments is independent of all of them jointly.
\end{proof}

The following proposition extends \cref{prop:indirect_estimands} to the average direct effect.

\begin{proposition}[Estimands under Weighted Interference]\label{prop:general_estimands}
Assume that Assumption~\ref{assump:random_graph_graphon} holds for $\bE$, that Assumptions~\ref{assump:anonymous}, \ref{assump:smoothness}, and \ref{assump:weighted_independence} hold for the weighted interference graph $\bE^{\mathrm{weighted}}$, and that parts (i)--(iii) of Assumption~\ref{assump:independence} hold for $\bigl(\bE,(\alpha_{ij})_{i<j}\bigr)$. Conditional on $\bE^{\mathrm{weighted}}$ and the potential outcome functions $f_i$, the estimands \eqref{def:taubar,dir} and \eqref{def:taubar,ind} satisfy
\begin{align}
    \bar{\tau}_{\mathrm{ADE}}
    &=\frac{1}{n}\sum_{i=1}^n\bigl(f_i(1,\pi)-f_i(0,\pi)\bigr)
      +O\biggl(\frac{B}{1\vee\min_iN_i}\biggr),\label{eq:general_ade}\\
    \bar{\tau}_{\mathrm{AIE}}
    &=\frac{1}{n}\sum_{i=1}^n\bigl(\pi f_i'(1,\pi)+(1-\pi)f_i'(0,\pi)\bigr)
      +O\biggl(\frac{B}{\sqrt{1\vee\min_iN_i}}\biggr),\label{eq:general_aie}
\end{align}
where $B$ is the smoothness constant in \eqref{eq:smoothness} and the constants in the $O(\cdot)$ terms depend only on $\pi$ and $c_\alpha$. If, in addition, $\mathbb{E}[1/(1\vee\min_iN_i)]\to0$ as $n\to\infty$, then the limits in \eqref{def:taubar,dirlimit}--\eqref{def:taubar,totlimit} exist, and
\begin{align}\label{eq:general_limits}
    \tau_{\mathrm{ADE}}&=\mathbb{E}\bigl[f_i(1,\pi)-f_i(0,\pi)\bigr],\notag\\
    \tau_{\mathrm{AIE}}&=\mathbb{E}\bigl[\pi f_i'(1,\pi)+(1-\pi)f_i'(0,\pi)\bigr],\notag\\
    \tau_{\mathrm{AOE}}&=\tau_{\mathrm{ADE}}+\tau_{\mathrm{AIE}}.
\end{align}
\end{proposition}

\begin{proof}[Proof of \cref{prop:general_estimands}]
Throughout the proof, $C$ denotes a constant that depends only on $\pi$ and $c_\alpha$ and may change from line to line.

The estimator \eqref{eqn:unbiased}, computed from $\bE$, is unbiased for $\bar{\tau}_{\mathrm{AIE}}$ whenever each unit's outcome depends only on its own treatment and the treatments of its neighbors in $\bE$ \citep{hu2022average}. This condition holds under weighted interference, because by \eqref{eqn:outcome_model_weighted} the outcome of unit $i$ depends on $W_j$, $j\ne i$, only when $E_{ij}=1$. Since
\begin{align}\label{eq:centered_count}
    \frac{M_i}{\pi}-\frac{N_i-M_i}{1-\pi}=\frac{M_i-\pi N_i}{\pi(1-\pi)},
\end{align}
the unbiasedness of \eqref{eqn:unbiased} can be written as
\begin{align}\label{eq:aie_identity}
    \bar{\tau}_{\mathrm{AIE}}
    =\frac{1}{n\pi(1-\pi)}\sum_{i=1}^n
     \mathbb{E}\bigl[Y_i(M_i-\pi N_i)\mid\bE,\alpha,f(\cdot)\bigr].
\end{align}

Suppose first that $\min_iN_i>0$. Then $T_i\ge c_\alpha N_i>0$ for every $i$, because $\alpha_{ij}\ge c_\alpha$ by \cref{assump:weighted_independence}. For $w\in\{0,1\}$, Taylor's theorem and \cref{assump:smoothness} give
\begin{align}\label{eq:taylorexpansion}
    f_i\biggl(w,\frac{S_i}{T_i}\biggr)
    =f_i(w,\pi)+f_i'(w,\pi)\biggl(\frac{S_i}{T_i}-\pi\biggr)
     +\tfrac{1}{2}f_i''(w,\pi_i^*)\biggl(\frac{S_i}{T_i}-\pi\biggr)^2
\end{align}
for some $\pi_i^*$, which depends on $w$, between $\pi$ and $S_i/T_i$. By \cref{lem:exposure_moments}, conditional on $\bE$, $\alpha$ and $f(\cdot)$, the ratio $S_i/T_i-\pi=(S_i-\pi T_i)/T_i$ has mean zero, and
\begin{align}\label{eq:exposure_ratio_second}
    \mathbb{E}\Biggl[\biggl(\frac{S_i}{T_i}-\pi\biggr)^2\Biggm|\bE,\alpha,f(\cdot)\Biggr]\le\frac{\pi(1-\pi)}{T_i}.
\end{align}

We begin with the direct effect. Since $S_i$ does not involve $W_i$, the definition \eqref{def:taubar,dir} gives
\begin{align}\label{eq:ade_conditional_form}
    \bar{\tau}_{\mathrm{ADE}}
    =\frac{1}{n}\sum_{i=1}^n
     \mathbb{E}\Biggl[f_i\biggl(1,\frac{S_i}{T_i}\biggr)-f_i\biggl(0,\frac{S_i}{T_i}\biggr)\Biggm|\bE,\alpha,f(\cdot)\Biggr].
\end{align}
We take conditional expectations in \eqref{eq:taylorexpansion} for $w=1$ and for $w=0$. The linear term has conditional mean zero. Since $|f_i''|\le B$, \eqref{eq:exposure_ratio_second} shows that the conditional mean of the quadratic term is at most $B\pi(1-\pi)/(2T_i)$ in absolute value. Hence
\begin{align*}
    \biggl|\bar{\tau}_{\mathrm{ADE}}
      -\frac{1}{n}\sum_{i=1}^n\bigl(f_i(1,\pi)-f_i(0,\pi)\bigr)\biggr|
    \le\frac{B\pi(1-\pi)}{\min_iT_i}
    \le\frac{B}{c_\alpha\min_iN_i}.
\end{align*}

We turn to the indirect effect. Substituting \eqref{eq:taylorexpansion} with $w=W_i$ into $Y_i=f_i(W_i,S_i/T_i)$ splits each summand in \eqref{eq:aie_identity} into three terms, which we treat in turn. By parts~(ii) and~(iii) of \cref{assump:independence}, conditional on $\bE$, $\alpha$ and $f(\cdot)$, the treatments are independent, so $W_i$ is independent of $(W_j)_{j\ne i}$. By \eqref{eq:centered_sums}, both $S_i-\pi T_i$ and $M_i-\pi N_i$ are functions of $(W_j)_{j\ne i}$.

For the constant term, $f_i(W_i,\pi)$ is conditionally independent of $M_i-\pi N_i$, which has conditional mean zero. Hence
\begin{align}\label{eq:aie_constant_term}
    \mathbb{E}\bigl[f_i(W_i,\pi)(M_i-\pi N_i)\mid\bE,\alpha,f(\cdot)\bigr]=0.
\end{align}

For the linear term, the conditional mean of $f_i'(W_i,\pi)$ is $\pi f_i'(1,\pi)+(1-\pi)f_i'(0,\pi)$, and, by \eqref{eq:centered_sums},
\begin{align*}
    \mathbb{E}\bigl[(S_i-\pi T_i)(M_i-\pi N_i)\mid\bE,\alpha,f(\cdot)\bigr]
    =\pi(1-\pi)\sum_{j\ne i}\alpha_{ij}E_{ij}
    =\pi(1-\pi)T_i.
\end{align*}
By independence,
\begin{align}\label{eq:aie_linear_term}
    \mathbb{E}\Biggl[f_i'(W_i,\pi)\biggl(\frac{S_i}{T_i}-\pi\biggr)(M_i-\pi N_i)\Biggm|\bE,\alpha,f(\cdot)\Biggr]
    =\pi(1-\pi)\bigl(\pi f_i'(1,\pi)+(1-\pi)f_i'(0,\pi)\bigr).
\end{align}

For the quadratic term, we first bound the conditional mean of $(S_i/T_i-\pi)^4(M_i-\pi N_i)^2$. By \cref{lem:exposure_moments}, the conditional eighth moment of $S_i-\pi T_i$ and the conditional fourth moment of $M_i-\pi N_i$ are at most $CN_i^4$ and $CN_i^2$, respectively, so by the Cauchy--Schwarz inequality the conditional mean of $(S_i-\pi T_i)^4(M_i-\pi N_i)^2$ is at most $CN_i^3$. Since $T_i\ge c_\alpha N_i$, it follows that
\begin{align*}
    \mathbb{E}\Biggl[\biggl(\frac{S_i}{T_i}-\pi\biggr)^4(M_i-\pi N_i)^2\Biggm|\bE,\alpha,f(\cdot)\Biggr]
    \le\frac{CN_i^3}{c_\alpha^4N_i^4}
    \le\frac{C}{N_i}.
\end{align*}
Since $|f_i''|\le B$, another application of the Cauchy--Schwarz inequality gives
\begin{align}\label{eq:aie_quadratic_term}
    \Biggl|\,\mathbb{E}\Biggl[f_i''(W_i,\pi_i^*)\biggl(\frac{S_i}{T_i}-\pi\biggr)^2(M_i-\pi N_i)\Biggm|\bE,\alpha,f(\cdot)\Biggr]\,\Biggr|
    \le\frac{CB}{\sqrt{N_i}}.
\end{align}

Combining \eqref{eq:aie_constant_term}, \eqref{eq:aie_linear_term} and \eqref{eq:aie_quadratic_term} with \eqref{eq:aie_identity}, we obtain
\begin{align*}
    \biggl|\bar{\tau}_{\mathrm{AIE}}
      -\frac{1}{n}\sum_{i=1}^n\bigl(\pi f_i'(1,\pi)+(1-\pi)f_i'(0,\pi)\bigr)\biggr|
    \le\frac{CB}{\sqrt{\min_iN_i}}.
\end{align*}

Suppose now that $\min_iN_i=0$, so that $1\vee\min_iN_i=1$. It then suffices to show that every term in \eqref{eq:general_ade} and \eqref{eq:general_aie} is at most a constant multiple of $B$ in absolute value. By \cref{assump:smoothness}, $|\bar{\tau}_{\mathrm{ADE}}|\le2B$, and the averages on the right-hand sides of \eqref{eq:general_ade} and \eqref{eq:general_aie} are at most $2B$ and $B$ in absolute value. For $\bar{\tau}_{\mathrm{AIE}}$, fix two units $i\ne j$. If $T_j>0$, changing the treatment of unit $i$ changes the exposure $S_j/T_j$ of unit $j$ by $\alpha_{ij}E_{ij}/T_j$, and hence, since $|f_j'|\le B$, changes its outcome by at most $B\alpha_{ij}E_{ij}/T_j$. If $T_j=0$, the outcome of unit $j$ does not depend on the treatment of unit $i$. By the definition \eqref{def:taubar,ind},
\begin{align*}
    |\bar{\tau}_{\mathrm{AIE}}|
    \le\frac{B}{n}\sum_{j:T_j>0}\sum_{i\ne j}\frac{\alpha_{ij}E_{ij}}{T_j}
    \le B.
\end{align*}

For the population limits, we take expectations in \eqref{eq:general_ade} and \eqref{eq:general_aie}. By part~(i) of \cref{assump:independence}, the functions $f_i$ are identically distributed, so the expectations of the two averages are $\mathbb{E}[f_i(1,\pi)-f_i(0,\pi)]$ and $\mathbb{E}[\pi f_i'(1,\pi)+(1-\pi)f_i'(0,\pi)]$, which do not depend on $n$. The expectations of the error terms tend to zero, because $\mathbb{E}[1/(1\vee\min_iN_i)]\to0$ and, by Jensen's inequality,
\begin{align*}
    \mathbb{E}\biggl[\frac{1}{\sqrt{1\vee\min_iN_i}}\biggr]
    \le\Biggl\{\mathbb{E}\biggl[\frac{1}{1\vee\min_iN_i}\biggr]\Biggr\}^{1/2}.
\end{align*}
This gives the formulas for $\tau_{\mathrm{ADE}}$ and $\tau_{\mathrm{AIE}}$ in \eqref{eq:general_limits}. Finally, $\bar{\tau}_{\mathrm{AOE}}=\bar{\tau}_{\mathrm{ADE}}+\bar{\tau}_{\mathrm{AIE}}$ \citep{hu2022average}, so the limit in \eqref{def:taubar,totlimit} exists and equals $\tau_{\mathrm{ADE}}+\tau_{\mathrm{AIE}}$.
\end{proof}

We now deduce \cref{prop:indirect_estimands} from \cref{prop:general_estimands} and \cref{lem:weighted_degree_lower}.

\begin{proof}[Proof of \cref{prop:indirect_estimands}]
The first assertion is \eqref{eq:general_aie}. If \cref{assump:graphon} also holds for $\bE$, then $g_1\ge c_l$ and $n\rho_n/{\log n}\to\infty$, so $\mathbb{E}[1/(1\vee\min_iN_i)]\to0$ by \cref{lem:weighted_degree_lower}, and the second assertion follows from \eqref{eq:general_limits}.
\end{proof}

The limit theorems are stated with the centering $\tau_{\mathrm{AIE}}$ and with the centering $\bar{\tau}_{\mathrm{AIE}}$. The next lemma bounds the difference between the two. We state it under the lower bound on $g_1$ and the condition $n\rho_n/{\log n}\to\infty$, and not under all of \cref{assump:graphon}, because Appendix~\ref{appendix:supergraph} applies it to a graph that need not satisfy \cref{assump:graphon}.

\begin{lemma}\label{lem:aie_centering}
Under the setting of \cref{prop:general_estimands}, suppose also that the function $g_1$ in \eqref{eqn:g1_def} satisfies $g_1(u)\ge c_l$ for every $u\in[0,1]$ and some constant $c_l>0$, and that $n\rho_n/{\log n}\to\infty$. Then the limit $\tau_{\mathrm{AIE}}$ in \eqref{def:taubar,indlimit} exists and is given by \eqref{eq:general_limits}, and
\begin{align*}
    \bar{\tau}_{\mathrm{AIE}}-\tau_{\mathrm{AIE}}=O_p\biggl(\frac{B}{\sqrt{n\rho_n}}\biggr).
\end{align*}
\end{lemma}

\begin{proof}[Proof of \cref{lem:aie_centering}]
By \cref{lem:weighted_degree_lower}, $\mathbb{E}[1/(1\vee\min_iN_i)]\to0$, so \cref{prop:general_estimands} shows that the limit $\tau_{\mathrm{AIE}}$ exists and is given by \eqref{eq:general_limits}. By the same lemma, $\min_iN_i\ge c_ln\rho_n/4$ with probability tending to one, so \eqref{eq:general_aie} gives
\begin{align*}
    \bar{\tau}_{\mathrm{AIE}}
    =\frac{1}{n}\sum_{i=1}^n\bigl(\pi f_i'(1,\pi)+(1-\pi)f_i'(0,\pi)\bigr)
     +O_p\biggl(\frac{B}{\sqrt{n\rho_n}}\biggr).
\end{align*}
By part~(i) of \cref{assump:independence}, the terms of this average are independent and identically distributed. They are bounded by $B$, and their mean is $\tau_{\mathrm{AIE}}$, so the average is $\tau_{\mathrm{AIE}}+O_p(B/\sqrt n)$ by Chebyshev's inequality. Since $\rho_n\le1$, we have $B/\sqrt n\le B/\sqrt{n\rho_n}$, and the lemma follows.
\end{proof}

\subsection{Proof of \crefpdf{Theorem}{thm:weighted_graphs}}\label{proof:thm_weighted_graphs}

The estimator $\hat{\tau}^{\mathrm{PC}}_{\mathrm{AIE}}(\bE)$ is computed from the binary graph $\bE$, so the weights enter only through the outcomes $Y_i=f_i(W_i,S_i/T_i)$. We expand each outcome around the exposure $\pi$. The zeroth-order term is the same estimator computed from the outcomes $f_i(W_i,\pi)$. These outcomes do not involve the weights, and \cref{thm:limit_theorem} gives the limiting distribution of this term. In the first-order terms and in the remainder, $S_i/T_i-\pi$ takes the place of $M_i/N_i-\pi$, and we bound these terms using $0\le\alpha_{ij}\le1$ and $T_i\ge c_\alpha N_i$.

Let $\hat\psi_1,\ldots,\hat\psi_r$ be the eigenvectors of $\bE$ selected in Step~2 of Algorithm~\ref{alg:pc_balancing_estimator}. Since $\bE$ is symmetric, they can be chosen orthogonal, and we normalize them so that $\sum_{i=1}^n\hat\psi_k(U_i)^2=n$ for every $k$. By \eqref{eq:centered_count}, the weight of unit $i$ in \eqref{def:pc_balancing_estimator} is
\begin{align}\label{eq:pc_weight}
    \hat\gamma_i=\frac{M_i-\pi N_i}{\pi(1-\pi)}+\sum_{k=1}^r\hat\beta_k\hat\psi_k(U_i),
\end{align}
so that
\begin{align*}
    \hat{\tau}^{\mathrm{PC}}_{\mathrm{AIE}}(\bE)=\frac{1}{n}\sum_{i=1}^n\hat\gamma_iY_i.
\end{align*}

The first-order terms of the expansion of $Y_i$ around the exposure $\pi$ contain $f_i'(W_i,\pi)$, which we decompose as
\begin{align}\label{eq:fprime_decomposition}
    f_i'(W_i,\pi)=(W_i-\pi)c_i+\zeta(U_i)+D_i,
\end{align}
where
\begin{align}
    c_i&=f_i'(1,\pi)-f_i'(0,\pi),\label{eq:fprime_difference}\\
    \zeta(U_i)&=\mathbb{E}\bigl[\pi f_i'(1,\pi)+(1-\pi)f_i'(0,\pi)\mid U_i\bigr],\label{eq:fprime_mean}\\
    D_i&=\pi f_i'(1,\pi)+(1-\pi)f_i'(0,\pi)-\zeta(U_i).\notag
\end{align}

Throughout this subsection, $O_p$ and $o_p$ refer to $n\to\infty$, and $C$ denotes a constant that depends only on $\pi$, $c_\alpha$, $c_l$ and $c_u$ and may change from line to line. In particular, $C$ does not depend on $n$ or on the smoothness constant $B$ in \eqref{eq:smoothness}.

The bounds below use the following properties of the weights $\hat\gamma_i$, of the degrees and the edges of $\bE$, and of the quantities $c_i$, $\zeta(U_i)$ and $D_i$ in \eqref{eq:fprime_decomposition}, together with Markov's inequality on an event of probability tending to one.

\begin{lemma}\label{lem:pc_preliminaries}
Under the setting of \cref{thm:weighted_graphs}, the following statements hold.
\begin{enumerate}[label=(\roman*)]
    \item The vector $(\hat\gamma_i)_{i=1}^n$ of the weights in \eqref{eq:pc_weight} is the orthogonal projection of the vector with entries $(M_i-\pi N_i)/\{\pi(1-\pi)\}$ onto the orthogonal complement of the span of $\hat\psi_1,\ldots,\hat\psi_r$. Hence the estimator depends on the eigenvectors only through their span, and not on the normalization, and
\begin{align}\label{eq:pc_weight_norm}
    \sum_{i=1}^n\hat\gamma_i^2\le\frac{1}{\pi^2(1-\pi)^2}\sum_{i=1}^n(M_i-\pi N_i)^2.
\end{align}
    These assertions also hold when Algorithm~\ref{alg:pc_balancing_estimator} is run with another graph in place of $\bE$, with the weights, the selected eigenvectors and the numbers $M_i$ and $N_i$ of that graph.
    \item The sparsity level satisfies $\rho_n\to0$ and $\sqrt n\,\rho_n\to\infty$, and hence $n\rho_n\to\infty$. The event
\begin{align*}
    \Omega_n=\biggl\{\min\nolimits_iN_i\ge\frac{c_ln\rho_n}{4}\biggr\}
\end{align*}
    is determined by $\bE$, and $\mathbb{P}(\Omega_n)\to1$. On $\Omega_n$, every unit $i$ has $T_i\ge c_\alpha N_i\ge c_\alpha c_ln\rho_n/4>0$.
    \item For distinct units $i$, $j$, $k$ and $m$,
\begin{subequations}\label{eq:edge_moments}
\begin{align}
    \mathbb{E}[E_{ij}]&\le c_u\rho_n,\label{eq:edge_moments_a}\\
    \mathbb{E}[E_{ij}E_{ik}]&\le c_u^2\rho_n^2,\label{eq:edge_moments_b}\\
    \mathbb{E}[E_{ij}E_{ik}E_{jk}]&\le c_u^3\rho_n^3,\label{eq:edge_moments_c}\\
    \mathbb{E}[E_{ij}E_{ik}E_{mj}E_{mk}]&\le c_u^4\rho_n^4.\label{eq:edge_moments_d}
\end{align}
\end{subequations}
    \item If random variables $X_n$, events $\Omega_n'$ and positive numbers $a_n$ satisfy $\mathbb{E}[\mathbf{1}_{\Omega_n'}|X_n|]\le a_n$, then, for every $K>0$,
\begin{align}\label{eq:markov}
    \mathbb{P}(|X_n|>Ka_n)\le\mathbb{P}\bigl((\Omega_n')^c\bigr)+\frac{1}{K}.
\end{align}
    In particular, $X_n=O_p(a_n)$ whenever $\mathbb{E}[\mathbf{1}_{\Omega_n}X_n^2]\le a_n^2$.
    \item The quantities $c_i$, $\zeta(U_i)$ and $D_i$ in \eqref{eq:fprime_decomposition} satisfy the bounds $|c_i|\le2B$, $|\zeta(U_i)|\le B$ and $|D_i|\le2B$. The variables $\zeta(U_1),\ldots,\zeta(U_n)$ are independent and identically distributed with mean $\tau_{\mathrm{AIE}}$. Conditional on $\bE$, $\alpha$, $U$ and the treatments, the variables $D_1,\ldots,D_n$ are independent with mean zero.
\end{enumerate}
Statements~(ii) and~(iii) use only \cref{assump:random_graph_graphon,assump:graphon} for $\bE$ and, for the bound on $T_i$ in statement~(ii), the bound $\alpha_{ij}\ge c_\alpha$ in \cref{assump:weighted_independence}. The inequality \eqref{eq:markov} in statement~(iv) holds for arbitrary random variables $X_n$, events $\Omega_n'$ and positive numbers $a_n$.
\end{lemma}

\begin{proof}[Proof of \cref{lem:pc_preliminaries}]
For statement~(i), the equations in Step~3 of Algorithm~\ref{alg:pc_balancing_estimator} state that the vector $(\hat\gamma_i)_{i=1}^n$ is orthogonal to $\hat\psi_1,\ldots,\hat\psi_r$. By \eqref{eq:pc_weight}, this vector differs from the vector with entries $(M_i-\pi N_i)/\{\pi(1-\pi)\}$ by a linear combination of $\hat\psi_1,\ldots,\hat\psi_r$, so it is the orthogonal projection of the latter vector onto the orthogonal complement of the span of $\hat\psi_1,\ldots,\hat\psi_r$. An orthogonal projection does not increase the Euclidean norm, which gives \eqref{eq:pc_weight_norm}. This argument uses only Steps~3 and~4 of Algorithm~\ref{alg:pc_balancing_estimator}, so it applies when the algorithm is run with another graph in place of $\bE$.

For statement~(ii), the two conditions on $\log\rho_n/{\log n}$ in \cref{assump:graphon} give $\rho_n\to0$ and $\sqrt n\,\rho_n\to\infty$, and hence $n\rho_n\to\infty$. The event $\Omega_n$ is determined by $\bE$, and $\mathbb{P}(\Omega_n)\to1$ by \cref{lem:weighted_degree_lower}. The bound $T_i\ge c_\alpha N_i$ holds because $\alpha_{ij}\ge c_\alpha$ by \cref{assump:weighted_independence}.

For statement~(iii), conditional on $U$, the edges are independent and $E_{ij}$ has mean $G_n(U_i,U_j)\le\rho_nG(U_i,U_j)$. Together with the bounds $\mathbb{E}[G(U_1,U_2)]\le c_u$ and $\mathbb{E}[G(U_1,U_2)^2]\le c_u^2$ in \cref{assump:graphon} and the Cauchy--Schwarz inequality, this gives \eqref{eq:edge_moments}. For \eqref{eq:edge_moments_b} and \eqref{eq:edge_moments_c}, we apply the Cauchy--Schwarz inequality conditionally on $U_i$, and for \eqref{eq:edge_moments_d}, conditionally on $(U_i,U_m)$.

For statement~(iv), the event that $|X_n|>Ka_n$ is contained in the union of $(\Omega_n')^c$ and the event that $\mathbf{1}_{\Omega_n'}|X_n|>Ka_n$, and the latter has probability at most $1/K$ by Markov's inequality. The last assertion follows with $\Omega_n'=\Omega_n$, because $\mathbb{E}[\mathbf{1}_{\Omega_n}|X_n|]\le\{\mathbb{E}[\mathbf{1}_{\Omega_n}X_n^2]\}^{1/2}$ and $\mathbb{P}(\Omega_n)\to1$.

For statement~(v), the three bounds follow from \cref{assump:smoothness}. By part~(i) of \cref{assump:independence}, the variables $\zeta(U_1),\ldots,\zeta(U_n)$ are independent and identically distributed, and their mean is $\tau_{\mathrm{AIE}}$ by the second assertion of \cref{prop:indirect_estimands}. By parts~(i), (iii) and~(iv) of \cref{assump:independence} for $\bigl(\bE,(\alpha_{ij})_{i<j}\bigr)$, conditional on $\bE$, $\alpha$, $U$ and the treatments, the potential outcome functions $f_1,\ldots,f_n$ are independent and the distribution of $f_i$ depends only on $U_i$. Hence, conditional on $\bE$, $\alpha$, $U$ and the treatments, the variables $D_1,\ldots,D_n$ are independent with mean zero.
\end{proof}

Adding and subtracting the first two terms of the Taylor expansion of $Y_i=f_i(W_i,S_i/T_i)$ around the exposure $\pi$, we obtain
\begin{align}\label{eq:pc_expansion}
    \hat{\tau}^{\mathrm{PC}}_{\mathrm{AIE}}(\bE)
    &=\underbrace{\frac{1}{n}\sum_{i=1}^n\hat\gamma_if_i(W_i,\pi)}_{I_1}
      +\underbrace{\frac{1}{n\pi(1-\pi)}\sum_{i=1}^n(M_i-\pi N_i)\biggl(\frac{S_i}{T_i}-\pi\biggr)f_i'(W_i,\pi)}_{I_2}\notag\\
    &\qquad+\underbrace{\frac{1}{n}\sum_{i=1}^n\biggl(\sum_{k=1}^r\hat\beta_k\hat\psi_k(U_i)\biggr)\biggl(\frac{S_i}{T_i}-\pi\biggr)f_i'(W_i,\pi)}_{I_3}\notag\\
    &\qquad+\underbrace{\frac{1}{n}\sum_{i=1}^n\hat\gamma_i\Biggl(Y_i-f_i(W_i,\pi)-f_i'(W_i,\pi)\biggl(\frac{S_i}{T_i}-\pi\biggr)\Biggr)}_{I_4}.
\end{align}
This is the weighted analogue of the expansion (47) of \citet{li2022random}, with $S_i/T_i$ in place of $M_i/N_i$. \Cref{lem:pc_I2,lem:pc_I3,lem:pc_I4} below bound $I_2$, $I_3$ and $I_4$, and \cref{lem:zeroth_order} gives the limiting distribution of $I_1$. The proofs of the three bounds use the event $\Omega_n$ in statement~(ii) of \cref{lem:pc_preliminaries}.

In $I_2$, conditional on the graph and the weights, the product $(M_i-\pi N_i)(S_i/T_i-\pi)$ has mean $\pi(1-\pi)$ whenever $T_i>0$. By \eqref{eq:fprime_decomposition}, $I_2$ is therefore close to the average of $\zeta(U_1),\ldots,\zeta(U_n)$, whose mean is $\tau_{\mathrm{AIE}}$.

\begin{lemma}\label{lem:pc_I2}
Under the setting of \cref{thm:weighted_graphs}, the term $I_2$ defined in \eqref{eq:pc_expansion} satisfies
\begin{align*}
    \frac{1}{n\pi(1-\pi)}\sum_{i=1}^n(M_i-\pi N_i)\biggl(\frac{S_i}{T_i}-\pi\biggr)f_i'(W_i,\pi)
    =\tau_{\mathrm{AIE}}+O_p(B\rho_n).
\end{align*}
\end{lemma}

\begin{proof}[Proof of \cref{lem:pc_I2}]
By \eqref{eq:fprime_decomposition},
\begin{align}\label{eq:prop9_terms}
    I_2&=\underbrace{\frac{1}{n\pi(1-\pi)}\sum_{i=1}^nc_i(W_i-\pi)(M_i-\pi N_i)\biggl(\frac{S_i}{T_i}-\pi\biggr)}_{J_1}
     +\underbrace{\frac{1}{n\pi(1-\pi)}\sum_{i=1}^nD_i(M_i-\pi N_i)\biggl(\frac{S_i}{T_i}-\pi\biggr)}_{J_2}\notag\\
    &\qquad+\underbrace{\frac{1}{n\pi(1-\pi)}\sum_{i=1}^n\zeta(U_i)(M_i-\pi N_i)\biggl(\frac{S_i}{T_i}-\pi\biggr)}_{J_3}.
\end{align}
We show that $J_1$ and $J_2$ are $O_p(B/\sqrt n)$ and that $J_3=\tau_{\mathrm{AIE}}+O_p(B/\sqrt n)+O_p(B\rho_n)$.

The bounds for $J_1$ and $J_2$ use the second moment of $(M_i-\pi N_i)(S_i/T_i-\pi)$. By the Cauchy--Schwarz inequality and \cref{lem:exposure_moments}, the conditional mean of $(M_i-\pi N_i)^2(S_i-\pi T_i)^2$ given $\bE$, $\alpha$, $U$ and $f(\cdot)$ is at most $CN_i^2$. Since $T_i\ge c_\alpha N_i>0$ on $\Omega_n$, it follows that, on $\Omega_n$,
\begin{align}\label{eq:product_moment}
    \mathbb{E}\Biggl[(M_i-\pi N_i)^2\biggl(\frac{S_i}{T_i}-\pi\biggr)^2\Biggm|\bE,\alpha,U,f(\cdot)\Biggr]\le C.
\end{align}

We begin with $J_1$. Since $|c_i(W_i-\pi)|\le2B$, the bound \eqref{eq:product_moment} shows that, on $\Omega_n$, the conditional second moment of each summand $c_i(W_i-\pi)(M_i-\pi N_i)(S_i/T_i-\pi)$ is at most $CB^2$.

For two units $i\ne j$, we expand the four sums $M_i-\pi N_i$, $S_i-\pi T_i$, $M_j-\pi N_j$ and $S_j-\pi T_j$ by \eqref{eq:centered_sums} and take the conditional mean of the product of $(W_i-\pi)(W_j-\pi)$ and these four sums term by term. Conditional on $\bE$, $\alpha$, $U$ and $f(\cdot)$, the treatments are independent, so a product of the variables $W_k-\pi$ has mean zero unless every variable in it appears at least twice. The variable $W_i-\pi$ appears in the two sums for unit $j$ only in the terms $E_{ij}(W_i-\pi)$ and $\alpha_{ij}E_{ij}(W_i-\pi)$, and the same holds with $i$ and $j$ exchanged. The only products that can have nonzero mean are therefore $(W_i-\pi)^3(W_j-\pi)^3$ and $(W_i-\pi)^2(W_j-\pi)^2(W_k-\pi)^2$ with $k\ne i,j$. Since
\begin{align*}
    \mathbb{E}\bigl[(W_i-\pi)^2\bigr]=\pi(1-\pi)
    \qquad\text{and}\qquad
    \mathbb{E}\bigl[(W_i-\pi)^3\bigr]=\pi(1-\pi)(1-2\pi),
\end{align*}
we obtain
\begin{align*}
    &\mathbb{E}\bigl[(W_i-\pi)(W_j-\pi)(M_i-\pi N_i)(S_i-\pi T_i)(M_j-\pi N_j)(S_j-\pi T_j)\mid\bE,\alpha,U,f(\cdot)\bigr]\\
    &\qquad=E_{ij}\Bigl(\alpha_{ij}^2\pi^2(1-\pi)^2(1-2\pi)^2
      +\pi^3(1-\pi)^3\sum_{k\ne i,j}E_{ik}E_{jk}(\alpha_{ik}+\alpha_{ij})(\alpha_{jk}+\alpha_{ij})\Bigr).
\end{align*}
Since $0\le\alpha_{ij}\le1$, the right-hand side is nonnegative and at most $E_{ij}(1+\sum_{k\ne i,j}E_{ik}E_{jk})$. On $\Omega_n$, we also have $T_iT_j\ge(c_\alpha c_ln\rho_n/4)^2$ and $|c_ic_j|\le4B^2$. Adding the bounds for the $n$ summands and for the pairs $i\ne j$ and taking expectations, we obtain from \eqref{eq:edge_moments_a} and \eqref{eq:edge_moments_c}
\begin{align*}
    \mathbb{E}\bigl[\mathbf{1}_{\Omega_n}\{n\pi(1-\pi)J_1\}^2\bigr]
    &\le CB^2n+\frac{CB^2}{n^2\rho_n^2}\sum_{i\ne j}\mathbb{E}\biggl[E_{ij}\Bigl(1+\sum_{k\ne i,j}E_{ik}E_{jk}\Bigr)\biggr]\\
    &\le CB^2\bigl(n+\rho_n^{-1}+n\rho_n\bigr).
\end{align*}
The right-hand side is at most $CB^2n$ for all sufficiently large $n$, because $n\rho_n\to\infty$ and $\rho_n\le1$. By \eqref{eq:markov},
\begin{align}\label{eq:prop9_J1_bound}
    J_1=O_p\biggl(\frac{B}{\sqrt n}\biggr).
\end{align}

For $J_2$, by statement~(v) of \cref{lem:pc_preliminaries}, the variables $D_i$ are independent with mean zero conditional on $\bE$, $\alpha$, $U$ and the treatments. Moreover, $M_i-\pi N_i$ and $S_i/T_i$ are functions of $\bE$, $\alpha$ and the treatments. The products of two different summands therefore have mean zero. Since $|D_i|\le2B$, \eqref{eq:product_moment} gives
\begin{align*}
    \mathbb{E}\bigl[\mathbf{1}_{\Omega_n}\{n\pi(1-\pi)J_2\}^2\bigr]
    =\sum_{i=1}^n\mathbb{E}\Biggl[\mathbf{1}_{\Omega_n}D_i^2(M_i-\pi N_i)^2\biggl(\frac{S_i}{T_i}-\pi\biggr)^2\Biggr]
    \le CB^2n.
\end{align*}
By \eqref{eq:markov},
\begin{align}\label{eq:prop9_J2_bound}
    J_2=O_p\biggl(\frac{B}{\sqrt n}\biggr).
\end{align}

We turn to the term $J_3$ in \eqref{eq:prop9_terms}. On $\Omega_n$, every $T_i$ is positive, and \eqref{eq:centered_sums} gives
\begin{align*}
    (M_i-\pi N_i)\biggl(\frac{S_i}{T_i}-\pi\biggr)
    =\frac{1}{T_i}\sum_{j\ne i}\alpha_{ij}E_{ij}(W_j-\pi)^2
     +\frac{1}{T_i}\sum_{\substack{j,k\ne i\\ j\ne k}}\alpha_{ij}E_{ij}E_{ik}(W_j-\pi)(W_k-\pi).
\end{align*}
We substitute this identity into $J_3$ and exchange the order of summation in the second sum. On $\Omega_n$, this gives
\begin{align}\label{eq:prop9_split}
    J_3&=\underbrace{\frac{1}{n\pi(1-\pi)}\sum_{i=1}^n\frac{\zeta(U_i)}{T_i}\sum_{j\ne i}\alpha_{ij}E_{ij}(W_j-\pi)^2}_{J_4}\notag\\
    &\qquad+\underbrace{\frac{1}{n\pi(1-\pi)}\sum_{j\ne k}(W_j-\pi)(W_k-\pi)\sum_{i\ne j,k}\frac{\alpha_{ij}E_{ij}E_{ik}\zeta(U_i)}{T_i}}_{J_5}.
\end{align}
We treat $J_4$ and $J_5$ separately.

Since $\sum_{j\ne i}\alpha_{ij}E_{ij}=T_i$,
\begin{align}\label{eq:prop9_J4}
    J_4=\frac{1}{n}\sum_{i=1}^n\zeta(U_i)
     +\frac{1}{n\pi(1-\pi)}\sum_{j=1}^n\bigl((W_j-\pi)^2-\pi(1-\pi)\bigr)\sum_{i\ne j}\frac{\alpha_{ij}E_{ij}\zeta(U_i)}{T_i}.
\end{align}
Conditional on $\bE$, $\alpha$ and $U$, the variables $(W_j-\pi)^2-\pi(1-\pi)$ are independent with mean zero, and they are bounded by one in absolute value. On $\Omega_n$, the inner sum over $i\ne j$ in \eqref{eq:prop9_J4} is at most $CBN_j/(n\rho_n)$ in absolute value, because $|\zeta(U_i)|\le B$ and $\sum_{i\ne j}E_{ij}=N_j$. Hence
\begin{align*}
    \mathbb{E}\Biggl[\mathbf{1}_{\Omega_n}\biggl(\sum_{j=1}^n\bigl((W_j-\pi)^2-\pi(1-\pi)\bigr)\sum_{i\ne j}\frac{\alpha_{ij}E_{ij}\zeta(U_i)}{T_i}\biggr)^2\Biggr]
    \le\frac{CB^2}{n^2\rho_n^2}\sum_{j=1}^n\mathbb{E}[N_j^2]
    \le CB^2n
\end{align*}
for all sufficiently large $n$, where the last step uses $\mathbb{E}[N_j^2]\le c_un\rho_n+c_u^2n^2\rho_n^2$, which follows from \eqref{eq:edge_moments_a} and \eqref{eq:edge_moments_b}, and $n\rho_n\to\infty$. By \eqref{eq:markov}, the sum over $j$ in \eqref{eq:prop9_J4} is $O_p(B\sqrt n)$. It enters $J_4$ with the factor $1/\{n\pi(1-\pi)\}$, and so adds $O_p(B/\sqrt n)$ to it.

By statement~(v) of \cref{lem:pc_preliminaries}, the variables $\zeta(U_i)$ are independent and identically distributed with mean $\tau_{\mathrm{AIE}}$, and they are bounded by $B$, so $n^{-1}\sum_{i=1}^n\zeta(U_i)=\tau_{\mathrm{AIE}}+O_p(B/\sqrt n)$ by Chebyshev's inequality. Hence
\begin{align}\label{eq:prop9_J4_bound}
    J_4=\tau_{\mathrm{AIE}}+O_p\biggl(\frac{B}{\sqrt n}\biggr).
\end{align}

We turn to the term $J_5$ in \eqref{eq:prop9_split}. Conditional on $\bE$, $\alpha$ and $U$, the product $(W_j-\pi)(W_k-\pi)(W_{j'}-\pi)(W_{k'}-\pi)$ with $j\ne k$ and $j'\ne k'$ has mean zero unless $\{j',k'\}=\{j,k\}$, in which case its mean is $\pi^2(1-\pi)^2$. By the Cauchy--Schwarz inequality, the conditional second moment of $J_5$ is therefore at most
\begin{align*}
    \frac{2}{n^2}\sum_{j\ne k}\biggl(\sum_{i\ne j,k}\frac{\alpha_{ij}E_{ij}E_{ik}\zeta(U_i)}{T_i}\biggr)^2.
\end{align*}
On $\Omega_n$, the inner sum is at most $CB(n\rho_n)^{-1}\sum_{i\ne j,k}E_{ij}E_{ik}$ in absolute value. Expanding the square of $\sum_{i\ne j,k}E_{ij}E_{ik}$ and applying \eqref{eq:edge_moments_b} to the terms with $i=m$ and \eqref{eq:edge_moments_d} to the others, we find that
\begin{align*}
    \mathbb{E}\bigl[\mathbf{1}_{\Omega_n}J_5^2\bigr]
    \le\frac{CB^2}{n^4\rho_n^2}\sum_{j\ne k}\sum_{i,m\ne j,k}\mathbb{E}[E_{ij}E_{ik}E_{mj}E_{mk}]
    \le\frac{CB^2}{n^4\rho_n^2}\bigl(n^3\rho_n^2+n^4\rho_n^4\bigr)
    =CB^2\bigl(n^{-1}+\rho_n^2\bigr).
\end{align*}
The right-hand side is at most $CB^2\rho_n^2$ for all sufficiently large $n$, because $\sqrt n\,\rho_n\to\infty$. By \eqref{eq:markov},
\begin{align}\label{eq:prop9_J5_bound}
    J_5=O_p(B\rho_n).
\end{align}

Combining \eqref{eq:prop9_terms} and \eqref{eq:prop9_split} with \eqref{eq:prop9_J1_bound}, \eqref{eq:prop9_J2_bound}, \eqref{eq:prop9_J4_bound} and \eqref{eq:prop9_J5_bound}, we obtain $I_2=\tau_{\mathrm{AIE}}+O_p(B/\sqrt n)+O_p(B\rho_n)$. Since $\sqrt n\,\rho_n\to\infty$, this proves the lemma.
\end{proof}

The term $I_3$ in \eqref{eq:pc_expansion} contains the coefficients $\hat\beta_k$. They are computed from $\bE$ and the treatments alone, so the bound that \citet{li2022random} prove for them applies here.

\begin{lemma}[Lemma~29 in the Supplementary Material of \citealp{li2022random}]\label{lem:beta_bound}
Suppose that \cref{assump:random_graph_graphon,assump:graphon} hold for $\bE$ and that parts~(ii) and~(iii) of \cref{assump:independence} hold. Then the coefficients in Step~3 of Algorithm~\ref{alg:pc_balancing_estimator}, computed with eigenvectors normalized so that $\sum_{i=1}^n\hat\psi_k(U_i)^2=n$, satisfy $\hat\beta_k=O_p(\sqrt n\,\rho_n)$ for $k=1,\ldots,r$.
\end{lemma}

\begin{lemma}\label{lem:pc_I3}
Under the setting of \cref{thm:weighted_graphs}, the term $I_3$ defined in \eqref{eq:pc_expansion} satisfies
\begin{align*}
    \frac{1}{n}\sum_{i=1}^n\biggl(\sum_{k=1}^r\hat\beta_k\hat\psi_k(U_i)\biggr)\biggl(\frac{S_i}{T_i}-\pi\biggr)f_i'(W_i,\pi)
    =O_p(B\rho_n).
\end{align*}
\end{lemma}

\begin{proof}[Proof of \cref{lem:pc_I3}]
Since $r$ is fixed and $\hat\beta_k=O_p(\sqrt n\,\rho_n)$ by \cref{lem:beta_bound}, it suffices to show that, for every $k$,
\begin{align}\label{eq:prop10_target}
    \sum_{i=1}^n\hat\psi_k(U_i)\biggl(\frac{S_i}{T_i}-\pi\biggr)f_i'(W_i,\pi)=O_p(B\sqrt n).
\end{align}
By \eqref{eq:fprime_decomposition}, the sum on the left-hand side is equal to
\begin{align}\label{eq:prop10_terms}
    \underbrace{\sum_{i=1}^nc_i(W_i-\pi)\hat\psi_k(U_i)\biggl(\frac{S_i}{T_i}-\pi\biggr)}_{J_6}
    +\underbrace{\sum_{i=1}^nD_i\hat\psi_k(U_i)\biggl(\frac{S_i}{T_i}-\pi\biggr)}_{J_7}
    +\underbrace{\sum_{i=1}^n\zeta(U_i)\hat\psi_k(U_i)\biggl(\frac{S_i}{T_i}-\pi\biggr)}_{J_8}.
\end{align}
The eigenvector $\hat\psi_k$ is a function of $\bE$. On $\Omega_n$, the normalization $\sum_{i=1}^n\hat\psi_k(U_i)^2=n$ and the bound $\min_iN_i\ge c_ln\rho_n/4$ give
\begin{align}\label{eq:psi_sums}
    \sum_{i=1}^n\frac{\hat\psi_k(U_i)^2}{N_i}\le\frac{C}{\rho_n}
    \qquad\text{and}\qquad
    \sum_{i=1}^n\frac{\hat\psi_k(U_i)^2}{N_i^2}\le\frac{C}{n\rho_n^2}.
\end{align}

We begin with $J_6$ and condition on $\bE$, $\alpha$, $U$ and $f(\cdot)$. The treatment $W_i$ is independent of $S_i$, so by \cref{lem:exposure_moments} the conditional second moment of $(W_i-\pi)(S_i-\pi T_i)$ is at most $T_i$. For $i\ne j$, we expand $S_i-\pi T_i$ and $S_j-\pi T_j$ by \eqref{eq:centered_sums}. The only product with nonzero mean is $(W_i-\pi)^2(W_j-\pi)^2$, so
\begin{align*}
    \mathbb{E}\bigl[(W_i-\pi)(S_i-\pi T_i)(W_j-\pi)(S_j-\pi T_j)\mid\bE,\alpha,U,f(\cdot)\bigr]
    =\alpha_{ij}^2E_{ij}\pi^2(1-\pi)^2
    \le E_{ij}.
\end{align*}
Since $|c_i|\le2B$, on $\Omega_n$ the conditional second moment of $J_6$ is at most
\begin{align}\label{eq:prop10_J6}
    4B^2\sum_{i=1}^n\frac{\hat\psi_k(U_i)^2}{T_i}
    +4B^2\sum_{i\ne j}\frac{E_{ij}|\hat\psi_k(U_i)\hat\psi_k(U_j)|}{T_iT_j}
    \le4B^2\sum_{i=1}^n\hat\psi_k(U_i)^2\biggl(\frac{1}{T_i}+\frac{N_i}{T_i^2}\biggr),
\end{align}
where the inequality uses $\sum_{j\ne i}E_{ij}=N_i$ and
\begin{align*}
    \frac{2|\hat\psi_k(U_i)\hat\psi_k(U_j)|}{T_iT_j}
    \le\frac{\hat\psi_k(U_i)^2}{T_i^2}+\frac{\hat\psi_k(U_j)^2}{T_j^2}.
\end{align*}
By $T_i\ge c_\alpha N_i$ and \eqref{eq:psi_sums}, the right-hand side of \eqref{eq:prop10_J6} is at most $CB^2/\rho_n$ on $\Omega_n$, so $\mathbb{E}[\mathbf{1}_{\Omega_n}J_6^2]\le CB^2/\rho_n$. Since $1/\rho_n\le n$ for all sufficiently large $n$, \eqref{eq:markov} shows that
\begin{align}\label{eq:prop10_J6_bound}
    J_6=O_p(B\sqrt n).
\end{align}

For $J_7$, the products of two different summands have mean zero, because the variables $D_i$ are independent with mean zero conditional on $\bE$, $\alpha$, $U$ and the treatments, by statement~(v) of \cref{lem:pc_preliminaries}. Since $|D_i|\le2B$, \cref{lem:exposure_moments} and \eqref{eq:psi_sums} give
\begin{align*}
    \mathbb{E}\bigl[\mathbf{1}_{\Omega_n}J_7^2\bigr]
    \le4B^2\,\mathbb{E}\biggl[\mathbf{1}_{\Omega_n}\sum_{i=1}^n\frac{\hat\psi_k(U_i)^2}{T_i}\biggr]
    \le\frac{CB^2}{\rho_n}.
\end{align*}
By \eqref{eq:markov} and $1/\rho_n\le n$, as for $J_6$,
\begin{align}\label{eq:prop10_J7_bound}
    J_7=O_p(B\sqrt n).
\end{align}

We turn to the term $J_8$ in \eqref{eq:prop10_terms}. By \eqref{eq:centered_sums}, on $\Omega_n$,
\begin{align*}
    J_8=\sum_{j=1}^n(W_j-\pi)\sum_{i\ne j}\frac{\alpha_{ij}E_{ij}\zeta(U_i)\hat\psi_k(U_i)}{T_i}.
\end{align*}
Conditional on $\bE$, $\alpha$ and $U$, the variables $W_j-\pi$ are independent with mean zero and variance $\pi(1-\pi)$. The conditional second moment of $J_8$ is therefore $\pi(1-\pi)$ times the squared Euclidean norm of the product of $\bE^{\mathrm{weighted}}$ and the vector with entries $\zeta(U_i)\hat\psi_k(U_i)/T_i$, and hence at most
\begin{align}\label{eq:prop10_J8}
    \|\bE^{\mathrm{weighted}}\|_{\op}^2\sum_{i=1}^n\frac{\zeta(U_i)^2\hat\psi_k(U_i)^2}{T_i^2}.
\end{align}
The entries of $\bE^{\mathrm{weighted}}$ are nonnegative and at most those of $\bE$, and the operator norm of a matrix with nonnegative entries does not decrease when its entries increase, so $\|\bE^{\mathrm{weighted}}\|_{\op}\le\|\bE\|_{\op}$. By $|\zeta(U_i)|\le B$, $T_i\ge c_\alpha N_i$ and \eqref{eq:psi_sums}, the sum over $i$ in \eqref{eq:prop10_J8} is at most $CB^2/(n\rho_n^2)$ on $\Omega_n$. For $L>0$, on the intersection of $\Omega_n$ and the event that $\|\bE\|_{\op}\le Ln\rho_n$, the conditional second moment of $J_8$ is therefore at most $CL^2B^2n$.

It remains to show that $\|\bE\|_{\op}=O_p(n\rho_n)$. Lemma~25 in the Supplementary Material of \citet{li2022random} bounds the operator norm of the difference between $\bE$ and the matrix $(\rho_nG(U_i,U_j))_{i,j=1}^n$ by $O_p((\log n)^2\sqrt{n\rho_n})$. Since $G\le1$ by \cref{assump:random_graph_graphon}, every entry of the latter matrix is at most $\rho_n$, so its Frobenius norm, which bounds its operator norm, is at most $n\rho_n$. Since $\sqrt n\,\rho_n\to\infty$, we have $(\log n)^4\le\sqrt n\le n\rho_n$, and hence $(\log n)^2\sqrt{n\rho_n}\le n\rho_n$, for all sufficiently large $n$. The triangle inequality now gives $\|\bE\|_{\op}=O_p(n\rho_n)$.

We apply \eqref{eq:markov} with $\Omega_n'$ equal to the intersection of $\Omega_n$ and the event that $\|\bE\|_{\op}\le Ln\rho_n$. Letting first $L$ and then $K$ be large, we conclude that
\begin{align}\label{eq:prop10_J8_bound}
    J_8=O_p(B\sqrt n).
\end{align}
Combining \eqref{eq:prop10_terms}, \eqref{eq:prop10_J6_bound}, \eqref{eq:prop10_J7_bound} and \eqref{eq:prop10_J8_bound}, we obtain \eqref{eq:prop10_target}, which proves the lemma.
\end{proof}

The term $I_4$ in \eqref{eq:pc_expansion} contains the remainders of the Taylor expansions, which are quadratic in $S_i/T_i-\pi$.

\begin{lemma}\label{lem:pc_I4}
Under the setting of \cref{thm:weighted_graphs}, with $\hat\gamma_i$ defined in \eqref{eq:pc_weight}, the term $I_4$ defined in \eqref{eq:pc_expansion} satisfies
\begin{align*}
    \frac{1}{n}\sum_{i=1}^n\hat\gamma_i\Biggl(Y_i-f_i(W_i,\pi)-f_i'(W_i,\pi)\biggl(\frac{S_i}{T_i}-\pi\biggr)\Biggr)
    =O_p\biggl(\frac{B}{\sqrt{n\rho_n}}\biggr).
\end{align*}
\end{lemma}

\begin{proof}[Proof of \cref{lem:pc_I4}]
On $\Omega_n$, every $T_i$ is positive, so $Y_i=f_i(W_i,S_i/T_i)$ with $S_i/T_i\in[0,1]$, and Taylor's theorem and \cref{assump:smoothness} give
\begin{align*}
    \Biggl|Y_i-f_i(W_i,\pi)-f_i'(W_i,\pi)\biggl(\frac{S_i}{T_i}-\pi\biggr)\Biggr|\le\frac{B}{2}\biggl(\frac{S_i}{T_i}-\pi\biggr)^2.
\end{align*}
By the Cauchy--Schwarz inequality applied to the sum over $i$, on $\Omega_n$,
\begin{align}\label{eq:prop11_cs}
    |I_4|\le\frac{B}{2n}\biggl(\sum_{i=1}^n\hat\gamma_i^2\biggr)^{1/2}\Biggl(\sum_{i=1}^n\biggl(\frac{S_i}{T_i}-\pi\biggr)^4\Biggr)^{1/2}.
\end{align}

We bound the two sums in \eqref{eq:prop11_cs} in turn. By \cref{lem:exposure_moments} and \eqref{eq:edge_moments_a}, the expectation of $\sum_{i=1}^n(M_i-\pi N_i)^2$ is $\pi(1-\pi)\sum_{i=1}^n\mathbb{E}[N_i]\le c_un^2\rho_n$, so $\mathbb{E}[\sum_{i=1}^n\hat\gamma_i^2]\le Cn^2\rho_n$ by \eqref{eq:pc_weight_norm}.

For the sum of the fourth powers, \cref{lem:exposure_moments} and $T_i\ge c_\alpha N_i$ show that, on $\Omega_n$,
\begin{align*}
    \mathbb{E}\Biggl[\biggl(\frac{S_i}{T_i}-\pi\biggr)^4\Biggm|\bE,\alpha\Biggr]
    \le\frac{CN_i^2}{T_i^4}
    \le\frac{C}{N_i^2}
    \le\frac{C}{n^2\rho_n^2}.
\end{align*}
Hence $\mathbb{E}[\mathbf{1}_{\Omega_n}\sum_{i=1}^n(S_i/T_i-\pi)^4]\le C/(n\rho_n^2)$.

By the Cauchy--Schwarz inequality for expectations, the expectation of $\mathbf{1}_{\Omega_n}$ times the right-hand side of \eqref{eq:prop11_cs} is at most
\begin{align*}
    \frac{B}{2n}\bigl(Cn^2\rho_n\bigr)^{1/2}\biggl(\frac{C}{n\rho_n^2}\biggr)^{1/2}
    =\frac{CB}{\sqrt{n\rho_n}},
\end{align*}
and the lemma follows from \eqref{eq:markov}.
\end{proof}

The term $I_1$ in \eqref{eq:pc_expansion} is the estimator of Algorithm~\ref{alg:pc_balancing_estimator} computed from the outcomes $f_i(W_i,\pi)$ in place of $Y_i$. These outcomes do not depend on the exposure, so they follow the model of \cref{assump:anonymous} whatever the interference graph is, and \cref{thm:limit_theorem} gives the limiting distribution of the estimator computed from any graph that satisfies its conditions. We state this step for a general graph, because Appendices~\ref{appendix:supergraph} and~\ref{appendix:subgraph} use it for an observed graph that differs from the interference graph.

\begin{lemma}\label{lem:zeroth_order}
Let $\tilde{\bE}$ be a random graph on the $n$ units that satisfies \cref{assump:random_graph_graphon,assump:graphon}, and let $\tilde\rho_n$ be its sparsity level and $r$ the rank of its graphon. Suppose that the potential outcome functions $f_i$ satisfy \cref{assump:smoothness} and that \cref{assump:independence} holds for $\tilde{\bE}$, or for a tuple of graphs and edge weights that contains $\tilde{\bE}$. Let $\tilde\gamma_i$ be the weight of unit $i$ when Algorithm~\ref{alg:pc_balancing_estimator} is run with $\tilde{\bE}$ in place of $\bE$, that is, the factor that multiplies $Y_i$ in \eqref{def:pc_balancing_estimator}. Let $\tilde\sigma_{\mathrm{AIE}}^2$ be the variance in \cref{thm:limit_theorem} for the graph $\tilde{\bE}$, that is, the expression $\sigma_{\mathrm{AIE}}^2$ there with $a_i$ and $b_i$ defined in \eqref{def:variance_parameters} and with the graphon of $\tilde{\bE}$, the function $g_1$ of this graphon in \eqref{eqn:g1_def} and its eigenfunctions in place of $G$, $g_1$ and $\psi_1,\ldots,\psi_r$. If $\tilde\sigma_{\mathrm{AIE}}^2>0$, then
\begin{align*}
    \frac{1}{\sqrt{\tilde\rho_n}\,\tilde\sigma_{\mathrm{AIE}}}\cdot\frac{1}{n}\sum_{i=1}^n\tilde\gamma_if_i(W_i,\pi)\Rightarrow\mathcal{N}(0,1).
\end{align*}
\end{lemma}

\begin{proof}[Proof of \cref{lem:zeroth_order}]
The weights $\tilde\gamma_i$ depend only on $\tilde{\bE}$ and the treatments. The average in the statement of the lemma is therefore the estimator of Algorithm~\ref{alg:pc_balancing_estimator} computed from $\tilde{\bE}$, the treatments, and the outcomes $f_i(W_i,\pi)$ in place of $Y_i$. These outcomes satisfy \cref{assump:anonymous} for the interference graph $\tilde{\bE}$ with the potential outcome functions $(w,x)\mapsto f_i(w,\pi)$, which do not depend on the exposure $x$. We apply \cref{thm:limit_theorem} to this model and verify its remaining conditions.

\Cref{assump:random_graph_graphon,assump:graphon} hold for $\tilde{\bE}$ by assumption. \Cref{assump:smoothness} holds with the same constant $B$, because $|f_i(w,\pi)|\le B$ and the derivatives of $(w,x)\mapsto f_i(w,\pi)$ with respect to $x$ are zero. \Cref{assump:independence} holds for $\tilde{\bE}$. The function $(w,x)\mapsto f_i(w,\pi)$ is determined by $f_i$, so part~(i) holds for the new pairs because it holds for the pairs $(U_i,f_i)$. Part~(ii) concerns only the treatments. Parts~(iii) and~(iv) hold for the functions $f_i$ and for $\tilde{\bE}$ or a tuple that contains it, and independence and conditional independence are preserved when the other components of the tuple are dropped and each $f_i$ is replaced by a function of it.

The quantities $a_i$ and $b_i$ in \eqref{def:variance_parameters} involve $f_i$ only through $f_i(1,\pi)$ and $f_i(0,\pi)$, so they are the same for the functions $(w,x)\mapsto f_i(w,\pi)$ as for the functions $f_i$. The variance in \cref{thm:limit_theorem} for this model is therefore $\tilde\sigma_{\mathrm{AIE}}^2$, which is positive by assumption. Finally, in this model the outcome of a unit does not depend on the treatments of the other units, so the average indirect effect \eqref{def:taubar,ind} is zero for every $n$, and its limit \eqref{def:taubar,indlimit} is zero. The first limit in \cref{thm:limit_theorem} is therefore the assertion of the lemma.
\end{proof}

It remains to combine \cref{lem:zeroth_order} with \cref{lem:pc_I2,lem:pc_I3,lem:pc_I4}.

\begin{proof}[Proof of \cref{thm:weighted_graphs}]
In the notation of this appendix, the estimator in \cref{thm:weighted_graphs} is $\hat{\tau}^{\mathrm{PC}}_{\mathrm{AIE}}(\bE)$. By \eqref{eq:pc_expansion} and \cref{lem:pc_I2,lem:pc_I3,lem:pc_I4},
\begin{align}\label{eq:thm2_expansion}
    \hat{\tau}^{\mathrm{PC}}_{\mathrm{AIE}}(\bE)-\tau_{\mathrm{AIE}}
    =I_1+O_p(B\rho_n)+O_p\biggl(\frac{B}{\sqrt{n\rho_n}}\biggr).
\end{align}
The last two terms are $o_p(\sqrt{\rho_n})$, because $\rho_n\to0$ and $\sqrt n\,\rho_n\to\infty$.

For the term $I_1$, we apply \cref{lem:zeroth_order} with $\tilde{\bE}=\bE$. By the conditions of \cref{thm:weighted_graphs}, \cref{assump:random_graph_graphon,assump:graphon} hold for $\bE$, \cref{assump:smoothness} holds, and \cref{assump:independence} holds for the tuple $\bigl(\bE,(\alpha_{ij})_{i<j}\bigr)$, which contains $\bE$. The weights in the lemma are then the weights $\hat\gamma_i$ in \eqref{eq:pc_weight}, the sparsity level is $\rho_n$, and the variance is $\sigma_{\mathrm{AIE}}^2$ in \cref{thm:weighted_graphs}, which is positive by assumption. Hence
\begin{align*}
    \frac{I_1}{\sqrt{\rho_n}\,\sigma_{\mathrm{AIE}}}\Rightarrow\mathcal{N}(0,1).
\end{align*}
Together with \eqref{eq:thm2_expansion}, Slutsky's theorem gives the first limit in \cref{thm:weighted_graphs}.

For the second limit, we compare $\bar{\tau}_{\mathrm{AIE}}$ with $\tau_{\mathrm{AIE}}$. Since \cref{assump:graphon} holds for $\bE$, we have $g_1\ge c_l$ and $n\rho_n/{\log n}\to\infty$, so \cref{lem:aie_centering} gives $\bar{\tau}_{\mathrm{AIE}}-\tau_{\mathrm{AIE}}=O_p(B/\sqrt{n\rho_n})$. This is $o_p(\sqrt{\rho_n})$ because $\sqrt n\,\rho_n\to\infty$. The second limit follows from the first by Slutsky's theorem.
\end{proof}

\subsection{Direct-Effect Estimation under Weighted Interference}
\label{appendix:direct_effect_weighted_graph}

The Horvitz--Thompson and H\'ajek estimators of the average direct effect \citep{li2022random} are
\begin{align}
    \hat{\tau}^{\mathrm{HT}}_{\mathrm{ADE}}
    &=\frac{1}{n}\sum_{i=1}^n\frac{W_iY_i}{\pi}-\frac{1}{n}\sum_{i=1}^n\frac{(1-W_i)Y_i}{1-\pi},\label{def:ADE,HT}\\
    \hat{\tau}^{\mathrm{HAJ}}_{\mathrm{ADE}}
    &=\frac{\sum_{i=1}^nW_iY_i}{\sum_{i=1}^nW_i}-\frac{\sum_{i=1}^n(1-W_i)Y_i}{\sum_{i=1}^n(1-W_i)},\label{def:ADE,HAJ}
\end{align}
where the H\'ajek estimator is set to zero if all units receive the same treatment. Neither estimator uses the interference graph, so the weights enter only through the outcomes $Y_i=f_i(W_i,S_i/T_i)$. For a binary graph, Theorem~4 of \citet{li2022random} shows that both estimators are asymptotically normal. The following theorem is the weighted version of their result.

\begin{theorem}\label{thm:infer_dir}
Assume that \cref{assump:random_graph_graphon,assump:graphon} hold for $\bE$, that \cref{assump:anonymous,assump:smoothness,assump:weighted_independence} hold for the weighted interference graph $\bE^{\mathrm{weighted}}$, and that \cref{assump:independence} holds for $\bigl(\bE,(\alpha_{ij})_{i<j}\bigr)$. Let $e(u,v)$ denote the mean of the distribution $P(u,v)$ in \cref{assump:weighted_independence}, and let $c_j=f_j'(1,\pi)-f_j'(0,\pi)$ as in \eqref{eq:fprime_difference}. Define
\begin{align*}
    h(u)&=\int_0^1e(u,t)G(u,t)\,\diff t,\\
    R_i&=\frac{f_i(1,\pi)}{\pi}+\frac{f_i(0,\pi)}{1-\pi},\\
    Q_i&=\mathbb{E}\biggl[\frac{e(U_i,U_j)G(U_i,U_j)c_j}{h(U_j)}\biggm|U_i\biggr],
\end{align*}
where $j$ is any unit other than $i$. Then the estimators \eqref{def:ADE,HT} and \eqref{def:ADE,HAJ} and the estimand $\bar{\tau}_{\mathrm{ADE}}$ of \eqref{def:taubar,dir} satisfy
\begin{align*}
    \sqrt n\bigl(\hat{\tau}^{\mathrm{HT}}_{\mathrm{ADE}}-\bar{\tau}_{\mathrm{ADE}}\bigr)
    &\Rightarrow\mathcal{N}\bigl(0,\pi(1-\pi)\,\mathbb{E}[(R_i+Q_i)^2]\bigr),\\
    \sqrt n\bigl(\hat{\tau}^{\mathrm{HAJ}}_{\mathrm{ADE}}-\bar{\tau}_{\mathrm{ADE}}\bigr)
    &\Rightarrow\mathcal{N}\Bigl(0,\pi(1-\pi)\bigl(\operatorname{Var}(R_i+Q_i)+(\mathbb{E}[Q_i])^2\bigr)\Bigr).
\end{align*}
Moreover, with $\tau_{\mathrm{ADE}}$ defined in \eqref{def:taubar,dirlimit} and $\sigma_0^2=\operatorname{Var}(a_i)$ for $a_i$ in \eqref{def:variance_parameters},
\begin{align*}
    \sqrt n\bigl(\hat{\tau}^{\mathrm{HT}}_{\mathrm{ADE}}-\tau_{\mathrm{ADE}}\bigr)
    &\Rightarrow\mathcal{N}\bigl(0,\sigma_0^2+\pi(1-\pi)\,\mathbb{E}[(R_i+Q_i)^2]\bigr),\\
    \sqrt n\bigl(\hat{\tau}^{\mathrm{HAJ}}_{\mathrm{ADE}}-\tau_{\mathrm{ADE}}\bigr)
    &\Rightarrow\mathcal{N}\Bigl(0,\sigma_0^2+\pi(1-\pi)\bigl(\operatorname{Var}(R_i+Q_i)+(\mathbb{E}[Q_i])^2\bigr)\Bigr).
\end{align*}
If one of these variances is zero, $\mathcal{N}(0,0)$ denotes the point mass at zero.
\end{theorem}

The weights enter the four limits only through their mean $e$, which appears in $Q_i$. If $e$ is constant, then $h=e\,g_1$ for the function $g_1$ in \eqref{eqn:g1_def}, because $G\le1$. In this case
\begin{align*}
    Q_i=\mathbb{E}\biggl[\frac{G(U_i,U_j)c_j}{g_1(U_j)}\biggm|U_i\biggr],
\end{align*}
and the four limits are those of Theorem~4 of \citet{li2022random} for the binary graph $\bE$.

The proof follows the outline of the proof of Theorem~4 of \citet{li2022random}, which is in Section~B.6 of their Supplementary Material. We first expand both estimators around the exposure $\pi$ (\cref{lem:ade_expansion}). The expansion leaves a sum over the units $i$ of $W_i-\pi$ times a coefficient that depends on the graph and the weights. We then show that this coefficient can be replaced by $R_i+Q_i$ for the Horvitz--Thompson estimator and by $R_i-\mathbb{E}[R_i]+Q_i$ for the H\'ajek estimator, so that the terms of the sum are independent and identically distributed.

Several terms of the expansion are averages of $(W_i-\pi)\varphi_i(S_i/T_i)$ for functions $\varphi_i$ that are small near $\pi$. The following lemma bounds such averages. It is the weighted version of Proposition~3 of \citet{li2022random}.

\begin{lemma}\label{lem:ade_auxiliary}
Suppose that parts~(ii) and~(iii) of \cref{assump:independence} hold for $\bigl(\bE,(\alpha_{ij})_{i<j}\bigr)$ and that $\alpha_{ij}\ge c_\alpha$ as in \cref{assump:weighted_independence}. For each unit $i$, let $\varphi_i\colon[0,1]\to\mathbb{R}$ be a measurable function that is determined by $f(\cdot)$. Let $C_0$ be a constant, and let $B$ be the constant in \eqref{eq:smoothness}. If $\min_iN_i>0$ and
\begin{align*}
    \mathbb{E}\Biggl[\varphi_i\biggl(\frac{S_i}{T_i}\biggr)^2\Biggm|\bE,\alpha,f(\cdot)\Biggr]\le\frac{C_0B^2}{T_i^2}
\end{align*}
for every $i$, then
\begin{align*}
    \mathbb{E}\Biggl[\biggl(\frac{1}{n}\sum_{i=1}^n(W_i-\pi)\varphi_i\biggl(\frac{S_i}{T_i}\biggr)\biggr)^2\Biggm|\bE,\alpha,f(\cdot)\Biggr]
    \le\frac{2C_0B^2}{c_\alpha n\min_iT_i}.
\end{align*}
\end{lemma}

\begin{proof}[Proof of \cref{lem:ade_auxiliary}]
Since $\min_iN_i>0$ and $\alpha_{ij}\ge c_\alpha$, every unit has $T_i\ge c_\alpha N_i\ge c_\alpha$. We expand the square and take conditional means given $\bE$, $\alpha$ and $f(\cdot)$. By parts~(ii) and~(iii) of \cref{assump:independence}, the treatments are independent under this conditioning, and $S_i/T_i$ depends on them only through the $W_j$ with $E_{ij}=1$.

In the square of the $i$-th term, $W_i$ is independent of $S_i$, and $(W_i-\pi)^2$ has mean $\pi(1-\pi)\le1/4$. Since $T_i^2\ge c_\alpha\min_jT_j$, the squares contribute at most
\begin{align}\label{eq:ade_aux_squares}
    \frac{1}{4n^2}\sum_{i=1}^n\frac{C_0B^2}{T_i^2}
    \le\frac{C_0B^2}{4c_\alpha n\min_iT_i}.
\end{align}

Consider now the product of the $i$-th and the $j$-th terms for $i\ne j$. If $E_{ij}=0$, the treatment $W_i$ enters neither $S_i$ nor $S_j$. Then $W_i-\pi$ is independent of the other factors of the product, and the product has conditional mean zero. If $E_{ij}=1$, the bound $|W_i-\pi|\le1$ and the Cauchy--Schwarz inequality give
\begin{align*}
    \Biggl|\,\mathbb{E}\Biggl[(W_i-\pi)(W_j-\pi)\varphi_i\biggl(\frac{S_i}{T_i}\biggr)\varphi_j\biggl(\frac{S_j}{T_j}\biggr)\Biggm|\bE,\alpha,f(\cdot)\Biggr]\,\Biggr|
    \le\frac{C_0B^2}{T_iT_j}.
\end{align*}
Since $\sum_{j\ne i}E_{ij}=N_i\le T_i/c_\alpha$, the products contribute at most
\begin{align}\label{eq:ade_aux_products}
    \frac{C_0B^2}{n^2}\sum_{i\ne j}\frac{E_{ij}}{T_iT_j}
    \le\frac{C_0B^2}{n^2\min_jT_j}\sum_{i=1}^n\frac{N_i}{T_i}
    \le\frac{C_0B^2}{c_\alpha n\min_iT_i}.
\end{align}
Adding \eqref{eq:ade_aux_squares} and \eqref{eq:ade_aux_products} proves the lemma.
\end{proof}

The next lemma is the weighted version of Lemma~2 of \citet{li2022random}. Its error term depends on the graph, so the lemma also says in what sense the error is of this order.

\begin{lemma}\label{lem:ade_expansion}
Suppose that \cref{assump:anonymous,assump:smoothness,assump:weighted_independence} hold for the weighted interference graph $\bE^{\mathrm{weighted}}$ and that parts~(ii) and~(iii) of \cref{assump:independence} hold for $\bigl(\bE,(\alpha_{ij})_{i<j}\bigr)$. Let $R_i$ and $c_j$ be as in \cref{thm:infer_dir}, let $\bar R=n^{-1}\sum_{j=1}^nR_j$, and let
\begin{align}\label{eq:ade_delta}
    \delta=\frac{B}{\sqrt{n\min_iN_i}}+\frac{B\bigl(\sum_{j=1}^nN_j^2\bigr)^{1/2}}{n(\min_iN_i)^{3/2}}.
\end{align}
Then, whenever $\min_iN_i>0$, the estimators \eqref{def:ADE,HT} and \eqref{def:ADE,HAJ} and the estimand $\bar{\tau}_{\mathrm{ADE}}$ of \eqref{def:taubar,dir} satisfy
\begin{align}
    \hat{\tau}^{\mathrm{HT}}_{\mathrm{ADE}}-\bar{\tau}_{\mathrm{ADE}}
    &=\frac{1}{n}\sum_{i=1}^n\biggl(R_i+\sum_{j\ne i}\frac{\alpha_{ij}E_{ij}c_j}{T_j}\biggr)(W_i-\pi)+O_p(\delta),\label{eq:ade_ht_expansion}\\
    \hat{\tau}^{\mathrm{HAJ}}_{\mathrm{ADE}}-\bar{\tau}_{\mathrm{ADE}}
    &=\frac{1}{n}\sum_{i=1}^n\biggl(R_i-\bar R+\sum_{j\ne i}\frac{\alpha_{ij}E_{ij}c_j}{T_j}\biggr)(W_i-\pi)+O_p(\delta).\label{eq:ade_hajek_expansion}
\end{align}
Here $O_p(\delta)$ denotes a random variable $X$ with the following property: for every $\epsilon>0$ there are $K$ and $n_0$, depending only on $\epsilon$, $\pi$ and $c_\alpha$, such that
\begin{align*}
    \mathbb{P}\bigl(|X|>K\delta\mid\bE,\alpha,f(\cdot)\bigr)\le\epsilon
\end{align*}
for all $n\ge n_0$, whenever $\min_iN_i>0$.
\end{lemma}

\begin{proof}[Proof of \cref{lem:ade_expansion}]
Throughout the proof, we assume that $\min_iN_i>0$ and condition on $\bE$, $\alpha$ and $f(\cdot)$, and $C$ denotes a constant that depends only on $\pi$ and $c_\alpha$ and may change from line to line. Since $\alpha_{ij}\ge c_\alpha$ by \cref{assump:weighted_independence}, every unit has $T_i\ge c_\alpha N_i\ge c_\alpha$. By parts~(ii) and~(iii) of \cref{assump:independence}, the treatments are independent under this conditioning.

We begin with the Horvitz--Thompson estimator. Since
\begin{align*}
    \frac{W_i}{\pi}=1+\frac{W_i-\pi}{\pi}
    \qquad\text{and}\qquad
    \frac{1-W_i}{1-\pi}=1-\frac{W_i-\pi}{1-\pi},
\end{align*}
substituting $Y_i=f_i(W_i,S_i/T_i)$ into \eqref{def:ADE,HT} gives
\begin{align}\label{eq:ade_ht_form}
    \hat{\tau}^{\mathrm{HT}}_{\mathrm{ADE}}
    =\underbrace{\frac{1}{n}\sum_{i=1}^n\Biggl(f_i\biggl(1,\frac{S_i}{T_i}\biggr)-f_i\biggl(0,\frac{S_i}{T_i}\biggr)\Biggr)}_{J_1}
    +\underbrace{\frac{1}{n}\sum_{i=1}^n(W_i-\pi)\biggl(\frac{f_i(1,S_i/T_i)}{\pi}+\frac{f_i(0,S_i/T_i)}{1-\pi}\biggr)}_{J_2}.
\end{align}
By \eqref{eq:ade_conditional_form}, the estimand $\bar{\tau}_{\mathrm{ADE}}$ is the conditional mean of $J_1$. Hence
\begin{align*}
    \hat{\tau}^{\mathrm{HT}}_{\mathrm{ADE}}-\bar{\tau}_{\mathrm{ADE}}
    =J_1-\mathbb{E}\bigl[J_1\mid\bE,\alpha,f(\cdot)\bigr]+J_2.
\end{align*}

We expand $J_1$ and $J_2$ to second order around the exposure $\pi$, with a remainder of third order. For $w\in\{0,1\}$ and $x\in[0,1]$, let
\begin{align*}
    r_i(w,x)=f_i(w,x)-f_i(w,\pi)-f_i'(w,\pi)(x-\pi)-\tfrac{1}{2}f_i''(w,\pi)(x-\pi)^2,
\end{align*}
so that $|r_i(w,x)|\le B|x-\pi|^3/6$ by Taylor's theorem and \cref{assump:smoothness}. By \cref{lem:exposure_moments}, for $p\in\{2,4,6\}$,
\begin{align}\label{eq:ade_ratio_moments}
    \mathbb{E}\Biggl[\biggl(\frac{S_i}{T_i}-\pi\biggr)^p\Biggm|\bE,\alpha,f(\cdot)\Biggr]
    \le\frac{CN_i^{p/2}}{T_i^p}
    \le\frac{C}{c_\alpha^pN_i^{p/2}}
    \le\frac{C}{N_i^{p/2}},
\end{align}
where the second inequality uses $T_i\ge c_\alpha N_i$ and the third absorbs the factor $c_\alpha^{-p}$ into $C$. Together with the bound on $r_i(w,x)$, the case $p=6$ gives
\begin{align}\label{eq:ade_remainder_moment}
    \mathbb{E}\Biggl[r_i\biggl(w,\frac{S_i}{T_i}\biggr)^2\Biggm|\bE,\alpha,f(\cdot)\Biggr]\le\frac{CB^2}{N_i^3}.
\end{align}

We write
\begin{align*}
    v_i&=\biggl(\frac{S_i}{T_i}-\pi\biggr)^2-\mathbb{E}\Biggl[\biggl(\frac{S_i}{T_i}-\pi\biggr)^2\Biggm|\bE,\alpha,f(\cdot)\Biggr],\\
    r_i^c(w)&=r_i\biggl(w,\frac{S_i}{T_i}\biggr)-\mathbb{E}\Biggl[r_i\biggl(w,\frac{S_i}{T_i}\biggr)\Biggm|\bE,\alpha,f(\cdot)\Biggr]
\end{align*}
for the quadratic term and the remainder minus their conditional means. Since $S_i/T_i-\pi$ has conditional mean zero by \cref{lem:exposure_moments},
\begin{align}\label{eq:ade_centered_part}
    J_1-\mathbb{E}\bigl[J_1\mid\bE,\alpha,f(\cdot)\bigr]
    &=\underbrace{\frac{1}{n}\sum_{i=1}^nc_i\biggl(\frac{S_i}{T_i}-\pi\biggr)}_{I_1}
     +\underbrace{\frac{1}{2n}\sum_{i=1}^n\bigl(f_i''(1,\pi)-f_i''(0,\pi)\bigr)v_i}_{I_2}\notag\\
    &\qquad+\underbrace{\frac{1}{n}\sum_{i=1}^n\bigl(r_i^c(1)-r_i^c(0)\bigr)}_{I_3},
\end{align}
and
\begin{align}\label{eq:ade_treatment_part}
    J_2&=\underbrace{\frac{1}{n}\sum_{i=1}^n(W_i-\pi)R_i}_{I_4}
     +\underbrace{\frac{1}{n}\sum_{i=1}^n(W_i-\pi)\biggl(\frac{S_i}{T_i}-\pi\biggr)\biggl(\frac{f_i'(1,\pi)}{\pi}+\frac{f_i'(0,\pi)}{1-\pi}\biggr)}_{I_5}\notag\\
    &\qquad+\underbrace{\frac{1}{2n}\sum_{i=1}^n(W_i-\pi)\biggl(\frac{S_i}{T_i}-\pi\biggr)^2\biggl(\frac{f_i''(1,\pi)}{\pi}+\frac{f_i''(0,\pi)}{1-\pi}\biggr)}_{I_6}\notag\\
    &\qquad+\underbrace{\frac{1}{n}\sum_{i=1}^n(W_i-\pi)\biggl(\frac{r_i(1,S_i/T_i)}{\pi}+\frac{r_i(0,S_i/T_i)}{1-\pi}\biggr)}_{I_7}.
\end{align}

Together, $I_4$ and $I_1$ give the leading sum in \eqref{eq:ade_ht_expansion}. The term $I_4$ is the part of this sum with $R_i$. For $I_1$, \eqref{eq:centered_sums} for unit $j$, the symmetry of $\bE$ and of the weights, and an exchange of the two sums give
\begin{align*}
    I_1=\frac{1}{n}\sum_{j=1}^nc_j\biggl(\frac{S_j}{T_j}-\pi\biggr)
    =\frac{1}{n}\sum_{i=1}^n(W_i-\pi)\sum_{j\ne i}\frac{\alpha_{ij}E_{ij}c_j}{T_j}.
\end{align*}
The remainder in \eqref{eq:ade_ht_expansion} is therefore $I_2+I_3+I_5+I_6+I_7$. We bound the conditional second moments of these five terms in turn.

By \eqref{eq:centered_sums},
\begin{align*}
    I_5=\frac{1}{n}\sum_{i\ne j}(W_i-\pi)(W_j-\pi)\frac{\alpha_{ij}E_{ij}}{T_i}\biggl(\frac{f_i'(1,\pi)}{\pi}+\frac{f_i'(0,\pi)}{1-\pi}\biggr).
\end{align*}
Since the treatments are independent, the product $(W_i-\pi)(W_j-\pi)(W_k-\pi)(W_m-\pi)$ with $i\ne j$ and $k\ne m$ has mean zero unless $\{k,m\}=\{i,j\}$, in which case its mean is $\pi^2(1-\pi)^2$. By \cref{assump:smoothness}, $|f_i'(1,\pi)/\pi+f_i'(0,\pi)/(1-\pi)|\le B/\{\pi(1-\pi)\}$. Together with the fact that a product of two numbers is at most half the sum of their squares, this shows that
\begin{align}\label{eq:ade_I5_bound}
    \mathbb{E}\bigl[I_5^2\mid\bE,\alpha,f(\cdot)\bigr]
    \le\frac{2B^2}{n^2}\sum_{i\ne j}\frac{\alpha_{ij}^2E_{ij}}{T_i^2}
    \le\frac{2B^2}{n^2}\sum_{i=1}^n\frac{1}{T_i}
    \le\frac{2B^2}{c_\alpha n\min_iN_i},
\end{align}
where the second inequality uses $\alpha_{ij}^2\le\alpha_{ij}$ and $\sum_{j\ne i}\alpha_{ij}E_{ij}=T_i$, and the third uses $T_i\ge c_\alpha N_i$.

The terms $I_6$ and $I_7$ in \eqref{eq:ade_treatment_part} are averages of $(W_i-\pi)\varphi_i(S_i/T_i)$, with
\begin{align*}
    \varphi_i(x)=\frac{1}{2}(x-\pi)^2\biggl(\frac{f_i''(1,\pi)}{\pi}+\frac{f_i''(0,\pi)}{1-\pi}\biggr)
    \qquad\text{and}\qquad
    \varphi_i(x)=\frac{r_i(1,x)}{\pi}+\frac{r_i(0,x)}{1-\pi},
\end{align*}
respectively. In both cases, \eqref{eq:ade_ratio_moments}, \eqref{eq:ade_remainder_moment} and $N_i\ge T_i$ show that the conditional second moment of $\varphi_i(S_i/T_i)$ is at most $CB^2/N_i^2\le CB^2/T_i^2$. By \cref{lem:ade_auxiliary} and $\min_iT_i\ge c_\alpha\min_iN_i$,
\begin{align}\label{eq:ade_I67_bound}
    \mathbb{E}\bigl[I_6^2+I_7^2\mid\bE,\alpha,f(\cdot)\bigr]
    \le\frac{CB^2}{n\min_iT_i}
    \le\frac{CB^2}{n\min_iN_i}.
\end{align}

We turn to the term $I_2$ in \eqref{eq:ade_centered_part}. By \eqref{eq:centered_sums} and \eqref{eq:exposure_second_moments},
\begin{align}\label{eq:ade_square_expansion}
    T_i^2v_i
    =\sum_{j\ne i}\alpha_{ij}^2E_{ij}\bigl((W_j-\pi)^2-\pi(1-\pi)\bigr)
     +\sum_{\substack{j,k\ne i\\ j\ne k}}\alpha_{ij}\alpha_{ik}E_{ij}E_{ik}(W_j-\pi)(W_k-\pi).
\end{align}
For two units $i\ne m$, we multiply the expansions \eqref{eq:ade_square_expansion} of $T_i^2v_i$ and $T_m^2v_m$ and take conditional means term by term. The variables $(W_j-\pi)^2-\pi(1-\pi)$ and $W_j-\pi$ have mean zero, and the treatments are independent. The product of a term of the first expansion and a term of the second therefore has mean zero unless both terms contain the same treatments, which requires $j\ne i,m$ in the single sums and $j,k\ne i,m$ in the double sums. Hence
\begin{align*}
    \mathbb{E}\bigl[T_i^2v_i\,T_m^2v_m\mid\bE,\alpha,f(\cdot)\bigr]
    &=\operatorname{Var}\bigl((W_1-\pi)^2\bigr)\sum_{j\ne i,m}\alpha_{ij}^2\alpha_{mj}^2E_{ij}E_{mj}\\
    &\qquad+2\pi^2(1-\pi)^2\sum_{\substack{j,k\ne i,m\\ j\ne k}}\alpha_{ij}\alpha_{ik}\alpha_{mj}\alpha_{mk}E_{ij}E_{ik}E_{mj}E_{mk}.
\end{align*}
The two coefficients are at most one and $0\le\alpha_{ij}\le1$, so the right-hand side is nonnegative and at most the square of $\sum_{j\ne i,m}E_{ij}E_{mj}$.

This sum is the number of common neighbors of $i$ and $m$, which is at most $\min\{N_i,N_m\}$. Dividing by $T_i^2T_m^2$, which is at least $c_\alpha^4N_i^2N_m^2$, we obtain
\begin{align}\label{eq:ade_v_covariance}
    \bigl|\mathbb{E}[v_iv_m\mid\bE,\alpha,f(\cdot)]\bigr|
    \le\frac{1}{c_\alpha^4(\min_kN_k)^3}\sum_{j\ne i,m}E_{ij}E_{mj}
    \le\frac{C}{(\min_kN_k)^3}\sum_{j\ne i,m}E_{ij}E_{mj}.
\end{align}
The bound \eqref{eq:ade_v_covariance} also holds for $i=m$. In this case the sum on its right-hand side is $N_i$. The argument above applies with $m=i$ and shows that the conditional mean of $(T_i^2v_i)^2$ is at most $N_i^2$, and $T_i^4\ge c_\alpha^4N_i^4$, so the conditional mean of $v_i^2$ is at most $1/(c_\alpha^4N_i^2)\le N_i/\{c_\alpha^4(\min_kN_k)^3\}$. Exchanging the order of summation, we have
\begin{align}\label{eq:ade_common_neighbors}
    \sum_{i=1}^n\sum_{m=1}^n\sum_{j\ne i,m}E_{ij}E_{mj}
    =\sum_{j=1}^n\Bigl(\sum_{i\ne j}E_{ij}\Bigr)^2
    =\sum_{j=1}^nN_j^2.
\end{align}
Since $|f_i''(1,\pi)-f_i''(0,\pi)|\le2B$, \eqref{eq:ade_v_covariance} and \eqref{eq:ade_common_neighbors} give
\begin{align}\label{eq:ade_I2_bound}
    \mathbb{E}\bigl[I_2^2\mid\bE,\alpha,f(\cdot)\bigr]
    \le\frac{B^2}{n^2}\sum_{i=1}^n\sum_{m=1}^n\bigl|\mathbb{E}[v_iv_m\mid\bE,\alpha,f(\cdot)]\bigr|
    \le\frac{CB^2\sum_{j=1}^nN_j^2}{n^2(\min_kN_k)^3}.
\end{align}

For $I_3$, the difference $r_i^c(1)-r_i^c(0)$ has conditional mean zero, and its conditional second moment is at most $CB^2/N_i^3$ by \eqref{eq:ade_remainder_moment}. It depends on the treatments only through the $W_j$ with $E_{ij}=1$. For two units $i\ne m$ without a common neighbor, the differences for $i$ and for $m$ are therefore independent, and their product has conditional mean zero. For every other pair $(i,m)$, including the pairs with $i=m$, we have $\sum_{j\ne i,m}E_{ij}E_{mj}\ge1$, and by the Cauchy--Schwarz inequality the conditional mean of the product is at most $CB^2/(N_iN_m)^{3/2}\le CB^2/(\min_kN_k)^3$ in absolute value. By \eqref{eq:ade_common_neighbors},
\begin{align}\label{eq:ade_I3_bound}
    \mathbb{E}\bigl[I_3^2\mid\bE,\alpha,f(\cdot)\bigr]
    \le\frac{1}{n^2}\sum_{i=1}^n\sum_{m=1}^n\frac{CB^2}{(\min_kN_k)^3}\sum_{j\ne i,m}E_{ij}E_{mj}
    =\frac{CB^2\sum_{j=1}^nN_j^2}{n^2(\min_kN_k)^3}.
\end{align}

Combining \eqref{eq:ade_I5_bound}, \eqref{eq:ade_I67_bound}, \eqref{eq:ade_I2_bound} and \eqref{eq:ade_I3_bound}, we find that the remainder $X=I_2+I_3+I_5+I_6+I_7$ in \eqref{eq:ade_ht_expansion} satisfies $\mathbb{E}[X^2\mid\bE,\alpha,f(\cdot)]\le C\delta^2$, with $\delta$ defined in \eqref{eq:ade_delta}. By Chebyshev's inequality, $\mathbb{P}(|X|>K\delta\mid\bE,\alpha,f(\cdot))\le C/K^2$ for every $n$. This proves \eqref{eq:ade_ht_expansion}.

We turn to the H\'ajek estimator. Let $\hat\pi=n^{-1}\sum_{i=1}^nW_i$ and, for $w\in\{0,1\}$,
\begin{align*}
    \tilde f_i(w)=f_i\biggl(w,\frac{S_i}{T_i}\biggr)-\frac{1}{n}\sum_{j=1}^nf_j(w,\pi).
\end{align*}
Suppose that $0<\hat\pi<1$. The computation that gave \eqref{eq:ade_ht_form}, with $\hat\pi$ in place of $\pi$, shows that
\begin{align}\label{eq:ade_hajek_form}
    \hat{\tau}^{\mathrm{HAJ}}_{\mathrm{ADE}}-J_1
    &=\frac{1}{n}\sum_{i=1}^n(W_i-\hat\pi)\biggl(\frac{f_i(1,S_i/T_i)}{\hat\pi}+\frac{f_i(0,S_i/T_i)}{1-\hat\pi}\biggr)\notag\\
    &=\frac{1}{n}\sum_{i=1}^n(W_i-\hat\pi)\biggl(\frac{\tilde f_i(1)}{\hat\pi}+\frac{\tilde f_i(0)}{1-\hat\pi}\biggr),
\end{align}
where the second equality holds because $\sum_{i=1}^n(W_i-\hat\pi)=0$. Similarly, since $n^{-1}\sum_{i=1}^n(W_i-\pi)=\hat\pi-\pi$,
\begin{align}\label{eq:ade_ht_second_sum}
    J_2=\bar R(\hat\pi-\pi)+\frac{1}{n}\sum_{i=1}^n(W_i-\pi)\biggl(\frac{\tilde f_i(1)}{\pi}+\frac{\tilde f_i(0)}{1-\pi}\biggr).
\end{align}
Since $\hat{\tau}^{\mathrm{HT}}_{\mathrm{ADE}}=J_1+J_2$ by \eqref{eq:ade_ht_form}, subtracting \eqref{eq:ade_ht_second_sum} from \eqref{eq:ade_hajek_form} and writing $W_i-\hat\pi=(W_i-\pi)-(\hat\pi-\pi)$, we obtain
\begin{align}\label{eq:ade_hajek_difference}
    &\hat{\tau}^{\mathrm{HAJ}}_{\mathrm{ADE}}-\hat{\tau}^{\mathrm{HT}}_{\mathrm{ADE}}+\bar R(\hat\pi-\pi)\notag\\
    &\qquad=\biggl(\frac{1}{\hat\pi}-\frac{1}{\pi}\biggr)\frac{1}{n}\sum_{i=1}^n(W_i-\pi)\tilde f_i(1)
      +\biggl(\frac{1}{1-\hat\pi}-\frac{1}{1-\pi}\biggr)\frac{1}{n}\sum_{i=1}^n(W_i-\pi)\tilde f_i(0)\notag\\
    &\qquad\qquad-\frac{\hat\pi-\pi}{\hat\pi}\cdot\frac{1}{n}\sum_{i=1}^n\tilde f_i(1)
      -\frac{\hat\pi-\pi}{1-\hat\pi}\cdot\frac{1}{n}\sum_{i=1}^n\tilde f_i(0).
\end{align}

Each of the four sums on the right-hand side of \eqref{eq:ade_hajek_difference} has conditional second moment at most $CB^2/\min_iN_i$: for $w\in\{0,1\}$,
\begin{align}
    \mathbb{E}\Biggl[\biggl(\frac{1}{n}\sum_{i=1}^n\tilde f_i(w)\biggr)^2\Biggm|\bE,\alpha,f(\cdot)\Biggr]
    &\le\frac{CB^2}{\min_iN_i},\label{eq:ade_hajek_sums_a}\\
    \mathbb{E}\Biggl[\biggl(\frac{1}{n}\sum_{i=1}^n(W_i-\pi)\tilde f_i(w)\biggr)^2\Biggm|\bE,\alpha,f(\cdot)\Biggr]
    &\le\frac{CB^2}{\min_iN_i}.\label{eq:ade_hajek_sums_b}
\end{align}
For \eqref{eq:ade_hajek_sums_a}, note that
\begin{align*}
    \frac{1}{n}\sum_{i=1}^n\tilde f_i(w)=\frac{1}{n}\sum_{i=1}^n\Biggl(f_i\biggl(w,\frac{S_i}{T_i}\biggr)-f_i(w,\pi)\Biggr)
\end{align*}
and that $|f_i(w,S_i/T_i)-f_i(w,\pi)|\le B|S_i/T_i-\pi|$ by \cref{assump:smoothness}. The Cauchy--Schwarz inequality and \eqref{eq:ade_ratio_moments} with $p=2$ give \eqref{eq:ade_hajek_sums_a}.

For \eqref{eq:ade_hajek_sums_b}, we write
\begin{align*}
    \tilde f_i(w)
    =\biggl(f_i(w,\pi)-\frac{1}{n}\sum_{j=1}^nf_j(w,\pi)\biggr)
     +\Biggl(f_i\biggl(w,\frac{S_i}{T_i}\biggr)-f_i(w,\pi)\Biggr).
\end{align*}
The first part is at most $2B$ in absolute value and is not random under our conditioning, so it contributes a sum of independent terms with mean zero, whose second moment is at most $4B^2\pi(1-\pi)/n\le B^2/n$. For the second part, $|W_i-\pi|\le1$ and the argument for \eqref{eq:ade_hajek_sums_a} give a second moment of at most $CB^2/\min_iN_i$. Since $\min_iN_i\le n$, \eqref{eq:ade_hajek_sums_b} follows.

Consider the event that $|\hat\pi-\pi|\le\min\{\pi,1-\pi\}/2$. On this event, $0<\hat\pi<1$, $1/\hat\pi\le2/\pi$ and $|1/\hat\pi-1/\pi|\le2|\hat\pi-\pi|/\pi^2$, and the last two bounds also hold with $1-\hat\pi$ and $1-\pi$ in place of $\hat\pi$ and $\pi$. The right-hand side of \eqref{eq:ade_hajek_difference} is then at most $C|\hat\pi-\pi|$ times the sum of the absolute values of the four sums. Since $\mathbb{E}[(\hat\pi-\pi)^2]=\pi(1-\pi)/n$, the Cauchy--Schwarz inequality, \eqref{eq:ade_hajek_sums_a} and \eqref{eq:ade_hajek_sums_b} show that the conditional mean of this bound is at most $CB/\sqrt{n\min_iN_i}\le C\delta$. By Markov's inequality,
\begin{align}\label{eq:ade_hajek_tail}
    \mathbb{P}\Bigl(\bigl|\hat{\tau}^{\mathrm{HAJ}}_{\mathrm{ADE}}-\hat{\tau}^{\mathrm{HT}}_{\mathrm{ADE}}+\bar R(\hat\pi-\pi)\bigr|>K\delta\Bigm|\bE,\alpha,f(\cdot)\Bigr)
    \le\mathbb{P}\biggl(|\hat\pi-\pi|>\frac{\min\{\pi,1-\pi\}}{2}\biggr)+\frac{C}{K}.
\end{align}
The treatments are independent of $\bE$, $\alpha$ and $f(\cdot)$, so by Chebyshev's inequality the first term on the right-hand side is at most $4\pi(1-\pi)/(n\min\{\pi,1-\pi\}^2)$. This bound depends only on $n$ and $\pi$, and it tends to zero. Finally, $\bar R(\hat\pi-\pi)=n^{-1}\sum_{i=1}^n\bar R(W_i-\pi)$, so \eqref{eq:ade_ht_expansion} and \eqref{eq:ade_hajek_tail} give \eqref{eq:ade_hajek_expansion}, with $K$ and $n_0$ depending only on $\epsilon$, $\pi$ and $c_\alpha$.
\end{proof}

We now combine \cref{lem:ade_expansion} with the lower bound on the degrees in \cref{lem:weighted_degree_lower} and the edge-moment bounds \eqref{eq:edge_moments} to prove \cref{thm:infer_dir}.

\begin{proof}[Proof of \cref{thm:infer_dir}]
Throughout the proof, $O_p$ and $o_p$ refer to $n\to\infty$, and $C$ denotes a constant that depends only on $\pi$, $c_\alpha$, $c_l$ and $c_u$ and may change from line to line. Since $G\le1$ by \cref{assump:random_graph_graphon} and $\rho_n\le1$, we have $G_n=\rho_nG$ and $g_1(u)=\int_0^1G(u,t)\,\diff t$. Since $c_\alpha\le e\le1$ by \cref{assump:weighted_independence} and $g_1\ge c_l$ by \cref{assump:graphon}, it follows that
\begin{align}\label{eq:ade_h_bounds}
    c_\alpha c_l\le h(u)\le1\qquad\text{for almost every }u\in[0,1].
\end{align}

We first show that the error term $\delta$ in \cref{lem:ade_expansion} is $o_p(B/\sqrt n)$. \Cref{assump:graphon} implies $n\rho_n/{\log n}\to\infty$, so $\min_iN_i\ge c_ln\rho_n/4$ with probability tending to one by \cref{lem:weighted_degree_lower}. By \eqref{eq:edge_moments_a} and \eqref{eq:edge_moments_b},
\begin{align*}
    \mathbb{E}\Bigl[\sum_{j=1}^nN_j^2\Bigr]
    \le n\bigl(c_un\rho_n+c_u^2n^2\rho_n^2\bigr)
    \le Cn^3\rho_n^2
\end{align*}
for all sufficiently large $n$, so $\sum_{j=1}^nN_j^2=O_p(n^3\rho_n^2)$ by Markov's inequality. Substituting these two bounds into \eqref{eq:ade_delta}, we obtain
\begin{align*}
    \delta=O_p\biggl(\frac{B}{n\sqrt{\rho_n}}\biggr),
\end{align*}
which is $o_p(B/\sqrt n)$ because $n\rho_n\to\infty$.

The constants $K$ and $n_0$ in \cref{lem:ade_expansion} do not depend on the graph, the weights or the potential outcome functions, so the bounds of the lemma also hold without the conditioning, on the event that $\min_iN_i>0$. The probability of this event tends to one. On it, every $T_j$ is positive and
\begin{align}\label{eq:ade_ht_unconditional}
    \hat{\tau}^{\mathrm{HT}}_{\mathrm{ADE}}-\bar{\tau}_{\mathrm{ADE}}
    =\frac{1}{n}\sum_{i=1}^n\biggl(R_i+\sum_{j\ne i}\frac{\alpha_{ij}E_{ij}c_j}{T_j}\biggr)(W_i-\pi)+o_p\biggl(\frac{B}{\sqrt n}\biggr),
\end{align}
and the same holds for the H\'ajek estimator with $R_i-\bar R$ in place of $R_i$.

We next show that the inner sum in \eqref{eq:ade_ht_unconditional} can be replaced by $Q_i$. We continue to work on the event that $\min_iN_i>0$, so that every $T_j$ is positive, and show that
\begin{align}\label{eq:ade_inner_replacement}
    \frac{1}{n}\sum_{i=1}^n\biggl(\sum_{j\ne i}\frac{\alpha_{ij}E_{ij}c_j}{T_j}-Q_i\biggr)(W_i-\pi)=o_p\biggl(\frac{B}{\sqrt n}\biggr).
\end{align}
The coefficients of $W_i-\pi$ in \eqref{eq:ade_inner_replacement} are functions of $U$, $\bE$, $\alpha$ and $f(\cdot)$, and by parts~(ii) and~(iii) of \cref{assump:independence} the treatments are independent of these and of each other. Conditional on $U$, $\bE$, $\alpha$ and $f(\cdot)$, the left-hand side of \eqref{eq:ade_inner_replacement} therefore has mean zero, and its second moment is $\pi(1-\pi)/n$ times
\begin{align}\label{eq:ade_inner_average}
    \frac{1}{n}\sum_{i=1}^n\biggl(\sum_{j\ne i}\frac{\alpha_{ij}E_{ij}c_j}{T_j}-Q_i\biggr)^2.
\end{align}
By Chebyshev's inequality, applied conditionally, it suffices to show that the average \eqref{eq:ade_inner_average} is $o_p(B^2)$. To this end, we compare $T_j$ with $(n-1)\rho_nh(U_j)$, which is its conditional mean given $U_j$. By the triangle inequality,
\begin{align}\label{eq:ade_inner_split}
    \biggl|\sum_{j\ne i}\frac{\alpha_{ij}E_{ij}c_j}{T_j}-Q_i\biggr|
    \le\underbrace{\biggl|\frac{1}{n-1}\sum_{j\ne i}\frac{\alpha_{ij}E_{ij}c_j}{\rho_nh(U_j)}-Q_i\biggr|}_{J_{3,i}}
    +\underbrace{\sum_{j\ne i}\alpha_{ij}E_{ij}|c_j|\,\biggl|\frac{1}{T_j}-\frac{1}{(n-1)\rho_nh(U_j)}\biggr|}_{J_{4,i}}.
\end{align}

We begin with $J_{3,i}$. By \cref{assump:random_graph_graphon,assump:weighted_independence} and parts~(i) and~(iv) of \cref{assump:independence}, conditional on $U_i$ the tuples $(U_j,f_j,E_{ij},\alpha_{ij})$, $j\ne i$, are independent and identically distributed, and
\begin{align*}
    \mathbb{E}[\alpha_{ij}E_{ij}c_j\mid U_i,U_j]
    =\rho_ne(U_i,U_j)G(U_i,U_j)\,\mathbb{E}[c_j\mid U_j].
\end{align*}
Conditional on $U_i$, the variables $\alpha_{ij}E_{ij}c_j/\{\rho_nh(U_j)\}$, $j\ne i$, are therefore independent and identically distributed with mean $Q_i$. Since $|c_j|\le2B$, $\alpha_{ij}\le1$, $h\ge c_\alpha c_l$ and $\mathbb{E}[E_{ij}\mid U_i]\le\rho_n$, their second moment is at most $CB^2/\rho_n$. Hence
\begin{align}\label{eq:ade_inner_first}
    \mathbb{E}\bigl[J_{3,i}^2\bigr]
    \le\frac{CB^2}{(n-1)\rho_n}.
\end{align}

For $J_{4,i}$, let
\begin{align*}
    d_n=\max_{1\le j\le n}\biggl|\frac{T_j}{(n-1)\rho_nh(U_j)}-1\biggr|.
\end{align*}
By the same assumptions, conditional on $U_j$, the variables $\alpha_{jk}E_{jk}$, $k\ne j$, are independent, take values in $[0,1]$ and have mean $\rho_nh(U_j)$, which is at least $c_\alpha c_l\rho_n$ by \eqref{eq:ade_h_bounds}. Bernstein's inequality gives, for $0<s\le1$ and $n\ge2$,
\begin{align*}
    \mathbb{P}\bigl(|T_j-(n-1)\rho_nh(U_j)|>s(n-1)\rho_nh(U_j)\mid U_j\bigr)
    \le2\exp\biggl(-\frac{3c_\alpha c_ln\rho_ns^2}{16}\biggr).
\end{align*}
By a union bound over $j$, the probability that $d_n>s$ is at most $2n\exp(-3c_\alpha c_ln\rho_ns^2/16)$, which tends to zero for every fixed $s$ because $n\rho_n/{\log n}\to\infty$. Hence $d_n=o_p(1)$.

On the event that $d_n\le1/2$, \eqref{eq:ade_h_bounds} gives, for every $j$,
\begin{align*}
    \frac{c_\alpha c_l}{2}(n-1)\rho_n\le T_j\le\frac{3}{2}(n-1)\rho_n
    \qquad\text{and}\qquad
    \biggl|\frac{1}{T_j}-\frac{1}{(n-1)\rho_nh(U_j)}\biggr|\le\frac{d_n}{T_j}.
\end{align*}
Since $|c_j|\le2B$ and $\sum_{j\ne i}\alpha_{ij}E_{ij}=T_i$, we then have
\begin{align}\label{eq:ade_inner_second}
    J_{4,i}
    \le2Bd_n\sum_{j\ne i}\frac{\alpha_{ij}E_{ij}}{T_j}
    \le2Bd_n\frac{T_i}{\min_jT_j}
    \le\frac{6Bd_n}{c_\alpha c_l}.
\end{align}

The square of a sum of two numbers is at most twice the sum of their squares. By \eqref{eq:ade_inner_split} and \eqref{eq:ade_inner_second}, on the event that $d_n\le1/2$ the average \eqref{eq:ade_inner_average} is therefore at most
\begin{align*}
    \frac{2}{n}\sum_{i=1}^nJ_{3,i}^2+CB^2d_n^2.
\end{align*}
By \eqref{eq:ade_inner_first}, the expectation of $(2/n)\sum_{i=1}^nJ_{3,i}^2$ is at most $CB^2/\{(n-1)\rho_n\}$, so this average is $o_p(B^2)$ by Markov's inequality and $n\rho_n\to\infty$. The term $CB^2d_n^2$ is $o_p(B^2)$ because $d_n=o_p(1)$. Hence the average \eqref{eq:ade_inner_average} is $o_p(B^2)$, which proves \eqref{eq:ade_inner_replacement}.

By \eqref{eq:ade_ht_unconditional} and \eqref{eq:ade_inner_replacement},
\begin{align}\label{eq:ade_ht_iid}
    \hat{\tau}^{\mathrm{HT}}_{\mathrm{ADE}}-\bar{\tau}_{\mathrm{ADE}}
    =\frac{1}{n}\sum_{i=1}^n(R_i+Q_i)(W_i-\pi)+o_p\biggl(\frac{B}{\sqrt n}\biggr).
\end{align}
Here $R_i$ is a function of $f_i$, and $Q_i$ is the value at $U_i$ of a function that does not depend on $i$ or $n$. By parts~(i)--(iii) of \cref{assump:independence}, the triples $(U_i,f_i,W_i)$ are independent and identically distributed, and $W_i$ is independent of $(U_i,f_i)$. The variables $(R_i+Q_i)(W_i-\pi)$ are therefore independent and identically distributed with mean zero and variance $\pi(1-\pi)\,\mathbb{E}[(R_i+Q_i)^2]$, which is finite because $|R_i|\le CB$ and $|Q_i|\le CB$. The central limit theorem and Slutsky's theorem give the first limit.

For the H\'ajek estimator, the same argument gives
\begin{align}\label{eq:ade_hajek_iid}
    \hat{\tau}^{\mathrm{HAJ}}_{\mathrm{ADE}}-\bar{\tau}_{\mathrm{ADE}}
    =\frac{1}{n}\sum_{i=1}^n(R_i-\bar R+Q_i)(W_i-\pi)+o_p\biggl(\frac{B}{\sqrt n}\biggr).
\end{align}
The variables $R_i$ are independent and identically distributed and bounded by $CB$, so $\bar R-\mathbb{E}[R_i]=O_p(B/\sqrt n)$ by Chebyshev's inequality, and likewise $n^{-1}\sum_{i=1}^n(W_i-\pi)=O_p(1/\sqrt n)$. Replacing $\bar R$ by $\mathbb{E}[R_i]$ therefore changes the right-hand side of \eqref{eq:ade_hajek_iid} by $O_p(B/n)$. The variables $(R_i-\mathbb{E}[R_i]+Q_i)(W_i-\pi)$ are independent and identically distributed with mean zero and variance
\begin{align*}
    \pi(1-\pi)\,\mathbb{E}\bigl[(R_i-\mathbb{E}[R_i]+Q_i)^2\bigr]
    =\pi(1-\pi)\bigl(\operatorname{Var}(R_i+Q_i)+(\mathbb{E}[Q_i])^2\bigr),
\end{align*}
and the second limit follows in the same way.

For the limits centered at $\tau_{\mathrm{ADE}}$, recall that $a_i=f_i(1,\pi)-f_i(0,\pi)$. By \eqref{eq:general_limits}, \eqref{eq:general_ade} and \cref{lem:weighted_degree_lower}, $\tau_{\mathrm{ADE}}=\mathbb{E}[a_i]$ and, with probability tending to one,
\begin{align}\label{eq:ade_centering}
    \biggl|\bar{\tau}_{\mathrm{ADE}}-\frac{1}{n}\sum_{i=1}^na_i\biggr|\le\frac{CB}{n\rho_n}.
\end{align}
The right-hand side is $o(B/\sqrt n)$, because $\sqrt n\,\rho_n\to\infty$ under \cref{assump:graphon}. This is the only step of the proof that uses this rate; the other steps use only $n\rho_n/{\log n}\to\infty$. By \eqref{eq:ade_centering} and \eqref{eq:ade_ht_iid}, we obtain
\begin{align*}
    \hat{\tau}^{\mathrm{HT}}_{\mathrm{ADE}}-\tau_{\mathrm{ADE}}
    =\frac{1}{n}\sum_{i=1}^n\bigl(a_i-\tau_{\mathrm{ADE}}+(R_i+Q_i)(W_i-\pi)\bigr)+o_p\biggl(\frac{B}{\sqrt n}\biggr).
\end{align*}
The terms of the sum are independent and identically distributed with mean zero. Since $W_i$ is independent of $(U_i,f_i)$, the product of $a_i-\tau_{\mathrm{ADE}}$ and $(R_i+Q_i)(W_i-\pi)$ has mean zero, so the variance of each term is $\sigma_0^2+\pi(1-\pi)\,\mathbb{E}[(R_i+Q_i)^2]$. This gives the third limit, and the same argument with $R_i-\mathbb{E}[R_i]$ in place of $R_i$ gives the fourth.
\end{proof}

\subsection{Variance of the Unbiased Estimator under Weighted Interference}
\label{appendix:weighted_balancing_needed}

The estimator $\hat{\tau}^{\mathrm{unbiased}}_{\mathrm{AIE}}$ of \eqref{eqn:unbiased}, computed from $\bE$, has no PC correction. Under weighted interference it is unbiased for $\bar{\tau}_{\mathrm{AIE}}$ by \eqref{eq:aie_identity}, and its sum with the Horvitz--Thompson estimator \eqref{def:ADE,HT} estimates the average overall effect \eqref{def:taubar,tot}, which is equal to $\bar{\tau}_{\mathrm{ADE}}+\bar{\tau}_{\mathrm{AIE}}$ \citep{hu2022average}. For a binary interference graph, Proposition~5 of \citet{li2022random} shows that the variances of this estimator and of this sum can be of order $n\rho_n^2$. The following proposition is the weighted version of their result.

\begin{proposition}\label{prop:weighted_pc_needed}
Under the setting of \cref{thm:infer_dir}, let $\hat{\tau}^{\mathrm{unbiased}}_{\mathrm{AIE}}$ be the estimator \eqref{eqn:unbiased} computed from $\bE$, let $\hat{\tau}^{\mathrm{HT}}_{\mathrm{ADE}}$ be the estimator \eqref{def:ADE,HT}, and let $b_i$ be as in \eqref{def:variance_parameters}. Define
\begin{align*}
    q(u)=\mathbb{E}\bigl[b_iG(U_i,u)\bigr]\quad\text{for }u\in[0,1]
    \qquad\text{and}\qquad
    \nu=\frac{1}{\pi(1-\pi)}\int_0^1q(u)^2\,\diff u.
\end{align*}
Then, as $n\to\infty$,
\begin{align*}
    \frac{\operatorname{Var}\bigl(\hat{\tau}^{\mathrm{unbiased}}_{\mathrm{AIE}}\bigr)}{n\rho_n^2}\to\nu
    \qquad\text{and}\qquad
    \frac{\operatorname{Var}\bigl(\hat{\tau}^{\mathrm{HT}}_{\mathrm{ADE}}+\hat{\tau}^{\mathrm{unbiased}}_{\mathrm{AIE}}\bigr)}{n\rho_n^2}\to\nu,
\end{align*}
where the variances are taken over the latent types, the potential outcome functions, the graph, the weights and the treatments.
\end{proposition}

The constant $\nu$ does not involve the weights. Since $n\rho_n^2\to\infty$ under \cref{assump:graphon}, both variances in \cref{prop:weighted_pc_needed} tend to infinity when $\nu>0$.

Under the rank-$r$ form of the graphon in \cref{assump:graphon}, the function $q$ is a linear combination of the eigenfunctions $\psi_1,\ldots,\psi_r$, and their orthonormality gives
\begin{align*}
    q(u)&=\sum_{k=1}^r\lambda_k\,\mathbb{E}[b_i\psi_k(U_i)]\,\psi_k(u)\quad\text{for almost every }u\in[0,1],\\
    \nu&=\frac{1}{\pi(1-\pi)}\sum_{k=1}^r\lambda_k^2\bigl(\mathbb{E}[b_i\psi_k(U_i)]\bigr)^2.
\end{align*}
Since every $\lambda_k$ is nonzero, $\nu=0$ if and only if $\mathbb{E}[b_i\psi_k(U_i)]=0$ for every $k$, that is, if and only if the residual $\eta_i$ in \cref{thm:weighted_graphs} is almost surely equal to $b_i$. In every other case the two variances diverge, and the divergence comes from the projection of $b_i$ onto $\psi_1(U_i),\ldots,\psi_r(U_i)$. This is the part of $b_i$ that the PC correction removes: the limiting variance in \cref{thm:weighted_graphs} involves $b_i$ only through $\eta_i$.

\begin{proof}[Proof of \cref{prop:weighted_pc_needed}]
Throughout the proof, $C$ denotes a constant that depends only on $\pi$ and $c_\alpha$ and may change from line to line. \Cref{assump:graphon} requires $\liminf\log\rho_n/{\log n}>-1/2$, which implies $n\rho_n^2\to\infty$ and hence $n\rho_n\to\infty$. Since $G\le1$ by \cref{assump:random_graph_graphon} and $\rho_n\le1$, we have $G_n=\rho_nG$, so that $\mathbb{E}[E_{ij}]\le\rho_n$ for $i\ne j$.

By \eqref{eq:centered_count}, the estimator \eqref{eqn:unbiased} is equal to $\{n\pi(1-\pi)\}^{-1}\sum_{i=1}^nY_i(M_i-\pi N_i)$. With $a_i$ and $b_i$ as in \eqref{def:variance_parameters}, we have $f_i(W_i,\pi)=b_i+a_i(W_i-\pi)$. We write $Y_i$ as the sum of $b_i$, $a_i(W_i-\pi)$ and $Y_i-f_i(W_i,\pi)$, and expand $M_i-\pi N_i$ in the first two terms by \eqref{eq:centered_sums}. Since $\bE$ is symmetric, this gives
\begin{align}\label{eq:unbiased_decomposition}
    \hat{\tau}^{\mathrm{unbiased}}_{\mathrm{AIE}}
    &=\underbrace{\frac{1}{n\pi(1-\pi)}\sum_{j=1}^n(W_j-\pi)\sum_{i\ne j}b_iE_{ij}}_{I_1}
      +\underbrace{\frac{1}{n\pi(1-\pi)}\sum_{i<j}E_{ij}(a_i+a_j)(W_i-\pi)(W_j-\pi)}_{I_2}\notag\\
    &\qquad+\underbrace{\frac{1}{n\pi(1-\pi)}\sum_{i=1}^n(M_i-\pi N_i)\bigl(Y_i-f_i(W_i,\pi)\bigr)}_{I_3}.
\end{align}
We show that $I_2$ and $I_3$ have bounded second moments, and we compute the variance of $I_1$.

We begin with $I_2$. By parts~(ii) and~(iii) of \cref{assump:independence}, conditional on $\bE$, $\alpha$, $U$ and $f(\cdot)$, the treatments are independent. The products $(W_i-\pi)(W_j-\pi)$, $i<j$, therefore have conditional mean zero and conditional variance $\pi^2(1-\pi)^2$, and the products for two different pairs are uncorrelated. Hence
\begin{align*}
    \mathbb{E}\bigl[I_2^2\mid\bE,\alpha,U,f(\cdot)\bigr]
    =\frac{1}{n^2}\sum_{i<j}E_{ij}(a_i+a_j)^2.
\end{align*}
By \cref{assump:smoothness}, $|a_i|\le2B$. Since $\mathbb{E}[E_{ij}]\le\rho_n\le1$, it follows that
\begin{align}\label{eq:unbiased_I2_bound}
    \mathbb{E}\bigl[I_2^2\bigr]\le8B^2.
\end{align}

We turn to $I_3$. Consider first a unit $i$ with $N_i>0$. Then $T_i\ge c_\alpha N_i>0$ by \cref{assump:weighted_independence}, so $Y_i=f_i(W_i,S_i/T_i)$, and the mean value theorem and \cref{assump:smoothness} give $|Y_i-f_i(W_i,\pi)|\le B\,|S_i/T_i-\pi|=B\,|S_i-\pi T_i|/T_i$. By \cref{lem:exposure_moments}, the conditional fourth moments of $M_i-\pi N_i$ and of $S_i-\pi T_i$ given $\bE$, $\alpha$, $U$ and $f(\cdot)$ are at most $CN_i^2$. The Cauchy--Schwarz inequality and $T_i\ge c_\alpha N_i$ therefore give
\begin{align}\label{eq:unbiased_unit_bound}
    \mathbb{E}\Bigl[(M_i-\pi N_i)^2\bigl(Y_i-f_i(W_i,\pi)\bigr)^2\Bigm|\bE,\alpha,U,f(\cdot)\Bigr]
    \le\frac{CB^2N_i^2}{T_i^2}
    \le\frac{CB^2}{c_\alpha^2}.
\end{align}
If $N_i=0$, then $M_i-\pi N_i=0$, and the left-hand side of \eqref{eq:unbiased_unit_bound} is zero. The final bound in \eqref{eq:unbiased_unit_bound} thus holds for every unit. Since the square of a sum of $n$ numbers is at most $n$ times the sum of their squares,
\begin{align}\label{eq:unbiased_I3_bound}
    \mathbb{E}\bigl[I_3^2\bigr]
    \le\frac{1}{n\pi^2(1-\pi)^2}\sum_{i=1}^n\mathbb{E}\Bigl[(M_i-\pi N_i)^2\bigl(Y_i-f_i(W_i,\pi)\bigr)^2\Bigr]
    \le CB^2.
\end{align}
Since $(I_2+I_3)^2\le2I_2^2+2I_3^2$, combining \eqref{eq:unbiased_I2_bound} and \eqref{eq:unbiased_I3_bound}, we obtain
\begin{align}\label{eq:unbiased_remainder}
    \mathbb{E}\bigl[(I_2+I_3)^2\bigr]\le CB^2.
\end{align}

For $I_1$, the coefficient $\sum_{i\ne j}b_iE_{ij}$ of $W_j-\pi$ is a function of $\bE$ and $f(\cdot)$. By parts~(ii) and~(iii) of \cref{assump:independence}, the treatments are independent of $\bE$ and $f(\cdot)$ and of each other, and $W_j-\pi$ has mean zero and variance $\pi(1-\pi)$. Hence $I_1$ has mean zero and
\begin{align}\label{eq:unbiased_leading_variance}
    \operatorname{Var}(I_1)
    =\frac{1}{n^2\pi(1-\pi)}\sum_{j=1}^n\mathbb{E}\biggl[\Bigl(\sum_{i\ne j}b_iE_{ij}\Bigr)^2\biggr].
\end{align}
Fix $j$. By \cref{assump:random_graph_graphon} and parts~(i) and~(iv) of \cref{assump:independence}, conditional on $U_j$ the triples $(U_i,f_i,E_{ij})$, $i\ne j$, are independent and identically distributed, and $b_i$ and $E_{ij}$ are conditionally independent given $(U_i,U_j)$. Since $G_n=\rho_nG$, we obtain
\begin{align*}
    \mathbb{E}[b_iE_{ij}\mid U_j]=\rho_n\,\mathbb{E}\bigl[b_iG(U_i,U_j)\mid U_j\bigr]=\rho_nq(U_j)
    \qquad\text{and}\qquad
    \mathbb{E}[b_i^2E_{ij}\mid U_j]\le B^2\rho_n,
\end{align*}
where the inequality uses $|b_i|\le B$. The second moment of a sum of independent variables is the square of the sum of their means plus the sum of their variances, so
\begin{align*}
    \mathbb{E}\biggl[\Bigl(\sum_{i\ne j}b_iE_{ij}\Bigr)^2\biggm|U_j\biggr]
    =(n-1)^2\rho_n^2q(U_j)^2+\sum_{i\ne j}\operatorname{Var}(b_iE_{ij}\mid U_j),
\end{align*}
and the last sum is nonnegative and at most $nB^2\rho_n$. Since $U_j$ is uniform on $[0,1]$, we have $\mathbb{E}[q(U_j)^2]=\pi(1-\pi)\nu$. We take expectations and substitute the result into \eqref{eq:unbiased_leading_variance}. This gives
\begin{align}\label{eq:unbiased_leading_limit}
    \biggl|\operatorname{Var}(I_1)-\frac{(n-1)^2}{n}\,\nu\rho_n^2\biggr|\le CB^2\rho_n.
\end{align}
Since $n\rho_n\to\infty$, it follows that $\operatorname{Var}(I_1)/(n\rho_n^2)\to\nu$.

It remains to compare the variances of the two estimators with that of $I_1$. By \eqref{eq:unbiased_decomposition}, \eqref{eq:unbiased_remainder} and the Cauchy--Schwarz inequality,
\begin{align}\label{eq:unbiased_comparison}
    \bigl|\operatorname{Var}\bigl(\hat{\tau}^{\mathrm{unbiased}}_{\mathrm{AIE}}\bigr)-\operatorname{Var}(I_1)\bigr|
    &=\bigl|\operatorname{Var}(I_2+I_3)+2\operatorname{Cov}(I_1,I_2+I_3)\bigr|\notag\\
    &\le CB^2+CB\bigl\{\operatorname{Var}(I_1)\bigr\}^{1/2}.
\end{align}
Since $|q|\le B$, we have $\nu\le CB^2$, so \eqref{eq:unbiased_leading_limit} gives $\operatorname{Var}(I_1)\le CB^2(n\rho_n^2+1)$. Since $n\rho_n^2\to\infty$, the right-hand side of \eqref{eq:unbiased_comparison} divided by $n\rho_n^2$ tends to zero, which proves the first limit. For the second limit, $|Y_i|\le B$ by \cref{assump:smoothness}, and for each unit one of $W_i$ and $1-W_i$ is zero, so \eqref{def:ADE,HT} gives $|\hat{\tau}^{\mathrm{HT}}_{\mathrm{ADE}}|\le B/\min\{\pi,1-\pi\}$. The sum $I_2+I_3+\hat{\tau}^{\mathrm{HT}}_{\mathrm{ADE}}$ therefore also has second moment at most $CB^2$, and \eqref{eq:unbiased_comparison} holds with this sum in place of $I_2+I_3$ and with $\hat{\tau}^{\mathrm{HT}}_{\mathrm{ADE}}+\hat{\tau}^{\mathrm{unbiased}}_{\mathrm{AIE}}$ in place of $\hat{\tau}^{\mathrm{unbiased}}_{\mathrm{AIE}}$, which proves the second limit.
\end{proof}

%% file: sections/supersampling.tex
\section{Proofs for \crefpdf{Section}{sec:supersampling}: Supergraphs}\label{appendix:supergraph}

This appendix proves the results of \cref{sec:supersampling}. Appendix~\ref{proof:thm_supersampling} proves \cref{thm:supersampling}, in which the observed graph contains every edge of the true graph. Appendix~\ref{proof:cor_imperfect_supersampling} proves \cref{cor:imperfect_supersampling}, in which the observed graph may miss true edges as long as the average fraction of missing neighbors of a unit is small. Appendix~\ref{appendix:two_graphs} compares the estimators computed from two graphs whose adjacency matrices are close in operator norm. Appendix~\ref{pf:corcomp} uses this comparison to prove \cref{cor:composite_graph}, in which the observed graph is the union of several candidate graphs, and Appendix~\ref{appendix:general} uses it as well. \Cref{cor:supersampling_construction} is proved in the main text.

\subsection{Proof of \crefpdf{Theorem}{thm:supersampling}}\label{proof:thm_supersampling}

The estimator $\hat{\tau}^{\mathrm{PC}}_{\mathrm{AIE}}(\bE^{\mathrm{ob}})$ in \eqref{def:pc_balancing_estimator_ob} is computed from the observed graph $\bE^{\mathrm{ob}}$, while the outcomes $Y_i=f_i(W_i,M_i/N_i)$ are generated by the true graph $\bE$. As in Appendix~\ref{proof:thm_weighted_graphs}, we expand each outcome around the exposure $\pi$. The zeroth-order term is the same estimator computed from the outcomes $f_i(W_i,\pi)$. These outcomes do not involve the true graph, and \cref{thm:limit_theorem}, applied to the observed graph, gives the limiting distribution of this term. The first-order terms and the remainder combine the exposure $M_i/N_i$ in the true graph with weights computed from the observed graph. We bound them using the moments of $M_i-\pi N_i$ and of its counterpart in the observed graph, together with bounds on the degrees of the true graph. These bounds do not need the relation $E_{ij}^{\mathrm{ob}}\ge E_{ij}$. The relation is used once, to show that the leading part of the first-order term is close to $\tau_{\mathrm{AIE}}$.

As in Appendix~\ref{appendix:weighted}, we write $U=(U_i)_{i=1}^n$ and $f(\cdot)=(f_i)_{i=1}^n$ when we condition on the latent types and the potential outcome functions. By \cref{assump:two_random_graph}, the adjacency matrices $\bE$ and $\bE^{\mathrm{ob}}$ are symmetric and have zero diagonal. Recall that $N_i$ and $M_i$ are the numbers of neighbors and of treated neighbors of unit $i$ in $\bE$, and that $N_i^{\mathrm{ob}}$ and $M_i^{\mathrm{ob}}$ are the corresponding numbers in $\bE^{\mathrm{ob}}$, so that
\begin{align}\label{eq:super_centered_sums}
    M_i-\pi N_i=\sum_{j\ne i}E_{ij}(W_j-\pi)
    \qquad\text{and}\qquad
    M_i^{\mathrm{ob}}-\pi N_i^{\mathrm{ob}}=\sum_{j\ne i}E_{ij}^{\mathrm{ob}}(W_j-\pi).
\end{align}

Throughout Appendices~\ref{proof:thm_supersampling} and~\ref{proof:cor_imperfect_supersampling}, $O_p$ and $o_p$ refer to $n\to\infty$, and $C$ denotes a constant that depends only on $\pi$ and $c_l$ and may change from line to line. In particular, $C$ does not depend on $n$ or on the smoothness constant $B$ in \eqref{eq:smoothness}.

The bounds below use the following properties of the two graphs, of the sums in \eqref{eq:super_centered_sums}, and of the decomposition \eqref{eq:fprime_decomposition} of $f_i'(W_i,\pi)$.

\begin{lemma}\label{lem:super_preliminaries}
Under the setting of \cref{thm:supersampling}, without the relation $E_{ij}^{\mathrm{ob}}\ge E_{ij}$, the following statements hold.
\begin{enumerate}[label=(\roman*)]
    \item The sparsity levels satisfy $\rho_n^{\mathrm{ob}}\to0$, $\sqrt n\,\rho_n^{\mathrm{ob}}\to\infty$ and $\sqrt n\,\rho_n\to\infty$, and hence $n\rho_n^{\mathrm{ob}}\to\infty$ and $n\rho_n/{\log n}\to\infty$.
    \item Both graphs satisfy \cref{assump:random_graph_graphon}, the true graph $\bE$ with $G$ and $\rho_n$ and the observed graph $\bE^{\mathrm{ob}}$ with $G^{\mathrm{ob}}$ and $\rho_n^{\mathrm{ob}}$, and the function $g_1$ in \eqref{eqn:g1_def} for the true graph satisfies $g_1(u)\ge c_l$ for every $u\in[0,1]$. The event
\begin{align}\label{eq:super_degree_event}
    \Xi_n=\biggl\{\frac{c_ln\rho_n}{4}\le N_i\le2n\rho_n\text{ for every }i\biggr\}
\end{align}
    is determined by $\bE$, and $\mathbb{P}(\Xi_n)\to1$. Every $N_i$ is positive on $\Xi_n$, and
\begin{align}\label{eq:super_opnorm}
    \|\bE\|_{\op}\le\max\nolimits_iN_i\le2n\rho_n
    \qquad\text{on }\Xi_n.
\end{align}
    \item For disjoint finite sets $\mathcal{S}$ and $\mathcal{S}'$ of unordered pairs of distinct units,
\begin{align}\label{eq:super_edge_moments}
    \mathbb{E}\biggl[\,\prod_{\{i,j\}\in\mathcal{S}}E_{ij}\prod_{\{i,j\}\in\mathcal{S}'}E_{ij}^{\mathrm{ob}}\biggr]
    \le\rho_n^{|\mathcal{S}|}\bigl(\rho_n^{\mathrm{ob}}\bigr)^{|\mathcal{S}'|}.
\end{align}
    In particular, $\mathbb{E}[N_i^{\mathrm{ob}}]\le n\rho_n^{\mathrm{ob}}$.
    \item Conditional on $\bE$, $\bE^{\mathrm{ob}}$, $U$ and $f(\cdot)$, the two sums in \eqref{eq:super_centered_sums} have mean zero and second moments $\pi(1-\pi)N_i$ and $\pi(1-\pi)N_i^{\mathrm{ob}}$, and
\begin{align}\label{eq:super_exposure_moments}
    \mathbb{E}\bigl[(M_i-\pi N_i)^4\mid\bE,\bE^{\mathrm{ob}},U,f(\cdot)\bigr]&\le CN_i^2,\notag\\
    \mathbb{E}\bigl[(M_i^{\mathrm{ob}}-\pi N_i^{\mathrm{ob}})^4\mid\bE,\bE^{\mathrm{ob}},U,f(\cdot)\bigr]&\le C\bigl(N_i^{\mathrm{ob}}\bigr)^2.
\end{align}
    The same statements hold conditional on $\bE$ and $\bE^{\mathrm{ob}}$ alone.
    \item The quantities $c_i$, $\zeta(U_i)$ and $D_i$ in the decomposition \eqref{eq:fprime_decomposition} of $f_i'(W_i,\pi)$ satisfy $|c_i|\le2B$, $|\zeta(U_i)|\le B$ and $|D_i|\le2B$, and the variables $\zeta(U_1),\ldots,\zeta(U_n)$ are independent and identically distributed. The limit $\tau_{\mathrm{AIE}}$ in \eqref{def:taubar,indlimit} exists, and
\begin{align}\label{eq:super_tau}
    \tau_{\mathrm{AIE}}=\mathbb{E}\bigl[\pi f_i'(1,\pi)+(1-\pi)f_i'(0,\pi)\bigr]=\mathbb{E}[\zeta(U_i)].
\end{align}
    Moreover, the average indirect effect $\bar{\tau}_{\mathrm{AIE}}$ in \eqref{def:taubar,ind} satisfies $\bar{\tau}_{\mathrm{AIE}}-\tau_{\mathrm{AIE}}=O_p(B/\sqrt{n\rho_n})$, and
\begin{align}\label{eq:super_zeta_average}
    \frac{1}{n}\sum_{i=1}^n\zeta(U_i)=\tau_{\mathrm{AIE}}+O_p\biggl(\frac{B}{\sqrt n}\biggr).
\end{align}
    Conditional on $\bE$, $\bE^{\mathrm{ob}}$, $U$ and the treatments, the variables $D_1,\ldots,D_n$ are independent with mean zero.
    \item Under part~(ii) of \cref{assump:independence} alone, for real numbers $z_j$, $1\le j\le n$, and $z_{jk}$, $1\le j\ne k\le n$,
\begin{align}
    \mathbb{E}\biggl[\Bigl(\sum_{j=1}^nz_j(W_j-\pi)\Bigr)^2\biggr]&=\pi(1-\pi)\sum_{j=1}^nz_j^2,\label{eq:union_linear_form}\\
    \mathbb{E}\biggl[\Bigl(\sum_{j\ne k}z_{jk}(W_j-\pi)(W_k-\pi)\Bigr)^2\biggr]&\le2\pi^2(1-\pi)^2\sum_{j\ne k}z_{jk}^2.\label{eq:union_quadratic_form}
\end{align}
    Both assertions also hold for the conditional expectations given random variables that are independent of the treatments, when $z_j$ and $z_{jk}$ are functions of these variables.
\end{enumerate}
\end{lemma}

\begin{proof}[Proof of \cref{lem:super_preliminaries}]
For statement~(i), \cref{assump:graphon} for $\bE^{\mathrm{ob}}$ gives $\rho_n^{\mathrm{ob}}\to0$ and $\sqrt n\,\rho_n^{\mathrm{ob}}\to\infty$, and the condition $\liminf\log\rho_n/{\log n}>-1/2$ on the true graph gives $\sqrt n\,\rho_n\to\infty$. Hence $n\rho_n^{\mathrm{ob}}\to\infty$ and $n\rho_n/{\log n}\to\infty$.

For statement~(ii), under \cref{assump:two_random_graph} the latent types are independent and uniform on $[0,1]$, and, conditional on $U$, the pairs $(E_{ij},E_{ij}^{\mathrm{ob}})$, $i<j$, are independent, so the edges of each graph are independent Bernoulli variables, with means $G_n(U_i,U_j)$ and $G_n^{\mathrm{ob}}(U_i,U_j)$, respectively. Hence both graphs satisfy \cref{assump:random_graph_graphon}. Since $G\le1$, the function $g_1$ in \eqref{eqn:g1_def} is $g_1(u)=\int_0^1G(u,t)\,\diff t$ for the true graph, and it is at least $c_l$ by the conditions of \cref{thm:supersampling}. The event $\Xi_n$ is determined by $\bE$, and $\mathbb{P}(\Xi_n)\to1$ by statement~(i) and \cref{lem:weighted_degree_lower}, applied to the true graph. On $\Xi_n$, every $N_i$ is positive. The operator norm of a symmetric matrix is at most its largest absolute row sum, which gives \eqref{eq:super_opnorm}.

For statement~(iii), conditional on $U$, the pairs $(E_{ij},E_{ij}^{\mathrm{ob}})$, $i<j$, are independent, and the means of $E_{ij}$ and $E_{ij}^{\mathrm{ob}}$ satisfy $G_n(U_i,U_j)\le\rho_n$ and $G_n^{\mathrm{ob}}(U_i,U_j)\le\rho_n^{\mathrm{ob}}$, because $G\le1$ and $G^{\mathrm{ob}}\le1$. The sets $\mathcal{S}$ and $\mathcal{S}'$ are disjoint, so every pair of units contributes at most one factor to the product in \eqref{eq:super_edge_moments}, and the bound follows. With $\mathcal{S}$ empty and $\mathcal{S}'$ a single pair, it gives $\mathbb{E}[E_{ij}^{\mathrm{ob}}]\le\rho_n^{\mathrm{ob}}$, and hence $\mathbb{E}[N_i^{\mathrm{ob}}]\le n\rho_n^{\mathrm{ob}}$.

For statement~(iv), by part~(iii) of \cref{assump:independence} for $(\bE,\bE^{\mathrm{ob}})$, the treatments are independent of $\bE$, $\bE^{\mathrm{ob}}$, $U$ and $f(\cdot)$. We apply \cref{lem:exposure_moments} with all weights equal to one, once to $\bE$, conditioning in addition on $\bE^{\mathrm{ob}}$, and once with $\bE^{\mathrm{ob}}$ in the role of $\bE$, conditioning in addition on $\bE$. Conditional on $\bE$, $\bE^{\mathrm{ob}}$, $U$ and $f(\cdot)$, the two sums in \eqref{eq:super_centered_sums} therefore have mean zero and second moments $\pi(1-\pi)N_i$ and $\pi(1-\pi)N_i^{\mathrm{ob}}$, and \eqref{eq:super_exposure_moments} holds. These conditional moments and bounds are functions of $\bE$ and $\bE^{\mathrm{ob}}$, so the same statements hold conditional on $\bE$ and $\bE^{\mathrm{ob}}$ alone.

For statement~(v), the three bounds follow from \cref{assump:smoothness}, as in the proof of statement~(v) of \cref{lem:pc_preliminaries}. By part~(i) of \cref{assump:independence}, the variables $\zeta(U_1),\ldots,\zeta(U_n)$ are independent and identically distributed. To find their mean, we regard $\bE$ as a weighted graph with all weights equal to one and apply \cref{lem:aie_centering}. Its conditions hold. \Cref{assump:random_graph_graphon} holds for $\bE$, and the conditions on $g_1$ and on $n\rho_n/{\log n}$ hold, by statements~(i) and~(ii). \Cref{assump:weighted_independence} holds with $c_\alpha=1$, and \cref{assump:anonymous,assump:smoothness} hold by the conditions of \cref{thm:supersampling}. Parts~(i)--(iii) of \cref{assump:independence} hold for $(\bE,\bE^{\mathrm{ob}})$, and hence for $\bE$ together with the constant weights. The lemma shows that the limit $\tau_{\mathrm{AIE}}$ in \eqref{def:taubar,indlimit} exists, that $\bar{\tau}_{\mathrm{AIE}}-\tau_{\mathrm{AIE}}=O_p(B/\sqrt{n\rho_n})$, and that \eqref{eq:super_tau} holds, where the second equality follows from the definition \eqref{eq:fprime_mean} of $\zeta$. Since $\zeta(U_1),\ldots,\zeta(U_n)$ are independent with mean $\tau_{\mathrm{AIE}}$ and are bounded by $B$, Chebyshev's inequality gives \eqref{eq:super_zeta_average}. By parts~(i), (iii) and~(iv) of \cref{assump:independence} for $(\bE,\bE^{\mathrm{ob}})$, conditional on $\bE$, $\bE^{\mathrm{ob}}$, $U$ and the treatments, the potential outcome functions $f_1,\ldots,f_n$ are independent and the distribution of $f_i$ depends only on $U_i$. Hence, conditional on $\bE$, $\bE^{\mathrm{ob}}$, $U$ and the treatments, the variables $D_1,\ldots,D_n$ are independent with mean zero.

For statement~(vi), the variables $W_j-\pi$ are independent with mean zero and variance $\pi(1-\pi)$ by part~(ii) of \cref{assump:independence}, which gives \eqref{eq:union_linear_form}. For \eqref{eq:union_quadratic_form}, the product $(W_j-\pi)(W_k-\pi)(W_{j'}-\pi)(W_{k'}-\pi)$ with $j\ne k$ and $j'\ne k'$ has mean zero unless $\{j',k'\}=\{j,k\}$, in which case its mean is $\pi^2(1-\pi)^2$, so the left-hand side is $\pi^2(1-\pi)^2\sum_{j\ne k}z_{jk}(z_{jk}+z_{kj})$, which is at most the right-hand side because $2z_{jk}z_{kj}\le z_{jk}^2+z_{kj}^2$. When the treatments are independent of the conditioning variables, their conditional distribution is their distribution, so \eqref{eq:union_linear_form} and \eqref{eq:union_quadratic_form} also hold for the conditional expectations when $z_j$ and $z_{jk}$ are functions of these variables.
\end{proof}

Let $\hat\psi_1^{\mathrm{ob}},\ldots,\hat\psi_r^{\mathrm{ob}}$ be the eigenvectors of $\bE^{\mathrm{ob}}$ selected in Step~2 of Algorithm~\ref{alg:pc_balancing_estimator}. As in Appendix~\ref{proof:thm_weighted_graphs}, we choose them orthogonal and normalize them so that $\sum_{i=1}^n\hat\psi_k^{\mathrm{ob}}(U_i)^2=n$ for every $k$. By \eqref{eq:centered_count}, the weight of unit $i$ in \eqref{def:pc_balancing_estimator_ob} is
\begin{align}\label{eq:super_weight}
    \hat\gamma_i^{\mathrm{ob}}=\frac{M_i^{\mathrm{ob}}-\pi N_i^{\mathrm{ob}}}{\pi(1-\pi)}+\sum_{k=1}^r\hat\beta_k^{\mathrm{ob}}\hat\psi_k^{\mathrm{ob}}(U_i),
\end{align}
so that
\begin{align*}
    \hat{\tau}^{\mathrm{PC}}_{\mathrm{AIE}}(\bE^{\mathrm{ob}})=\frac{1}{n}\sum_{i=1}^n\hat\gamma_i^{\mathrm{ob}}Y_i.
\end{align*}

Adding and subtracting the first two terms of the Taylor expansion of $Y_i=f_i(W_i,M_i/N_i)$ around the exposure $\pi$, we obtain
\begin{align}\label{eq:super_expansion}
    \hat{\tau}^{\mathrm{PC}}_{\mathrm{AIE}}(\bE^{\mathrm{ob}})
    &=\underbrace{\frac{1}{n}\sum_{i=1}^n\hat\gamma_i^{\mathrm{ob}}f_i(W_i,\pi)}_{I_1}
      +\underbrace{\frac{1}{n\pi(1-\pi)}\sum_{i=1}^n(M_i^{\mathrm{ob}}-\pi N_i^{\mathrm{ob}})\biggl(\frac{M_i}{N_i}-\pi\biggr)f_i'(W_i,\pi)}_{I_2}\notag\\
    &\qquad+\underbrace{\frac{1}{n}\sum_{i=1}^n\biggl(\sum_{k=1}^r\hat\beta_k^{\mathrm{ob}}\hat\psi_k^{\mathrm{ob}}(U_i)\biggr)\biggl(\frac{M_i}{N_i}-\pi\biggr)f_i'(W_i,\pi)}_{I_3}\notag\\
    &\qquad+\underbrace{\frac{1}{n}\sum_{i=1}^n\hat\gamma_i^{\mathrm{ob}}\Biggl(Y_i-f_i(W_i,\pi)-f_i'(W_i,\pi)\biggl(\frac{M_i}{N_i}-\pi\biggr)\Biggr)}_{I_4}.
\end{align}
This is the expansion \eqref{eq:pc_expansion} with the weights computed from $\bE^{\mathrm{ob}}$ and with $M_i/N_i$ in place of $S_i/T_i$. As in \cref{assump:anonymous}, the ratio $M_i/N_i$ is zero when $N_i=0$. \Cref{lem:super_I2,lem:super_I3,lem:super_I4} below bound $I_2$, $I_3$ and $I_4$, and \cref{lem:zeroth_order} gives the limiting distribution of $I_1$. The proofs use the event $\Xi_n$ in \eqref{eq:super_degree_event} and Markov's inequality in the form of statement~(iv) of \cref{lem:pc_preliminaries} with $\Omega_n'=\Xi_n$: if $\mathbb{E}[\mathbf{1}_{\Xi_n}X_n^2]\le a_n^2$ for random variables $X_n$ and positive numbers $a_n$, then $X_n=O_p(a_n)$ by \eqref{eq:markov}, because $\mathbb{E}[\mathbf{1}_{\Xi_n}|X_n|]\le a_n$ by the Cauchy--Schwarz inequality and $\mathbb{P}(\Xi_n)\to1$.

In $I_2$, conditional on the two graphs, the product $(M_i^{\mathrm{ob}}-\pi N_i^{\mathrm{ob}})(M_i-\pi N_i)$ has mean $\pi(1-\pi)\sum_{j\ne i}E_{ij}E_{ij}^{\mathrm{ob}}$, where the sum is the number of neighbors of unit $i$ in $\bE$ that are also its neighbors in $\bE^{\mathrm{ob}}$. By \eqref{eq:fprime_decomposition}, $I_2$ is therefore close to an average of the variables $\zeta(U_i)$ in which each unit of positive true degree is weighted by the fraction of its true neighbors that are observed. When $\bE^{\mathrm{ob}}$ contains every edge of $\bE$, this fraction is one.

\begin{lemma}\label{lem:super_I2}
Under the setting of \cref{thm:supersampling}, without the relation $E_{ij}^{\mathrm{ob}}\ge E_{ij}$, the term $I_2$ defined in \eqref{eq:super_expansion} satisfies
\begin{align}\label{eq:super_I2}
    I_2=\frac{1}{n}\sum_{i=1}^n\frac{\zeta(U_i)}{N_i}\sum_{j\ne i}E_{ij}E_{ij}^{\mathrm{ob}}
     +O_p\bigl(B\rho_n^{\mathrm{ob}}\bigr)
     +O_p\biggl(B\sqrt{\frac{\rho_n^{\mathrm{ob}}}{n\rho_n}}\biggr),
\end{align}
where $\zeta(U_i)$ is defined in \eqref{eq:fprime_mean} and the summand of unit $i$ is zero when $N_i=0$. If, in addition, $E_{ij}^{\mathrm{ob}}\ge E_{ij}$ for all $i\ne j$, then
\begin{align}\label{eq:super_I2_supergraph}
    I_2=\tau_{\mathrm{AIE}}
     +O_p\bigl(B\rho_n^{\mathrm{ob}}\bigr)
     +O_p\biggl(B\sqrt{\frac{\rho_n^{\mathrm{ob}}}{n\rho_n}}\biggr).
\end{align}
\end{lemma}

\begin{proof}[Proof of \cref{lem:super_I2}]
By \eqref{eq:fprime_decomposition},
\begin{align}\label{eq:super_I2_terms}
    I_2&=\underbrace{\frac{1}{n\pi(1-\pi)}\sum_{i=1}^nc_i(W_i-\pi)(M_i^{\mathrm{ob}}-\pi N_i^{\mathrm{ob}})\biggl(\frac{M_i}{N_i}-\pi\biggr)}_{J_1}\notag\\
    &\qquad+\underbrace{\frac{1}{n\pi(1-\pi)}\sum_{i=1}^nD_i(M_i^{\mathrm{ob}}-\pi N_i^{\mathrm{ob}})\biggl(\frac{M_i}{N_i}-\pi\biggr)}_{J_2}\notag\\
    &\qquad+\underbrace{\frac{1}{n\pi(1-\pi)}\sum_{i=1}^n\zeta(U_i)(M_i^{\mathrm{ob}}-\pi N_i^{\mathrm{ob}})\biggl(\frac{M_i}{N_i}-\pi\biggr)}_{J_3}.
\end{align}
We show that $J_1$ and $J_2$ are $O_p\bigl(B\sqrt{\rho_n^{\mathrm{ob}}/(n\rho_n)}\bigr)$ and that $J_3$ differs from the leading term in \eqref{eq:super_I2} by $O_p(B/\sqrt n)+O_p(B\rho_n^{\mathrm{ob}})+O_p\bigl(B\sqrt{\rho_n^{\mathrm{ob}}/(n\rho_n)}\bigr)$.

The bounds for $J_1$ and $J_2$ use the second moment of $(M_i^{\mathrm{ob}}-\pi N_i^{\mathrm{ob}})(M_i/N_i-\pi)$. By the Cauchy--Schwarz inequality and \eqref{eq:super_exposure_moments}, the conditional mean of $(M_i^{\mathrm{ob}}-\pi N_i^{\mathrm{ob}})^2(M_i-\pi N_i)^2$ given $\bE$, $\bE^{\mathrm{ob}}$, $U$ and $f(\cdot)$ is at most $CN_i^{\mathrm{ob}}N_i$. Since $N_i\ge c_ln\rho_n/4$ on $\Xi_n$, it follows that, on $\Xi_n$,
\begin{align}\label{eq:super_product_moment}
    \mathbb{E}\Biggl[(M_i^{\mathrm{ob}}-\pi N_i^{\mathrm{ob}})^2\biggl(\frac{M_i}{N_i}-\pi\biggr)^2\Biggm|\bE,\bE^{\mathrm{ob}},U,f(\cdot)\Biggr]
    \le\frac{CN_i^{\mathrm{ob}}}{n\rho_n}.
\end{align}

We begin with $J_1$. Since $|c_i(W_i-\pi)|\le2B$, the bound \eqref{eq:super_product_moment} shows that, on $\Xi_n$, the conditional second moment of the summand of unit $i$ in $n\pi(1-\pi)J_1$ is at most $CB^2N_i^{\mathrm{ob}}/(n\rho_n)$.

For two units $i\ne j$, we expand the four sums $M_i^{\mathrm{ob}}-\pi N_i^{\mathrm{ob}}$, $M_i-\pi N_i$, $M_j^{\mathrm{ob}}-\pi N_j^{\mathrm{ob}}$ and $M_j-\pi N_j$ by \eqref{eq:super_centered_sums} and take the conditional mean of the product of $(W_i-\pi)(W_j-\pi)$ and these four sums term by term. Conditional on $\bE$, $\bE^{\mathrm{ob}}$, $U$ and $f(\cdot)$, the treatments are independent, so a product of the variables $W_k-\pi$ has mean zero unless every variable in it appears at least twice. The variable $W_i-\pi$ appears in the two sums for unit $j$ only in the terms $E_{ij}^{\mathrm{ob}}(W_i-\pi)$ and $E_{ij}(W_i-\pi)$, and the same holds with $i$ and $j$ exchanged. As in the proof of \cref{lem:pc_I2}, the only products that can have nonzero mean are therefore $(W_i-\pi)^3(W_j-\pi)^3$, with mean $\pi^2(1-\pi)^2(1-2\pi)^2$, and $(W_i-\pi)^2(W_j-\pi)^2(W_k-\pi)^2$ with $k\ne i,j$, with mean $\pi^3(1-\pi)^3$. In a product of the second kind, one of the two sums for unit $i$ contributes its term with index $j$ and the other its term with index $k$, and likewise for unit $j$. We obtain
\begin{align*}
    &\mathbb{E}\bigl[(W_i-\pi)(W_j-\pi)(M_i^{\mathrm{ob}}-\pi N_i^{\mathrm{ob}})(M_i-\pi N_i)(M_j^{\mathrm{ob}}-\pi N_j^{\mathrm{ob}})(M_j-\pi N_j)\mid\bE,\bE^{\mathrm{ob}},U,f(\cdot)\bigr]\\
    &\qquad=E_{ij}E_{ij}^{\mathrm{ob}}\pi^2(1-\pi)^2(1-2\pi)^2
      +\pi^3(1-\pi)^3\sum_{k\ne i,j}\bigl(E_{ij}^{\mathrm{ob}}E_{ik}+E_{ij}E_{ik}^{\mathrm{ob}}\bigr)\bigl(E_{ij}^{\mathrm{ob}}E_{jk}+E_{ij}E_{jk}^{\mathrm{ob}}\bigr).
\end{align*}
The right-hand side is nonnegative. The second factor in the sum over $k$ is at most two, so the right-hand side is at most $E_{ij}+2\sum_{k\ne i,j}(E_{ij}^{\mathrm{ob}}E_{ik}+E_{ij}E_{ik}^{\mathrm{ob}})$. On $\Xi_n$, we also have $N_iN_j\ge(c_ln\rho_n/4)^2$ and $|c_ic_j|\le4B^2$. Adding the bounds for the $n$ summands and for the pairs $i\ne j$ and taking expectations, we obtain from \eqref{eq:super_edge_moments}
\begin{align*}
    \mathbb{E}\bigl[\mathbf{1}_{\Xi_n}\{n\pi(1-\pi)J_1\}^2\bigr]
    &\le\frac{CB^2}{n\rho_n}\sum_{i=1}^n\mathbb{E}\bigl[N_i^{\mathrm{ob}}\bigr]
      +\frac{CB^2}{n^2\rho_n^2}\sum_{i\ne j}\mathbb{E}\biggl[E_{ij}+2\sum_{k\ne i,j}\bigl(E_{ij}^{\mathrm{ob}}E_{ik}+E_{ij}E_{ik}^{\mathrm{ob}}\bigr)\biggr]\\
    &\le CB^2\biggl(\frac{n\rho_n^{\mathrm{ob}}}{\rho_n}+\frac{1}{\rho_n}\biggr).
\end{align*}
The right-hand side is at most $CB^2n\rho_n^{\mathrm{ob}}/\rho_n$ for all sufficiently large $n$, because $n\rho_n^{\mathrm{ob}}\to\infty$. By \eqref{eq:markov},
\begin{align}\label{eq:super_J1_bound}
    J_1=O_p\biggl(B\sqrt{\frac{\rho_n^{\mathrm{ob}}}{n\rho_n}}\biggr).
\end{align}

For $J_2$, recall from statement~(v) of \cref{lem:super_preliminaries} that the variables $D_i$ are independent with mean zero conditional on $\bE$, $\bE^{\mathrm{ob}}$, $U$ and the treatments, and that $M_i^{\mathrm{ob}}-\pi N_i^{\mathrm{ob}}$ and $M_i/N_i$ are functions of $\bE$, $\bE^{\mathrm{ob}}$ and the treatments. The products of two different summands therefore have mean zero. Since $|D_i|\le2B$, \eqref{eq:super_product_moment} and \eqref{eq:super_edge_moments} give
\begin{align*}
    \mathbb{E}\bigl[\mathbf{1}_{\Xi_n}\{n\pi(1-\pi)J_2\}^2\bigr]
    =\sum_{i=1}^n\mathbb{E}\Biggl[\mathbf{1}_{\Xi_n}D_i^2(M_i^{\mathrm{ob}}-\pi N_i^{\mathrm{ob}})^2\biggl(\frac{M_i}{N_i}-\pi\biggr)^2\Biggr]
    \le\frac{CB^2n\rho_n^{\mathrm{ob}}}{\rho_n}.
\end{align*}
By \eqref{eq:markov},
\begin{align}\label{eq:super_J2_bound}
    J_2=O_p\biggl(B\sqrt{\frac{\rho_n^{\mathrm{ob}}}{n\rho_n}}\biggr).
\end{align}

We turn to the term $J_3$ in \eqref{eq:super_I2_terms}. On $\Xi_n$, every $N_i$ is positive, and \eqref{eq:super_centered_sums} gives
\begin{align*}
    (M_i^{\mathrm{ob}}-\pi N_i^{\mathrm{ob}})\biggl(\frac{M_i}{N_i}-\pi\biggr)
    =\frac{1}{N_i}\sum_{j\ne i}E_{ij}E_{ij}^{\mathrm{ob}}(W_j-\pi)^2
     +\frac{1}{N_i}\sum_{\substack{j,k\ne i\\ j\ne k}}E_{ij}^{\mathrm{ob}}E_{ik}(W_j-\pi)(W_k-\pi).
\end{align*}
We substitute this identity into $J_3$ and exchange the order of summation in the second sum. On $\Xi_n$, this gives
\begin{align}\label{eq:super_J3_split}
    J_3&=\underbrace{\frac{1}{n\pi(1-\pi)}\sum_{i=1}^n\frac{\zeta(U_i)}{N_i}\sum_{j\ne i}E_{ij}E_{ij}^{\mathrm{ob}}(W_j-\pi)^2}_{J_4}\notag\\
    &\qquad+\underbrace{\frac{1}{n\pi(1-\pi)}\sum_{j\ne k}(W_j-\pi)(W_k-\pi)\sum_{i\ne j,k}\frac{E_{ij}^{\mathrm{ob}}E_{ik}\zeta(U_i)}{N_i}}_{J_5}.
\end{align}
We treat $J_4$ and $J_5$ separately.

Separating the mean $\pi(1-\pi)$ of $(W_j-\pi)^2$, we write
\begin{align}\label{eq:super_J4}
    J_4=\frac{1}{n}\sum_{i=1}^n\frac{\zeta(U_i)}{N_i}\sum_{j\ne i}E_{ij}E_{ij}^{\mathrm{ob}}
     +\frac{1}{n\pi(1-\pi)}\sum_{j=1}^n\bigl((W_j-\pi)^2-\pi(1-\pi)\bigr)\sum_{i\ne j}\frac{E_{ij}E_{ij}^{\mathrm{ob}}\zeta(U_i)}{N_i}.
\end{align}
The first term is the leading term in \eqref{eq:super_I2}. Conditional on $\bE$, $\bE^{\mathrm{ob}}$ and $U$, the variables $(W_j-\pi)^2-\pi(1-\pi)$ are independent with mean zero, and they are bounded by one in absolute value. On $\Xi_n$, the inner sum over $i\ne j$ in \eqref{eq:super_J4} is at most $4BN_j/(c_ln\rho_n)\le8B/c_l$ in absolute value, because $|\zeta(U_i)|\le B$, $E_{ij}E_{ij}^{\mathrm{ob}}\le E_{ij}$ and $c_ln\rho_n/4\le N_i\le2n\rho_n$ for every $i$. Hence
\begin{align*}
    \mathbb{E}\Biggl[\mathbf{1}_{\Xi_n}\biggl(\sum_{j=1}^n\bigl((W_j-\pi)^2-\pi(1-\pi)\bigr)\sum_{i\ne j}\frac{E_{ij}E_{ij}^{\mathrm{ob}}\zeta(U_i)}{N_i}\biggr)^2\Biggr]
    \le CB^2n.
\end{align*}
By \eqref{eq:markov}, the sum over $j$ in \eqref{eq:super_J4} is $O_p(B\sqrt n)$. It enters $J_4$ with the factor $1/\{n\pi(1-\pi)\}$, so that
\begin{align}\label{eq:super_J4_bound}
    J_4=\frac{1}{n}\sum_{i=1}^n\frac{\zeta(U_i)}{N_i}\sum_{j\ne i}E_{ij}E_{ij}^{\mathrm{ob}}
     +O_p\biggl(\frac{B}{\sqrt n}\biggr).
\end{align}

We turn to the term $J_5$ in \eqref{eq:super_J3_split}. By \eqref{eq:union_quadratic_form}, applied conditionally on $\bE$, $\bE^{\mathrm{ob}}$ and $U$ with $z_{jk}$ equal to $1/\{n\pi(1-\pi)\}$ times the inner sum over $i$, the conditional second moment of $J_5$ is at most
\begin{align*}
    \frac{2}{n^2}\sum_{j\ne k}\biggl(\sum_{i\ne j,k}\frac{E_{ij}^{\mathrm{ob}}E_{ik}\zeta(U_i)}{N_i}\biggr)^2.
\end{align*}
On $\Xi_n$, the inner sum is at most $CB(n\rho_n)^{-1}\sum_{i\ne j,k}E_{ij}^{\mathrm{ob}}E_{ik}$ in absolute value. We expand the square of $\sum_{i\ne j,k}E_{ij}^{\mathrm{ob}}E_{ik}$ into a sum over two indices $i$ and $m$ and apply \eqref{eq:super_edge_moments}. A term with $m=i$ is $E_{ij}^{\mathrm{ob}}E_{ik}$, with mean at most $\rho_n^{\mathrm{ob}}\rho_n$, and a term with $m\ne i$ involves four distinct pairs of units, so its mean is at most $(\rho_n^{\mathrm{ob}})^2\rho_n^2$. We find that
\begin{align*}
    \mathbb{E}\bigl[\mathbf{1}_{\Xi_n}J_5^2\bigr]
    \le\frac{CB^2}{n^4\rho_n^2}\sum_{j\ne k}\sum_{i,m\ne j,k}\mathbb{E}\bigl[E_{ij}^{\mathrm{ob}}E_{ik}E_{mj}^{\mathrm{ob}}E_{mk}\bigr]
    \le CB^2\biggl(\frac{\rho_n^{\mathrm{ob}}}{n\rho_n}+\bigl(\rho_n^{\mathrm{ob}}\bigr)^2\biggr).
\end{align*}
By \eqref{eq:markov},
\begin{align}\label{eq:super_J5_bound}
    J_5=O_p\bigl(B\rho_n^{\mathrm{ob}}\bigr)
     +O_p\biggl(B\sqrt{\frac{\rho_n^{\mathrm{ob}}}{n\rho_n}}\biggr).
\end{align}
Combining \eqref{eq:super_I2_terms} and \eqref{eq:super_J3_split} with \eqref{eq:super_J1_bound}, \eqref{eq:super_J2_bound}, \eqref{eq:super_J4_bound} and \eqref{eq:super_J5_bound}, we obtain \eqref{eq:super_I2}, because the term $O_p(B/\sqrt n)$ in \eqref{eq:super_J4_bound} is $O_p(B\rho_n^{\mathrm{ob}})$ by $\sqrt n\,\rho_n^{\mathrm{ob}}\to\infty$.

Suppose now that $E_{ij}^{\mathrm{ob}}\ge E_{ij}$ for all $i\ne j$. Then $E_{ij}E_{ij}^{\mathrm{ob}}=E_{ij}$, so $\sum_{j\ne i}E_{ij}E_{ij}^{\mathrm{ob}}=N_i$, and on $\Xi_n$ the leading term in \eqref{eq:super_I2} is the average of $\zeta(U_1),\ldots,\zeta(U_n)$. Combining \eqref{eq:super_I2} and \eqref{eq:super_zeta_average}, we obtain \eqref{eq:super_I2_supergraph}, because $\mathbb{P}(\Xi_n)\to1$ and the term $O_p(B/\sqrt n)$ in \eqref{eq:super_zeta_average} is $O_p(B\rho_n^{\mathrm{ob}})$.
\end{proof}

The term $I_3$ in \eqref{eq:super_expansion} contains the coefficients $\hat\beta_k^{\mathrm{ob}}$. They are computed from $\bE^{\mathrm{ob}}$ and the treatments alone, so \cref{lem:beta_bound} applies to them with $\bE^{\mathrm{ob}}$ in the role of $\bE$. The other factors of $I_3$ involve the true graph through $M_i/N_i$, and we bound them using the degree bounds on $\Xi_n$.

\begin{lemma}\label{lem:super_I3}
Under the setting of \cref{thm:supersampling}, without the relation $E_{ij}^{\mathrm{ob}}\ge E_{ij}$, the term $I_3$ defined in \eqref{eq:super_expansion} satisfies
\begin{align}\label{eq:super_I3}
    I_3=O_p\bigl(B\rho_n^{\mathrm{ob}}\bigr).
\end{align}
\end{lemma}

\begin{proof}[Proof of \cref{lem:super_I3}]
\Cref{assump:random_graph_graphon,assump:graphon} hold for $\bE^{\mathrm{ob}}$, and parts~(ii) and~(iii) of \cref{assump:independence} hold for $(\bE,\bE^{\mathrm{ob}})$ and hence for $\bE^{\mathrm{ob}}$. \Cref{lem:beta_bound}, applied to $\bE^{\mathrm{ob}}$, therefore gives $\hat\beta_k^{\mathrm{ob}}=O_p(\sqrt n\,\rho_n^{\mathrm{ob}})$ for $k=1,\ldots,r$. Since $r$ is fixed, it suffices to show that, for every $k$,
\begin{align}\label{eq:super_I3_sum}
    \sum_{i=1}^n\hat\psi_k^{\mathrm{ob}}(U_i)\biggl(\frac{M_i}{N_i}-\pi\biggr)f_i'(W_i,\pi)=O_p(B\sqrt n).
\end{align}
By \eqref{eq:fprime_decomposition}, the sum on the left-hand side is equal to
\begin{align}\label{eq:super_I3_terms}
    &\underbrace{\sum_{i=1}^nc_i(W_i-\pi)\hat\psi_k^{\mathrm{ob}}(U_i)\biggl(\frac{M_i}{N_i}-\pi\biggr)}_{J_6}
    +\underbrace{\sum_{i=1}^nD_i\hat\psi_k^{\mathrm{ob}}(U_i)\biggl(\frac{M_i}{N_i}-\pi\biggr)}_{J_7}\notag\\
    &\qquad+\underbrace{\sum_{i=1}^n\zeta(U_i)\hat\psi_k^{\mathrm{ob}}(U_i)\biggl(\frac{M_i}{N_i}-\pi\biggr)}_{J_8}.
\end{align}
The eigenvector $\hat\psi_k^{\mathrm{ob}}$ is a function of $\bE^{\mathrm{ob}}$. On $\Xi_n$, the normalization $\sum_{i=1}^n\hat\psi_k^{\mathrm{ob}}(U_i)^2=n$ and the bound $\min_iN_i\ge c_ln\rho_n/4$ give
\begin{align}\label{eq:super_psi_sums}
    \sum_{i=1}^n\frac{\hat\psi_k^{\mathrm{ob}}(U_i)^2}{N_i}\le\frac{C}{\rho_n}
    \qquad\text{and}\qquad
    \sum_{i=1}^n\frac{\hat\psi_k^{\mathrm{ob}}(U_i)^2}{N_i^2}\le\frac{C}{n\rho_n^2}.
\end{align}

We begin with $J_6$ and condition on $\bE$, $\bE^{\mathrm{ob}}$, $U$ and $f(\cdot)$. The treatment $W_i$ is independent of $M_i$, so the conditional second moment of $(W_i-\pi)(M_i-\pi N_i)$ is $\pi^2(1-\pi)^2N_i\le N_i$. For $i\ne j$, we expand $M_i-\pi N_i$ and $M_j-\pi N_j$ by \eqref{eq:super_centered_sums}. The only product with nonzero mean is $(W_i-\pi)^2(W_j-\pi)^2$, so
\begin{align*}
    \mathbb{E}\bigl[(W_i-\pi)(M_i-\pi N_i)(W_j-\pi)(M_j-\pi N_j)\mid\bE,\bE^{\mathrm{ob}},U,f(\cdot)\bigr]
    =E_{ij}\pi^2(1-\pi)^2
    \le E_{ij}.
\end{align*}
Since $|c_i|\le2B$, on $\Xi_n$ the conditional second moment of $J_6$ is at most
\begin{align}\label{eq:super_J6}
    4B^2\sum_{i=1}^n\frac{\hat\psi_k^{\mathrm{ob}}(U_i)^2}{N_i}
    +4B^2\sum_{i\ne j}\frac{E_{ij}\bigl|\hat\psi_k^{\mathrm{ob}}(U_i)\hat\psi_k^{\mathrm{ob}}(U_j)\bigr|}{N_iN_j}
    \le8B^2\sum_{i=1}^n\frac{\hat\psi_k^{\mathrm{ob}}(U_i)^2}{N_i},
\end{align}
where the inequality uses $\sum_{j\ne i}E_{ij}=N_i$ and
\begin{align*}
    \frac{2\bigl|\hat\psi_k^{\mathrm{ob}}(U_i)\hat\psi_k^{\mathrm{ob}}(U_j)\bigr|}{N_iN_j}
    \le\frac{\hat\psi_k^{\mathrm{ob}}(U_i)^2}{N_i^2}+\frac{\hat\psi_k^{\mathrm{ob}}(U_j)^2}{N_j^2}.
\end{align*}
By \eqref{eq:super_psi_sums}, the right-hand side of \eqref{eq:super_J6} is at most $CB^2/\rho_n$ on $\Xi_n$, so $\mathbb{E}[\mathbf{1}_{\Xi_n}J_6^2]\le CB^2/\rho_n$.

For $J_7$, the products of two different summands have mean zero, because the variables $D_i$ are independent with mean zero conditional on $\bE$, $\bE^{\mathrm{ob}}$, $U$ and the treatments. Since $|D_i|\le2B$ and the conditional second moment of $M_i-\pi N_i$ is at most $N_i$, \eqref{eq:super_psi_sums} gives
\begin{align*}
    \mathbb{E}\bigl[\mathbf{1}_{\Xi_n}J_7^2\bigr]
    \le4B^2\,\mathbb{E}\biggl[\mathbf{1}_{\Xi_n}\sum_{i=1}^n\frac{\hat\psi_k^{\mathrm{ob}}(U_i)^2}{N_i}\biggr]
    \le\frac{CB^2}{\rho_n}.
\end{align*}
Since $1/\rho_n\le n$ for all sufficiently large $n$, \eqref{eq:markov} gives
\begin{align}\label{eq:super_J67_bound}
    J_6=O_p(B\sqrt n)
    \qquad\text{and}\qquad
    J_7=O_p(B\sqrt n).
\end{align}

We turn to the term $J_8$ in \eqref{eq:super_I3_terms}. By \eqref{eq:super_centered_sums}, on $\Xi_n$,
\begin{align*}
    J_8=\sum_{j=1}^n(W_j-\pi)\sum_{i\ne j}\frac{E_{ij}\zeta(U_i)\hat\psi_k^{\mathrm{ob}}(U_i)}{N_i}.
\end{align*}
By \eqref{eq:union_linear_form}, applied conditionally on $\bE$, $\bE^{\mathrm{ob}}$ and $U$, the conditional second moment of $J_8$ is $\pi(1-\pi)$ times the squared Euclidean norm of the product of $\bE$ and the vector with entries $\zeta(U_i)\hat\psi_k^{\mathrm{ob}}(U_i)/N_i$, and hence at most
\begin{align*}
    \|\bE\|_{\op}^2\sum_{i=1}^n\frac{\zeta(U_i)^2\hat\psi_k^{\mathrm{ob}}(U_i)^2}{N_i^2}.
\end{align*}
On $\Xi_n$, this is at most $(2n\rho_n)^2\,CB^2/(n\rho_n^2)=CB^2n$, by \eqref{eq:super_opnorm}, $|\zeta(U_i)|\le B$ and \eqref{eq:super_psi_sums}. Hence $\mathbb{E}[\mathbf{1}_{\Xi_n}J_8^2]\le CB^2n$, and \eqref{eq:markov} gives
\begin{align}\label{eq:super_J8_bound}
    J_8=O_p(B\sqrt n).
\end{align}
Combining \eqref{eq:super_I3_terms}, \eqref{eq:super_J67_bound} and \eqref{eq:super_J8_bound}, we obtain \eqref{eq:super_I3_sum}, and \eqref{eq:super_I3} follows.
\end{proof}

The term $I_4$ in \eqref{eq:super_expansion} contains the remainders of the Taylor expansions, which are quadratic in $M_i/N_i-\pi$, with the weights $\hat\gamma_i^{\mathrm{ob}}$ computed from the observed graph.

\begin{lemma}\label{lem:super_I4}
Under the setting of \cref{thm:supersampling}, without the relation $E_{ij}^{\mathrm{ob}}\ge E_{ij}$, the term $I_4$ defined in \eqref{eq:super_expansion}, with the weights $\hat\gamma_i^{\mathrm{ob}}$ defined in \eqref{eq:super_weight}, satisfies
\begin{align}\label{eq:super_I4}
    I_4=O_p\biggl(\frac{B\sqrt{\rho_n^{\mathrm{ob}}}}{\sqrt n\,\rho_n}\biggr).
\end{align}
\end{lemma}

\begin{proof}[Proof of \cref{lem:super_I4}]
On $\Xi_n$, every $N_i$ is positive, so $Y_i=f_i(W_i,M_i/N_i)$ with $M_i/N_i\in[0,1]$, and Taylor's theorem and \cref{assump:smoothness} give
\begin{align*}
    \Biggl|Y_i-f_i(W_i,\pi)-f_i'(W_i,\pi)\biggl(\frac{M_i}{N_i}-\pi\biggr)\Biggr|\le\frac{B}{2}\biggl(\frac{M_i}{N_i}-\pi\biggr)^2.
\end{align*}
By the Cauchy--Schwarz inequality applied to the sum over $i$, on $\Xi_n$,
\begin{align}\label{eq:super_I4_cs}
    |I_4|\le\frac{B}{2n}\biggl(\sum_{i=1}^n\bigl(\hat\gamma_i^{\mathrm{ob}}\bigr)^2\biggr)^{1/2}\Biggl(\sum_{i=1}^n\biggl(\frac{M_i}{N_i}-\pi\biggr)^4\Biggr)^{1/2}.
\end{align}

We bound the two sums in \eqref{eq:super_I4_cs} in turn. The bound \eqref{eq:pc_weight_norm}, applied to the weights computed from $\bE^{\mathrm{ob}}$, is
\begin{align*}
    \sum_{i=1}^n\bigl(\hat\gamma_i^{\mathrm{ob}}\bigr)^2\le\frac{1}{\pi^2(1-\pi)^2}\sum_{i=1}^n(M_i^{\mathrm{ob}}-\pi N_i^{\mathrm{ob}})^2.
\end{align*}
The second moment of $M_i^{\mathrm{ob}}-\pi N_i^{\mathrm{ob}}$ is $\pi(1-\pi)\mathbb{E}[N_i^{\mathrm{ob}}]\le n\rho_n^{\mathrm{ob}}$, so $\mathbb{E}[\sum_{i=1}^n(\hat\gamma_i^{\mathrm{ob}})^2]\le Cn^2\rho_n^{\mathrm{ob}}$.

For the sum of the fourth powers, \eqref{eq:super_exposure_moments} shows that, on $\Xi_n$,
\begin{align*}
    \mathbb{E}\Biggl[\biggl(\frac{M_i}{N_i}-\pi\biggr)^4\Biggm|\bE,\bE^{\mathrm{ob}}\Biggr]
    \le\frac{C}{N_i^2}
    \le\frac{C}{n^2\rho_n^2}.
\end{align*}
Hence $\mathbb{E}[\mathbf{1}_{\Xi_n}\sum_{i=1}^n(M_i/N_i-\pi)^4]\le C/(n\rho_n^2)$.

By the Cauchy--Schwarz inequality for expectations, the expectation of $\mathbf{1}_{\Xi_n}$ times the right-hand side of \eqref{eq:super_I4_cs} is at most
\begin{align*}
    \frac{B}{2n}\bigl(Cn^2\rho_n^{\mathrm{ob}}\bigr)^{1/2}\biggl(\frac{C}{n\rho_n^2}\biggr)^{1/2}
    =\frac{CB\sqrt{\rho_n^{\mathrm{ob}}}}{\sqrt n\,\rho_n},
\end{align*}
and \eqref{eq:super_I4} follows from \eqref{eq:markov}.
\end{proof}

It remains to apply \cref{lem:zeroth_order} to the term $I_1$ in \eqref{eq:super_expansion} and to combine the result with \cref{lem:super_I2,lem:super_I3,lem:super_I4}. The relation $E_{ij}^{\mathrm{ob}}\ge E_{ij}$ enters through \eqref{eq:super_I2_supergraph}.

\begin{proof}[Proof of \cref{thm:supersampling}]
Combining \eqref{eq:super_expansion} with \eqref{eq:super_I2_supergraph}, \eqref{eq:super_I3} and \eqref{eq:super_I4}, we obtain
\begin{align}\label{eq:super_thm_expansion}
    \hat{\tau}^{\mathrm{PC}}_{\mathrm{AIE}}(\bE^{\mathrm{ob}})-\tau_{\mathrm{AIE}}
    =I_1+O_p\bigl(B\rho_n^{\mathrm{ob}}\bigr)
     +O_p\biggl(B\sqrt{\frac{\rho_n^{\mathrm{ob}}}{n\rho_n}}\biggr)
     +O_p\biggl(\frac{B\sqrt{\rho_n^{\mathrm{ob}}}}{\sqrt n\,\rho_n}\biggr).
\end{align}
The three $O_p$ terms are $o_p\bigl(\sqrt{\rho_n^{\mathrm{ob}}}\bigr)$. For the term $O_p(B\rho_n^{\mathrm{ob}})$, this holds because $\rho_n^{\mathrm{ob}}\to0$ by \cref{assump:graphon} for $\bE^{\mathrm{ob}}$. The other two terms are $\sqrt{\rho_n^{\mathrm{ob}}}$ times $O_p(B/\sqrt{n\rho_n})$ and $O_p(B/(\sqrt n\,\rho_n))$, which tend to zero in probability because $\sqrt n\,\rho_n\to\infty$ by the condition $\liminf\log\rho_n/{\log n}>-1/2$ on the true graph.

For the term $I_1$, we apply \cref{lem:zeroth_order} with $\tilde{\bE}=\bE^{\mathrm{ob}}$. Under \cref{assump:two_random_graph}, \cref{assump:random_graph_graphon} holds for $\bE^{\mathrm{ob}}$ with $G^{\mathrm{ob}}$ and $\rho_n^{\mathrm{ob}}$. By the conditions of \cref{thm:supersampling}, \cref{assump:graphon} holds for $\bE^{\mathrm{ob}}$, \cref{assump:smoothness} holds, and \cref{assump:independence} holds for the pair $(\bE,\bE^{\mathrm{ob}})$, which contains $\bE^{\mathrm{ob}}$. The weights in the lemma are then the weights $\hat\gamma_i^{\mathrm{ob}}$ in \eqref{eq:super_weight}, the sparsity level is $\rho_n^{\mathrm{ob}}$, and the variance is $(\sigma_{\mathrm{AIE}}^{\mathrm{ob}})^2$ in \cref{thm:supersampling}, which is positive by assumption. Hence
\begin{align*}
    \frac{I_1}{\sqrt{\rho_n^{\mathrm{ob}}}\,\sigma_{\mathrm{AIE}}^{\mathrm{ob}}}\Rightarrow\mathcal{N}(0,1).
\end{align*}
Together with \eqref{eq:super_thm_expansion}, Slutsky's theorem gives the first limit in \cref{thm:supersampling}.

For the second limit, we compare $\bar{\tau}_{\mathrm{AIE}}$ with $\tau_{\mathrm{AIE}}$. By statement~(v) of \cref{lem:super_preliminaries}, $\bar{\tau}_{\mathrm{AIE}}-\tau_{\mathrm{AIE}}=O_p(B/\sqrt{n\rho_n})$. This is $o_p\bigl(\sqrt{\rho_n^{\mathrm{ob}}}\bigr)$, because $n\rho_n\rho_n^{\mathrm{ob}}=(\sqrt n\,\rho_n)(\sqrt n\,\rho_n^{\mathrm{ob}})\to\infty$. The second limit follows from the first by Slutsky's theorem.
\end{proof}

\subsection{Proof of \crefpdf{Corollary}{cor:imperfect_supersampling}}\label{proof:cor_imperfect_supersampling}

Under the setting of \cref{cor:imperfect_supersampling}, all conditions of \cref{thm:supersampling} hold except the relation $E_{ij}^{\mathrm{ob}}\ge E_{ij}$, so \cref{lem:super_preliminaries,lem:super_I2,lem:super_I3,lem:super_I4} apply. In Appendix~\ref{proof:thm_supersampling}, the relation is used only to pass from \eqref{eq:super_I2} to \eqref{eq:super_I2_supergraph}: under the relation, every neighbor of a unit in $\bE$ is also its neighbor in $\bE^{\mathrm{ob}}$. Recall from \cref{sec:supersampling} that $\deg_{\mathrm{miss}}(i)=\sum_{j\ne i}E_{ij}(1-E_{ij}^{\mathrm{ob}})$ is the number of neighbors of unit $i$ in $\bE$ that are not its neighbors in $\bE^{\mathrm{ob}}$, so that
\begin{align}\label{eq:super_common_neighbors}
    \sum_{j\ne i}E_{ij}E_{ij}^{\mathrm{ob}}=N_i-\deg_{\mathrm{miss}}(i).
\end{align}
In the leading term in \eqref{eq:super_I2}, a unit $i$ of positive degree in $\bE$ therefore has the weight $1-\deg_{\mathrm{miss}}(i)/N_i$ in place of one, and the term changes by at most $B$ times the average of $\deg_{\mathrm{miss}}(i)/N_i$ over the units. The condition on the missing edges in \cref{cor:imperfect_supersampling} states that this average is $o_p\bigl(\sqrt{\rho_n^{\mathrm{ob}}}\bigr)$, and the limits in the corollary are normalized by $\sqrt{\rho_n^{\mathrm{ob}}}$. The proof of the corollary therefore follows that of \cref{thm:supersampling}, with the condition on the missing edges in place of the relation $E_{ij}^{\mathrm{ob}}\ge E_{ij}$.

\begin{proof}[Proof of \cref{cor:imperfect_supersampling}]
We first compare the leading term in \eqref{eq:super_I2} with $\tau_{\mathrm{AIE}}$. On $\Xi_n$, every $N_i$ is positive, and \eqref{eq:super_common_neighbors} and the bound $|\zeta(U_i)|\le B$ give
\begin{align*}
    \biggl|\frac{1}{n}\sum_{i=1}^n\frac{\zeta(U_i)}{N_i}\sum_{j\ne i}E_{ij}E_{ij}^{\mathrm{ob}}-\frac{1}{n}\sum_{i=1}^n\zeta(U_i)\biggr|
    =\biggl|\frac{1}{n}\sum_{i=1}^n\zeta(U_i)\frac{\deg_{\mathrm{miss}}(i)}{N_i}\biggr|
    \le\frac{B}{n}\sum_{i=1}^n\frac{\deg_{\mathrm{miss}}(i)}{N_i}.
\end{align*}
The right-hand side is $o_p\bigl(\sqrt{\rho_n^{\mathrm{ob}}}\bigr)$ by the condition on the missing edges. By \eqref{eq:super_zeta_average}, the average of $\zeta(U_1),\ldots,\zeta(U_n)$ is $\tau_{\mathrm{AIE}}+O_p(B/\sqrt n)$, and this error is also $o_p\bigl(\sqrt{\rho_n^{\mathrm{ob}}}\bigr)$, because $n\rho_n^{\mathrm{ob}}\to\infty$. Since $\mathbb{P}(\Xi_n)\to1$, it follows that
\begin{align}\label{eq:super_cor_leading}
    \frac{1}{n}\sum_{i=1}^n\frac{\zeta(U_i)}{N_i}\sum_{j\ne i}E_{ij}E_{ij}^{\mathrm{ob}}
    =\tau_{\mathrm{AIE}}+o_p\Bigl(\sqrt{\rho_n^{\mathrm{ob}}}\Bigr).
\end{align}

Combining \eqref{eq:super_expansion} with \eqref{eq:super_I2}, \eqref{eq:super_cor_leading}, \eqref{eq:super_I3} and \eqref{eq:super_I4}, we obtain
\begin{align}\label{eq:super_cor_expansion}
    \hat{\tau}^{\mathrm{PC}}_{\mathrm{AIE}}(\bE^{\mathrm{ob}})-\tau_{\mathrm{AIE}}
    =I_1+o_p\Bigl(\sqrt{\rho_n^{\mathrm{ob}}}\Bigr)
     +O_p\bigl(B\rho_n^{\mathrm{ob}}\bigr)
     +O_p\biggl(B\sqrt{\frac{\rho_n^{\mathrm{ob}}}{n\rho_n}}\biggr)
     +O_p\biggl(\frac{B\sqrt{\rho_n^{\mathrm{ob}}}}{\sqrt n\,\rho_n}\biggr).
\end{align}
The three $O_p$ terms are those in \eqref{eq:super_thm_expansion}, and they are $o_p\bigl(\sqrt{\rho_n^{\mathrm{ob}}}\bigr)$ because $\rho_n^{\mathrm{ob}}\to0$ and $\sqrt n\,\rho_n\to\infty$.

For the term $I_1$, we apply \cref{lem:zeroth_order} with $\tilde{\bE}=\bE^{\mathrm{ob}}$. Under \cref{assump:two_random_graph}, \cref{assump:random_graph_graphon} holds for $\bE^{\mathrm{ob}}$ with $G^{\mathrm{ob}}$ and $\rho_n^{\mathrm{ob}}$. By the conditions of \cref{cor:imperfect_supersampling}, \cref{assump:graphon} holds for $\bE^{\mathrm{ob}}$, \cref{assump:smoothness} holds, \cref{assump:independence} holds for the pair $(\bE,\bE^{\mathrm{ob}})$, which contains $\bE^{\mathrm{ob}}$, and the variance $(\sigma_{\mathrm{AIE}}^{\mathrm{ob}})^2$ is positive. Hence
\begin{align*}
    \frac{I_1}{\sqrt{\rho_n^{\mathrm{ob}}}\,\sigma_{\mathrm{AIE}}^{\mathrm{ob}}}\Rightarrow\mathcal{N}(0,1).
\end{align*}
Together with \eqref{eq:super_cor_expansion}, Slutsky's theorem gives the first limit in \cref{cor:imperfect_supersampling}.

For the second limit, we compare $\bar{\tau}_{\mathrm{AIE}}$ with $\tau_{\mathrm{AIE}}$. By statement~(v) of \cref{lem:super_preliminaries}, $\bar{\tau}_{\mathrm{AIE}}-\tau_{\mathrm{AIE}}=O_p(B/\sqrt{n\rho_n})$. This is $o_p\bigl(\sqrt{\rho_n^{\mathrm{ob}}}\bigr)$, because $n\rho_n\rho_n^{\mathrm{ob}}=(\sqrt n\,\rho_n)(\sqrt n\,\rho_n^{\mathrm{ob}})\to\infty$. The second limit follows from the first by Slutsky's theorem.
\end{proof}

\subsection{Estimators Computed from Two Graphs}\label{appendix:two_graphs}

The estimators that Algorithm~\ref{alg:pc_balancing_estimator} computes from two graphs differ through the neighbor counts and through the selected eigenvectors. When the adjacency matrices are close in operator norm and one of the graphs has a low-rank graphon, the eigenvectors selected for the two graphs span nearby subspaces (\cref{lem:two_graphs_spectrum}), and this gives a bound on the difference of the two estimators (\cref{lem:two_graphs}). In this subsection, a graph on the $n$ units is a symmetric $n\times n$ matrix with entries in $\{0,1\}$ and zero diagonal, $O_p$ and $o_p$ refer to $n\to\infty$, and we write $\|\cdot\|_F$ for the Frobenius norm of a matrix.

Algorithm~\ref{alg:pc_balancing_estimator} selects the eigenvectors with the $r$ largest absolute eigenvalues. When a graphon has eigenvalues of both signs, these need not be consecutive in algebraic order among the eigenvalues of the adjacency matrix, and the Davis--Kahan theorem in the form of \citet{yu2015useful}, which concerns consecutive eigenvalues, does not apply to them directly. The next lemma compares the spans of the eigenvectors selected for two matrices when the selected eigenvalues are separated from the others in absolute value.

\begin{lemma}[$\sin\Theta$ theorem of \citealp{davis1970rotation}]\label{lem:union_projection}
Let $Z$ and $Z'$ be symmetric $n\times n$ matrices, and let $1\le r<n$. We write $s_1(Z)\ge\cdots\ge s_n(Z)$ for the absolute values of the eigenvalues of $Z$, and $s_1(Z')\ge\cdots\ge s_n(Z')$ for those of $Z'$. Let $P$ be the orthogonal projection onto the span of $r$ orthonormal eigenvectors of $Z$ whose eigenvalues have the absolute values $s_1(Z),\ldots,s_r(Z)$, and let $P'$ be defined in the same way for $Z'$. If $s_{r+1}(Z)<s_r(Z')$, then
\begin{align*}
    \|P'-PP'\|_{\op}\le\frac{\|Z'-Z\|_{\op}}{s_r(Z')-s_{r+1}(Z)}.
\end{align*}
\end{lemma}

The lemma is the $\sin\Theta$ theorem applied to the following two sets of eigenvalues. The eigenvalues of $Z$ that are not selected lie in the interval $[-s_{r+1}(Z),s_{r+1}(Z)]$, and the selected eigenvalues of $Z'$ lie outside the interval $(-s_r(Z'),s_r(Z'))$, which is the first interval enlarged by $s_r(Z')-s_{r+1}(Z)$ on each side. The theorem then bounds the operator norm of $P'-PP'$ by $\|Z'-Z\|_{\op}$ divided by this number.

We also use Weyl's inequality for singular values \citep{weyl1912asymptotische}, which for a symmetric matrix are the absolute values of its eigenvalues. Any two symmetric $n\times n$ matrices $Z$ and $Z'$ satisfy
\begin{align}\label{eq:union_weyl}
    |s_k(Z)-s_k(Z')|\le\|Z-Z'\|_{\op},\qquad k=1,\ldots,n.
\end{align}

The next lemma applies these two results to a graph with a low-rank graphon. For such a graph, the results of \citet{li2022random} separate the $r$ largest absolute eigenvalues of the adjacency matrix from the others, and by \eqref{eq:union_weyl} the same holds for every symmetric matrix that is close to the adjacency matrix in operator norm.

\begin{lemma}\label{lem:two_graphs_spectrum}
Let $\tilde{\bE}$ be a random graph on the $n$ units that satisfies \cref{assump:random_graph_graphon,assump:graphon}. Let $\tilde\rho_n$ be its sparsity level, $r$ the rank of its graphon, and $\tilde\lambda_r$ the eigenvalue of smallest absolute value in the decomposition of its graphon in \cref{assump:graphon}. In the notation $s_k(\cdot)$ of \cref{lem:union_projection} and for $n>r$, let
\begin{align}\label{eq:two_graphs_spectral_event}
    \tilde\Xi_n=\biggl\{s_r(\tilde{\bE})\ge\frac{3}{4}\,n\tilde\rho_n|\tilde\lambda_r|,\quad
    s_{r+1}(\tilde{\bE})\le\frac{1}{4}\,n\tilde\rho_n|\tilde\lambda_r|,\quad
    \|\tilde{\bE}\|_{\op}\le2n\tilde\rho_n\biggr\}.
\end{align}
Then $\mathbb{P}(\tilde\Xi_n)\to1$. Moreover, on $\tilde\Xi_n$, every symmetric $n\times n$ matrix $A$ with $\|A-\tilde{\bE}\|_{\op}\le n\tilde\rho_n|\tilde\lambda_r|/8$ has the following properties. The span of $r$ orthonormal eigenvectors of $A$ whose eigenvalues have the absolute values $s_1(A),\ldots,s_r(A)$ is uniquely determined, and so is the corresponding span for $\tilde{\bE}$. With $P_A$ and $\tilde P$ the orthogonal projections onto these two spans,
\begin{align}\label{eq:two_graphs_projection_bounds}
    \|P_A-\tilde P\|_{\op}\le\frac{16\,\|A-\tilde{\bE}\|_{\op}}{3n\tilde\rho_n|\tilde\lambda_r|}
    \qquad\text{and}\qquad
    \|P_AA-\tilde P\tilde{\bE}\|_{\op}\le\biggl(1+\frac{32}{3|\tilde\lambda_r|}\biggr)\|A-\tilde{\bE}\|_{\op},
\end{align}
and the matrix $P_AA-\tilde P\tilde{\bE}$ has rank at most $2r$.
\end{lemma}

\begin{proof}[Proof of \cref{lem:two_graphs_spectrum}]
Let $\tilde\lambda_1,\ldots,\tilde\lambda_r$ and $\tilde\psi_1,\ldots,\tilde\psi_r$ be the eigenvalues and the eigenfunctions in the decomposition of the graphon of $\tilde{\bE}$ in \cref{assump:graphon}. Consider the $n\times n$ matrix with the entries $\tilde\rho_n\sum_{k=1}^r\tilde\lambda_k\tilde\psi_k(U_i)\tilde\psi_k(U_j)$ for all $1\le i,j\le n$, including $i=j$. Its rank is at most $r$, and, by \cref{assump:random_graph_graphon,assump:graphon}, almost surely its entries with $i\ne j$ are the edge probabilities of $\tilde{\bE}$, because the graphon takes values in $[0,1]$ and $\tilde\rho_n\le1$.

\Cref{assump:random_graph_graphon,assump:graphon} for $\tilde{\bE}$ contain the conditions of Lemmas~25 and~26 in the Supplementary Material of \citet{li2022random}, namely their Assumptions~1, 2 and~4 and the conditions of their Theorem~6 on the sparsity level, the low-rank graphon and the Bernstein condition, and the matrix above is $\tilde\rho_n$ times the matrix of rank at most $r$ in these lemmas. Part~1 of their Lemma~26 shows that the $r$ eigenvalues of this matrix that can be nonzero are $n\tilde\rho_n\bigl(\tilde\lambda_k+O_p(n^{-1/2})\bigr)$, $k=1,\ldots,r$. Hence its $r$-th largest absolute eigenvalue is at least $n\tilde\rho_n\bigl(|\tilde\lambda_r|-O_p(n^{-1/2})\bigr)$, and the next one is zero. Part~3 of their Lemma~25 shows that the operator norm of the difference between this matrix and $\tilde{\bE}$ is $O_p\bigl((\log n)^2\sqrt{n\tilde\rho_n}\bigr)$, which is $o_p(n\tilde\rho_n)$ because $n\tilde\rho_n\ge\sqrt n$ for all sufficiently large $n$. By \eqref{eq:union_weyl}, the two bounds on the eigenvalues in \eqref{eq:two_graphs_spectral_event} therefore hold with probability tending to one. The operator norm of the symmetric matrix $\tilde{\bE}$ is at most its largest row sum, which is at most $2n\tilde\rho_n$ with probability tending to one by \cref{lem:weighted_degree_lower}, applied to $\tilde{\bE}$. Hence $\mathbb{P}(\tilde\Xi_n)\to1$.

Now suppose that $\tilde\Xi_n$ holds, and let $A$ be a symmetric matrix with $\|A-\tilde{\bE}\|_{\op}\le n\tilde\rho_n|\tilde\lambda_r|/8$. By \eqref{eq:union_weyl} and \eqref{eq:two_graphs_spectral_event},
\begin{align*}
    s_r(A)\ge\frac{5}{8}\,n\tilde\rho_n|\tilde\lambda_r|
    \qquad\text{and}\qquad
    s_{r+1}(A)\le\frac{3}{8}\,n\tilde\rho_n|\tilde\lambda_r|.
\end{align*}
Hence $s_r$ exceeds $s_{r+1}$ for each of the matrices $A$ and $\tilde{\bE}$, so each of the two spans is the span of all eigenvectors whose eigenvalues have absolute value at least $s_r$, and it is uniquely determined. Moreover, $s_r(A)-s_{r+1}(\tilde{\bE})$ and $s_r(\tilde{\bE})-s_{r+1}(A)$ are both at least $3n\tilde\rho_n|\tilde\lambda_r|/8$. We apply \cref{lem:union_projection} twice, with $(Z,Z')=(\tilde{\bE},A)$ and with $(Z,Z')=(A,\tilde{\bE})$. Since $P_A-\tilde P=(P_A-\tilde PP_A)-(\tilde P-\tilde PP_A)$ and $\tilde P-\tilde PP_A$ is the transpose of $\tilde P-P_A\tilde P$, the two applications give the first bound in \eqref{eq:two_graphs_projection_bounds}. For the second bound, the first bound and $\|\tilde{\bE}\|_{\op}\le2n\tilde\rho_n$ give
\begin{align*}
    \|P_AA-\tilde P\tilde{\bE}\|_{\op}
    &=\bigl\|(P_A-\tilde P)\tilde{\bE}+P_A(A-\tilde{\bE})\bigr\|_{\op}\\
    &\le\frac{16\,\|A-\tilde{\bE}\|_{\op}}{3n\tilde\rho_n|\tilde\lambda_r|}\cdot2n\tilde\rho_n+\|A-\tilde{\bE}\|_{\op}.
\end{align*}
Finally, each of $P_AA$ and $\tilde P\tilde{\bE}$ has rank at most $r$, so their difference has rank at most $2r$.
\end{proof}

We turn to the estimators. Let $\bE^{(1)}$ and $\bE^{(2)}$ be two graphs on the $n$ units, and let $P^{(1)}$ and $P^{(2)}$ be the orthogonal projections onto the spans of the $r$ eigenvectors of $\bE^{(1)}$ and of $\bE^{(2)}$ that are selected in Step~2 of Algorithm~\ref{alg:pc_balancing_estimator}. By statement~(i) of \cref{lem:pc_preliminaries}, which applies to any graph, the vector of the weights that Algorithm~\ref{alg:pc_balancing_estimator} computes from a graph is $1/\{\pi(1-\pi)\}$ times the projection of the vector with entries $M_i-\pi N_i$ of that graph onto the orthogonal complement of the span of the selected eigenvectors. For $\bE^{(1)}$, the latter vector has the entries $\sum_{j=1}^nE_{ij}^{(1)}(W_j-\pi)$, so the weight of unit $i$ is $\sum_{j=1}^n(\bE^{(1)}-P^{(1)}\bE^{(1)})_{ij}(W_j-\pi)/\{\pi(1-\pi)\}$, and the same holds for $\bE^{(2)}$ with $P^{(2)}$. Let
\begin{align}\label{eq:two_graphs_H}
    \Delta=\bE^{(2)}-\bE^{(1)}
    \qquad\text{and}\qquad
    H=P^{(2)}\bE^{(2)}-P^{(1)}\bE^{(1)}.
\end{align}
The matrices $\bE^{(2)}-P^{(2)}\bE^{(2)}$ and $\bE^{(1)}-P^{(1)}\bE^{(1)}$ differ by $\Delta-H$, and we obtain
\begin{align}\label{eq:two_graphs_difference}
    \hat{\tau}^{\mathrm{PC}}_{\mathrm{AIE}}(\bE^{(2)})-\hat{\tau}^{\mathrm{PC}}_{\mathrm{AIE}}(\bE^{(1)})
    =\frac{1}{n\pi(1-\pi)}\sum_{i=1}^n\sum_{j=1}^n\bigl(\Delta_{ij}-H_{ij}\bigr)(W_j-\pi)Y_i.
\end{align}

The outcomes $Y_i=f_i(W_i,M_i/N_i)$ are generated by the interference graph $\bE$, which need not be one of the two graphs. As in Appendix~\ref{proof:thm_supersampling}, we expand each outcome around the exposure $\pi$. The part of \eqref{eq:two_graphs_difference} that contains $H$ is small because $\|H\|_{\op}$ is small. For the part that contains $\Delta$, the Cauchy--Schwarz inequality gives only a bound of order $B\|\Delta\|_{\op}/\sqrt{n\rho_n}$. This bound does not by itself give the rate $o_p(\sqrt{\rho_n})$, neither under the conditions of \cref{cor:composite_graph} nor under those of \cref{thm:arb_miss_upper}. We therefore treat its first-order term separately. In this term, a pair of units that is an edge of $\bE$ and on which the two graphs differ contributes a square $(W_j-\pi)^2$, whose mean is not zero. These contributions give the first term on the right-hand side of \eqref{eq:two_graphs} below, which we call the leading term in \eqref{eq:two_graphs}. This term is zero when the two graphs agree on every edge of $\bE$, as in Appendix~\ref{pf:corcomp}, and it can be the largest term in Appendix~\ref{appendix:general}.

\begin{lemma}\label{lem:two_graphs}
Suppose that the interference graph $\bE$ satisfies \cref{assump:random_graph_graphon} with the sparsity level $\rho_n$, that the function $g_1$ in \eqref{eqn:g1_def} satisfies $g_1(u)\ge c_l$ for every $u\in[0,1]$ and some constant $c_l>0$, and that $n\rho_n/{\log n}\to\infty$. Suppose that \cref{assump:anonymous,assump:smoothness} hold. Let $\bE^{(1)}$ and $\bE^{(2)}$ be two random graphs on the $n$ units such that parts~(ii) and~(iii) of \cref{assump:independence} hold for $(\bE,\bE^{(1)},\bE^{(2)})$. Suppose that $\bE^{(1)}$ satisfies \cref{assump:random_graph_graphon,assump:graphon}, with the sparsity level $\rho_n^{(1)}$ and a graphon of rank $r$, and that there are positive numbers $\omega_n$ such that $\omega_n/(n\rho_n^{(1)})\to0$ and, with probability tending to one, the matrix $\Delta$ in \eqref{eq:two_graphs_H} satisfies $\|\Delta\|_{\op}\le\omega_n$. Then the estimators of Algorithm~\ref{alg:pc_balancing_estimator} computed from $\bE^{(1)}$ and from $\bE^{(2)}$ with the $r$ leading eigenvectors satisfy
\begin{align}\label{eq:two_graphs}
    \hat{\tau}^{\mathrm{PC}}_{\mathrm{AIE}}(\bE^{(2)})-\hat{\tau}^{\mathrm{PC}}_{\mathrm{AIE}}(\bE^{(1)})
    &=\frac{1}{n}\sum_{i=1}^n\frac{\pi f_i'(1,\pi)+(1-\pi)f_i'(0,\pi)}{N_i}\sum_{j\ne i}\Delta_{ij}E_{ij}\notag\\
    &\qquad+O_p\biggl(\frac{B\omega_n}{\sqrt n}\biggr)
     +O_p\biggl(\frac{B\omega_n}{n\rho_n}\biggr)
     +O_p\biggl(\frac{B}{\sqrt n}\biggr),
\end{align}
where $N_i$ is the degree of unit $i$ in $\bE$ and the summand of unit $i$ is zero when $N_i=0$. Moreover, with probability tending to one, the leading term in \eqref{eq:two_graphs} is at most $4B\omega_n^2/(c_ln\rho_n)$ in absolute value.
\end{lemma}

If $\mathbb{E}[\|\Delta\|_{\op}^2]=o(\omega_n^2)$, then $\|\Delta\|_{\op}\le\omega_n$ with probability tending to one by Markov's inequality.

\begin{proof}[Proof of \cref{lem:two_graphs}]
In this proof, $C$ denotes a constant that depends only on $\pi$, $c_l$, $r$ and the eigenvalue $\lambda_r^{(1)}$ of smallest absolute value in the decomposition of the graphon of $\bE^{(1)}$ in \cref{assump:graphon}, and that may change from line to line. We write $\Xi_n$ for the event in \eqref{eq:super_degree_event}, defined with the degrees $N_i$ of $\bE$ and with the constant $c_l$ and the sparsity level $\rho_n$ of the lemma. This event is determined by $\bE$, and $\mathbb{P}(\Xi_n)\to1$ by \cref{lem:weighted_degree_lower}. On $\Xi_n$, every $N_i$ is positive and $\|\bE\|_{\op}\le2n\rho_n$, as in \eqref{eq:super_opnorm}. Let $\Omega_n'$ be the intersection of $\Xi_n$, the event $\tilde\Xi_n$ in \eqref{eq:two_graphs_spectral_event} for $\tilde{\bE}=\bE^{(1)}$, and the event $\{\|\Delta\|_{\op}\le\omega_n\}$. Each of these three events has probability tending to one, the first by \cref{lem:weighted_degree_lower}, the second by \cref{lem:two_graphs_spectrum} and the third by the conditions of the lemma, so $\mathbb{P}(\Omega_n')\to1$. The event $\Omega_n'$ is determined by the three graphs. Since $\omega_n/(n\rho_n^{(1)})\to0$, we have $\omega_n\le n\rho_n^{(1)}|\lambda_r^{(1)}|/8$ for all sufficiently large $n$, and we consider only such $n$. On $\Omega_n'$, \cref{lem:two_graphs_spectrum} then applies with $A=\bE^{(2)}$. It shows that the projections $P^{(1)}$ and $P^{(2)}$, and hence the two estimators, are uniquely determined, that $\|H\|_{\op}\le C\omega_n$, and that $H$ has rank at most $2r$, so that $\|H\|_F\le\sqrt{2r}\,\|H\|_{\op}$. The matrix $\Delta$ is symmetric, with entries in $\{-1,0,1\}$ and zero diagonal, because $\bE^{(1)}$ and $\bE^{(2)}$ are adjacency matrices. Hence $\sum_{j=1}^n\Delta_{ij}^2$ is the entry $(i,i)$ of $\Delta^2$ and is at most $\|\Delta\|_{\op}^2$, and on $\Omega_n'$,
\begin{align}\label{eq:two_graphs_event_bounds}
    \max\nolimits_i\sum_{j=1}^n\Delta_{ij}^2\le\omega_n^2,
    \qquad
    \|\Delta\|_F^2\le n\omega_n^2,
    \qquad
    \|\Delta-H\|_{\op}\le C\omega_n
    \qquad\text{and}\qquad
    \|H\|_F\le C\omega_n.
\end{align}

Adding and subtracting, in \eqref{eq:two_graphs_difference}, the first two terms of the Taylor expansion of $Y_i$ around the exposure $\pi$ in the part with $\Delta$, and the first term in the part with $H$, we obtain
\begin{align}\label{eq:two_graphs_expansion}
    &\hat{\tau}^{\mathrm{PC}}_{\mathrm{AIE}}(\bE^{(2)})-\hat{\tau}^{\mathrm{PC}}_{\mathrm{AIE}}(\bE^{(1)})\notag\\
    &\qquad=\underbrace{\frac{1}{n\pi(1-\pi)}\sum_{i=1}^n\sum_{j=1}^n\bigl(\Delta_{ij}-H_{ij}\bigr)(W_j-\pi)f_i(W_i,\pi)}_{I_1}\notag\\
    &\qquad\qquad-\underbrace{\frac{1}{n\pi(1-\pi)}\sum_{i=1}^n\sum_{j=1}^nH_{ij}(W_j-\pi)\bigl(Y_i-f_i(W_i,\pi)\bigr)}_{I_2}\notag\\
    &\qquad\qquad+\underbrace{\frac{1}{n\pi(1-\pi)}\sum_{i=1}^n\sum_{j=1}^n\Delta_{ij}(W_j-\pi)\biggl(\frac{M_i}{N_i}-\pi\biggr)f_i'(W_i,\pi)}_{I_3}\notag\\
    &\qquad\qquad+\underbrace{\frac{1}{n\pi(1-\pi)}\sum_{i=1}^n\sum_{j=1}^n\Delta_{ij}(W_j-\pi)\Biggl(Y_i-f_i(W_i,\pi)-f_i'(W_i,\pi)\biggl(\frac{M_i}{N_i}-\pi\biggr)\Biggr)}_{I_4}.
\end{align}

By parts~(ii) and~(iii) of \cref{assump:independence}, the treatments are independent of $U$, $f(\cdot)$ and the three graphs. In this proof, conditional means and conditional second moments are taken given these variables, so that the matrices $\bE$, $\Delta$ and $H$ are fixed. By statement~(vi) of \cref{lem:super_preliminaries}, whose only condition is part~(ii) of \cref{assump:independence}, the second-moment formulas \eqref{eq:union_linear_form} and \eqref{eq:union_quadratic_form} hold for these conditional expectations when $z_j$ and $z_{jk}$ are functions of the conditioning variables. By \cref{lem:exposure_moments}, applied to $\bE$ with all weights equal to one and with $\bE^{(1)}$ and $\bE^{(2)}$ among the conditioning variables, $M_i-\pi N_i$ has conditional mean zero, conditional second moment $\pi(1-\pi)N_i$ and conditional fourth moment at most $CN_i^2$.

We bound the four terms in \eqref{eq:two_graphs_expansion} in turn and use Markov's inequality in the form \eqref{eq:markov} with the event $\Omega_n'$, which is determined by the conditioning variables and is contained in $\Xi_n$.

We begin with $I_1$. By \eqref{def:variance_parameters}, $f_i(W_i,\pi)=b_i+a_i(W_i-\pi)$, where $|b_i|\le B$ and $|a_i|\le2B$ by \cref{assump:smoothness}. Since $\Delta_{ii}=0$,
\begin{align}\label{eq:two_graphs_I1_terms}
    I_1&=\underbrace{\frac{1}{n\pi(1-\pi)}\sum_{i=1}^n\sum_{j=1}^nb_i\bigl(\Delta_{ij}-H_{ij}\bigr)(W_j-\pi)}_{J_1}
     -\underbrace{\frac{1}{n\pi(1-\pi)}\sum_{i=1}^na_iH_{ii}(W_i-\pi)^2}_{J_2}\notag\\
    &\qquad+\underbrace{\frac{1}{n\pi(1-\pi)}\sum_{i\ne j}a_i\bigl(\Delta_{ij}-H_{ij}\bigr)(W_i-\pi)(W_j-\pi)}_{J_3}.
\end{align}
By \eqref{eq:union_linear_form} with $z_j=\sum_{i=1}^nb_i(\Delta_{ij}-H_{ij})$, the conditional second moment of $J_1$ is
\begin{align*}
    \frac{1}{n^2\pi(1-\pi)}\sum_{j=1}^n\Bigl(\sum_{i=1}^nb_i\bigl(\Delta_{ij}-H_{ij}\bigr)\Bigr)^2
    \le\frac{B^2\,\|\Delta-H\|_{\op}^2}{n\pi(1-\pi)},
\end{align*}
because the vector $(b_i)_{i=1}^n$ has squared Euclidean norm at most $nB^2$. By \eqref{eq:two_graphs_event_bounds}, $\mathbb{E}[\mathbf{1}_{\Omega_n'}J_1^2]\le CB^2\omega_n^2/n$. For $J_2$, we have $(W_i-\pi)^2\le1$, and the Cauchy--Schwarz inequality gives $\sum_{i=1}^n|H_{ii}|\le\sqrt n\,\|H\|_F$, so $|J_2|\le CB\omega_n/\sqrt n$ on $\Omega_n'$ by \eqref{eq:two_graphs_event_bounds}. For $J_3$, \eqref{eq:union_quadratic_form} shows that the conditional second moment is at most
\begin{align*}
    \frac{2}{n^2}\sum_{i\ne j}a_i^2\bigl(\Delta_{ij}-H_{ij}\bigr)^2
    \le\frac{16B^2}{n^2}\bigl(\|\Delta\|_F^2+\|H\|_F^2\bigr),
\end{align*}
which is at most $CB^2\omega_n^2/n$ on $\Omega_n'$ by \eqref{eq:two_graphs_event_bounds}. By \eqref{eq:markov}, these three bounds give
\begin{align}\label{eq:two_graphs_J123}
    J_1=O_p\biggl(\frac{B\omega_n}{\sqrt n}\biggr),
    \qquad
    J_2=O_p\biggl(\frac{B\omega_n}{\sqrt n}\biggr)
    \qquad\text{and}\qquad
    J_3=O_p\biggl(\frac{B\omega_n}{\sqrt n}\biggr).
\end{align}
Combining \eqref{eq:two_graphs_I1_terms} and \eqref{eq:two_graphs_J123}, we obtain
\begin{align}\label{eq:two_graphs_I1}
    I_1=O_p\biggl(\frac{B\omega_n}{\sqrt n}\biggr).
\end{align}

For $I_2$, every $N_i$ is positive on $\Xi_n$, so $Y_i=f_i(W_i,M_i/N_i)$, and $|Y_i-f_i(W_i,\pi)|\le B|M_i/N_i-\pi|$ by the mean value theorem and \cref{assump:smoothness}. By the Cauchy--Schwarz inequality applied to the sum over $i$, on $\Xi_n$,
\begin{align}\label{eq:two_graphs_I2_cs}
    |I_2|\le\frac{B}{n\pi(1-\pi)}\Biggl(\sum_{i=1}^n\biggl(\frac{M_i}{N_i}-\pi\biggr)^2\Biggr)^{1/2}\Biggl(\sum_{i=1}^n\Bigl(\sum_{j=1}^nH_{ij}(W_j-\pi)\Bigr)^2\Biggr)^{1/2}.
\end{align}
On $\Xi_n$, the first sum in \eqref{eq:two_graphs_I2_cs} has conditional mean $\pi(1-\pi)\sum_{i=1}^n1/N_i\le C/\rho_n$. By \eqref{eq:union_linear_form}, the second sum has conditional mean $\pi(1-\pi)\|H\|_F^2$, which is at most $C\omega_n^2$ on $\Omega_n'$. By the Cauchy--Schwarz inequality for expectations,
\begin{align*}
    \mathbb{E}\bigl[\mathbf{1}_{\Omega_n'}|I_2|\bigr]
    \le\frac{B}{n\pi(1-\pi)}\biggl(\frac{C}{\rho_n}\biggr)^{1/2}\bigl(C\omega_n^2\bigr)^{1/2}
    =\frac{CB\omega_n}{n\sqrt{\rho_n}},
\end{align*}
so that $I_2=O_p\bigl(B\omega_n/(n\sqrt{\rho_n})\bigr)$ by \eqref{eq:markov}. Since $n\rho_n\ge1$ for all sufficiently large $n$, it follows that
\begin{align}\label{eq:two_graphs_I2}
    I_2=O_p\biggl(\frac{B\omega_n}{\sqrt n}\biggr).
\end{align}

We turn to $I_3$. On $\Xi_n$, we substitute $M_i/N_i-\pi=N_i^{-1}\sum_{k\ne i}E_{ik}(W_k-\pi)$ from \eqref{eq:super_centered_sums} into $I_3$ and separate the terms with $k=j$ from the terms with $k\ne j$. By \eqref{eq:fprime_decomposition}, $f_i'(W_i,\pi)=d_i+c_i(W_i-\pi)$, where $c_i$ is defined in \eqref{eq:fprime_difference} and $d_i=\pi f_i'(1,\pi)+(1-\pi)f_i'(0,\pi)=\zeta(U_i)+D_i$. By \cref{assump:smoothness}, $|c_i|\le2B$ and $|d_i|\le B$. We use this decomposition in the terms with $k\ne j$. The diagonals of $\Delta$ and $\bE$ are zero, so the three indices $i$, $j$ and $k$ of every nonzero term with $k\ne j$ are distinct. Hence, on $\Xi_n$,
\begin{align}\label{eq:two_graphs_I3_terms}
    I_3&=\underbrace{\frac{1}{n}\sum_{i=1}^n\frac{d_i}{N_i}\sum_{j\ne i}\Delta_{ij}E_{ij}}_{J_4}
     +\underbrace{\frac{1}{n\pi(1-\pi)}\sum_{i=1}^n\sum_{j\ne i}\frac{\Delta_{ij}E_{ij}}{N_i}\Bigl(f_i'(W_i,\pi)(W_j-\pi)^2-\pi(1-\pi)d_i\Bigr)}_{J_5}\notag\\
    &\qquad+\underbrace{\frac{1}{n\pi(1-\pi)}\sum_{j\ne k}(W_j-\pi)(W_k-\pi)\sum_{i=1}^n\frac{d_i\Delta_{ij}E_{ik}}{N_i}}_{J_6}\notag\\
    &\qquad+\underbrace{\frac{1}{n\pi(1-\pi)}\sum_{i=1}^n\sum_{j\ne k}\frac{c_i\Delta_{ij}E_{ik}}{N_i}(W_i-\pi)(W_j-\pi)(W_k-\pi)}_{J_7}.
\end{align}
The term $J_4$ is the leading term in \eqref{eq:two_graphs}. Together with $J_5$, it collects the terms with $k=j$.

For $J_5$, the treatments take the values zero and one, so $(W_j-\pi)^2=\pi(1-\pi)+(1-2\pi)(W_j-\pi)$. Together with the decomposition of $f_i'(W_i,\pi)$, this shows that the last factor of the summand in $J_5$ is
\begin{align*}
    \pi(1-\pi)c_i(W_i-\pi)+(1-2\pi)d_i(W_j-\pi)+(1-2\pi)c_i(W_i-\pi)(W_j-\pi).
\end{align*}
Hence $J_5=\sum_{j=1}^nz_j(W_j-\pi)+\sum_{i\ne j}z_{ij}(W_i-\pi)(W_j-\pi)$, with the coefficients
\begin{align*}
    z_j=\frac{c_j}{nN_j}\sum_{k\ne j}\Delta_{jk}E_{jk}+\frac{1-2\pi}{n\pi(1-\pi)}\sum_{i\ne j}\frac{d_i\Delta_{ij}E_{ij}}{N_i}
    \qquad\text{and}\qquad
    z_{ij}=\frac{(1-2\pi)c_i\Delta_{ij}E_{ij}}{n\pi(1-\pi)N_i}.
\end{align*}
Since $|\Delta_{ij}|\le1$ and $\bE$ is symmetric, $\sum_{k\ne j}|\Delta_{jk}|E_{jk}$ and $\sum_{i\ne j}|\Delta_{ij}|E_{ij}$ are at most $N_j$. With $|c_j|\le2B$, $|d_i|\le B$ and the bounds $c_ln\rho_n/4\le N_i\le2n\rho_n$ on $\Xi_n$, we obtain, on $\Xi_n$,
\begin{align*}
    |z_j|\le\frac{CB}{n}
    \qquad\text{and}\qquad
    \sum_{i\ne j}z_{ij}^2\le\frac{CB^2}{n^2}\sum_{i=1}^n\frac{1}{N_i}\le\frac{CB^2}{n^2\rho_n}.
\end{align*}
By \eqref{eq:union_linear_form} and \eqref{eq:union_quadratic_form}, the conditional second moment of $J_5$ is therefore at most $CB^2/n+CB^2/(n^2\rho_n)$ on $\Xi_n$, and $\mathbb{E}[\mathbf{1}_{\Xi_n}J_5^2]\le CB^2/n$ for all sufficiently large $n$. By \eqref{eq:markov},
\begin{align}\label{eq:two_graphs_J5}
    J_5=O_p\biggl(\frac{B}{\sqrt n}\biggr).
\end{align}

In $J_6$, the inner sum over $i$ is the entry $(j,k)$ of the product of $\Delta$, the diagonal matrix with the entries $d_i/N_i$, and $\bE$. The Frobenius norm of a product is at most the Frobenius norm of the first factor times the operator norms of the other factors. On $\Xi_n$, the diagonal matrix has operator norm at most $4B/(c_ln\rho_n)$ and $\|\bE\|_{\op}\le2n\rho_n$. By \eqref{eq:union_quadratic_form}, on $\Xi_n$ the conditional second moment of $J_6$ is therefore at most
\begin{align*}
    \frac{2}{n^2}\biggl(\frac{4B}{c_ln\rho_n}\biggr)^2(2n\rho_n)^2\,\|\Delta\|_F^2
    =\frac{128B^2}{c_l^2n^2}\|\Delta\|_F^2,
\end{align*}
and \eqref{eq:two_graphs_event_bounds} gives $\mathbb{E}[\mathbf{1}_{\Omega_n'}J_6^2]\le CB^2\omega_n^2/n$. By \eqref{eq:markov},
\begin{align}\label{eq:two_graphs_J6}
    J_6=O_p\biggl(\frac{B\omega_n}{\sqrt n}\biggr).
\end{align}

For $J_7$, consider two triples $(i,j,k)$ and $(i',j',k')$, each with three distinct indices. The product of the six variables $W_i-\pi$, $W_j-\pi$, $W_k-\pi$, $W_{i'}-\pi$, $W_{j'}-\pi$ and $W_{k'}-\pi$ has conditional mean zero unless $\{i',j',k'\}=\{i,j,k\}$, in which case its mean is $\pi^3(1-\pi)^3$. For every triple, six triples have the same set of indices. We bound the product of the coefficients of two such triples by half the sum of their squares. The conditional second moment of $J_7$ is therefore at most
\begin{align*}
    \frac{6\pi(1-\pi)}{n^2}\sum_{i=1}^n\sum_{j\ne k}\frac{c_i^2\Delta_{ij}^2E_{ik}}{N_i^2}
    \le\frac{6\pi(1-\pi)}{n^2}\sum_{i=1}^n\frac{c_i^2}{N_i}\sum_{j=1}^n\Delta_{ij}^2,
\end{align*}
where the inequality holds because $\sum_{k\ne i}E_{ik}=N_i$. Since $|c_i|\le2B$ and $N_i\ge c_ln\rho_n/4$ on $\Xi_n$, \eqref{eq:two_graphs_event_bounds} gives $\mathbb{E}[\mathbf{1}_{\Omega_n'}J_7^2]\le CB^2\omega_n^2/(n^2\rho_n)$, which is at most $CB^2\omega_n^2/n$ for all sufficiently large $n$. By \eqref{eq:markov},
\begin{align}\label{eq:two_graphs_J7}
    J_7=O_p\biggl(\frac{B\omega_n}{\sqrt n}\biggr).
\end{align}
Combining \eqref{eq:two_graphs_I3_terms} with \eqref{eq:two_graphs_J5}, \eqref{eq:two_graphs_J6} and \eqref{eq:two_graphs_J7}, we obtain
\begin{align}\label{eq:two_graphs_I3}
    I_3=J_4+O_p\biggl(\frac{B\omega_n}{\sqrt n}\biggr)+O_p\biggl(\frac{B}{\sqrt n}\biggr).
\end{align}

For $I_4$, Taylor's theorem and \cref{assump:smoothness} show that, on $\Xi_n$, the last factor of the summand in $I_4$ is at most $(B/2)(M_i/N_i-\pi)^2$ in absolute value. By the Cauchy--Schwarz inequality applied to the sum over $i$, on $\Xi_n$,
\begin{align}\label{eq:two_graphs_I4_cs}
    |I_4|\le\frac{B}{2n\pi(1-\pi)}\Biggl(\sum_{i=1}^n\biggl(\frac{M_i}{N_i}-\pi\biggr)^4\Biggr)^{1/2}\Biggl(\sum_{i=1}^n\Bigl(\sum_{j=1}^n\Delta_{ij}(W_j-\pi)\Bigr)^2\Biggr)^{1/2}.
\end{align}
On $\Xi_n$, the first sum in \eqref{eq:two_graphs_I4_cs} has conditional mean at most $\sum_{i=1}^nC/N_i^2\le C/(n\rho_n^2)$. By \eqref{eq:union_linear_form}, the second sum has conditional mean $\pi(1-\pi)\|\Delta\|_F^2$, which is at most $n\omega_n^2$ on $\Omega_n'$ by \eqref{eq:two_graphs_event_bounds}. By the Cauchy--Schwarz inequality for expectations,
\begin{align*}
    \mathbb{E}\bigl[\mathbf{1}_{\Omega_n'}|I_4|\bigr]
    \le\frac{B}{2n\pi(1-\pi)}\biggl(\frac{C}{n\rho_n^2}\biggr)^{1/2}\bigl(n\omega_n^2\bigr)^{1/2}
    =\frac{CB\omega_n}{n\rho_n},
\end{align*}
and \eqref{eq:markov} gives
\begin{align}\label{eq:two_graphs_I4}
    I_4=O_p\biggl(\frac{B\omega_n}{n\rho_n}\biggr).
\end{align}
Combining \eqref{eq:two_graphs_expansion} with \eqref{eq:two_graphs_I1}, \eqref{eq:two_graphs_I2}, \eqref{eq:two_graphs_I3} and \eqref{eq:two_graphs_I4}, we obtain \eqref{eq:two_graphs}.

For the last assertion, $|\Delta_{ij}E_{ij}|\le\Delta_{ij}^2$, because the entries of $\Delta$ are integers. On $\Omega_n'$, \eqref{eq:two_graphs_event_bounds}, the bound $|d_i|\le B$ and $N_i\ge c_ln\rho_n/4$ therefore show that $J_4$ is at most $4B\omega_n^2/(c_ln\rho_n)$ in absolute value.
\end{proof}

\subsection{Proof of \crefpdf{Corollary}{cor:composite_graph}}\label{pf:corcomp}

Under \cref{assump:multiple_random_graph}, with the common sparsity level $\rho_n$ of \cref{cor:composite_graph}, candidate $k$ has the edge probabilities $\rho_nG^{\mathrm{ob},k}(U_i,U_j)$, because $G^{\mathrm{ob},k}\le1$ and $\rho_n\le1$. Conditional on $U$, the edges of the union graph $\bE^{\mathrm{ob}}$ in \eqref{eqn:max_graph} are then independent, and
\begin{align}\label{eq:union_edge_probability}
    \mathbb{P}\bigl(E_{ij}^{\mathrm{ob}}=0\mid U\bigr)=\prod_{k=1}^m\bigl(1-\rho_nG^{\mathrm{ob},k}(U_i,U_j)\bigr).
\end{align}
As noted after \cref{cor:composite_graph}, the probability of an edge is $\rho_n^{\mathrm{ob}}G^{\mathrm{ob}}(U_i,U_j)$ minus a term of order $\rho_n^2$, and in general it is not of the form that \cref{assump:two_random_graph} requires of the observed graph, so \cref{thm:supersampling} does not apply to the union graph.

The proof uses a decomposition of $G^{\mathrm{ob}}$ of the form in \cref{assump:graphon}. By that assumption, each candidate graphon is a finite linear combination of products $\psi(u)\psi(v)$ of its eigenfunctions for almost all $u,v\in[0,1]$, and so is $G^{\mathrm{ob}}$, with the eigenfunctions of all candidates. Its rank $r$ is therefore finite, and, as explained after \cref{assump:graphon}, it has a decomposition
\begin{align}\label{eq:union_graphon}
    G^{\mathrm{ob}}(u,v)=\sum_{k=1}^r\lambda_k^{\mathrm{ob}}\psi_k^{\mathrm{ob}}(u)\psi_k^{\mathrm{ob}}(v)
    \qquad\text{for almost all }u,v\in[0,1],
\end{align}
where the functions $\psi_1^{\mathrm{ob}},\ldots,\psi_r^{\mathrm{ob}}$ are orthonormal in $L^2[0,1]$ and $|\lambda_1^{\mathrm{ob}}|\ge\cdots\ge|\lambda_r^{\mathrm{ob}}|>0$. These are the eigenfunctions in the variance $(\sigma_{\mathrm{AIE}}^{\mathrm{ob}})^2$ of \cref{cor:composite_graph}.

Relabeling the candidates, we assume that the true graph is the first candidate, $\bE=\bE^{\mathrm{ob},1}$, and we write $c_l$ for the lower bound on $\int_0^1G^{\mathrm{ob},1}(u,t)\,\diff t$ in \cref{assump:graphon} for this candidate. By \cref{assump:multiple_random_graph} and \eqref{eqn:max_graph}, the adjacency matrices of the candidates and of the union graph are symmetric and have zero diagonal. In this subsection, $O_p$ and $o_p$ refer to $n\to\infty$.

We compare $\bE^{\mathrm{ob}}$ with a graph $\bE^+$ that contains it and whose edges, conditional on $U$, are independent with probabilities equal to $\rho_n^{\mathrm{ob}}G^{\mathrm{ob}}(U_i,U_j)$. It is obtained from the union graph by adding edges, with additional randomness that is independent of all other variables, and \cref{thm:supersampling} applies to it (\cref{lem:union_coupling}). The two graphs differ in few edges, since a pair of units is an edge of $\bE^+$ and not of $\bE^{\mathrm{ob}}$ with probability at most $m^2\rho_n^2/2$, and the difference of their adjacency matrices has operator norm at most $m^2n\rho_n^2$ with probability tending to one (\cref{lem:union_norms}). No added edge is an edge of the true graph, so the leading term in \eqref{eq:two_graphs} is zero, and \cref{lem:two_graphs} shows that the estimators computed from the two graphs differ by $O_p(B\sqrt n\,\rho_n^2)+O_p(B\rho_n)+O_p(B/\sqrt n)$. The first of these terms comes from the term of order $\rho_n^2$ in the edge probabilities of the union graph, which the $r$ eigenvectors need not balance. The first term is $o_p(\sqrt{\rho_n})$ when $n\rho_n^3\to0$, and this is why the corollary assumes $\limsup\log\rho_n/{\log n}<-1/3$.

\begin{lemma}\label{lem:union_coupling}
Under the setting of \cref{cor:composite_graph}, let $n$ be so large that $m\rho_n<1$, and let $V_{ij}$, $1\le i<j\le n$, be independent random variables that are uniformly distributed on $[0,1]$, such that the family $(V_{ij})_{i<j}$ is independent of $U$, $f(\cdot)$, the candidate graphs and the treatments taken together. For $i<j$, let
\begin{align}\label{eq:union_added_probability}
    q_{ij}=1-\frac{1-\rho_n^{\mathrm{ob}}G^{\mathrm{ob}}(U_i,U_j)}{\mathbb{P}\bigl(E_{ij}^{\mathrm{ob}}=0\mid U\bigr)},
\end{align}
with the denominator given by \eqref{eq:union_edge_probability}, and
\begin{align}\label{eq:union_added_edges}
    E_{ij}^{\mathrm{add}}=\bigl(1-E_{ij}^{\mathrm{ob}}\bigr)\mathbf{1}\{V_{ij}\le q_{ij}\}
    \qquad\text{and}\qquad
    E_{ij}^+=E_{ij}^{\mathrm{ob}}+E_{ij}^{\mathrm{add}}.
\end{align}
Let $\bE^{\mathrm{add}}$ and $\bE^+$ be the symmetric matrices with these entries above the diagonal and with zero diagonal. Then the following statements hold.
\begin{enumerate}[label=(\roman*)]
    \item For all $i\ne j$, we have $E_{ij}\le E_{ij}^{\mathrm{ob}}\le E_{ij}^+$ and $E_{ij}E_{ij}^{\mathrm{add}}=0$.
    \item Conditional on $U$, the variables $E_{ij}^{\mathrm{add}}$, $i<j$, are independent, and $\mathbb{P}(E_{ij}^{\mathrm{add}}=1\mid U)\le m^2\rho_n^2/2$.
    \item \Cref{assump:two_random_graph} holds for the pair $(\bE,\bE^+)$ with the graphons $G^{\mathrm{ob},1}$ and $G^{\mathrm{ob}}$ and the sparsity levels $\rho_n$ and $\rho_n^{\mathrm{ob}}$. \Cref{assump:graphon} holds for $\bE^+$ with the decomposition \eqref{eq:union_graphon}, and \cref{assump:independence} holds for $(\bE^{\mathrm{ob},1},\ldots,\bE^{\mathrm{ob},m},\bE^+)$.
\end{enumerate}
Consequently, the pair $(\bE,\bE^+)$ satisfies all conditions of \cref{thm:supersampling}, with $r$ equal to the rank of $G^{\mathrm{ob}}$ and with the variance $(\sigma_{\mathrm{AIE}}^{\mathrm{ob}})^2$ of \cref{cor:composite_graph}.
\end{lemma}

\begin{proof}[Proof of \cref{lem:union_coupling}]
Conditional on $U$, the events $\{E_{ij}^{\mathrm{ob},k}=1\}$, $k=1,\ldots,m$, are independent with probabilities $\rho_nG^{\mathrm{ob},k}(U_i,U_j)$, and their union is the event $\{E_{ij}^{\mathrm{ob}}=1\}$. The sum of these probabilities is $\rho_n^{\mathrm{ob}}G^{\mathrm{ob}}(U_i,U_j)$, so the union bound and the second Bonferroni inequality give
\begin{align}\label{eq:union_bonferroni}
    \rho_n^{\mathrm{ob}}G^{\mathrm{ob}}(U_i,U_j)-\rho_n^2\sum_{1\le k<l\le m}G^{\mathrm{ob},k}(U_i,U_j)G^{\mathrm{ob},l}(U_i,U_j)
    &\le\mathbb{P}\bigl(E_{ij}^{\mathrm{ob}}=1\mid U\bigr)\notag\\
    &\le\rho_n^{\mathrm{ob}}G^{\mathrm{ob}}(U_i,U_j).
\end{align}
Since $G^{\mathrm{ob}}\le1$ and $\rho_n^{\mathrm{ob}}=m\rho_n<1$, the second inequality shows that the denominator in \eqref{eq:union_added_probability} is at least $1-\rho_n^{\mathrm{ob}}G^{\mathrm{ob}}(U_i,U_j)>0$, and hence that $0\le q_{ij}<1$.

For statement~(i), $E_{ij}^+\ge E_{ij}^{\mathrm{ob}}$ by \eqref{eq:union_added_edges}, and $E_{ij}^{\mathrm{ob}}\ge E_{ij}^{\mathrm{ob},1}=E_{ij}$ by \eqref{eqn:max_graph}. If $E_{ij}^{\mathrm{add}}=1$, then $E_{ij}^{\mathrm{ob}}=0$ and hence $E_{ij}=0$.

We turn to the distribution of $\bE^+$. Conditional on $U$, the vectors $(E_{ij}^{\mathrm{ob},1},\ldots,E_{ij}^{\mathrm{ob},m},V_{ij})$, $i<j$, are independent, and $E_{ij}$, $E_{ij}^{\mathrm{add}}$ and $E_{ij}^+$ are functions of $U$ and of the vector with the indices $(i,j)$. Hence the pairs $(E_{ij},E_{ij}^+)$, $i<j$, are independent, and so are the variables $E_{ij}^{\mathrm{add}}$, $i<j$. By \eqref{eq:union_added_edges} and \eqref{eq:union_added_probability},
\begin{align*}
    \mathbb{P}\bigl(E_{ij}^+=0\mid U\bigr)
    =\mathbb{P}\bigl(E_{ij}^{\mathrm{ob}}=0\mid U\bigr)(1-q_{ij})
    =1-\rho_n^{\mathrm{ob}}G^{\mathrm{ob}}(U_i,U_j).
\end{align*}
The edge $E_{ij}^+$ therefore has mean $\rho_n^{\mathrm{ob}}G^{\mathrm{ob}}(U_i,U_j)=\min\{1,\rho_n^{\mathrm{ob}}G^{\mathrm{ob}}(U_i,U_j)\}$, and $E_{ij}$ has mean $\rho_nG^{\mathrm{ob},1}(U_i,U_j)$. This proves the first assertion of statement~(iii). For statement~(ii), $E_{ij}^{\mathrm{add}}=E_{ij}^+-E_{ij}^{\mathrm{ob}}$, so the first inequality in \eqref{eq:union_bonferroni} and $G^{\mathrm{ob},k}\le1$ give
\begin{align*}
    \mathbb{P}\bigl(E_{ij}^{\mathrm{add}}=1\mid U\bigr)
    =\rho_n^{\mathrm{ob}}G^{\mathrm{ob}}(U_i,U_j)-\mathbb{P}\bigl(E_{ij}^{\mathrm{ob}}=1\mid U\bigr)
    \le\frac{m(m-1)}{2}\rho_n^2
    \le\frac{m^2\rho_n^2}{2}.
\end{align*}

Next, we verify \cref{assump:graphon} for $\bE^+$, whose graphon is $G^{\mathrm{ob}}$ and whose sparsity level is $\rho_n^{\mathrm{ob}}$. For every $u$, we have $\int_0^1G^{\mathrm{ob}}(u,t)\,\diff t\ge m^{-1}\int_0^1G^{\mathrm{ob},1}(u,t)\,\diff t\ge c_l/m$. The moment bounds hold with $c_u=1$, because $G^{\mathrm{ob}}\le1$. Since $\log\rho_n^{\mathrm{ob}}/{\log n}$ and $\log\rho_n/{\log n}$ differ by $\log m/{\log n}$, which tends to zero, the two conditions on the sparsity level hold for $\rho_n^{\mathrm{ob}}$ because they hold for $\rho_n$. The graphon has the form \eqref{eq:union_graphon}. It remains to verify the Bernstein condition. Setting $v=t$ in \eqref{eq:union_graphon}, multiplying by $\psi_k^{\mathrm{ob}}(t)$ and integrating over $t$, we obtain, for almost every $u$,
\begin{align*}
    \bigl|\lambda_k^{\mathrm{ob}}\psi_k^{\mathrm{ob}}(u)\bigr|
    =\biggl|\int_0^1G^{\mathrm{ob}}(u,t)\psi_k^{\mathrm{ob}}(t)\,\diff t\biggr|
    \le\biggl(\int_0^1G^{\mathrm{ob}}(u,t)^2\,\diff t\biggr)^{1/2}
    \le1,
\end{align*}
by the Cauchy--Schwarz inequality and $G^{\mathrm{ob}}\le1$. Hence $|\psi_k^{\mathrm{ob}}(U_i)|\le1/|\lambda_r^{\mathrm{ob}}|$ almost surely for every $k$. A random variable $X$ that is bounded by $b/2$ in absolute value satisfies the Bernstein condition with parameter $b$, because then $|X-\mu|\le b$ and $\mathbb{E}[|X-\mu|^p]\le\sigma^2b^{p-2}$ for every integer $p\ge2$, with $\mu$ and $\sigma^2$ the mean and the variance of $X$. The condition therefore holds with the parameter $2/|\lambda_r^{\mathrm{ob}}|$ for every $k$.

For \cref{assump:independence}, parts~(i) and~(ii) do not involve the graphs. The variables $V_{ij}$ are independent of all the other variables jointly. Parts~(iii) and~(iv) for $(\bE^{\mathrm{ob},1},\ldots,\bE^{\mathrm{ob},m})$ therefore remain true when the variables $V_{ij}$ are added to the candidate graphs, and $\bE^+$ is a function of $U$, the candidate graphs and the variables $V_{ij}$. Hence the treatments are independent of $U$, $f(\cdot)$, the candidate graphs and $\bE^+$, and, conditional on $U$, the potential outcome functions are independent of the candidate graphs and $\bE^+$.

Finally, the pair $(\bE,\bE^+)$ satisfies the conditions of \cref{thm:supersampling}. Statements~(i) and~(iii) give \cref{assump:two_random_graph}, the relation $E_{ij}^+\ge E_{ij}$, \cref{assump:graphon} for $\bE^+$, and \cref{assump:independence} for the pair, which is part of the tuple. \Cref{assump:anonymous,assump:smoothness} and the positivity of $(\sigma_{\mathrm{AIE}}^{\mathrm{ob}})^2$, which is the variance of \cref{thm:supersampling} for the graphon $G^{\mathrm{ob}}$, are conditions of \cref{cor:composite_graph}, and the conditions on the true graph are part of \cref{assump:graphon} for the first candidate.
\end{proof}

The next lemma bounds the operator norm of the matrix $\bE^{\mathrm{add}}=\bE^+-\bE^{\mathrm{ob}}$ of the added edges.

\begin{lemma}\label{lem:union_norms}
Under the setting of \cref{lem:union_coupling}, the matrix $\bE^{\mathrm{add}}$ in \eqref{eq:union_added_edges} satisfies, with probability tending to one,
\begin{align*}
    \|\bE^{\mathrm{add}}\|_{\op}\le m^2n\rho_n^2.
\end{align*}
\end{lemma}

\begin{proof}[Proof of \cref{lem:union_norms}]
The operator norm of the symmetric matrix $\bE^{\mathrm{add}}$ is at most its largest row sum. Fix $i$. Conditional on $U$, the row sum $\sum_{j\ne i}E_{ij}^{\mathrm{add}}$ is a sum of independent Bernoulli variables with means at most $m^2\rho_n^2/2$, by statement~(ii) of \cref{lem:union_coupling}. It is therefore stochastically smaller than a binomial variable $X$ with parameters $n$ and $m^2\rho_n^2/2$, and the Chernoff bound $\mathbb{P}(X\ge2\mathbb{E}[X])\le\exp(-\mathbb{E}[X]/3)$ and a union bound over $i$ give
\begin{align*}
    \mathbb{P}\biggl(\max\nolimits_i\sum_{j\ne i}E_{ij}^{\mathrm{add}}>m^2n\rho_n^2\biggr)
    \le n\exp\biggl(-\frac{m^2n\rho_n^2}{6}\biggr).
\end{align*}
The right-hand side tends to zero, because the condition $\liminf\log\rho_n/{\log n}>-1/2$ implies $n\rho_n^2/{\log n}\to\infty$.
\end{proof}

\begin{proof}[Proof of \cref{cor:composite_graph}]
Since $\rho_n\to0$, we have $m\rho_n<1$ for all sufficiently large $n$, and for these $n$ we construct $\bE^+$ as in \cref{lem:union_coupling}, on an enlarged probability space that carries the variables $V_{ij}$. By that lemma, \cref{thm:supersampling} applies to the true graph $\bE$ and the graph $\bE^+$, and gives
\begin{align}\label{eq:union_limits}
    \frac{\hat{\tau}^{\mathrm{PC}}_{\mathrm{AIE}}(\bE^+)-\tau_{\mathrm{AIE}}}{\sqrt{\rho_n^{\mathrm{ob}}}\,\sigma_{\mathrm{AIE}}^{\mathrm{ob}}}\Rightarrow\mathcal{N}(0,1)
    \qquad\text{and}\qquad
    \frac{\hat{\tau}^{\mathrm{PC}}_{\mathrm{AIE}}(\bE^+)-\bar{\tau}_{\mathrm{AIE}}}{\sqrt{\rho_n^{\mathrm{ob}}}\,\sigma_{\mathrm{AIE}}^{\mathrm{ob}}}\Rightarrow\mathcal{N}(0,1),
\end{align}
with $\rho_n^{\mathrm{ob}}=m\rho_n$ and the variance $(\sigma_{\mathrm{AIE}}^{\mathrm{ob}})^2$ of \cref{cor:composite_graph}.

We compare the estimators computed from $\bE^+$ and from $\bE^{\mathrm{ob}}$ by \cref{lem:two_graphs}, with the true graph $\bE$ as the interference graph, $\bE^{(1)}=\bE^+$ and $\bE^{(2)}=\bE^{\mathrm{ob}}$. We verify the conditions of that lemma. By \cref{lem:union_coupling}, the pair $(\bE,\bE^+)$ satisfies the conditions of \cref{thm:supersampling}. By statement~(ii) of \cref{lem:super_preliminaries} for this pair, $\bE$ satisfies \cref{assump:random_graph_graphon} with $G^{\mathrm{ob},1}$ and $\rho_n$, and $\bE^+$ satisfies it with $G^{\mathrm{ob}}$ and $\rho_n^{\mathrm{ob}}$. \Cref{assump:graphon} for the first candidate gives the lower bound $c_l$ on the function $g_1$ of the true graph and, by \cref{lem:weighted_degree_lower}, $n\rho_n/{\log n}\to\infty$. By statement~(iii) of \cref{lem:union_coupling}, \cref{assump:graphon} holds for $\bE^+$, whose graphon has rank $r$, and \cref{assump:independence} holds for the tuple of the candidate graphs and $\bE^+$. Since $\bE$ is the first candidate and $\bE^{\mathrm{ob}}$ is a function of the candidate graphs, parts~(ii) and~(iii) of \cref{assump:independence} hold for $(\bE,\bE^+,\bE^{\mathrm{ob}})$. \Cref{assump:anonymous,assump:smoothness} are conditions of \cref{cor:composite_graph}. The matrix $\Delta$ in \eqref{eq:two_graphs_H} is $\bE^{\mathrm{ob}}-\bE^+=-\bE^{\mathrm{add}}$. By \cref{lem:union_norms}, its operator norm is at most $\omega_n=m^2n\rho_n^2$ with probability tending to one, and $\omega_n/(n\rho_n^{\mathrm{ob}})=m\rho_n\to0$.

The leading term in \eqref{eq:two_graphs} is zero, because $E_{ij}^{\mathrm{add}}E_{ij}=0$ for all $i\ne j$ by statement~(i) of \cref{lem:union_coupling}. The remainder terms in \eqref{eq:two_graphs} are of the orders $B\omega_n/\sqrt n=m^2B\sqrt n\,\rho_n^2$, $B\omega_n/(n\rho_n)=m^2B\rho_n$ and $B/\sqrt n$. Dividing \eqref{eq:two_graphs} by $\sqrt{\rho_n^{\mathrm{ob}}}=\sqrt{m\rho_n}$, we obtain
\begin{align}\label{eq:union_difference}
    \frac{\hat{\tau}^{\mathrm{PC}}_{\mathrm{AIE}}(\bE^{\mathrm{ob}})-\hat{\tau}^{\mathrm{PC}}_{\mathrm{AIE}}(\bE^+)}{\sqrt{\rho_n^{\mathrm{ob}}}}
    =O_p\Bigl(B\sqrt{n\rho_n^3}\Bigr)+O_p\bigl(B\sqrt{\rho_n}\bigr)+O_p\biggl(\frac{B}{\sqrt{n\rho_n}}\biggr).
\end{align}
The three terms tend to zero in probability, because the condition $\limsup\log\rho_n/{\log n}<-1/3$ gives $n\rho_n^3\to0$ and $\rho_n\to0$, and the condition $\liminf\log\rho_n/{\log n}>-1/2$ gives $n\rho_n\to\infty$. Combining \eqref{eq:union_limits} and \eqref{eq:union_difference}, we obtain the two limits in \cref{cor:composite_graph} by Slutsky's theorem.
\end{proof}

%% file: sections/unweighted_graph_with_misspecification.tex
\section{Proofs for \crefpdf{Section}{sec:subsampling}: Random Subgraphs}\label{appendix:subgraph}

This appendix proves \cref{thm:subsampling}. The estimator in the theorem is computed from the matrix $\bE^{\mathrm{ob}}/p$, and we first show that it is $p^{-1}$ times the estimator $\hat{\tau}^{\mathrm{PC}}_{\mathrm{AIE}}(\bE^{\mathrm{ob}})$ computed from the observed graph (\cref{lem:sub_rescaling}). The observed graph keeps each edge of the true graph with probability $p$, so it is a random graph with the graphon $G$ of the true graph and with the sparsity level $p\rho_n$. The pair $(\bE,\bE^{\mathrm{ob}})$ therefore satisfies the conditions of \cref{thm:supersampling} except the relation $E_{ij}^{\mathrm{ob}}\ge E_{ij}$, and the expansion \eqref{eq:super_expansion} and \cref{lem:super_preliminaries,lem:super_I2,lem:super_I3,lem:super_I4} of Appendix~\ref{proof:thm_supersampling} apply to $\hat{\tau}^{\mathrm{PC}}_{\mathrm{AIE}}(\bE^{\mathrm{ob}})$. The one new step concerns the leading term in \eqref{eq:super_I2}. Each unit keeps about the fraction $p$ of its neighbors, so this term is close to $p\,\tau_{\mathrm{AIE}}$ and not to $\tau_{\mathrm{AIE}}$, and the factor $p^{-1}$ in the estimator corrects for this. We use the notation of Appendix~\ref{proof:thm_supersampling}. As there, $O_p$ and $o_p$ refer to $n\to\infty$.

We begin with the estimator. In \cref{sec:subsampling}, the modified estimator is obtained by running Algorithm~\ref{alg:pc_balancing_estimator} with $\hat N_i=N_i^{\mathrm{ob}}/p$ and $\hat M_i=M_i^{\mathrm{ob}}/p$ in place of $N_i$ and $M_i$. These are the numbers that Step~1 of the algorithm computes from the matrix $\hat{\bE}=\bE^{\mathrm{ob}}/p$ of \cref{sec:subsampling}, and \cref{thm:subsampling} writes the modified estimator as the output $\hat{\tau}^{\mathrm{PC}}_{\mathrm{AIE}}(\bE^{\mathrm{ob}}/p)$ of the algorithm run with this matrix in place of $\bE$.

\begin{lemma}\label{lem:sub_rescaling}
Under the setting of \cref{thm:subsampling}, let Algorithm~\ref{alg:pc_balancing_estimator} be run with the matrix $\bE^{\mathrm{ob}}/p$ and with the matrix $\bE^{\mathrm{ob}}$ in place of $\bE$, with the same choice of eigenvectors in Step~2 when eigenvalues are tied in absolute value. Then
\begin{align}\label{eq:sub_rescaling}
    \hat{\tau}^{\mathrm{PC}}_{\mathrm{AIE}}(\bE^{\mathrm{ob}}/p)=\frac{1}{p}\,\hat{\tau}^{\mathrm{PC}}_{\mathrm{AIE}}(\bE^{\mathrm{ob}}).
\end{align}
\end{lemma}

\begin{proof}[Proof of \cref{lem:sub_rescaling}]
The matrices $\bE^{\mathrm{ob}}/p$ and $\bE^{\mathrm{ob}}$ have the same eigenvectors, and the eigenvalues of the first are those of the second divided by $p$, so Step~2 selects the same eigenvectors $\hat\psi_1^{\mathrm{ob}},\ldots,\hat\psi_r^{\mathrm{ob}}$ for both matrices. For the matrix $\bE^{\mathrm{ob}}/p$, Step~1 computes the numbers $N_i^{\mathrm{ob}}/p$ and $M_i^{\mathrm{ob}}/p$. By \eqref{eq:centered_count}, the vector of the factors that multiply $Y_1,\ldots,Y_n$ in Step~4 then differs from the vector with the entries $(M_i^{\mathrm{ob}}-\pi N_i^{\mathrm{ob}})/\{p\pi(1-\pi)\}$ by a linear combination of the selected eigenvectors, and the equations in Step~3 state that it is orthogonal to these eigenvectors. As in the proof of statement~(i) of \cref{lem:pc_preliminaries}, it is therefore the orthogonal projection of the latter vector onto the orthogonal complement of the span of the selected eigenvectors. By the same argument for the matrix $\bE^{\mathrm{ob}}$, the vector of the weights $\hat\gamma_i^{\mathrm{ob}}$ in \eqref{eq:super_weight} is the projection of the vector with the entries $(M_i^{\mathrm{ob}}-\pi N_i^{\mathrm{ob}})/\{\pi(1-\pi)\}$ onto the same subspace. A projection is linear, so the factor that multiplies $Y_i$ is $\hat\gamma_i^{\mathrm{ob}}/p$, which gives \eqref{eq:sub_rescaling}.
\end{proof}

We next verify that the pair $(\bE,\bE^{\mathrm{ob}})$ satisfies the conditions of \cref{thm:supersampling} except the relation $E_{ij}^{\mathrm{ob}}\ge E_{ij}$. \Cref{assump:two_random_graph} is a condition of \cref{thm:subsampling}. Conditional on $U$, a pair $i<j$ is an edge of the true graph with probability $\rho_nG(U_i,U_j)$, because $G\le1$ and $\rho_n\le1$. By the conditions of \cref{thm:subsampling}, an edge of the true graph is an edge of the observed graph with conditional probability $p$, and $E_{ij}^{\mathrm{ob}}=0$ when $E_{ij}=0$. Conditional on $U$, the variable $E_{ij}^{\mathrm{ob}}$ is therefore Bernoulli with mean $p\rho_nG(U_i,U_j)$, so in \cref{assump:two_random_graph} we can take
\begin{align}\label{eq:sub_observed_graphon}
    G^{\mathrm{ob}}=G
    \qquad\text{and}\qquad
    \rho_n^{\mathrm{ob}}=p\rho_n.
\end{align}
In this appendix, $G^{\mathrm{ob}}$ and $\rho_n^{\mathrm{ob}}$ denote this graphon and this sparsity level. \Cref{assump:graphon} holds for $\bE$ by the conditions of \cref{thm:subsampling}. It then holds for $\bE^{\mathrm{ob}}$, because the graphon is the same and, since $p$ is a constant, $\log(p\rho_n)/{\log n}$ has the same lower and upper limits as $\log\rho_n/{\log n}$. \Cref{assump:anonymous,assump:smoothness} hold, and \cref{assump:independence} holds for $(\bE,\bE^{\mathrm{ob}})$, by the conditions of \cref{thm:subsampling}. The conditions of \cref{thm:supersampling} on the true graph are part of \cref{assump:graphon} for $\bE$, which contains the condition $\liminf\log\rho_n/{\log n}>-1/2$ and the bound $g_1(u)\ge c_l$ for every $u$, where $g_1(u)=\int_0^1G(u,t)\,\diff t$ because $G\le1$. Finally, since $G^{\mathrm{ob}}=G$, the variance $(\sigma_{\mathrm{AIE}}^{\mathrm{ob}})^2$ in \cref{thm:supersampling} is the variance $\sigma_{\mathrm{AIE}}^2$ in \cref{thm:limit_theorem}, and the variance in \cref{thm:subsampling} is
\begin{align}\label{eq:sub_variance}
    \bigl(\sigma_{\mathrm{AIE}}^{\mathrm{sub}}\bigr)^2=\frac{\sigma_{\mathrm{AIE}}^2}{p}.
\end{align}
Hence $\sigma_{\mathrm{AIE}}^2$ is positive by the conditions of \cref{thm:subsampling}, and all conditions of \cref{thm:supersampling} hold except the relation $E_{ij}^{\mathrm{ob}}\ge E_{ij}$. \Cref{lem:super_preliminaries,lem:super_I3,lem:super_I4} and the first assertion \eqref{eq:super_I2} of \cref{lem:super_I2} do not need this relation, so they apply, with $G^{\mathrm{ob}}$ and $\rho_n^{\mathrm{ob}}$ in \eqref{eq:sub_observed_graphon}.

The proof also uses the conditional distribution of the observed graph given the true graph. By \cref{assump:two_random_graph}, conditional on $U$, the pairs $(E_{ij},E_{ij}^{\mathrm{ob}})$, $i<j$, are independent. Conditional on $\bE$ and $U$, the variables $E_{ij}^{\mathrm{ob}}$, $i<j$, are therefore independent, and the distribution of $E_{ij}^{\mathrm{ob}}$ depends on $\bE$ only through $E_{ij}$. By the conditions of \cref{thm:subsampling}, this distribution is the Bernoulli distribution with mean $p$ when $E_{ij}=1$, and $E_{ij}^{\mathrm{ob}}=0$ when $E_{ij}=0$.

\begin{proof}[Proof of \cref{thm:subsampling}]
We first treat the leading term in \eqref{eq:super_I2}. Since $E_{ij}^{\mathrm{ob}}\le E_{ij}$, we have $E_{ij}E_{ij}^{\mathrm{ob}}=E_{ij}^{\mathrm{ob}}$, so $\sum_{j\ne i}E_{ij}E_{ij}^{\mathrm{ob}}=N_i^{\mathrm{ob}}$ and $N_i^{\mathrm{ob}}-pN_i=\sum_{j\ne i}E_{ij}(E_{ij}^{\mathrm{ob}}-p)$. On the event $\Xi_n$ in \eqref{eq:super_degree_event}, every $N_i$ is positive, and
\begin{align}\label{eq:sub_leading_centered}
    \frac{1}{n}\sum_{i=1}^n\zeta(U_i)\frac{N_i^{\mathrm{ob}}}{N_i}-\frac{p}{n}\sum_{i=1}^n\zeta(U_i)
    &=\frac{1}{n}\sum_{i=1}^n\frac{\zeta(U_i)}{N_i}\sum_{j\ne i}E_{ij}\bigl(E_{ij}^{\mathrm{ob}}-p\bigr)\notag\\
    &=\frac{1}{n}\sum_{i<j}E_{ij}\bigl(E_{ij}^{\mathrm{ob}}-p\bigr)\biggl(\frac{\zeta(U_i)}{N_i}+\frac{\zeta(U_j)}{N_j}\biggr).
\end{align}
The second equality holds because both matrices are symmetric, so the pair $i<j$ enters the sum of unit $i$ and the sum of unit $j$. Conditional on $\bE$ and $U$, the numbers $\zeta(U_i)$ and $N_i$ are fixed, and the variables $E_{ij}^{\mathrm{ob}}-p$ with $i<j$ and $E_{ij}=1$ are independent with mean zero and variance $p(1-p)\le1/4$. The right-hand side of \eqref{eq:sub_leading_centered} therefore has conditional mean zero, and on $\Xi_n$ its conditional variance is
\begin{align*}
    \frac{p(1-p)}{n^2}\sum_{i<j}E_{ij}\biggl(\frac{\zeta(U_i)}{N_i}+\frac{\zeta(U_j)}{N_j}\biggr)^2
    \le\frac{1}{2n^2}\sum_{i<j}E_{ij}\biggl(\frac{\zeta(U_i)^2}{N_i^2}+\frac{\zeta(U_j)^2}{N_j^2}\biggr)
    =\frac{1}{2n^2}\sum_{i=1}^n\frac{\zeta(U_i)^2}{N_i}
    \le\frac{2B^2}{c_ln^2\rho_n}.
\end{align*}
The equality uses $\sum_{j\ne i}E_{ij}=N_i$, and the last inequality uses $|\zeta(U_i)|\le B$ and $N_i\ge c_ln\rho_n/4$ on $\Xi_n$. The event $\Xi_n$ is determined by $\bE$, so the expectation of $\mathbf{1}_{\Xi_n}$ times the square of the left-hand side of \eqref{eq:sub_leading_centered} is at most $2B^2/(c_ln^2\rho_n)$. By Markov's inequality in the form \eqref{eq:markov} with $\Omega_n'=\Xi_n$, and because $n\rho_n\to\infty$,
\begin{align}\label{eq:sub_leading_centered_bound}
    \frac{1}{n}\sum_{i=1}^n\zeta(U_i)\frac{N_i^{\mathrm{ob}}}{N_i}-\frac{p}{n}\sum_{i=1}^n\zeta(U_i)
    =O_p\biggl(\frac{B}{n\sqrt{\rho_n}}\biggr)
    =O_p\biggl(\frac{B}{\sqrt n}\biggr).
\end{align}
Combining \eqref{eq:sub_leading_centered_bound} with \eqref{eq:super_zeta_average}, we obtain, because $p\le1$ and $\mathbb{P}(\Xi_n)\to1$,
\begin{align}\label{eq:sub_leading}
    \frac{1}{n}\sum_{i=1}^n\frac{\zeta(U_i)}{N_i}\sum_{j\ne i}E_{ij}E_{ij}^{\mathrm{ob}}
    =p\,\tau_{\mathrm{AIE}}+O_p\biggl(\frac{B}{\sqrt n}\biggr).
\end{align}

Since $\rho_n^{\mathrm{ob}}=p\rho_n\le\rho_n$, the error terms in \eqref{eq:super_I2} are $O_p(B\rho_n)$ and $O_p(B/\sqrt n)$, the bound in \eqref{eq:super_I3} is $O_p(B\rho_n)$, and the bound in \eqref{eq:super_I4} is $O_p(B/\sqrt{n\rho_n})$. The terms $O_p(B/\sqrt n)$ are also $O_p(B/\sqrt{n\rho_n})$, because $\rho_n\le1$. Combining \eqref{eq:super_expansion} with \eqref{eq:super_I2}, \eqref{eq:sub_leading}, \eqref{eq:super_I3} and \eqref{eq:super_I4}, we therefore obtain
\begin{align*}
    \hat{\tau}^{\mathrm{PC}}_{\mathrm{AIE}}(\bE^{\mathrm{ob}})
    =I_1+p\,\tau_{\mathrm{AIE}}+O_p(B\rho_n)+O_p\biggl(\frac{B}{\sqrt{n\rho_n}}\biggr).
\end{align*}
We divide by the constant $p$ and use \eqref{eq:sub_rescaling} to obtain
\begin{align}\label{eq:sub_expansion}
    \hat{\tau}^{\mathrm{PC}}_{\mathrm{AIE}}(\bE^{\mathrm{ob}}/p)-\tau_{\mathrm{AIE}}
    =\frac{I_1}{p}+O_p(B\rho_n)+O_p\biggl(\frac{B}{\sqrt{n\rho_n}}\biggr).
\end{align}
The two $O_p$ terms are $o_p(\sqrt{\rho_n})$, because $\rho_n\to0$ and $\sqrt n\,\rho_n\to\infty$ by the conditions on $\log\rho_n/{\log n}$ in \cref{assump:graphon} for $\bE$.

For the term $I_1$, we apply \cref{lem:zeroth_order} with $\tilde{\bE}=\bE^{\mathrm{ob}}$. By statement~(ii) of \cref{lem:super_preliminaries}, the graph $\bE^{\mathrm{ob}}$ satisfies \cref{assump:random_graph_graphon} with $G^{\mathrm{ob}}$ and $\rho_n^{\mathrm{ob}}$. As verified before the proof, \cref{assump:graphon} holds for $\bE^{\mathrm{ob}}$, \cref{assump:smoothness} holds, and \cref{assump:independence} holds for the pair $(\bE,\bE^{\mathrm{ob}})$, which contains $\bE^{\mathrm{ob}}$. The weights in the lemma are then the weights $\hat\gamma_i^{\mathrm{ob}}$ in \eqref{eq:super_weight}, the sparsity level is $p\rho_n$, and the variance is $\sigma_{\mathrm{AIE}}^2$, which is positive. Hence $I_1/(\sqrt{p\rho_n}\,\sigma_{\mathrm{AIE}})\Rightarrow\mathcal{N}(0,1)$. By \eqref{eq:sub_variance}, $\sqrt{p\rho_n}\,\sigma_{\mathrm{AIE}}=p\sqrt{\rho_n}\,\sigma_{\mathrm{AIE}}^{\mathrm{sub}}$, so
\begin{align*}
    \frac{I_1}{p\sqrt{\rho_n}\,\sigma_{\mathrm{AIE}}^{\mathrm{sub}}}\Rightarrow\mathcal{N}(0,1).
\end{align*}
Together with \eqref{eq:sub_expansion}, Slutsky's theorem gives the first limit in \cref{thm:subsampling}.

For the second limit, we compare $\bar{\tau}_{\mathrm{AIE}}$ with $\tau_{\mathrm{AIE}}$. By statement~(v) of \cref{lem:super_preliminaries}, $\bar{\tau}_{\mathrm{AIE}}-\tau_{\mathrm{AIE}}=O_p(B/\sqrt{n\rho_n})$. This is $o_p(\sqrt{\rho_n})$, because $\sqrt n\,\rho_n\to\infty$. The second limit follows from the first by Slutsky's theorem.
\end{proof}

%% file: sections/general_misspecification.tex
\section{Proofs for \crefpdf{Section}{sec:arb_miss}: General Graph Misspecification}\label{appendix:general}

This appendix proves the results of \cref{sec:arb_miss}. Appendix~\ref{proof:thm_arb_miss_upper} proves \cref{thm:arb_miss_upper}, in which the difference between the observed graph and the true graph is independent of the treatments and $\mathbb{E}[\|\bE^{\mathrm{ob}}-\bE\|_{\op}^2]=o(n\rho_n^{3/2})$. Appendix~\ref{proof:thm_arb_miss_lower} proves \cref{thm:arb_miss_lower} by an example in which this expectation is of order $n\rho_n^{3/2}$ and the estimator computed from the observed graph is shifted by a random amount of order $\sqrt{\rho_n}$. Both proofs compare the estimators computed from the observed graph and from the true graph by \cref{lem:two_graphs} of Appendix~\ref{appendix:two_graphs}. Appendix~\ref{proof:thm_arb_miss_treatment} proves \cref{thm:arb_miss_treatment} by an example in which the observed graph depends on the treatments. \Cref{lem:two_graphs} does not apply there, because the observed graph is not independent of the treatments. The two estimators are compared directly, with \cref{lem:two_graphs_spectrum} for the projections onto the selected eigenvectors.

\subsection{Proof of \crefpdf{Theorem}{thm:arb_miss_upper}}\label{proof:thm_arb_miss_upper}

The theorem follows from \cref{thm:limit_theorem} for the true graph once the estimators $\hat{\tau}^{\mathrm{PC}}_{\mathrm{AIE}}(\bE^{\mathrm{ob}})$ and $\hat{\tau}^{\mathrm{PC}}_{\mathrm{AIE}}(\bE)$ are shown to differ by $o_p(\sqrt{\rho_n})$. We compare the two estimators by \cref{lem:two_graphs}, in which the true graph $\bE$ is both the interference graph and the graph $\bE^{(1)}$, and $\bE^{(2)}=\bE^{\mathrm{ob}}$. The leading term in \eqref{eq:two_graphs} is then minus the average over the units $i$ of $\pi f_i'(1,\pi)+(1-\pi)f_i'(0,\pi)$ times the fraction of the neighbors of unit $i$ in the true graph that are not its neighbors in the observed graph. This is the shift of the estimator described after \cref{thm:arb_miss_upper}, and the bound on it is the only step of the proof that needs the exponent $3/2$ in the condition of the theorem. The other steps need only $\mathbb{E}[\|\bE^{\mathrm{ob}}-\bE\|_{\op}^2]=o(n\rho_n)$. In this subsection, $O_p$ and $o_p$ refer to $n\to\infty$.

\begin{proof}[Proof of \cref{thm:arb_miss_upper}]
We first verify the conditions of \cref{lem:two_graphs} for the interference graph $\bE$, with $\bE^{(1)}=\bE$ and $\bE^{(2)}=\bE^{\mathrm{ob}}$. By \cref{assump:two_random_graph}, the latent types are independent and uniformly distributed on $[0,1]$, and, conditional on the latent types, the edges of $\bE$ are independent with the probabilities $\min\{1,\rho_nG(U_i,U_j)\}$. Hence $\bE$ satisfies \cref{assump:random_graph_graphon} with the graphon $G$ and the sparsity level $\rho_n$. \Cref{assump:graphon} for $\bE$ gives the lower bound $c_l$ on the function $g_1$ in \eqref{eqn:g1_def} and a graphon of rank $r$. Its condition $\liminf\log\rho_n/{\log n}>-1/2$ gives $\sqrt n\,\rho_n\to\infty$. Hence $n\rho_n/{\log n}\to\infty$, and $n\rho_n^{3/2}\ge(\sqrt n\,\rho_n)^2\to\infty$ because $\rho_n\le1$. By \cref{assump:two_random_graph}, the matrices $\bE$ and $\bE^{\mathrm{ob}}$ are symmetric, with entries in $\{0,1\}$ and zero diagonal, so both are graphs on the $n$ units in the sense of Appendix~\ref{appendix:two_graphs}. \Cref{assump:anonymous,assump:smoothness} are conditions of the theorem, and so is \cref{assump:independence} for $(\bE,\bE^{\mathrm{ob}})$, whose parts~(ii) and~(iii) are the same for $(\bE,\bE,\bE^{\mathrm{ob}})$.

It remains to choose the numbers $\omega_n$. Let
\begin{align}\label{eq:upper_omega}
    \omega_n=\Bigl(\bigl(1+\mathbb{E}\bigl[\|\bE^{\mathrm{ob}}-\bE\|_{\op}^2\bigr]\bigr)\,n\rho_n^{3/2}\Bigr)^{1/4}.
\end{align}
These numbers are positive, and
\begin{align}\label{eq:upper_omega_rates}
    \frac{\mathbb{E}\bigl[\|\bE^{\mathrm{ob}}-\bE\|_{\op}^2\bigr]}{\omega_n^2}
    \le\frac{\omega_n^2}{n\rho_n^{3/2}}
    =\Biggl(\frac{1+\mathbb{E}\bigl[\|\bE^{\mathrm{ob}}-\bE\|_{\op}^2\bigr]}{n\rho_n^{3/2}}\Biggr)^{1/2}
    \to0,
\end{align}
where the limit holds by the condition of the theorem on $\mathbb{E}[\|\bE^{\mathrm{ob}}-\bE\|_{\op}^2]$ and because $n\rho_n^{3/2}\to\infty$. The matrix $\Delta$ in \eqref{eq:two_graphs_H} is $\bE^{\mathrm{ob}}-\bE$. By Markov's inequality and \eqref{eq:upper_omega_rates}, $\mathbb{P}(\|\Delta\|_{\op}>\omega_n)\le\mathbb{E}[\|\Delta\|_{\op}^2]/\omega_n^2\to0$. Moreover, \eqref{eq:upper_omega_rates} and $\rho_n\le1$ give $\omega_n^2/(n\rho_n)\to0$, and hence
\begin{align}\label{eq:upper_omega_small}
    \frac{\omega_n}{\sqrt{n\rho_n}}\to0
    \qquad\text{and}\qquad
    \frac{\omega_n}{n\rho_n}=\frac{\omega_n}{\sqrt{n\rho_n}}\cdot\frac{1}{\sqrt{n\rho_n}}\to0.
\end{align}
All conditions of \cref{lem:two_graphs} are therefore satisfied, with $\rho_n^{(1)}=\rho_n$ and the numbers $\omega_n$ in \eqref{eq:upper_omega}. Both estimators are computed with the rank $r$ of $G$, which is the rank in \cref{assump:graphon} for $\bE$. Since $\Delta_{ij}E_{ij}=-E_{ij}(1-E_{ij}^{\mathrm{ob}})$ for all $i\ne j$, the lemma gives
\begin{align}\label{eq:upper_expansion}
    \hat{\tau}^{\mathrm{PC}}_{\mathrm{AIE}}(\bE^{\mathrm{ob}})-\hat{\tau}^{\mathrm{PC}}_{\mathrm{AIE}}(\bE)
    &=-\frac{1}{n}\sum_{i=1}^n\frac{\pi f_i'(1,\pi)+(1-\pi)f_i'(0,\pi)}{N_i}\sum_{j\ne i}E_{ij}\bigl(1-E_{ij}^{\mathrm{ob}}\bigr)\notag\\
    &\qquad+O_p\biggl(\frac{B\omega_n}{\sqrt n}\biggr)
     +O_p\biggl(\frac{B\omega_n}{n\rho_n}\biggr)
     +O_p\biggl(\frac{B}{\sqrt n}\biggr),
\end{align}
where, as in \cref{lem:two_graphs}, the summand of unit $i$ is zero when $N_i=0$.

The remainder terms in \eqref{eq:upper_expansion}, divided by $\sqrt{\rho_n}$, are of the orders
\begin{align}\label{eq:upper_remainders}
    \frac{B\omega_n}{\sqrt{n\rho_n}}\to0,
    \qquad
    \frac{B\omega_n}{n\rho_n^{3/2}}=\frac{B\omega_n}{\sqrt{n\rho_n}}\cdot\frac{1}{\sqrt n\,\rho_n}\to0
    \qquad\text{and}\qquad
    \frac{B}{\sqrt{n\rho_n}}\to0,
\end{align}
by \eqref{eq:upper_omega_small} and because $\sqrt n\,\rho_n\to\infty$. Of the properties of $\omega_n$, these limits use only $\omega_n=o(\sqrt{n\rho_n})$. Numbers $\omega_n$ with this property and with $\mathbb{P}(\|\Delta\|_{\op}\le\omega_n)\to1$ exist whenever $\mathbb{E}[\|\bE^{\mathrm{ob}}-\bE\|_{\op}^2]=o(n\rho_n)$, as \eqref{eq:upper_omega} and \eqref{eq:upper_omega_rates} show with $n\rho_n$ in place of $n\rho_n^{3/2}$. By the last assertion of \cref{lem:two_graphs}, with probability tending to one, the leading term in \eqref{eq:upper_expansion} is at most $4B\omega_n^2/(c_ln\rho_n)$ in absolute value, and by \eqref{eq:upper_omega_rates},
\begin{align}\label{eq:upper_leading}
    \frac{1}{\sqrt{\rho_n}}\cdot\frac{4B\omega_n^2}{c_ln\rho_n}
    =\frac{4B}{c_l}\cdot\frac{\omega_n^2}{n\rho_n^{3/2}}\to0.
\end{align}
Combining \eqref{eq:upper_expansion}, \eqref{eq:upper_remainders} and \eqref{eq:upper_leading}, we obtain
\begin{align}\label{eq:upper_difference}
    \hat{\tau}^{\mathrm{PC}}_{\mathrm{AIE}}(\bE^{\mathrm{ob}})-\hat{\tau}^{\mathrm{PC}}_{\mathrm{AIE}}(\bE)=o_p\bigl(\sqrt{\rho_n}\bigr).
\end{align}

We now verify the conditions of \cref{thm:limit_theorem} for the true graph. It satisfies \cref{assump:random_graph_graphon}, as shown above, and \cref{assump:graphon,assump:anonymous,assump:smoothness} are conditions of \cref{thm:arb_miss_upper}. \Cref{assump:independence} for the pair $(\bE,\bE^{\mathrm{ob}})$ implies the same assumption for $\bE$ alone, and the variance $\sigma_{\mathrm{AIE}}^2$ in \cref{thm:arb_miss_upper} is the variance in \cref{thm:limit_theorem} and is positive. Hence
\begin{align}\label{eq:upper_limits}
    \frac{\hat{\tau}^{\mathrm{PC}}_{\mathrm{AIE}}(\bE)-\tau_{\mathrm{AIE}}}{\sqrt{\rho_n}\,\sigma_{\mathrm{AIE}}}\Rightarrow\mathcal{N}(0,1)
    \qquad\text{and}\qquad
    \frac{\hat{\tau}^{\mathrm{PC}}_{\mathrm{AIE}}(\bE)-\bar{\tau}_{\mathrm{AIE}}}{\sqrt{\rho_n}\,\sigma_{\mathrm{AIE}}}\Rightarrow\mathcal{N}(0,1).
\end{align}
Combining \eqref{eq:upper_limits} and \eqref{eq:upper_difference}, we obtain the two limits in \cref{thm:arb_miss_upper} by Slutsky's theorem.
\end{proof}

\subsection{Proof of \crefpdf{Theorem}{thm:arb_miss_lower}}\label{proof:thm_arb_miss_lower}

We prove the theorem by an example in which both graphons are constant and the outcome of each unit is the sum of its treatment and of the fraction of its neighbors that are treated. The observed graph is equal to the true graph when $U_1>1/2$. When $U_1\le1/2$, each pair of units is drawn again with probability $\sqrt{\rho_n}$, independently of the other pairs and of the true graph, so that the fraction of the neighbors of a unit in the true graph that are not its neighbors in the observed graph, averaged over the units, is about $\sqrt{\rho_n}$. For these outcomes, $\pi f_i'(1,\pi)+(1-\pi)f_i'(0,\pi)=1$, and the leading term in \eqref{eq:two_graphs} is minus this average (\cref{lem:lower_missing}). By \cref{lem:two_graphs}, the estimator computed from the observed graph is therefore shifted by about $-\sqrt{\rho_n}$ when $U_1\le1/2$, and the two estimators are equal when $U_1>1/2$. The pairs that are drawn again change the adjacency matrix by a matrix whose expected squared operator norm is of order $n\rho_n^{3/2}$ (\cref{lem:lower_opnorm}).

In the example, $\pi=1/2$, $\rho_n=n^{-1/4}$, both graphons are $G=G^{\mathrm{ob}}\equiv1$, both sparsity levels are $\rho_n$, and $f_i(w,x)=w+x$ for every unit $i$. The latent types $U_1,\ldots,U_n$ are independent and uniformly distributed on $[0,1]$, and the treatments $W_1,\ldots,W_n$ are independent Bernoulli variables with mean $1/2$. The variables $E_{ij}$, $E_{ij}'$ and $\chi_{ij}$, $1\le i<j\le n$, are independent Bernoulli variables, with mean $\rho_n$ for $E_{ij}$ and $E_{ij}'$ and with mean $\sqrt{\rho_n}$ for $\chi_{ij}$. The five families $(U_i)_{i=1}^n$, $(W_i)_{i=1}^n$, $(E_{ij})_{i<j}$, $(E_{ij}')_{i<j}$ and $(\chi_{ij})_{i<j}$ are independent of each other. For $i<j$, let
\begin{align}\label{eq:lower_graphs}
    E_{ij}^{\mathrm{ob}}=E_{ij}+\mathbf{1}\Bigl\{U_1\le\frac{1}{2}\Bigr\}\,\chi_{ij}(E_{ij}'-E_{ij}),
\end{align}
so that $E_{ij}^{\mathrm{ob}}=E_{ij}'$ when $U_1\le1/2$ and $\chi_{ij}=1$, and $E_{ij}^{\mathrm{ob}}=E_{ij}$ otherwise. Let $\bE$ and $\bE^{\mathrm{ob}}$ be the symmetric matrices with the entries $E_{ij}$ and $E_{ij}^{\mathrm{ob}}$ above the diagonal and with zero diagonal. As in Appendix~\ref{appendix:weighted}, we write $U=(U_i)_{i=1}^n$ when we condition on the latent types. In this subsection, $\Delta=\bE^{\mathrm{ob}}-\bE$, which is the matrix $\Delta$ in \eqref{eq:two_graphs_H} for $\bE^{(1)}=\bE$ and $\bE^{(2)}=\bE^{\mathrm{ob}}$, the number $N_i$ is the degree of unit $i$ in $\bE$, and $O_p$ and $o_p$ refer to $n\to\infty$. The variable $\delta_n$ in \cref{thm:arb_miss_lower} is
\begin{align}\label{eq:lower_delta}
    \delta_n=-\sqrt{\rho_n}\,\mathbf{1}\Bigl\{U_1\le\frac{1}{2}\Bigr\}.
\end{align}

By \eqref{eq:lower_graphs}, $\Delta_{ij}=\mathbf{1}\{U_1\le1/2\}\,\chi_{ij}(E_{ij}'-E_{ij})$ for $i<j$. The product $\chi_{ij}(E_{ij}'-E_{ij})$ is equal to one when $\chi_{ij}=1$, $E_{ij}'=1$ and $E_{ij}=0$, to minus one when $\chi_{ij}=1$, $E_{ij}'=0$ and $E_{ij}=1$, and to zero otherwise. It therefore takes each of the values $1$ and $-1$ with probability $\rho_n^{3/2}(1-\rho_n)$, and these products are independent for different pairs and independent of the latent types. Conditional on the latent types, the entries of $\Delta$ above the diagonal are thus independent, symmetrically distributed and at most one in absolute value.

\begin{lemma}\label{lem:lower_opnorm}
In the example \eqref{eq:lower_graphs}, there is a constant $C$ that does not depend on $n$ such that, for every $n\ge2$,
\begin{align}\label{eq:lower_opnorm}
    (n-1)\rho_n^{3/2}(1-\rho_n)
    \le\mathbb{E}\bigl[\|\bE^{\mathrm{ob}}-\bE\|_{\op}^2\bigr]
    \le18(n-1)\rho_n^{3/2}(1-\rho_n)+C(1+\log n).
\end{align}
Hence $\mathbb{E}\bigl[\|\bE^{\mathrm{ob}}-\bE\|_{\op}^2\bigr]=\Theta(n\rho_n^{3/2})$.
\end{lemma}

\begin{proof}[Proof of \cref{lem:lower_opnorm}]
For the lower bound, the Frobenius norm of an $n\times n$ matrix is at most $\sqrt n$ times its operator norm. For $i\ne j$, the entry $\Delta_{ij}$ is zero when $U_1>1/2$ and is equal to $1$ or $-1$ with conditional probability $2\rho_n^{3/2}(1-\rho_n)$ when $U_1\le1/2$, so $\mathbb{E}[\Delta_{ij}^2]=\rho_n^{3/2}(1-\rho_n)$. Hence
\begin{align*}
    \mathbb{E}\bigl[\|\Delta\|_{\op}^2\bigr]
    \ge\frac{1}{n}\sum_{i\ne j}\mathbb{E}\bigl[\Delta_{ij}^2\bigr]
    =(n-1)\rho_n^{3/2}(1-\rho_n).
\end{align*}

For the upper bound, $\Delta=0$ when $U_1>1/2$. Conditional on the latent types, when $U_1\le1/2$, the matrix $\Delta$ is symmetric with zero diagonal, and its entries above the diagonal are independent, are symmetrically distributed, are at most one in absolute value, and have variance $2\rho_n^{3/2}(1-\rho_n)$. The sum of the variances of the entries in each row is then $v_n=2(n-1)\rho_n^{3/2}(1-\rho_n)$. Corollary~3.12 of \citet{bandeira2016sharp}, with $\varepsilon=1/2$ in their notation, therefore gives a universal constant $C$ such that, when $U_1\le1/2$, for every $t\ge0$,
\begin{align}\label{eq:lower_tail}
    \mathbb{P}\bigl(\|\Delta\|_{\op}\ge3\sqrt{v_n}+t\bigm|U\bigr)\le ne^{-t^2/C}.
\end{align}
Let $X$ be the positive part of $\|\Delta\|_{\op}-3\sqrt{v_n}$. Then $\|\Delta\|_{\op}^2\le18v_n+2X^2$, and by \eqref{eq:lower_tail}, when $U_1\le1/2$,
\begin{align*}
    \mathbb{E}[X^2\mid U]
    =\int_0^\infty2t\,\mathbb{P}(X>t\mid U)\,\diff t
    \le\int_0^\infty2t\min\bigl\{1,ne^{-t^2/C}\bigr\}\,\diff t
    =C(1+\log n).
\end{align*}
In the last step, the integral over $t\le\sqrt{C\log n}$, where the minimum is one, is $C\log n$, and the integral over $t>\sqrt{C\log n}$ is $C$. Hence $\mathbb{E}[\|\Delta\|_{\op}^2\mid U]\le18v_n+2C(1+\log n)$ when $U_1\le1/2$. Since $\mathbb{P}(U_1\le1/2)=1/2$ and $9v_n=18(n-1)\rho_n^{3/2}(1-\rho_n)$, taking the expectation over the latent types gives the upper bound in \eqref{eq:lower_opnorm}.

For the last assertion, $n\rho_n^{3/2}=n^{5/8}$. For $n\ge2$, we have $n-1\ge n/2$ and $1-\rho_n\ge1-2^{-1/4}>1/10$, and $(1+\log n)/n^{5/8}$ is bounded. Hence the two sides of \eqref{eq:lower_opnorm} are bounded below and above by constant multiples of $n\rho_n^{3/2}$.
\end{proof}

We turn to the leading term in \eqref{eq:two_graphs}. The two graphs differ on an edge of $\bE$ when this edge is missing from $\bE^{\mathrm{ob}}$, and, when $U_1\le1/2$, each edge of $\bE$ is missing with probability $\sqrt{\rho_n}(1-\rho_n)$, independently of the other edges.

\begin{lemma}\label{lem:lower_missing}
In the example \eqref{eq:lower_graphs}, let $\Delta=\bE^{\mathrm{ob}}-\bE$, let $N_i$ be the degree of unit $i$ in $\bE$, and let $\delta_n$ be the variable in \eqref{eq:lower_delta}. Then
\begin{align}\label{eq:lower_missing}
    \frac{1}{n}\sum_{i=1}^n\frac{1}{N_i}\sum_{j\ne i}\Delta_{ij}E_{ij}
    =(1-\rho_n)\,\delta_n+O_p\biggl(\frac{1}{n\rho_n^{1/4}}\biggr),
\end{align}
where the summand of unit $i$ is zero when $N_i=0$.
\end{lemma}

\begin{proof}[Proof of \cref{lem:lower_missing}]
Let $\Xi_n$ be the event in \eqref{eq:super_degree_event} with $c_l=1$, that is, the event that $n\rho_n/4\le N_i\le2n\rho_n$ for every $i$. It is determined by $\bE$. The graph $\bE$ satisfies \cref{assump:random_graph_graphon} with $G\equiv1$, the function $g_1$ in \eqref{eqn:g1_def} is identically one, and $n\rho_n/{\log n}\to\infty$, so $\mathbb{P}(\Xi_n)\to1$ by \cref{lem:weighted_degree_lower}.

The entries of both adjacency matrices are zero or one, so $\Delta_{ij}E_{ij}=-E_{ij}(1-E_{ij}^{\mathrm{ob}})$ for $i\ne j$, and by \eqref{eq:lower_graphs}, $E_{ij}(1-E_{ij}^{\mathrm{ob}})=\mathbf{1}\{U_1\le1/2\}\,E_{ij}\chi_{ij}(1-E_{ij}')$ for $i<j$. Each pair $i<j$ appears in the sum of unit $i$ and in the sum of unit $j$. On $\Xi_n$, every $N_i$ is positive, and
\begin{align}\label{eq:lower_missing_pairs}
    \frac{1}{n}\sum_{i=1}^n\frac{1}{N_i}\sum_{j\ne i}\Delta_{ij}E_{ij}
    =-\frac{\mathbf{1}\{U_1\le1/2\}}{n}\sum_{i<j}E_{ij}\biggl(\frac{1}{N_i}+\frac{1}{N_j}\biggr)\chi_{ij}(1-E_{ij}').
\end{align}
The variables $\chi_{ij}(1-E_{ij}')$, $i<j$, are independent Bernoulli variables with mean $\sqrt{\rho_n}(1-\rho_n)$, and they are independent of the latent types and of $\bE$. We take the conditional mean and the conditional variance of the right-hand side of \eqref{eq:lower_missing_pairs} given the latent types and $\bE$. On $\Xi_n$, the sum of $E_{ij}(1/N_i+1/N_j)$ over $i<j$ is $n$, because each unit $i$ has $N_i$ neighbors and each of them contributes $1/N_i$. The conditional mean is therefore $-\mathbf{1}\{U_1\le1/2\}\sqrt{\rho_n}(1-\rho_n)=(1-\rho_n)\delta_n$. The conditional variance is at most
\begin{align*}
    \frac{\sqrt{\rho_n}}{n^2}\sum_{i<j}E_{ij}\biggl(\frac{1}{N_i}+\frac{1}{N_j}\biggr)^2
    \le\frac{\sqrt{\rho_n}}{n^2}\biggl(\frac{8}{n\rho_n}\biggr)^2n^2\rho_n
    =\frac{64}{n^2\sqrt{\rho_n}},
\end{align*}
because, on $\Xi_n$, every $N_i$ is at least $n\rho_n/4$ and $\sum_{i<j}E_{ij}$, which is half the sum of the degrees, is at most $n^2\rho_n$. Hence, on $\Xi_n$, the conditional second moment of the difference between the left-hand side of \eqref{eq:lower_missing} and $(1-\rho_n)\delta_n$ is at most $64/(n^2\sqrt{\rho_n})$, and \eqref{eq:lower_missing} follows from Markov's inequality in the form \eqref{eq:markov}, applied to the square of this difference with the events $\Xi_n$.
\end{proof}

\begin{proof}[Proof of \cref{thm:arb_miss_lower}]
We first verify that the example \eqref{eq:lower_graphs} satisfies the conditions of the theorem. Conditional on the latent types, the indicator of $\{U_1\le1/2\}$ is fixed and the pair $(E_{ij},E_{ij}^{\mathrm{ob}})$ is a function of $(E_{ij},E_{ij}',\chi_{ij})$, so these pairs are independent for different $i<j$. Conditional on the latent types, $E_{ij}$ is a Bernoulli variable with mean $\rho_n$, and so is $E_{ij}^{\mathrm{ob}}$, because it is equal to $E_{ij}'$ when $U_1\le1/2$ and $\chi_{ij}=1$ and to $E_{ij}$ otherwise, and $\chi_{ij}$ is independent of $E_{ij}$ and $E_{ij}'$. Hence \cref{assump:two_random_graph} holds with $G=G^{\mathrm{ob}}\equiv1$ and $\rho_n^{\mathrm{ob}}=\rho_n$. \Cref{assump:graphon} holds for $\bE$ with $c_l=c_u=1$, $r=1$, $\lambda_1=1$ and $\psi_1\equiv1$, because the function $g_1$ in \eqref{eqn:g1_def} is identically one, $\log\rho_n/{\log n}=-1/4$ for every $n\ge2$, and the constant variable $\psi_1(U_i)$ satisfies the Bernstein condition, both sides of which are zero. \Cref{assump:anonymous} holds with the outcomes $Y_i=W_i+M_i/N_i$, and \cref{assump:smoothness} holds with $B=2$, because $|f_i(w,x)|\le2$, the derivative of $f_i(w,x)$ in $x$ is one, and the higher derivatives are zero. \Cref{assump:independence} holds for $(\bE,\bE^{\mathrm{ob}})$. Parts~(i) and~(iv) hold because the functions $f_i$ are not random and are the same for all units, part~(ii) holds by construction, and part~(iii) holds because the two graphs are functions of the latent types and of the variables $E_{ij}$, $E_{ij}'$ and $\chi_{ij}$, all of which are independent of the treatments. The order of $\mathbb{E}[\|\bE^{\mathrm{ob}}-\bE\|_{\op}^2]$ is given by \cref{lem:lower_opnorm}. It remains to prove the last assertion of the theorem, with $\delta_n$ defined in \eqref{eq:lower_delta}.

We apply \cref{lem:two_graphs} with the interference graph $\bE$, with $\bE^{(1)}=\bE$ and $\bE^{(2)}=\bE^{\mathrm{ob}}$, and with $\omega_n=\sqrt n\,\rho_n^{5/8}$. Its conditions hold. As verified above, $\bE$ satisfies \cref{assump:random_graph_graphon,assump:graphon} with the sparsity level $\rho_n$ and a graphon of rank one, $g_1\equiv1$, \cref{assump:anonymous,assump:smoothness} hold, and parts~(ii) and~(iii) of \cref{assump:independence} hold for $(\bE,\bE,\bE^{\mathrm{ob}})$. Moreover, $n\rho_n/{\log n}\to\infty$ and $\omega_n/(n\rho_n)=n^{-13/32}\to0$. By \cref{lem:lower_opnorm} and Markov's inequality, the probability that $\|\Delta\|_{\op}>\omega_n$ is at most $\mathbb{E}[\|\Delta\|_{\op}^2]/\omega_n^2=O(\rho_n^{1/4})$, so $\|\Delta\|_{\op}\le\omega_n$ with probability tending to one. Both estimators are computed with $r=1$, the rank of both graphons. In the example, $\pi f_i'(1,\pi)+(1-\pi)f_i'(0,\pi)=1$ for every unit $i$ and $B=2$, so \eqref{eq:two_graphs} gives
\begin{align}\label{eq:lower_expansion}
    \hat{\tau}^{\mathrm{PC}}_{\mathrm{AIE}}(\bE^{\mathrm{ob}})-\hat{\tau}^{\mathrm{PC}}_{\mathrm{AIE}}(\bE)
    =\frac{1}{n}\sum_{i=1}^n\frac{1}{N_i}\sum_{j\ne i}\Delta_{ij}E_{ij}
     +O_p\bigl(\rho_n^{5/8}\bigr)
     +O_p\biggl(\frac{1}{\sqrt n\,\rho_n^{3/8}}\biggr)
     +O_p\biggl(\frac{1}{\sqrt n}\biggr).
\end{align}
Combining \eqref{eq:lower_expansion} and \eqref{eq:lower_missing}, we obtain
\begin{align*}
    \hat{\tau}^{\mathrm{PC}}_{\mathrm{AIE}}(\bE^{\mathrm{ob}})-\hat{\tau}^{\mathrm{PC}}_{\mathrm{AIE}}(\bE)
    =\delta_n-\rho_n\delta_n
     +O_p\biggl(\frac{1}{n\rho_n^{1/4}}\biggr)
     +O_p\bigl(\rho_n^{5/8}\bigr)
     +O_p\biggl(\frac{1}{\sqrt n\,\rho_n^{3/8}}\biggr)
     +O_p\biggl(\frac{1}{\sqrt n}\biggr).
\end{align*}
Here $|\rho_n\delta_n|\le\rho_n^{3/2}$. Since $\rho_n=n^{-1/4}$, the five terms after $\delta_n$ are of the orders $n^{-3/8}$, $n^{-15/16}$, $n^{-5/32}$, $n^{-13/32}$ and $n^{-1/2}$, and each of them is $o_p(\sqrt{\rho_n})$ because $\sqrt{\rho_n}=n^{-1/8}$. Finally, the indicator of $\{U_1\le1/2\}$ is a Bernoulli variable with mean $1/2$ and variance $1/4$, so $\mathbb{E}[\delta_n]=-\sqrt{\rho_n}/2$ and $\operatorname{Var}(\delta_n)=\rho_n/4$ by \eqref{eq:lower_delta}.
\end{proof}

We end with the limiting distribution of the estimator computed from the observed graph in the example \eqref{eq:lower_graphs}, which is stated after \cref{thm:arb_miss_lower} in the main text. In the example, $a_i=1$ and $b_i=1$ in \eqref{def:variance_parameters}, so $\eta_i=0$ and $\sigma_{\mathrm{AIE}}^2=\mathbb{E}[G(U_1,U_2)(a_1^2+a_1a_2)]=2$ in \cref{thm:limit_theorem}, and $\tau_{\mathrm{AIE}}=1$ by \cref{prop:indirect_estimands}, applied with all weights equal to one. The true graph and the potential outcomes satisfy the conditions of \cref{thm:limit_theorem}, as verified in the proof of \cref{thm:arb_miss_lower}, so
\begin{align*}
    \frac{\hat{\tau}^{\mathrm{PC}}_{\mathrm{AIE}}(\bE)-\tau_{\mathrm{AIE}}}{\sqrt{\rho_n}}\Rightarrow\mathcal{N}(0,2).
\end{align*}
The outcomes $Y_i=W_i+M_i/N_i$ are functions of $\bE$ and the treatments, and hence so is $\hat{\tau}^{\mathrm{PC}}_{\mathrm{AIE}}(\bE)$, which is therefore independent of $U_1$. By \cref{thm:arb_miss_lower}, $(\hat{\tau}^{\mathrm{PC}}_{\mathrm{AIE}}(\bE^{\mathrm{ob}})-\tau_{\mathrm{AIE}})/\sqrt{\rho_n}$ differs by $o_p(1)$ from the sum of $(\hat{\tau}^{\mathrm{PC}}_{\mathrm{AIE}}(\bE)-\tau_{\mathrm{AIE}})/\sqrt{\rho_n}$ and $\delta_n/\sqrt{\rho_n}$, which is equal to $-\mathbf{1}\{U_1\le1/2\}$ by \eqref{eq:lower_delta}. The two summands are independent, and the second is $0$ or $-1$ with probability $1/2$ each. By Slutsky's theorem, $(\hat{\tau}^{\mathrm{PC}}_{\mathrm{AIE}}(\bE^{\mathrm{ob}})-\tau_{\mathrm{AIE}})/\sqrt{\rho_n}$ therefore converges in distribution to the mixture of $\mathcal{N}(0,2)$ and $\mathcal{N}(-1,2)$ with equal weights.

\subsection{Proof of \crefpdf{Theorem}{thm:arb_miss_treatment}}\label{proof:thm_arb_miss_treatment}

We prove the theorem by an example in which the graphon is constant, $\pi=1/2$, $\rho_n=n^{-1/4}$, and the outcome of unit $i$ is $Y_i=W_i-1/2$. Without the PC correction, that is, without the terms of Step~4 of Algorithm~\ref{alg:pc_balancing_estimator} that contain the selected eigenvectors, the estimator computed from a graph is then $4/n$ times the sum of $(W_i-1/2)(W_j-1/2)$ over all ordered pairs $(i,j)$ of neighbors in that graph. An edge between two units with the same treatment adds $2/n$ to this quantity, and an edge between two units with different treatments subtracts $2/n$. The observed graph of the example has a few more edges between units with the same treatment than the true graph, and a few fewer edges between units with different treatments, so every pair of units at which the two graphs differ raises this quantity by $2/n$. The graphs differ at each pair with probability $\sqrt{\rho_n}/(4n)$, hence at about $n\sqrt{\rho_n}/8$ pairs, and the quantity is shifted by about $\sqrt{\rho_n}/4$. Different pairs change independently, and for a given unit the expected number of such pairs that contain it is less than $\sqrt{\rho_n}/4=n^{-1/8}/4$, a negative power of $n$. A union bound over the $n$ units therefore gives a bound that does not depend on $n$ on the second moment of the largest number of such pairs that contain one unit, and hence on $\mathbb{E}[\|\bE^{\mathrm{ob}}-\bE\|_{\op}^2]$ (\cref{lem:treat_opnorm}). The PC corrections of the two estimators differ by $o_p(\sqrt{\rho_n})$, because the projections onto the eigenvectors selected for the two graphs are close (\cref{lem:two_graphs_spectrum}).

In the example, $\pi=1/2$, $\rho_n=n^{-1/4}$, the graphon is $G\equiv1$, and $f_i(w,x)=w-1/2$ for every unit $i$. The latent types $U_1,\ldots,U_n$ are independent and uniformly distributed on $[0,1]$, the treatments $W_1,\ldots,W_n$ are independent Bernoulli variables with mean $1/2$, and $V_{ij}$, $1\le i<j\le n$, are independent random variables that are uniformly distributed on $[0,1]$. The three families $(U_i)_{i=1}^n$, $(W_i)_{i=1}^n$ and $(V_{ij})_{i<j}$ are independent of each other. Let $q_n=\sqrt{\rho_n}/(4n)$, and for $i<j$ let
\begin{align}\label{eq:treat_graphs}
    E_{ij}=\mathbf{1}\{V_{ij}\le\rho_n\}
    \qquad\text{and}\qquad
    E_{ij}^{\mathrm{ob}}=\mathbf{1}\biggl\{V_{ij}\le\rho_n+4q_n\Bigl(W_i-\frac{1}{2}\Bigr)\Bigl(W_j-\frac{1}{2}\Bigr)\biggr\}.
\end{align}
Let $\bE$ and $\bE^{\mathrm{ob}}$ be the symmetric matrices with these entries above the diagonal and with zero diagonal. The product $(W_i-1/2)(W_j-1/2)$ is $1/4$ when $W_i=W_j$ and $-1/4$ otherwise, so the threshold in the definition of $E_{ij}^{\mathrm{ob}}$ is $\rho_n+q_n$ for two units with the same treatment and $\rho_n-q_n$ for two units with different treatments. For $n\ge2$, both thresholds lie in $(0,1)$: we have $q_n<\rho_n$ because $4n\sqrt{\rho_n}=4n^{7/8}>1$, and $\rho_n+q_n$ decreases in $n$ and is less than $0.96$ for $n=2$. In this subsection, $O_p$ and $o_p$ refer to $n\to\infty$.

The two graphs differ at the pairs of units for which $V_{ij}$ lies between $\rho_n$ and the threshold of $E_{ij}^{\mathrm{ob}}$. The next lemma gives the sign of the difference at such a pair and the distribution of these pairs.

\begin{lemma}\label{lem:treat_changed_pairs}
Let $n\ge2$. In the example \eqref{eq:treat_graphs}, let $\xi_{ij}=\xi_{ji}=|E_{ij}^{\mathrm{ob}}-E_{ij}|$ for $i<j$. Then, for all $i\ne j$,
\begin{align}\label{eq:treat_sign}
    E_{ij}^{\mathrm{ob}}-E_{ij}=4\Bigl(W_i-\frac{1}{2}\Bigr)\Bigl(W_j-\frac{1}{2}\Bigr)\xi_{ij}.
\end{align}
Conditional on the latent types and the treatments, the variables $\xi_{ij}$, $i<j$, are independent Bernoulli variables with mean $q_n$.
\end{lemma}

\begin{proof}[Proof of \cref{lem:treat_changed_pairs}]
Fix $i<j$. The threshold of $E_{ij}^{\mathrm{ob}}$ in \eqref{eq:treat_graphs} is $\rho_n+q_n$ if $W_i=W_j$ and $\rho_n-q_n$ if $W_i\ne W_j$, so
\begin{align*}
    E_{ij}^{\mathrm{ob}}-E_{ij}=
    \begin{cases}
        \mathbf{1}\{\rho_n<V_{ij}\le\rho_n+q_n\}&\text{if }W_i=W_j,\\
        -\mathbf{1}\{\rho_n-q_n<V_{ij}\le\rho_n\}&\text{if }W_i\ne W_j.
    \end{cases}
\end{align*}
In the first case, the difference is equal to $\xi_{ij}$ and $4(W_i-1/2)(W_j-1/2)=1$. In the second case, the difference is equal to $-\xi_{ij}$ and $4(W_i-1/2)(W_j-1/2)=-1$. This proves \eqref{eq:treat_sign} for $i<j$, and both sides of \eqref{eq:treat_sign} are symmetric in $i$ and $j$.

In both cases, $\xi_{ij}$ is the indicator of the event that $V_{ij}$ lies in an interval of length $q_n$ that is contained in $[0,1]$ and is determined by the treatments. The variables $V_{ij}$, $i<j$, are independent and uniformly distributed on $[0,1]$, and they are independent of the latent types and the treatments. Conditional on the latent types and the treatments, the variables $\xi_{ij}$, $i<j$, are therefore independent, and each of them is equal to one with probability $q_n$.
\end{proof}

By \eqref{eq:treat_sign}, the sum of the absolute values of the entries in row $i$ of $\bE^{\mathrm{ob}}-\bE$ is $\sum_{j\ne i}\xi_{ij}$, the number of units $j$ such that the two graphs differ at the pair $\{i,j\}$. By \cref{lem:treat_changed_pairs}, this number is binomial with mean $(n-1)q_n<n^{-1/8}/4$. The operator norm of $\bE^{\mathrm{ob}}-\bE$ is at most the largest of these $n$ numbers, and a union bound controls the tail probabilities of the largest.

\begin{lemma}\label{lem:treat_opnorm}
In the example \eqref{eq:treat_graphs}, $\mathbb{E}\bigl[\|\bE^{\mathrm{ob}}-\bE\|_{\op}^2\bigr]\le50$ for every $n\ge2$.
\end{lemma}

\begin{proof}[Proof of \cref{lem:treat_opnorm}]
The operator norm of a symmetric matrix is at most its largest absolute row sum, so $\|\bE^{\mathrm{ob}}-\bE\|_{\op}\le\max_i\sum_{j\ne i}\xi_{ij}$ by \eqref{eq:treat_sign}. Fix a unit $i$ and an integer $k\ge1$. If $\sum_{j\ne i}\xi_{ij}\ge k$, then there is a set of $k$ units other than $i$ such that $\xi_{ij}=1$ for every unit $j$ in the set. There are $\binom{n-1}{k}$ sets of $k$ units other than $i$, and by \cref{lem:treat_changed_pairs}, for each of them, the probability that $\xi_{ij}=1$ for every unit $j$ in the set is $q_n^k$. A union bound over these sets and over $i$ gives
\begin{align}\label{eq:treat_row_tail}
    \mathbb{P}\biggl(\max_{1\le i\le n}\sum_{j\ne i}\xi_{ij}\ge k\biggr)
    \le n\binom{n-1}{k}q_n^k
    \le\frac{n(nq_n)^k}{k!}
    =\frac{n^{1-k/8}}{4^kk!},
\end{align}
where the second inequality uses $\binom{n-1}{k}\le n^k/k!$ and the equality uses $nq_n=\sqrt{\rho_n}/4=n^{-1/8}/4$. For $k\ge8$, the right-hand side is at most $4^{-k}$.

The square of a nonnegative integer is the sum of the odd numbers $2k-1$ over the positive integers $k$ that do not exceed it. Hence
\begin{align*}
    \mathbb{E}\bigl[\|\bE^{\mathrm{ob}}-\bE\|_{\op}^2\bigr]
    &\le\mathbb{E}\Biggl[\biggl(\max_{1\le i\le n}\sum_{j\ne i}\xi_{ij}\biggr)^2\Biggr]
    =\sum_{k=1}^\infty(2k-1)\,\mathbb{P}\biggl(\max_{1\le i\le n}\sum_{j\ne i}\xi_{ij}\ge k\biggr)\\
    &\le\sum_{k=1}^7(2k-1)+\sum_{k=8}^\infty\frac{2k-1}{4^k}
    \le50.
\end{align*}
In the second line, we bound the probability by one for $k\le7$ and by \eqref{eq:treat_row_tail} for $k\ge8$. The first sum is $49$, and the second is at most $\sum_{k\ge8}2^{-k}\le1$, because $2k-1\le2^k$.
\end{proof}

The PC corrections contain the projections onto the eigenvectors selected for the two graphs. The projection for the observed graph depends on the treatments, so the terms that contain it cannot be bounded by conditioning on the two graphs. We compare this projection with the projection for the true graph, which is independent of the treatments.

\begin{proof}[Proof of \cref{thm:arb_miss_treatment}]
In this proof, $\|\cdot\|_2$ denotes the Euclidean norm of a vector.

We first verify that the example \eqref{eq:treat_graphs} satisfies the conditions of the theorem. Conditional on the latent types, the edges $E_{ij}$, $i<j$, are independent Bernoulli variables with mean $\rho_n$, so \cref{assump:random_graph_graphon} holds with $G\equiv1$. \Cref{assump:graphon} holds with $c_l=c_u=1$, $r=1$, $\lambda_1=1$ and $\psi_1\equiv1$, because the function $g_1$ in \eqref{eqn:g1_def} is identically one, $\log\rho_n/{\log n}=-1/4$ for every $n\ge2$, and the constant variable $\psi_1(U_i)$ satisfies the Bernstein condition, both sides of which are zero. The function $f_i(w,x)=w-1/2$ does not depend on $x$, so \cref{assump:anonymous} holds with the outcomes $Y_i=W_i-1/2$, and \cref{assump:smoothness} holds with $B=1/2$. \Cref{assump:independence} holds for $\bE$. Parts~(i) and~(iv) hold because the functions $f_i$ are not random and are the same for all units, part~(ii) holds by construction, and part~(iii) holds because $\bE$ is a function of the variables $V_{ij}$, and the latent types and these variables are independent of the treatments. The matrix $\bE^{\mathrm{ob}}$ is symmetric and binary and has zero diagonal. It depends on the treatments: by \eqref{eq:treat_graphs}, the conditional probability that $E_{ij}^{\mathrm{ob}}=1$ given the treatments is $\rho_n+4q_n(W_i-1/2)(W_j-1/2)$. The bound on $\mathbb{E}[\|\bE^{\mathrm{ob}}-\bE\|_{\op}^2]$ is \cref{lem:treat_opnorm}. It remains to prove the last assertion of the theorem.

Let $\bY=(Y_i)_{i=1}^n$ be the vector of the outcomes, so that $\|\bY\|_2=\sqrt n/2$, and let $P$ and $P^{\mathrm{ob}}$ be the orthogonal projections onto the lines spanned by the eigenvectors of $\bE$ and of $\bE^{\mathrm{ob}}$ that are selected in Step~2 of Algorithm~\ref{alg:pc_balancing_estimator} with $r=1$. Since $\pi=1/2$ and $Y_j=W_j-1/2$, the numbers $M_i-\pi N_i$ in \eqref{eq:centered_sums} are the entries of the vector $\bE\bY$. By statement~(i) of \cref{lem:pc_preliminaries}, which applies to any graph, the vector of the weights that Algorithm~\ref{alg:pc_balancing_estimator} computes from $\bE$ is $1/\{\pi(1-\pi)\}=4$ times the projection of $\bE\bY$ onto the orthogonal complement of the selected eigenvector, which is $4(\bE-P\bE)\bY$. Hence
\begin{align*}
    \hat{\tau}^{\mathrm{PC}}_{\mathrm{AIE}}(\bE)=\frac{4}{n}\,\bY^\top(\bE-P\bE)\bY,
\end{align*}
and the same holds for $\bE^{\mathrm{ob}}$ with $P^{\mathrm{ob}}$. Since $P^{\mathrm{ob}}\bE^{\mathrm{ob}}-P\bE=P^{\mathrm{ob}}(\bE^{\mathrm{ob}}-\bE)+(P^{\mathrm{ob}}-P)\bE$, we obtain
\begin{align}\label{eq:treat_decomposition}
    \hat{\tau}^{\mathrm{PC}}_{\mathrm{AIE}}(\bE^{\mathrm{ob}})-\hat{\tau}^{\mathrm{PC}}_{\mathrm{AIE}}(\bE)
    &=\underbrace{\frac{4}{n}\,\bY^\top\bigl(\bE^{\mathrm{ob}}-\bE\bigr)\bY}_{I_1}
      -\underbrace{\frac{4}{n}\,\bY^\top P^{\mathrm{ob}}\bigl(\bE^{\mathrm{ob}}-\bE\bigr)\bY}_{I_2}\notag\\
    &\qquad-\underbrace{\frac{4}{n}\,\bY^\top\bigl(P^{\mathrm{ob}}-P\bigr)\bE\bY}_{I_3}.
\end{align}

We begin with $I_1$. Both matrices have zero diagonal, and $Y_i^2=1/4$ for every $i$, so \eqref{eq:treat_sign} gives
\begin{align*}
    I_1=\frac{4}{n}\sum_{i\ne j}\bigl(E_{ij}^{\mathrm{ob}}-E_{ij}\bigr)Y_iY_j
    =\frac{16}{n}\sum_{i\ne j}Y_i^2Y_j^2\xi_{ij}
    =\frac{1}{n}\sum_{i\ne j}\xi_{ij}
    =\frac{2}{n}\sum_{i<j}\xi_{ij}.
\end{align*}
By \cref{lem:treat_changed_pairs}, the sum over $i<j$ is a binomial variable with parameters $n(n-1)/2$ and $q_n$. Hence $I_1$ has mean $(n-1)q_n$, which differs from $nq_n=\sqrt{\rho_n}/4$ by $q_n\le\rho_n^{1/4}/\sqrt n$, and variance at most $2q_n=\sqrt{\rho_n}/(2n)$. By Chebyshev's inequality,
\begin{align}\label{eq:treat_I1}
    I_1=\frac{\sqrt{\rho_n}}{4}+O_p\biggl(\frac{\rho_n^{1/4}}{\sqrt n}\biggr).
\end{align}

We turn to the projections. As verified above, the true graph $\bE$ satisfies \cref{assump:random_graph_graphon,assump:graphon} with the sparsity level $\rho_n$, with $r=1$ and with $\lambda_1=1$. Let $\tilde\Xi_n$ be the event in \eqref{eq:two_graphs_spectral_event} for this graph. It is determined by $\bE$, and $\mathbb{P}(\tilde\Xi_n)\to1$ by \cref{lem:two_graphs_spectrum}. By \cref{lem:treat_opnorm} and Markov's inequality, $\|\bE^{\mathrm{ob}}-\bE\|_{\op}=O_p(1)$. Since $n\rho_n\to\infty$, it follows that $\|\bE^{\mathrm{ob}}-\bE\|_{\op}\le n\rho_n/8$ with probability tending to one. When this bound holds and $\tilde\Xi_n$ occurs, \cref{lem:two_graphs_spectrum} applies with $A=\bE^{\mathrm{ob}}$. It shows that the lines onto which $P$ and $P^{\mathrm{ob}}$ project are uniquely determined, and its first bound in \eqref{eq:two_graphs_projection_bounds} gives
\begin{align}\label{eq:treat_projection}
    \|P^{\mathrm{ob}}-P\|_{\op}\le\frac{16\,\|\bE^{\mathrm{ob}}-\bE\|_{\op}}{3n\rho_n}.
\end{align}
This bound therefore holds with probability tending to one, and $\|P^{\mathrm{ob}}-P\|_{\op}=O_p(1/(n\rho_n))$.

Next, we bound $\|P\bY\|_2$ and $\|P^{\mathrm{ob}}\bY\|_2$. On the event $\tilde\Xi_n$, the largest absolute eigenvalue of $\bE$ is at least $3n\rho_n/4$ and the next one is at most $n\rho_n/4$, so the projection $P$ is a function of $\bE$. By parts~(ii) and~(iii) of \cref{assump:independence}, the treatments are independent of $\bE$ and of each other, so, conditional on $\bE$, the entries of $\bY$ are independent with mean zero and variance $1/4$. On $\tilde\Xi_n$, the conditional mean of $\|P\bY\|_2^2=\bY^\top P\bY$ given $\bE$ is therefore one quarter of the trace of $P$, and the trace is one because $P$ has rank one. Hence $\mathbb{E}[\mathbf{1}_{\tilde\Xi_n}\|P\bY\|_2^2]\le1/4$, and $\|P\bY\|_2=O_p(1)$ by Markov's inequality in the form \eqref{eq:markov}, applied to $\|P\bY\|_2^2$ with the events $\tilde\Xi_n$, because $\mathbb{P}(\tilde\Xi_n)\to1$. The projection $P^{\mathrm{ob}}$ depends on the treatments, and we compare it with $P$. By \eqref{eq:treat_projection} and $\|\bY\|_2=\sqrt n/2$,
\begin{align}\label{eq:treat_PobY}
    \|P^{\mathrm{ob}}\bY\|_2
    \le\|P\bY\|_2+\|P^{\mathrm{ob}}-P\|_{\op}\,\|\bY\|_2
    =O_p(1)+O_p\biggl(\frac{1}{\sqrt n\,\rho_n}\biggr)
    =O_p(1),
\end{align}
where the last step holds because $\sqrt n\,\rho_n=n^{1/4}\to\infty$.

For $I_2$, the projection $P^{\mathrm{ob}}$ is symmetric. The Cauchy--Schwarz inequality, \eqref{eq:treat_PobY}, $\|\bE^{\mathrm{ob}}-\bE\|_{\op}=O_p(1)$ and $\|\bY\|_2=\sqrt n/2$ therefore give
\begin{align}\label{eq:treat_I2}
    |I_2|\le\frac{4}{n}\,\|P^{\mathrm{ob}}\bY\|_2\,\|\bE^{\mathrm{ob}}-\bE\|_{\op}\,\|\bY\|_2
    =O_p\biggl(\frac{1}{\sqrt n}\biggr).
\end{align}
For $I_3$, recall that the entries of $\bE\bY$ are the numbers $M_i-\pi N_i$. By \cref{lem:exposure_moments}, applied to $\bE$ with all weights equal to one, the conditional second moment of $M_i-\pi N_i$ given $\bE$ is $N_i/4$, and $\mathbb{E}[N_i]=(n-1)\rho_n$. Hence $\mathbb{E}[\|\bE\bY\|_2^2]\le n^2\rho_n/4$, so that $\|\bE\bY\|_2=O_p(n\sqrt{\rho_n})$ by Markov's inequality. Since $\|P^{\mathrm{ob}}-P\|_{\op}=O_p(1/(n\rho_n))$ by \eqref{eq:treat_projection},
\begin{align}\label{eq:treat_I3}
    |I_3|\le\frac{4}{n}\,\|\bY\|_2\,\|P^{\mathrm{ob}}-P\|_{\op}\,\|\bE\bY\|_2
    =O_p\biggl(\frac{1}{\sqrt{n\rho_n}}\biggr).
\end{align}

Combining \eqref{eq:treat_decomposition}, \eqref{eq:treat_I1}, \eqref{eq:treat_I2} and \eqref{eq:treat_I3}, we obtain
\begin{align*}
    \hat{\tau}^{\mathrm{PC}}_{\mathrm{AIE}}(\bE^{\mathrm{ob}})-\hat{\tau}^{\mathrm{PC}}_{\mathrm{AIE}}(\bE)
    =\frac{\sqrt{\rho_n}}{4}
     +O_p\biggl(\frac{\rho_n^{1/4}}{\sqrt n}\biggr)
     +O_p\biggl(\frac{1}{\sqrt n}\biggr)
     +O_p\biggl(\frac{1}{\sqrt{n\rho_n}}\biggr).
\end{align*}
Since $\rho_n\le1$, each of the three $O_p$ terms is $O_p(1/\sqrt{n\rho_n})$, and this is $o_p(\sqrt{\rho_n})$ because $\sqrt n\,\rho_n\to\infty$. This is the last assertion of \cref{thm:arb_miss_treatment}.
\end{proof}

We end with the limiting distributions of the two estimators in the example \eqref{eq:treat_graphs}, which are stated after \cref{thm:arb_miss_treatment} in the main text. No outcome depends on the treatment of another unit, so $\bar{\tau}_{\mathrm{AIE}}=0$ and $\tau_{\mathrm{AIE}}=0$. Moreover, $a_i=1$ and $b_i=0$ in \eqref{def:variance_parameters}, so $\eta_i=0$ and $\sigma_{\mathrm{AIE}}^2=\mathbb{E}[G(U_1,U_2)(a_1^2+a_1a_2)]=2$ in \cref{thm:limit_theorem}. The true graph and the potential outcomes satisfy the conditions of that theorem, as verified in the proof of \cref{thm:arb_miss_treatment}. \Cref{thm:limit_theorem}, \cref{thm:arb_miss_treatment} and Slutsky's theorem therefore give
\begin{align*}
    \frac{\hat{\tau}^{\mathrm{PC}}_{\mathrm{AIE}}(\bE)}{\sqrt{\rho_n}}\Rightarrow\mathcal{N}(0,2)
    \qquad\text{and}\qquad
    \frac{\hat{\tau}^{\mathrm{PC}}_{\mathrm{AIE}}(\bE^{\mathrm{ob}})}{\sqrt{\rho_n}}\Rightarrow\mathcal{N}\biggl(\frac{1}{4},2\biggr).
\end{align*}